\documentclass{article}

\usepackage{graphicx}
\usepackage[utf8]{inputenc}
\usepackage[margin=0.6in]{geometry} 
\usepackage{mathtools,amsmath,amsthm,amssymb,amsfonts}
\usepackage[backend=bibtex, style=alphabetic]{biblatex}
\usepackage{xcolor}
\usepackage{hyperref}
\usepackage{bbm}
\usepackage{enumitem}
\usepackage{blindtext}
\usepackage{hyperref}
\usepackage{caption}
\usepackage{subcaption}
\usepackage{float}
\usepackage{enumitem} 
\usepackage[final]{showlabels}
\usepackage{esdiff}
\usepackage{bookmark}
\usepackage{stmaryrd}

\DeclareMathAlphabet{\pazocal}{OMS}{zplm}{m}{n}
\DeclareFontFamily{T1}{calligra}{}
\DeclareFontShape{T1}{calligra}{m}{n}{<->s*[1.44]callig15}{}
\DeclareMathAlphabet{\mathcalligra}{T1}{calligra}{m}{n}

\makeatletter
\newcommand*{\rom}[1]{\expandafter\@slowromancap\romannumeral #1@}
\newcommand{\Exp}{\mathbb{E}}
\newcommand{\N}{\mathbb{N}}
\newcommand{\R}{\mathbb{R}}

\newcommand{\Z}{\mathbb{Z}}

\newcommand{\Prob}{\mathbb{P}}

\newcommand{\Div}{\mathrm{div}}

\newcommand{\ind}{\mathbf{1}}
\newcommand{\dist}{\mathrm{\mathbf{d}}}
\newcommand{\trace}{\text{Tr}}
\newcommand{\Id}{\text{Id}}

\newcommand{\bX}{X}
\newcommand{\bx}{x}
\newcommand{\by}{y}
\newcommand{\bz}{z}
\newcommand{\bb}{b}
\newcommand{\bXi}{\xi}
\newcommand{\btheta}{\theta}
\newcommand{\bF}{F}
\newcommand{\bK}{K}
\newcommand{\bm}{m}

\newcommand{\footremember}[2]{%
    \footnote{#2}
    \newcounter{#1}
    \setcounter{#1}{\value{footnote}}%
}
\providecommand{\keywords}[1]
{
  \small	
  \textbf{Keywords: } #1
}
\providecommand{\classification}[1]
{
  \small	
  \textbf{AMS Subject classification (2020): } #1
}

\newtheorem{theorem}{Theorem}[section]
\newtheorem{proposition}{Proposition}[section]
\newtheorem{lemma}{Lemma}[section]
\theoremstyle{definition}

\theoremstyle{definition}
\newtheorem{remark}{Remark}[section]

\newtheorem{corollary}{Corollary}[section]

\newtheorem{def-theorem}{Definition-Theorem}[section]

\numberwithin{equation}{section}

\title{Well-posedness of some singular kinetic McKean-Vlasov SDEs: degenerate Brownian motion as a driving noise}
\author{Anna Bahrii \footremember{alley}{Laboratoire de Modélisation Mathématiques d’Evry (LAMME), UMR CNRS 8071, Université d’Evry Val d’Essonne Paris Saclay, 23 Boulevard de France, 91037 Evry, France. Email: \href{mailto:anna.bahrii@univ-evry.fr}{anna.bahrii@univ-evry.fr}}}
\date{}

\begin{document}

\maketitle

\begin{abstract}
    We study the well-posedness of the kinetic McKean-Vlasov equation with singular (possibly distributional) interaction kernels acting on the $2d$ components of the system driven by a Brownian motion, which acts only on the first $d$ components. We prove global existence and uniqueness of a weak solution for the equation when the kernels belong to a suitable anisotropic Lebesgue-Besov space (in time-space) under the assumption that the initial distribution of the degenerate system belongs to an appropriate anisotropic Lebesgue-Hölder space, the kernels are divergence-free in each direction, and the coefficients are small enough. Strong well-posedness is provided under slightly stronger regularity assumptions on the kernels. The results rely on the regularizing properties of the degenerate noise, which are obtained in a Lebesgue-Hölder space.
\end{abstract}


\classification{60H10, 60H50, 60G52, 35K55, 35Q84, 30H25}

\tableofcontents

\section{Introduction}
\subsection{Statement of the problem}

We are interested in establishing the well-posedness (existence and uniqueness of a suitable solution) of the kinetic McKean-Vlasov stochastic differential equation (SDE) given by
\begin{align}
    \label{def-mckean-simple}
    \begin{dcases}
        d\bX^1_s=(\bb_1(s,\cdot)\ast\mu_s)(\bX^1_s,\bX^2_s)ds+dW_s\quad                                   \\
        d\bX^2_s=\big(\bX^1_s+(\bb_2(s,\cdot)\ast\mu_s)(\bX^1_s,\bX^2_s)\big)ds, & (\bX^1_0,\bX^2_0)\sim\mu_0\in\mathcal{P}(\R^{2d}),
    \end{dcases}
\end{align}
where $(W_s)_{s\geq0}$ is a $d$-dimensional Brownian motion, $d\geq1$, $T<+\infty$ is the final time horizon. We denote $\bX_s=(\bX^1_s,\bX^2_s)$ and $\mu_s:=\text{Law}(\bX_s)$. Above, $\mathcal{P}(\R^{2d})$ denotes the set of probability measures on $\R^{2d}$, $\mu_0\in\mathcal{P}(\R^{2d})$ is the initial distribution of the system, $\bb_j:\R_+\times\R^{2d}\to\R^d$, $j=1,2$, and $\ast$ denotes a spatial convolution on $\R^{2d}$:
\begin{align*}
    (\bb_j(s,\cdot)\ast\mu_s)(\bx)=\int_{\R^{2d}}\bb_j(s,\bx-\by)\mu_s(d\by),\quad (s,\bx)\in[0,T]\times\R^{2d},\quad j=1,2,
\end{align*}
whenever it is well-defined. In \eqref{def-mckean-simple}, we consider kernels $\bb_1,\bb_2$ belonging to some appropriate anisotropic Lebesgue-Besov spaces in time and space. We refer to Section \ref{section-spaces} for the definition of (anisotropic) Besov spaces.

\vspace{1mm}

We are concerned with the regularization effects of the degenerate Brownian noise (i.e., such that its dimension $d$ is strictly less than the dimension of the system $2d$) in the pair of non-linear differential equations, where the non-linearity is given by the drift convoluted in space with the full law of the equation. We say that such an equation is \emph{non-linear} in the sense of McKean-Vlasov. Under some regularity assumptions on $\mu_0$ and under the assumptions that $\Div_{\bx_1}(\bb_1)=\Div_{\bx_2}(\bb_1)=0$, $\Div_{\bx_1}(\bb_2)=\Div_{\bx_2}(\bb_2)=0$ (i.e., the divergence is taken in all the directions, on which the kernel depends) and $\mu_0,\bb_1,\bb_2$ are small enough in appropriate norms, we prove the regularizing properties of the law of \eqref{def-mckean-simple}, and we show the weak and strong well-posedness for possibly distributional interaction kernels. Our proof strategy consists of linearizing \eqref{def-mckean-simple} to make it suitable for a fixed-point argument, which allows us to obtain results for the non-linear Fokker-Planck equation related to \eqref{def-mckean-simple}. We are able to obtain the regularity estimates for such an equation by utilizing the existing Schauder theory \cite{chaudruderaynalDegenerateSchauder} on the iterated equation. We highlight that the condition $\Div_{\bx_1}(\bb_1)=\Div_{\bx_2}(\bb_2)=0$ comes from the suitable change of variables, which permits making a connection between the Fokker-Planck equation related to \eqref{def-mckean-simple} and a backward Kolmogorov equation suitable for invoking the existing Schauder estimates (see Section \ref{section-pde-proof} and equation \eqref{def-iterated-bk-pde}). On the other hand, the condition $\Div_{\bx_2}(\bb_1)=\Div_{\bx_1}(\bb_2)=0$ is strongly connected to the additional regularity of the law in the degenerate directions, which is needed for the fixed-point argument (see Section \ref{section-pde-proof-uniform-derivative}).

\paragraph{Regularization by noise: the non-degenerate framework.}
Regularization by noise is a phenomenon that describes how the presence of noise can convert an ill-posed ODE into a well-posed SDE, see \cite{Flandoli2011RBN} for an overview of the topic. The question of how irregular the coefficients can be for the Brownian motion-driven SDE to remain well-posed in some sense has been well understood in the literature when the noise is non-degenerate. In this short overview of the literature, we focus on singular drifts and additive noise. Linear in the sense of McKean-Vlasov Brownian-driven SDEs were first studied in \cite{zvonkin} and \cite{Veretennikov1981}, where the authors established strong existence and uniqueness with the drift being bounded and Borel measurable for $d=1$ and $d>1$, respectively. Krylov and Röckner proved in \cite{KrylovRockner2005LpLq} that a linear Brownian SDE is strongly well-posed when the drift belongs to the $L^q_t-L^p_x$ space with $d/p+2/q<1$. We also mention \cite{rockner2025sdescriticaltimedependent}, where a strong well-posedness result is proven in the critical Brownian case $d/p+2/q=1$, and \cite{krylov21pd}, which proves a strong well-posedness result for a time-homogeneous drift when $d/p=1$. This phenomenon has also been studied for pure jump $\alpha$-stable process as a driving noise, $\alpha\in(0,2]$ with $\alpha=2$ being Brownian noise: \cite{XieZhang2020LpLq,deraynal2022-linear-besov,DelarueDiel2016RoughPaths,KrempPerkowski2022}.

\vspace{1mm}

In the non-linear setting, when the dependency on the measure is not necessarily through the convolution, the classical work is by Sznitman \cite{sznitman}, where, under the Lipschitz regularity assumption, the strong well-posedness of the McKean-Vlasov equation is obtained, and the equation is understood as a limit of a system of interacting particles as the number of particles goes to infinity. Later, the assumptions were weakened in \cite{ChdRFMcKeanVlasovWP}. Therein, the authors addressed weak and strong well-posedness under some Hölder-type regularity assumptions on the coefficients w.r.t. the space and measure arguments.

\vspace{1mm}

When the drift is a convolution dependency with the measure, the authors in \cite{deraynal2022multidimensional} and \cite{deraynal2023multidimensionalstabledrivenmckeanvlasov} studied how this particular dependency has a ``double'' regularization effect for a singular drift $b$ compared to the linear case. More precisely, for a kernel living in the Lebesgue-Besov space $L^r_t-B^\beta_{p,q}$ with the coefficients satisfying $\beta>-1+\frac{2}{r}+\frac{d}{p}$, the corresponding McKean-Vlasov SDE is weakly and strongly well-posed. The lowest achievable threshold here is $\beta>-1$ compared to $\beta>-1/2$ in the linear setting. In \cite{deraynal2023multidimensionalstabledrivenmckeanvlasov}, the authors showed how additional regularity of the initial distribution of the equation can improve the previous conditions on the parameters and even allow for lower regularity of the kernel. Precisely, assuming that $\text{Law}(X_0)=\mu_0\in B^{\beta_0}_{p_0,q_0}$, weak and strong well-posedness holds if $\beta>-1+\frac{2}{r}+\big(-\beta+\frac{d}{p}-(\beta_0+\frac{d}{p_0'})(1\wedge\frac{p_0'}{p})\big)_+$, where $\frac{1}{p_0'}=1-\frac{1}{p_0}$. The positive part indicates that the smoothness of the initial data helps only up to a certain threshold, which, in this case, is still $\beta>-1$. However, with the initial data smooth enough, this condition allows us to consider a larger class of interaction kernels. This configuration also allowed the authors in \cite{deraynal2023multidimensionalstabledrivenmckeanvlasov} to reach the regularity $\beta=-1$ if $b,\Div(b)\in L^r_t-B^\beta_{p,q}$ and $1>\frac{2}{r}+\big(1+\frac{d}{p}-(\beta_0+\frac{d}{p_0'})(1\wedge\frac{p_0'}{p})\big)_+$ for the weak and strong well-posedness. While the condition $\Div(b)\in L^r_t-B^\beta_{p,q}$ may seem restrictive, the kernels satisfying $\Div(b)=0$ cover a wide class of examples, see Section 5 in the mentioned work. Finally, in \cite{bahrii2025wellposednessstabledrivenmckeanvlasovstochastic} the author reached the regularity $\beta>-2$ under the similar condition $\beta>-2+\frac{2}{r}+\big(-\theta-\beta+\frac{d}{p}-(\beta_0+\frac{d}{p_0'})(1\wedge\frac{p_0'}{p})\big)_+$, with $b,\Div(b)\in L^r_t-B^\beta_{p,q}$, where $-\theta\in(-1/2,0]$ is an auxiliary parameter corresponding to the spatial regularity of the convolution drift. The well-posedness is understood in the sense of the martingale problem or/and as weak well-posedness, depending on $r,\theta$, which should satisfy some additional conditions, and depending on the smoothness of the initial measure. Additionally, in the aforementioned works, the results are obtained for an $\alpha$-stable driving noise with $\alpha\in(1,2]$. 

\vspace{1mm}

Let us also mention \cite{bondi2026nonlocalsingularnonlinearfokkerplanck}, where the authors addressed the well-posedness of the rough martingale problem associated with the singular McKean-Vlasov equation with a different drift structure, which is less related to the current work. Therein, the drift is given by $F(K\ast v(s,X_s))b(s,X_s)$, where $v(s,\cdot)$ is the law density of $X_s$, $K$ is some probability density function having some Hölder regularity, $F$ is continuously differentiable with a bounded and Lipschitz derivative, and $b$ is a Besov distribution in the space variable of regularity in $(-1/2,0)$.

\paragraph{Regularization by noise: the degenerate framework.} The kinetic system 
\begin{align*}
    \begin{dcases}
        d\bX^1_s=\bF_1(s,\bX^1_s,\bX^2_s)ds+dW_s                  \\
        d\bX^2_s=\bF_2(s,\bX^1_s,\bX^2_s)ds,\quad & \bX_0=\bx\in\R^{2d},
    \end{dcases}
\end{align*} 
describes the position and velocity of an average moving particle. Such a system was studied in \cite{CdRStrongKinetic} and \cite{CdRWeakKinetic}, where the author reached almost sharp Hölder regularity thresholds for $\bF_2$ for weak and strong well-posedness. In \cite{CdRStrongKinetic}, the author showed that the kinetic system admits a unique strong solution when the Hölder exponent of $\bF_2(s,\bx_1,\cdot)$ is strictly greater than $2/3$. In \cite{CdRWeakKinetic}, weak well-posedness was obtained under a weaker condition that the Hölder exponent of $\bF_2(s,\bx_1,\cdot)$ is strictly greater than $1/3$. In both cases, $\bF_2(s,\cdot,\bx_2)$ must be Lipschitz continuous and $\bF_1(s,\cdot,\cdot)$ also has to be Hölder continuous. Importantly, for the noise to have a way to propagate into the degenerate equation, such a system should satisfy a so-called Hörmander-type condition first described in \cite{Hormander}, which roughly requires that $D_{1}\bF_2(s,\cdot)$ is non-degenerate. 

\vspace{1mm}

The weak well-posedness results were extended to the chain of equations
 \begin{align}
    \label{def-general-deg-sde}
    \begin{dcases}
        d\bX^1_s=\bF_1(s,\bX^1_s,...,\bX^n_s)ds+dW_s                  \\
        d\bX^2_s=\bF_2(s,\bX^1_s,\bX^2_s,...,\bX^n_s)ds\\
        \;\;\vdots \\
        d\bX^n_s=\bF_n(s,\bX^{n-1}_s,\bX^n_s)ds,\quad & \bX_0=\bx\in\R^{nd},\ n\geq2,
    \end{dcases}
\end{align} 
in \cite{ChdRMKineticChain}: it is a natural extension of the kinetic setup. Similarly, the strong well-posedness of \eqref{def-general-deg-sde} was established in \cite{CdRHMChainStrongWP}.

\vspace{2mm}

Let us now discuss the known well-posedness results for kinetic McKean-Vlasov equations. In \cite{hao2023secondorderfractionalmeanfield}, the authors established local and global weak and strong well-posedness of a singular $\alpha$-stable noise-driven kinetic McKean-Vlasov system $\bF_1(s,\bx_1,\bx_2)=(b\ast\text{Law}(\bX_s))(s,\bx_1,\bx_2)$ and $\bF_2(s,\bx_1,\bx_2)=\bx_1$. Therein, the regularity thresholds obtained for $b$ are compatible with the mentioned results in the non-degenerate setting and correspond to $\beta>-1$ under some assumptions on the initial measure. In \cite{PascucciRondelliKineticMcKeanVlasov}, the authors considered a general dependency on the law in the drift: $\bF_1(s,\bx)=B^0\bx+\tilde{\bF}_1(s,\bx,\text{Law}(\bX_s))$ and $\bF_2(s,\bx)=B^1\bx$, where $B^0,B^1$ are constant matrices of dimension $d\times 2d,d\times 2d$. Here, the drifts should be bounded, measurable, $\bF_2(s,\cdot)$ is assumed to satisfy a weak Hörmander's condition, and $\tilde{\bF}_1(s,\cdot)$ must be Hölder continuous in the spatial variables and the measure argument w.r.t. the anisotropic distance (see Section \ref{section-spaces} for the definitions). In this case, this non-linear equation is strongly well-posed. In \cite{ISSOGLIODegenerateMcKeanVlasov}, the authors considered a similar structure with $\bF_1(s,\bx)=B^0\bx+\tilde{\bF}_1\Big(\frac{\text{Law}(\bX_s)}{dx}(\bx)\Big)b(s,\bx)$, where $\frac{\text{Law}(\bX_s)}{dx}$ is the density of $\bX_s$ at time $s\geq0$, and $\bF_2(s,\bx)=B^1\bx$. Here, $B^0,B^1$ denote constant matrices of dimension $d\times 2d$, $d\times 2d$ respectively, $\tilde{\bF}_1$ is a matrix-valued Borel function, and $b(s,\cdot)$ is an anisotropic Besov distribution of regularity in $(-1/2,0)$. One of the difficulties there is to properly define the singular product. The authors obtained existence and uniqueness in law through the martingale problem formulation. Additionally, the result is also stated for a Brownian motion of dimension $<2d$. We finally mention \cite{PascucciRondelliVeretDegenerateMcKeanVlasov}, where the dependency on the law of the process is given by: $\bF_i(s,\bx)=\tilde{\bF}_i(s,\bx,\text{Law}(\bX_s))=\Exp[\tilde{\bF}_i(s,\bx,\bX_s)]$, for all $i=1,2$. Under assumptions that $|\tilde{\bF}_i(s,x,y)|\leq C(1+|x|+|y|)$, $\tilde{\bF}_i$ is continuous in $(\bx_2,\by_2)$ uniformly in $(t,\bx_1,\by_1)$, and the initial distribution has a finite fourth moment, the authors obtained the existence of a weak solution. If furthermore $\bF_2$ does not depend on the law, i.e., if it is linear in the sense of McKean-Vlasov in the degenerate components, then the weak solution is unique.

\vspace{1mm}

We refer the interested reader to the survey \cite{SurveyMckeanVlasov} on singular McKean-Vlasov equations in both degenerate and non-degenerate cases and to the recent lecture notes on kinetic McKean-Vlasov models \cite{PagliaraniKineticMcKeanVlasov}.

\paragraph{Organization of the paper.} The article is organized as follows. In Section \ref{section-spaces}, we introduce the notations needed to state the main results, which include definitions of the function spaces being used in the work. In Section \ref{section-results}, we state the main result for the McKean-Vlasov equation \eqref{def-mckean-simple}. In Section \ref{section-proof-outline}, we give the properties of Besov spaces that are used to prove the results, and the outline of the proof is given. In particular, we explain the main difficulties. Section \ref{section-pdes} is devoted to stating and proving the non-linear PDEs (related to \eqref{def-mckean-simple}) results. More precisely, Section \ref{section-pde-statement} provides the main PDEs results as well as discusses some potential generalizations of the results. In Section \ref{section-pde-proof}, we prove the main PDE result given by Theorem \ref{prop-pde-bk}. This section is split into four parts. Section \ref{section-pde-proof-uniform} deals with proving the uniform estimates needed for the fixed point theorem. In Section \ref{section-pde-proof-uniform-derivative}, we provide the regularity result for the degenerate derivatives of the density. Section \ref{section-pde-proof-contraction} provides the statement for the contraction property of a certain map, with the detailed proof in Appendix \ref{appendix-contraction-proof}. Finally, in Section \ref{section-pde-proof-conclusion}, we conclude the proof of Theorem \ref{prop-pde-bk} by applying the fixed point theorem and by showing some properties of the obtained limit. Section \ref{section-martingale-pb} is devoted to the well-posedness of the McKean-Vlasov equation \eqref{def-mckean-simple} in weak and strong senses.

\paragraph{Acknowledgements.} I would like to thank my advisor Stéphane Menozzi for all the productive discussions, suggestions and very careful reading of this article.

\subsection{Hölder and Besov spaces: notation}
\label{section-spaces}

\paragraph{Isotropic Hölder spaces.} We denote $C^{k+\gamma}(\R^m,\R^\ell)$ with $m\in\{1,d,2d\}$, $\ell\in\{1,d,d^2,2d\}$, $k\in\N\cup\{0\}$, $\gamma\in(0,1)$, the space of functions having continuous derivatives up to order $k$ and whose $k$-th derivative is $\gamma$-Hölder continuous. More precisely, for $\vartheta\in\N$ if $m\in\{1,d\}$ and $\vartheta=(\vartheta_1,\vartheta_2)\in\N^2$ is a multi-index if $m=2d$ with $|\vartheta|=\sum_{i=1}^2\vartheta_i$,
\begin{align*}
    C^{k+\gamma}(\R^m,\R^\ell):=\Big\{f:\R^m\to\R^\ell:\ \sum_{i=1}^k\sup_{|\vartheta|=i}\|D^\vartheta f\|_{L^\infty(\R^m,\R^\ell)}+\sup_{|\vartheta|=k}[D^\vartheta f]_{\gamma}<+\infty\Big\},
\end{align*}
where $[D^\vartheta f]_{\gamma}$ denotes a Hölder modulus of $D^\vartheta f$ and is defined as
\begin{align*}
    [D^\vartheta f]_{\gamma}:=\sup_{\substack{\bx,\by \in\R^m\\ \bx\neq \by}}\frac{|D^\vartheta f(\bx)-D^\vartheta f(\by)|}{|\bx -\by |^\gamma},
\end{align*}
where $D^\vartheta f$ denotes the $\vartheta$-th order derivative tensor of $f$ w.r.t. $\bx$. Precisely, if $m\in\{1,d\}$, then $D^{\vartheta}f$ is a vector of partial derivatives of $f$ of order $\vartheta$, and if $m=2d$, then $D^{\vartheta}f=D^{\vartheta_1}_{\bx_1}D^{\vartheta_2}_{\bx_2}f$. The space $C^{k+\gamma}(\R^m,\R^\ell)$ is equipped with the usual Hölder semi-norm
\begin{align*}
    \|f\|_{C^{k+\gamma}(\R^m,\R^\ell)}:=\sum_{i=1}^k\sup_{|\vartheta|=i}\|D^\vartheta f\|_{L^\infty(\R^m,\R^\ell)}+\sup_{|\vartheta|=k}[D^\vartheta f]_{\gamma}.
\end{align*}

In particular, if $k=0$, then
\begin{align*}
    C^{\gamma}(\R^m,\R^\ell):=\Big\{f:\R^m\to\R^\ell:\ [f]_{\gamma}<+\infty\Big\}.
\end{align*}

We also define a corresponding Hölder space equipped with the usual Hölder norm:
\begin{align*}
    C^{k+\gamma}_{\mathrm{b}}(\R^m,\R^\ell):=\Big\{f\in C^{k+\gamma}(\R^m,\R^\ell):\ \|f\|_{L^\infty(\R^m,\R^\ell)}<+\infty\Big\}.
\end{align*}

\paragraph{Anisotropic Hölder spaces.} For $\bx,\by \in\R^{2d}$, $\bx_k=(\bx_{k1},...,\bx_{kd})$, $\by_k=(\by_{k1},...,\by_{kd})$ for $k=1,2$, and for $0\leq t\leq s<+\infty$, we set
\begin{align}
    \label{def-d}
    \dist(\bx,\by):=\sum_{k=1}^{2}|\by_k-\bx_k|^{\frac{1}{2k-1}}
\end{align}
and
\begin{align*}
    \dist_{P}((t,\bx),(s,\by)):=(s-t)^{\frac{1}{2}}+\dist(\bx,\by),
\end{align*}
where $|\cdot|$ denotes the Euclidian distance on $\R^d$. Then $\dist_{P}$ is a homogeneous quasi-distance corresponding to the dilation operator $\delta_\lambda:\R_+\times\R^{2d}\to\R_+\times\R^{2d}$, $\lambda>0$, defined by
\begin{align*}
    \delta_\lambda(t,\bx):=(\lambda^2 t,\lambda \bx_1,\lambda^{3} \bx_2).
\end{align*}

More precisely, we have
\begin{align*}
    \dist_{P}(\delta_\lambda(t,\bx),\delta_\lambda(s,\by))=\lambda\dist_{P}((t,\bx),(s,\by)).
\end{align*}

The dilation operator reflects the multi-scale behaviour of \eqref{def-mckean-simple}, the nature of which is the appearance of the integral of a Brownian motion. In other words, the exponents appearing in the definition of $\dist$ correspond to the characteristic time-scale of a Brownian motion and its integral. The distance $\dist_P$ is then well adapted to the considered dynamics. See, e.g., \cite{Lanconelli1994OnAC} for more details. 

\vspace{1mm}

Note that for $k=1,2$ the following inequality holds
\begin{align}
    \label{ineq-distance-property}
    |\by_k-\bx_k|\leq\Big(\sum_{j=1}^{2}|\by_j-\bx_j|^{\frac{1}{2j-1}}\Big)^{2k-1}\leq\dist(\bx,\by)^{2k-1}.
\end{align}

\vspace{1mm}

We denote $C^{k+\gamma}_{\dist}(\R^{2d},\R^\ell)$ the anisotropic Hölder space given by
\begin{align}
    \label{def-anisotropic-homogeneous-holder}
    C^{k+\gamma}_{\dist}(\R^{2d},\R^\ell):=\Big\{f:\R^{2d}\to\R^\ell:\ \sup_{\bz_2\in\R^{d}}\|f(\cdot,\bz_2)\|_{C^{k+\gamma}(\R^d,\R^\ell)}+\sup_{\bz_1\in\R^{d}}\|f(\bz_1,\cdot)\|_{C^{\frac{k+\gamma}{3}}(\R^d,\R^\ell)}<+\infty\Big\}.
\end{align}

In particular, for $k=0$, $\|f\|_{C^{\gamma}_{\dist}(\R^{2d},\R^\ell)}$ is equivalent to 
\begin{align*}
    [f]_{\gamma,\dist}:=\sup_{\substack{\bx,\by \in\R^{2d}\\ \bx\neq \by}}\frac{|f(\bx)-f(\by)|}{\dist(\bx,\by)^\gamma}.
\end{align*}

Similarly to the usual Hölder space, we denote the subspace of $C^{k+\gamma}_{\dist}$ of bounded functions as
\begin{align*}
    C^{k+\gamma}_{\mathrm{b},\dist}(\R^{2d},\R^\ell):=\Big\{f\in C^{k+\gamma}_{\dist}(\R^{2d},\R^\ell):\ \|f\|_{L^\infty(\R^{2d},\R^\ell)}<+\infty\Big\}.
\end{align*}

\paragraph{Isotropic Besov spaces.} We denote $B^\gamma_{p,q}(\R^d,\R^\ell)$ with $\ell\in\{1,d,d^2,2d\}$ the \emph{Besov space} with regularity index $\gamma\in\R$ and integrability parameters $p,q\in[1,+\infty]$. The \emph{thermic characterization} of the space is given by
\begin{align*}
    B^\gamma_{p,q}(\R^d,\R^\ell)=\big\{f\in\mathcal{S}'(\R^d,\R^\ell):\ \|f\|_{B^\gamma_{p,q}(\R^d,\R^\ell)}:=\|\tilde{p}_{1}\ast f\|_{L^p(\R^d,\R^\ell)}+\mathcal{T}^\gamma_{p,q}(f)<+\infty\big\},
\end{align*}
where $\mathcal{S}'(\R^d,\R^\ell)$ denotes the dual space of the Schwartz class $\mathcal{S}(\R^d,\R^\ell)$, $\tilde{p}_v$ is the density function at time $v>0$ of the $d$-dimensional isotropic Brownian motion, and $\mathcal{T}^\gamma_{p,q}(f)$ is the thermic part of the norm defined by
\begin{align}
    \label{def-T-besov-isotropic}
    \mathcal{T}^\gamma_{p,q}(f):=
	\begin{dcases}
		\displaystyle\Bigg(\int_0^1\frac{dv}{v}v^{(n-\frac{\gamma}{2})q}\|\partial_v^n \tilde{p}_v\ast f\|^q_{L^p(\R^d,\R^\ell)}\Bigg)^{1/q},\quad & 1\leq q<+\infty, \\
		\\[0pt]
		\displaystyle\sup_{v\in(0,1]}v^{(n-\frac{\gamma}{2})}\|\partial_v^n \tilde{p}_v\ast f\|_{L^p(\R^d,\R^\ell)},\quad                      & q=\infty.
	\end{dcases}
\end{align}

Here, $n\in\big(\frac{\gamma}{2},+\infty\big)\cap\Z_+$. Importantly, when $\gamma\in\R_+\backslash\N$, $B^\gamma_{\infty,\infty}(\R^d,\R^\ell)$ coincides with $C^\gamma_{\mathrm{b}}(\R^d,\R^\ell)$.

\vspace{1mm}

We also define homogeneous Besov space through the thermic characterization for the same set of parameters:
\begin{align*}
    \dot{B}^\gamma_{p,q}(\R^d,\R^\ell)=\big\{f\in\mathcal{S}'(\R^d,\R^\ell):\ \|f\|_{\dot{B}^\gamma_{p,q}(\R^d,\R^\ell)}:=\dot{\mathcal{T}}^\gamma_{p,q}(f)<+\infty\big\},
\end{align*}
where
\begin{align*}
    \dot{\mathcal{T}}^\gamma_{p,q}(f):=
	\begin{dcases}
		\displaystyle\Bigg(\int_0^{+\infty}\frac{dv}{v}v^{(n-\frac{\gamma}{2})q}\|\partial_v^n \tilde{p}_v\ast f\|^q_{L^p(\R^{d},\R^\ell)}\Bigg)^{1/q},\quad & 1\leq q<+\infty, \\
		\\[0pt]
		\displaystyle\sup_{v\in(0,+\infty]}v^{(n-\frac{\gamma}{2})}\|\partial_v^n \tilde{p}_v\ast f\|_{L^p(\R^{d},\R^\ell)},\quad                      & q=\infty.
	\end{dcases}
\end{align*}

Furthermore, when $p,q=+\infty$, $\gamma\in\R_+\backslash\N$, we have $\dot{B}^\gamma_{\infty,\infty}(\R^d,\R^\ell)=C^\gamma(\R^d,\R^\ell)$.

\paragraph{Anisotropic Besov spaces.} Similarly to the Hölder spaces, we extend the notion of an isotropic Besov space to an anisotropic one. For $\gamma\in\R$, $p,q\in[1,+\infty]$, the \emph{thermic characterization} of the anisotropic Besov space is given by
\begin{align*}
    B^\gamma_{p,q,\dist}(\R^{2d},\R^\ell)=\big\{f\in\mathcal{S}'(\R^{2d},\R^\ell):\ \|f\|_{B^\gamma_{p,q}(\R^{2d},\R^\ell)}:=\|\tilde{p}^{\dist}_{1}\ast f\|_{L^p(\R^{2d},\R^\ell)}+\mathcal{T}^\gamma_{p,q,\dist}(f)<+\infty\big\},
\end{align*}
where
\begin{align*}
    \mathcal{T}^\gamma_{p,q,\dist}(f):=
	\begin{dcases}
		\displaystyle\Bigg(\int_0^1\frac{dv}{v}v^{(n-\frac{\gamma}{2})q}\|\partial_v^n \tilde{p}^{\dist}_v\ast f\|^q_{L^p(\R^{2d},\R^\ell)}\Bigg)^{1/q},\quad & 1\leq q<+\infty, \\
		\\[0pt]
		\displaystyle\sup_{v\in(0,1]}v^{(n-\frac{\gamma}{2})}\|\partial_v^n \tilde{p}^{\dist}_v\ast f\|_{L^p(\R^{2d},\R^\ell)},\quad                      & q=\infty.
	\end{dcases}
\end{align*}

Here, $n\in\big(\frac{\gamma}{2},+\infty\big)\cap\Z_+$ as before and we denote by $\tilde{p}^{\dist}_v$ a density at time $v>0$ given by
\begin{align}
    \label{def-anis-density-besov-space}
    \tilde{p}^{\dist}_v(\bz)=\tilde{p}^{1}_v(\bz_1)\tilde{p}^{2}_v(\bz_2),\quad \bz_1,\bz_2\in\R^d,
\end{align}
where $\tilde{p}^{k}_v(\bz_k)$ is a density of an isotropic $d$-dimensional Gaussian process given by
\begin{align*}
    \tilde{p}^{k}_v(\bz_k)=\frac{1}{(2\pi)^{d/2}v^{(2k-1)d/2}}\exp\Bigg(-\frac{|\bz_k|^2}{v^{2k-1}}\Bigg).
\end{align*}

See \cite{menozzi2026heatkernelestimtesbrownian} for some details about the thermic characterization of anisotropic Besov spaces and \cite{hao2023secondorderfractionalmeanfield} for a characterization through a anisotropic Littlewood-Paley decomposition. We also refer to \cite{Triebel3} for general theory of anisotropic spaces and to \cite{StochKineticEq-AnisotropicBesov-ZhangZhang} for vector-valued anisotropic Besov spaces. Similarly to the isotropic case, when $\gamma\in\R_+\backslash\N$, $B^\gamma_{\infty,\infty,\dist}(\R^{2d},\R^\ell)$ coincides with $C^\gamma_{\mathrm{b},\dist}(\R^{2d},\R^\ell)$. Additionally, we consider homogeneous anisotropic Besov spaces defined as
\begin{align*}
    \dot{B}^\gamma_{p,q,\dist}(\R^{2d},\R^\ell)=\big\{f\in\mathcal{S}'(\R^{2d},\R^\ell):\ \|f\|_{\dot{B}^\gamma_{p,q}(\R^{2d},\R^\ell)}:=\dot{\mathcal{T}}^\gamma_{p,q,\dist}(f)<+\infty\big\},
\end{align*}
where
\begin{align*}
    \dot{\mathcal{T}}^\gamma_{p,q,\dist}(f):=
	\begin{dcases}
		\displaystyle\Bigg(\int_0^{+\infty}\frac{dv}{v}v^{(n-\frac{\gamma}{2})q}\|\partial_v^n \tilde{p}^{\dist}_v\ast f\|^q_{L^p(\R^{2d},\R^\ell)}\Bigg)^{1/q},\quad & 1\leq q<+\infty, \\
		\\[0pt]
		\displaystyle\sup_{v\in(0,+\infty]}v^{(n-\frac{\gamma}{2})}\|\partial_v^n \tilde{p}^{\dist}_v\ast f\|_{L^p(\R^{2d},\R^\ell)},\quad                      & q=\infty.
	\end{dcases}
\end{align*}

When $p,q=+\infty$, $\gamma\in\R_+\backslash\N$, we have $\dot{B}^\gamma_{\infty,\infty,\dist}(\R^{2d},\R^\ell)=C^\gamma_{\dist}(\R^{2d},\R^\ell)$.

\paragraph{Mixed Besov spaces.} To address strong well-posedness, we will need so-called mixed Besov spaces, see \cite[Definition 2.2]{hao2023secondorderfractionalmeanfield}, \cite[Section 5.2]{StochKineticEq-AnisotropicBesov-ZhangZhang}, \cite{HAO2020KineticSchauder}:
\begin{align*}
    B^{(\gamma_2,\gamma_{\dist})}_{p,q,\bx_2,\dist}(\R^{2d},\R^\ell)=\big\{f\in\mathcal{S}'(\R^{2d},\R^\ell):\ \|f\|_{B^{(\gamma_2,\gamma_{\dist})}_{p,q,\bx_2,\dist}(\R^{2d},\R^\ell)}:=\|\tilde{p}_{1}\ast_{2}\tilde{p}^{\dist}_{1}\ast_{1,2} f\|_{L^p(\R^{2d},\R^\ell)}+\mathcal{T}^{(\gamma_2,\gamma_{\dist})}_{p,q,\bx_2,\dist}(f)<+\infty\big\},
\end{align*}
$\gamma_2,\gamma_{\dist}\in\R$, $p,q\in[1,+\infty]$, where by $\ast_2$ we denote a spatial convolution in the second variable on $\R^d$ and by $\ast_{1,2}$ we denote a full spatial convolution on $\R^{2d}$. Above, $\tilde{p}^{\dist}_{1}$ is an anisotropic Gaussian density defined in \eqref{def-anis-density-besov-space} at time $v=1$ and $\tilde{p}_{1}$ is an isotropic Gaussian density defined as in \eqref{def-T-besov-isotropic} at time $v=1$. The index $\gamma_2$ with the corresponding scaling corresponds to the regularity in the $\bx_2$ variable, and $\gamma_{\dist}$ corresponds to the anisotropic regularity. Moreover,
\begin{align*}
    \mathcal{T}^{(\gamma_2,\gamma_{\dist})}_{p,q,\bx_2,\dist}(f):=
	\begin{dcases}
		\displaystyle\Bigg(\int_0^1\int_0^1\frac{dv_2dv_1}{v_2v_1}v_2^{(n_2-\frac{\gamma_2}{6})q}v_1^{(n_1-\frac{\gamma_{\dist}}{2})q}\|\partial_{v_2}^{n_2} \tilde{p}_{v_2}\ast_{2}\partial_{v_1}^{n_1} \tilde{p}^{\dist}_{v_1}\ast_{1,2} f\|^q_{L^p(\R^{2d},\R^\ell)}\Bigg)^{1/q},\quad & 1\leq q<+\infty, \\
		\\[0pt]
		\displaystyle\sup_{v_2,v_1\in(0,1]}v_2^{(n_2-\frac{\gamma_2}{6})}v_1^{(n_1-\frac{\gamma_{\dist}}{2})}\|\partial_{v_2}^{n_2} \tilde{p}_{v_2}\ast_{2}\partial_{v_1}^{n_1} \tilde{p}^{\dist}_{v_1}\ast_{1,2} f\|_{L^p(\R^{2d},\R^\ell)},\quad                      & q=\infty.
	\end{dcases}
\end{align*}

This is the thermic characterization of a mixed Besov space, which is equivalent to the Littlewood-Paley characterization used in \cite[Definition 2.2]{hao2023secondorderfractionalmeanfield}. This equivalence can be shown using the same techniques as in \cite[Appendix C]{menozzi2026heatkernelestimtesbrownian}. For $\gamma_2\in\R$, $p,q\in[1,+\infty]$, we also define
\begin{align*}
    B^{\gamma_2}_{p,q,\bx_2}(\R^{2d},\R^\ell)=\big\{f\in\mathcal{S}'(\R^{2d},\R^\ell):\ \|f\|_{B^{\gamma_2}_{p,q,\bx_2}(\R^{2d},\R^\ell)}:=\|\tilde{p}_{1}\ast_{2} f\|_{L^p(\R^{2d},\R^\ell)}+\mathcal{T}^{\gamma_2}_{p,q,\bx_2}(f)<+\infty\big\},
\end{align*}
where
\begin{align*}
    \mathcal{T}^{\gamma_2}_{p,q,\bx_2}(f):=
	\begin{dcases}
		\displaystyle\Bigg(\int_0^1\frac{dv}{v}v^{(n-\frac{\gamma_2}{2})q}\|\partial_v^n \tilde{p}_v\ast_{2} f\|^q_{L^p(\R^d,\R^\ell)}\Bigg)^{1/q},\quad & 1\leq q<+\infty, \\
		\\[0pt]
		\displaystyle\sup_{v\in(0,1]}v^{(n-\frac{\gamma_2}{2})}\|\partial_v^n \tilde{p}_v\ast_{2} f\|_{L^p(\R^d,\R^\ell)},\quad                      & q=\infty.
	\end{dcases}
\end{align*}

In particular, we have $\|f\|_{B^{\gamma_2}_{\infty,\infty,\bx_2}}=\sup_{\bx_1\in\R^d}\|f(\bx_1,\cdot)\|_{C^{\gamma_2}}=:\|f\|_{C^{\gamma_2}_{\bx_2}}$. Note that the stated definitions are given for $q=\infty$ in the aforementioned articles, but they readily generalize to the case $q\in[1,+\infty)$.

\paragraph{General notation.} Throughout this work, for the sake of simplicity, for $m\in\{1,d,2d\}$, $\ell\in\{1,d,d^2,2d\}$, we write
\begin{align*}
    L^p:=L^p(\R^m,\R^\ell),\quad C^{k+\gamma}_{\mathrm{b},\dist}:=C^{k+\gamma}_{\mathrm{b},\dist}(\R^m,\R^\ell),\quad B^\gamma_{p,q,\dist}:=B^\gamma_{p,q,\dist}(\R^{2d},\R^\ell),
\end{align*}
and similarly for the other spaces. Also, for $\theta\in\R$, we use the following notations:
\begin{gather*}
    \|f_1\|_{L^\infty_t(C^{\theta}_{\dist})}:=\sup_{t\in[0,T]}\|f_1(t,\cdot)\|_{C^{\theta}_{\dist}(\R^{m},\R^{\ell})},\quad\|f_2\|_{L^\infty_t(C^{\theta}_{\mathrm{b},\dist})}:=\sup_{t\in[0,T]}\|f_2(t,\cdot)\|_{C^{\theta}_{\mathrm{b},\dist}(\R^{m},\R^{\ell})},\\
    \|f_3\|_{L^\infty_t(B^{\theta}_{p,q,\dist})}:=\sup_{t\in[0,T]}\|f_3(t,\cdot)\|_{B^{\theta}_{p,q,\dist}(\R^{2d},\R^\ell)},
\end{gather*}

and similarly for other spaces, e.g., mixed Besov spaces. The space $\big(L^\infty([0,T],C^{\theta}_{\mathrm{b},\dist}),\|\cdot\|_{L^\infty_t(C^{\theta}_{\mathrm{b},\dist})}\big)$ is also a Banach space (see, e.g., \cite{BanachSpaces}).

\vspace{1mm} 

In the sequel, we denote by $C$ a generic positive constant that may change from line to line and, unless specified explicitly, is of little importance. We assume that $C>1$, for the sake of uniformity, which can always be done. It depends on the general parameters of the system: $C=C(d,\bb,\mu_0)$, where by $\bb$ we mean the vector of interaction kernels $(\bb_1,\bb_2)$. By $\Div_{1:2}(f)=0$ for $f:\R^{2d}\to\R^{d}$, we mean $\Div_{\by_1}(f)=\Div_{\by_2}(f)=0$, where $\Div_{\by_j}(f)=\sum_{k=1}^{d}\partial_{\by_{j,k}}(f)_k$, $j=1,2$, with $\by_{j}=(\by_{j1},...,\by_{jd})$.

\subsection{Main results}
\label{section-results}

We state the main result of this work.

\begin{theorem}[Well-posedness of the McKean-Vlasov SDE \eqref{def-mckean-simple}]
    \label{thm-sde-wp}
    Assume that there exist constants $C_1(d,T),C_2(d,T)\ll1$ so that for some $\gamma\in(0,1)$ and for some $\beta_1,\beta_2\in\R$, the interaction kernels $\bb_1,\bb_2:[0,T]\times\R^{2d}\to\R^d$, and the initial distribution $\mu_0\in\mathcal{P}(\R^{2d})$ are such that
    \begin{gather}
        \label{conditions-b}
        \bb_j\in L^\infty([0,T],B^{\beta_j}_{1,1,\dist}(\R^{2d},\R^d)),\quad j=1,2,
    \end{gather}
    \begin{align}
        \label{conditions-b-addit}\Div_{1:2}(\bb_j)(s,\cdot)=0,\ \forall s\in[0,T],\quad \|\bb_j\|_{L^\infty_{t}(B^{\beta_j}_{1,1,\dist})}\|\mu_0\|_{C^{2+\gamma}_{\mathrm{b},\dist}}\leq C_j(d,T),
    \end{align}
    and
    \begin{align}
        \label{conditions-mu0}
        \mu_0(d\bx)=\mu_0(\bx)d\bx,\quad \mu_0\in C^{2+\gamma}_{\mathrm{b},\dist},\quad D_2\mu_0\in C^{\gamma}_{\mathrm{b},\dist}.
    \end{align}

    \begin{enumerate}
        \item(Weak well-posedness) If
        \begin{align}
            \label{cond-beta-weak}
            \beta_j>-2+(j-1), \quad j=1,2,
        \end{align} 
        there exists a unique weak solution to \eqref{def-mckean-simple}.

        \item(Strong well-posedness) If additionally $\bb_1,\bb_2$ are such that
        \begin{align*}
            \bb_j\in L^\infty\big([0,T],B^{\beta_j}_{1,1,\dist}(\R^{2d},\R^d)\cap B^{(\beta_{\textnormal{str}}^{2},\beta_{\textnormal{str}}^{\dist})}_{1,1,\bx_2,\dist}\big),\quad j=1,2,
        \end{align*}
        with $(\beta_j)_{j=1,2}$ as in \eqref{cond-beta-weak} and
        \begin{align}
            \label{def-beta-strong}
            \beta_{\textnormal{str}}^{2}=2+\gamma-\eta,\quad \beta_{\textnormal{str}}^{\dist}=-2-\gamma+\eta,\qquad \eta>0,
        \end{align}
        then the solution is strong.

        \item(Regularity of the law) If $\beta_1,\beta_2$ satisfy \eqref{cond-beta-weak} and \eqref{conditions-b}, \eqref{conditions-b-addit}, \eqref{conditions-mu0} hold, then \eqref{def-mckean-simple} admits a density $\rho(s,\cdot)$ for any time $s\in(0,T]$, and it is such that
        \begin{align*}
            \rho(s,\cdot)\in C^{2+\gamma}_{\mathrm{b},\dist},\quad D_{2}\rho(s,\cdot)\in C^{\gamma}_{\mathrm{b},\dist}.
        \end{align*}
    \end{enumerate}

\end{theorem}

\begin{remark}[Achievable regularity thresholds]
    The achievable regularity thresholds for the kernels in \eqref{def-mckean-simple} for the weak well-posedness are
    \begin{align*}
        \beta_1>-2, \quad \beta_2>-1.
    \end{align*}

    In particular, this means that $\bb_1(s,\cdot)$ can have the regularity $-2+\varepsilon$ w.r.t. $\bx_1$ for $\varepsilon\ll1$ and, thanks to the scaling, $(-2+\varepsilon)/3$ w.r.t. to $\bx_2$. Similarly, $\bb_2(s,\cdot)$ can have the regularity $-1+\varepsilon$ w.r.t. $\bx_1$, and the regularity $(-1+\varepsilon)/3$ w.r.t. to $\bx_2$. These are exactly the expected values from the regularization properties of the law, see in particular Proposition \ref{prop-schauder-linear} for the linear parabolic bootstrap result and discussion on page \pageref{cond-beta} for more details. Strong well-posedness requires additional regularity assumptions on the kernels, which are dictated by the result for linear SDEs \cite{CdRHMChainStrongWP} used on \eqref{def-mckean-simple} once the time marginals of the law are known. 
\end{remark}

\begin{remark}[Comparison with existing non-degenerate results]
    Let us comment on how the conditions and the results of Theorem \ref{thm-sde-wp} compare to \cite{bahrii2025wellposednessstabledrivenmckeanvlasovstochastic} when $\bb_1$ does not depend on $\bX^2$ and the first equation in \eqref{def-mckean-simple} becomes non-degenerate in the usual sense. Firstly, when $\bb_1$ does not depend on $\bX^2$, our results cannot be directly applied to the equation
    \begin{align}
        \label{sde-nondeg}
        dX_s=(b(s,\cdot)\ast\mu_s)(X_s)ds+dW_s,\quad X_0\sim\mu_0\in\mathcal{P}(\R^d),\quad \mu_s=\text{Law}(X_s),
    \end{align}
    since condition \eqref{conditions-b} requires some sort of integrability in both variables, and when $\bb_1(\bx_1,\bx_2)=\bb_1(\bx_1)$, there is nothing to integrate in $\bx_2$. However, the method developed in this work can be easily adapted to a non-degenerate setting, avoiding the main challenges of the non-degenerate setting. Therefore, let us formally compare Theorem \ref{thm-sde-wp} to \cite{bahrii2025wellposednessstabledrivenmckeanvlasovstochastic} for \eqref{sde-nondeg}. This equation is weakly well-posed on any time interval according to the stated theorem if
    \begin{align*}
        b\in L^\infty([0,T],B^{\beta}_{1,1}(\R^d,\R^d)),\quad \beta>-2,
    \end{align*}
    \begin{align}
        \label{example-nondeg-b-cond}
        \Div(b)=0,\quad \|b\|_{L^\infty_{t}(B^{\beta}_{1,1})}\|\mu_0\|_{C^{2+\gamma}_{\mathrm{b}}}\ll1,
    \end{align}
    and
    \begin{align*}
        \mu_0(dx)=\mu_0(x)dx,\quad \mu_0\in C^{2+\gamma}_{\mathrm{b}}.
    \end{align*}

    \textbf{Small time.} If we want to apply \cite{bahrii2025wellposednessstabledrivenmckeanvlasovstochastic} to \eqref{sde-nondeg}, we need to distinguish small and large time horizons. Assume first that $T$ is small enough. Then by \cite[Theorem 1.3]{bahrii2025wellposednessstabledrivenmckeanvlasovstochastic}, if
    \begin{align*}
        b,\Div(b)\in L^\infty([0,T],B^{\beta}_{1,1}(\R^d,\R^d)),\quad \beta>-2,
    \end{align*}
    and
    \begin{align*}
        \mu_0\in B^{\beta_0}_{p_0,q_0}, \quad \beta_0+\frac{d}{p_0'}>2+d,\quad \frac{1}{p_0'}=1-\frac{1}{p_0},
    \end{align*}
    then there exists $T^*\leq T\wedge1$ such that \eqref{sde-nondeg} is weakly and strongly well-posed. In this setting, the solutions are understood in the classical sense, as the resulting convolution drift is shown to be a function. We see that by taking $p_0,q_0=+\infty$, the above results are well compatible. As Theorem \ref{thm-sde-wp} is stated on an arbitrary time interval, it is natural to expect a smallness condition, whereas in \cite[Theorem 1.3]{bahrii2025wellposednessstabledrivenmckeanvlasovstochastic} the time interval is small enough. Hence, the smallness condition in \eqref{example-nondeg-b-cond} is the only essential difference.

    \vspace{1mm}

    If now for $b,\Div(b)\in L^\infty([0,T],B^{\beta}_{1,1}(\R^d,\R^d))$, we set
    \begin{align}
        \label{cond-ex-param}
        \beta=-2+\varepsilon,\quad \varepsilon\ll1,\quad \theta=\frac{1}{2}-\varepsilon,
    \end{align}
    and
    \begin{align}
        \label{cond-ex-init}
        \mu_0\in B^{\beta_0}_{p_0,q_0}\cap B^{\bar{\theta}}_{1,\infty}, \quad \beta_0+\frac{d}{p_0'}>2-\theta+d, \quad \bar{\theta}>\theta,
    \end{align}
    then by \cite[Theorem 1.1]{bahrii2025wellposednessstabledrivenmckeanvlasovstochastic} there exists $T^*\leq T\wedge1$ such that \eqref{sde-nondeg} is weakly well-posed on $[0,T^*]$ in the sense of Definition 1.3 given therein. We observe that this result allows us to take less regular initial data compared to Theorem \ref{thm-sde-wp}.

    \vspace{1mm}

    \textbf{Large time.} Let \eqref{cond-ex-param}, \eqref{cond-ex-init} hold for $b$ as before. Then, by Theorem 1.2 from the mentioned article, if
    \begin{align*}
        \|\mu_0\|_{B^{\beta_0}_{p_0,q_0}}\ll1,
    \end{align*}
    we have that \eqref{sde-nondeg} is weakly well-posed on $[0,T]$ in the sense of Definition 1.3 therein. Here, we observe that the smallness condition does not involve the norm of $b$, $\|b\|_{L^\infty_{t}(B^{\beta}_{1,1})}$, compared to \eqref{conditions-b-addit}. This can be explained by the differences in the proof approaches of regularity results for the non-linear PDE given by Theorem \ref{prop-pde-bk} and Corollary \ref{prop-pde-fp} stated below (proven in Section \ref{section-pde-proof}) and by Proposition 3.1 in the mentioned article (see Section 3 for the proof therein). Furthermore, taking $\theta=0$, $p_0,q_0=+\infty$, condition \eqref{cond-ex-init} reads as $\beta_0>2$, $\bar{\theta}>0$, and is well compatible with Theorem \ref{thm-sde-wp}.

    \vspace{1mm}

    \textbf{Strong well-posedness.} In a small time, strong well-posedness provided by Theorem \ref{thm-sde-wp} can be compared to \cite[Theorem 1.3]{bahrii2025wellposednessstabledrivenmckeanvlasovstochastic}: condition \eqref{example-nondeg-b-cond}, including the smallness of the coefficients, is the essential difference between the theorems, while all the other conditions stay the same. In a large time, Theorem \ref{thm-sde-wp} provides a strong well-posedness result under conditions specified before for $d\geq1$, while \cite{bahrii2025wellposednessstabledrivenmckeanvlasovstochastic} contains only a corollary for the strong existence and uniqueness for $d=1$.

    \vspace{2mm}

    Of course, the results of the mentioned article cover a much wider class of possible spaces for kernels and initial measures (in the non-degenerate setting), whereas herein we only provide the result for kernels in $B^{\beta}_{1,1}$. Despite this, in the kinetic setup, having an interaction kernel in the degenerate equation that lives in such a space with possibly negative regularity is, to the best of our knowledge, a new result. For a discussion about potential extensions, see Remark \ref{remark-generalization} below.
\end{remark}

\subsection{The outline of the proof}
\label{section-proof-outline}

\subsubsection{Some properties of Hölder and Besov spaces}

First, let us state a couple of important properties of the considered spaces that are needed for the proof.

\vspace{2mm}

\noindent
\textbf{Young's convolution inequalities} (\cite[Theorem 3]{Burenkov1990BesovYoungIneq}, \cite[Lemma 2.7, (2.12)]{hao2023secondorderfractionalmeanfield}, \cite[Theorem 2.2]{KuhnSchillingYoungIneq}). Let $\ell,m\in[1,\infty]$, $\gamma\in\R$. For any $\delta\in\R$, $\ell_1,\ell_2\in[1,+\infty]$ such that $1+\ell^{-1}=\ell_1^{-1}+\ell_2^{-1}$ and $m_1,m_2\in(0,+\infty]$ such that $m_1^{-1}\geq(m^{-1}-m_2^{-1})\vee0$, there exist constants $c_i=c_i(d)>0$, $i=1,2$, such that
\begin{align}
    \|f\ast g\|_{B^\gamma_{\ell,m}}&\leq c_1\|f\|_{B^{\gamma-\delta}_{\ell_1,m_1}}\|g\|_{B^{\delta}_{\ell_2,m_2}},\\
    \label{besov-prop-y-anisotropic}
    \|f\ast g\|_{B^\gamma_{\ell,m,\dist}}&\leq c_2\|f\|_{B^{\gamma-\delta}_{\ell_1,m_1,\dist}}\|g\|_{B^{\delta}_{\ell_2,m_2,\dist}}.
\end{align}

\noindent
\textbf{Continuous embeddings} (\cite[Proposition 2.2]{Sawano2018BesovSpaces}).
For $\ell,m\in[1,+\infty]$, $\gamma\in\R_+$,
\begin{align}
	\label{besov-prop-e1}
	B^{\gamma}_{\ell,m}\hookrightarrow \dot{B}^{\gamma}_{\ell,m}.
\end{align}
For $\ell_1,m_1,\ell_2,m_2\in[1,+\infty]$, $\gamma_1,\gamma_1\in\R$ s.t. $\ell_1\leq\ell_2$, $m_1\leq m_2$ and $\gamma_2-d/\ell_2\leq\gamma_1-d/\ell_1$,
\begin{align*}
	B^{\gamma_1}_{\ell_1,m_1}\hookrightarrow B^{\gamma_2}_{\ell_2,m_2}.
\end{align*}

\vspace{2mm}

A simple consequence of the Young inequality \eqref{besov-prop-y-anisotropic} and the embedding \eqref{besov-prop-e1} is the following Young inequality for the convolution in the homogeneous Besov space. For the parameters as in \eqref{besov-prop-y-anisotropic} with $\gamma>0$, there exist a constant $c=c(d)>0$ such that
\begin{align}
    \label{besov-prop-y-homog-anisotropic}
    \|f\ast g\|_{\dot{B}^\gamma_{\ell,m,\dist}}&\leq c\|f\|_{B^{\gamma-\delta}_{\ell_1,m_1,\dist}}\|g\|_{B^{\delta}_{\ell_2,m_2,\dist}}.
\end{align}

See additionally Remark \ref{remark-drift-boundedness} for a discussion about a purely homogeneous setting.

\vspace{1mm}
\noindent
\textbf{Embedding for mixed Besov spaces} (\cite[Lemma 2.6 (v)]{hao2023secondorderfractionalmeanfield}).
For $\gamma_2\in\R$, $\gamma_{\dist}\in\R_+$, $\ell,m\in[1,+\infty]$
\begin{align}
    \label{besov-prop-mixed-embedding}
    B^{(\gamma_2,\gamma_{\dist})}_{\ell,m,\bx_2,\dist}\hookrightarrow B^{\frac{\gamma_2+\gamma_{\dist}}{3}}_{\ell,m,\bx_2}.
\end{align}
This embedding will only be used in the proof of strong well-posedness of \eqref{def-mckean-simple}, see page \pageref{def-beta-strong-prf}.

\vspace{1mm}
\noindent
\textbf{Non-degenerate gradient control} (\cite[Lemma 2.6]{StochKineticEq-AnisotropicBesov-ZhangZhang}).
For $\gamma>0$, there exists a constant $c>0$ such that
\begin{align}
    \label{besov-prop-gradient-bound-anisotropic}
    \|D_{\bx_1}f\|_{L^\infty}\leq c\|f\|_{B^{1+\gamma}_{\infty,\infty,\dist}}.
\end{align}

\noindent
\textbf{Duality inequality} (\cite[Theorem 2.3]{LemariRieusset2002RecentDI}).
For $\ell,m\in[1,+\infty]$, $\gamma\in\R$ and $f\in B^\gamma_{\ell,m}$, $g\in B^{-\gamma}_{\ell',m'}$, where $\ell',m'$ are conjugates of $\ell,m$ respectfully (i.e., $1/\ell+1/\ell'=1$, $1/m+1/m'=1$),
\begin{align}
	\label{besov-prop-d}
	\langle f,g\rangle_{B^{\gamma}_{\ell,m},B^{-\gamma}_{\ell',m'}}:=\Big|\int_{\R^d}f(\by)g(\by)d\by \Big|\leq\|f\|_{B^{\gamma}_{\ell,m}}\|g\|_{B^{-\gamma}_{\ell',m'}}.
\end{align}

\subsubsection{Key ideas of the proof}

Consider the following linear SDE
\begin{align}
    \label{def-sde-linear}
    \begin{dcases}
        d\bX^1_s=\bF_1(s,\bX^1_s,\bX^2_s)ds+dW_s                  \\
        d\bX^2_s=\bF_2(s,\bX^1_s,\bX^2_s)ds,\quad & \bX_0=\bx\in\R^{2d}.
    \end{dcases}
\end{align}

It has been proven in \cite{ChdRMKineticChain} that this system is well-posed in a weak sense as soon as the following conditions hold:
\begin{enumerate}
    \item \textbf{Regularity of the coefficients:}
    \begin{enumerate}[label=\textbf{\theenumi.\alph*}]
        \item\label{cond-F} 
        For $j=1,2$, the function $\bF_j$ belongs to $L^\infty([0,T],C^{\theta_{\textnormal{weak}}^{j}}_{\dist})$ with
        \begin{align}
            \label{def-theta-weak}
            \theta_{\textnormal{weak}}^{j}:=(j-1)+\gamma,\quad \gamma\in(0,1);
        \end{align}
        \item\label{cond-F1-F2-time} The maps $s\mapsto \bF_1(s,0)$, $s\mapsto \bF_2(s,0)$ are bounded and measurable;
    \end{enumerate} 

    \item\label{cond-Hormander} \textbf{Weak Hörmander condition:} There exists a closed convex subset $\mathcal{E}_{1}\subset GL_d(\R)$ (the set of $d\times d$ invertible matrices over $\R$) such that $D_{\bx_1}F_2(s,\bx)\in\mathcal{E}_{1}$ uniformly in $s\in[0,T]$ and $\bx\in\R^{2d}$.

\end{enumerate}

\vspace{1mm}

It has been shown that the regularity for the weak well-posedness in \eqref{cond-F} is sharp: if $\theta_{\textnormal{weak}}^{2}<1+\gamma$, well-posedness can fail, as has been demonstrated by giving examples in \cite{ChdRMKineticChain}. It has moreover been proven in \cite{CdRHMChainStrongWP,CdRStrongKinetic} that if additionally to the conditions \ref{cond-F1-F2-time}, \ref{cond-Hormander} the following holds
\begin{enumerate}[label={\arabic*}$'$]
    \item \textbf{Regularity of the coefficients:}
    \begin{enumerate}[label=\textbf{\theenumi.\alph*}]
        \item\label{cond-F-2'} The function $\bF_1(s,\cdot,\bx_2)$ belongs to $C^{\theta_{\textnormal{strong}}^{1,1}}$ uniformly in $(s,\bx_2)\in[0,T]\times\R^{d}$, and $\bF_1(s,\bx_1,\cdot)$ belongs to $C^{\theta_{\textnormal{strong}}^{1,2}}$ uniformly in $(s,\bx_1)\in[0,T]\times\R^{d}$ with
        \begin{align}
            \label{def-theta-strong-F1}
            \theta_{\textnormal{strong}}^{1,j}:=\frac{2(j-1)+\gamma}{2j-1}.
        \end{align}
        The function $\bF_2(s,\cdot,\bx_2)$ belongs to $C^{\theta_{\textnormal{strong}}^{2,1}}$ uniformly in $(s,\bx_2)\in[0,T]\times\R^{d}$, and $\bF_2(s,\bx_1,\cdot)$ belongs to $C^{\theta_{\textnormal{strong}}^{2,2}}$ uniformly in $(s,\bx_1)\in[0,T]\times\R^{d}$ with
        \begin{align}
            \label{def-theta-strong-F2}
            \theta_{\textnormal{strong}}^{2,j}:=\frac{j+\gamma}{2j-1}.
        \end{align}
    \end{enumerate}
\end{enumerate}
then the unique solution is strong. Note that $\theta_{\textnormal{strong}}^{i,1}=\theta_{\textnormal{weak}}^{i}$ and $\theta_{\textnormal{strong}}^{1,2}=\theta_{\textnormal{strong}}^{2,2}\geq\frac{\theta_{\textnormal{weak}}^{i}}{3}$, $i=1,2$, meaning that strong well-posedness requires more Hölder regularity in the degenerate variable while the regularity required in the non-degenerate one remains the same as for the weak well-posedness. These regularity conditions can be furthermore satisfied from the following condition:
\begin{align*}
    \bF_j\in L^\infty\big([0,T],C^{\theta_{\textnormal{weak}}^{j}}_{\dist}\cap C^{\theta_{\textnormal{strong}}^{j,2}}_{\bx_2}\big)\implies\eqref{cond-F-2'} \text{ holds}.
\end{align*}

\vspace{1mm}

Let us discuss the regularization properties of the degenerate noise $(W_s)_{s\geq0}$. Let $\mathcal{L}=\frac{1}{2}\Delta$ be the generator of $(W_s)_{s\geq0}$. The following PDE result is known.

\begin{proposition}[\protect{\cite[Theorem 1]{chaudruderaynalDegenerateSchauder}}]
    \label{prop-schauder-linear}
    The backward Kolmogorov equation of the form
    \begin{align}
        \label{pde-linear-kol}
        \begin{dcases}
            \big(\partial_s+\mathcal{L}+\bF_1(s,\by)\cdot D_1+\bF_2(s,\by)\cdot D_2\big)u(s,\by)=-f(s,\by),\quad &(s,\by)\in[0,T)\times\R^{2d},\\
            u(T,\by)=g(\by),\quad &\by \in\R^{2d},
        \end{dcases}
    \end{align}
    where for $\gamma\in(0,1)$, $g\in C^{2+\gamma}_{\mathrm{b},\dist}(\R^{2d},\R)$, $f\in L^\infty([0,T],C^{\gamma}_{\mathrm{b},\dist}(\R^{2d},\R))$, and $\bF_1,\bF_2$ are such that
    \begin{itemize}
        \item $\bF_j\in L^\infty([0,T],C^{\theta_{\textnormal{weak}}^{j}}_{\dist}(\R^{2d},\R^d))$ with $\theta_{\textnormal{weak}}^{j}$ defined in \eqref{def-theta-weak},
        \item The measurable mappings $s\mapsto \bF_j(s,0)$ are bounded,
        \item There exists a closed convex subset $\mathcal{E}\subset\text{GL}_d(\R)$ s.t. for all $s\in[0,T]$, $\bx\in\R^{2d}$, $D_1F_2(s,\bx)\in\mathcal{E}$.
    \end{itemize}
    admits a unique mild and weak solution in $L^\infty([0,T],C^{2+\gamma}_{\mathrm{b},\dist}(\R^{2d},\R))$. Moreover, there exists a constant $\bar{C}=\bar{C}(T,\bF_1,\bF_2)>1$ such that
    \begin{align}
        \label{ineq-schauder-linear}
        \|u\|_{L^\infty_t(C^{2+\gamma}_{\mathrm{b},\dist})}\leq \bar{C}\Big(\|g\|_{C^{2+\gamma}_{\mathrm{b},\dist}}+\|f\|_{L^\infty_t(C^{\gamma}_{\mathrm{b},\dist})}\Big),
    \end{align}  
    where provided that $\sum_{k=1}^{2}\|\bF_k\|_{L^\infty_t(C^{\theta_{\textnormal{weak}}^{k}}_{\dist})}\ll c_0<1$, for $c_0\in(0,1)$,
    \begin{align}
        \label{def-constant-linear-schauder}
        \bar{C}^{\frac{1}{N}}:=\frac{C}{1-C\big(c_0^{-\frac{3}{2}+\frac{\gamma}{2}}+c_0^{\frac{\gamma}{2}}+T_0^{\frac{\gamma}{2}}\big)\sum_{k=1}^{2}\|\bF_k\|_{L^\infty_t(C^{\theta_{\textnormal{weak}}^{k}}_{\dist})}-Cc_0^{\frac{\gamma}{3}}},
    \end{align}
    with $C>0$, $T_0\ll1$ such that the denominator above is positive and
    \begin{align}
        \label{def-N}
        N=\Big\lceil\frac{T}{T_0}\Big\rceil.
    \end{align}
\end{proposition}

In other words, the regularizing effect of the considered degenerate noise is of order $2$ in the non-degenerate direction and of order $2/3$ in the degenerate one homogeneously with the metric $\dist$. Let us note that in \cite{chaudruderaynalDegenerateSchauder} the main theorem is stated without the smallness condition on $\sum_{k=1}^{2}\|\bF_k\|_{L^\infty_t(C^{\theta_{\textnormal{weak}}^{k}}_{\dist})}$. In the aforementioned work, the authors dropped it by invoking an appropriate rescaling argument; see, for example, Section 6 of \cite{chaudruderaynalDegenerateSchauder}. However, we will apply this result to the linearized PDE associated with \eqref{def-mckean-simple}, and the rescaling is not beneficial in this setting; see, in particular, Section \ref{section-pde-proof-uniform} below.

\vspace{2mm}

Now, let us consider
\begin{align*}
    \bF_1(s,\bX^1_s,\bX^2_s)&=(\bb_1(s,\cdot)\ast\mu_s)(\bX_s),\\
    \bF_2(s,\bX^2_s,\bX^2_s)&=\bX^1_s+(\bb_2(s,\cdot)\ast\mu_s)(\bX_s).
\end{align*}

In this framework, we are interested in the lowest possible regularity thresholds for $(\bb_j)_{j=1,2}$ so that the corresponding stochastic differential equation satisfies conditions \eqref{cond-F}, \eqref{cond-F1-F2-time} and admits a unique weak solution. The novelty of this work lies in well-posedness results for \eqref{def-mckean-simple} with a possibly distributional kernel $\bb_2$ in the degenerate equation of the system. To the best of our knowledge, the convolutional McKean-Vlasov structure in the degenerate equation of the system has not been studied in the literature yet. Taking into account the linear theory stated above (i.e., conditions \eqref{cond-F}-\eqref{cond-Hormander} for the linear degenerate system \eqref{def-sde-linear}), and the Schauder estimates given by Proposition \ref{prop-schauder-linear}, it is clear that some regularity of the law of the non-linear degenerate system \eqref{def-mckean-simple} is needed. As in the case of the linear system, the expected parabolic gain is $2$ in the non-degenerate direction and $2/3$ in the degenerate directions w.r.t. the spatially homogeneous distance defined in \eqref{def-d}. 

\vspace{1mm}

Let us discuss the expected regularity threshold for the interaction kernels. The system \ref{def-mckean-simple} contains two interaction kernels: the non-degenerate one $\bb_1$ of the spatial regularity $\beta_1$ and the degenerate one $\bb_2$ of the spatial regularity $\beta_2$, where the naming comes from the equation they are in. Denote by $\beta_2$ the regularity of the degenerate interaction kernel $\bb_2$. Let $\theta^2=\theta_{\textnormal{weak}}^{2}=1+\gamma$ with $\theta_{\textnormal{weak}}^{2}$ defined in \eqref{def-theta-weak}, $\gamma\in(0,1)$. Observe that
\begin{align}
    \label{cond-beta}
    \theta^2-\beta_2\leq2+\gamma\iff\beta_2\geq\theta^2-(2+\gamma)=-1.
\end{align}

Then, from the Young inequality \eqref{besov-prop-y-homog-anisotropic} for such $\beta_2$,
\begin{align*}
    \|\bb_2(s,\cdot)\ast\mu_s\|_{C^{\theta^2}}&\leq C\|\bb_2(s,\cdot)\|_{B^{\beta_2}_{1,1,\dist}}\|\mu_s\|_{C^{2+\gamma}_{\mathrm{b},\dist}}.
\end{align*}

Similarly, for the non-degenerate drift, we have
\begin{align*}
    \|\bb_1(s,\cdot)\ast\mu_s\|_{C^{\theta^1}}&\leq C\|\bb_1(s,\cdot)\|_{B^{\beta_1}_{1,1,\dist}}\|\mu_s\|_{C^{2+\gamma}_{\mathrm{b},\dist}},
\end{align*}
where
\begin{align*}
    \theta^1=\theta_{\textnormal{weak}}^{1}=\gamma,\quad \beta_1\geq-2.
\end{align*}

\vspace{1mm}

Let us note that the most straightforward approach is to use the \emph{classical} Duhamel expansion of $\rho$ to prove regularity estimates. More precisely, for $\bar{p}$ denoting the density of the Kolmogorov kinetic equation
\begin{align}
    \label{def-kolm-kinetic-sys}
    \begin{dcases}
        d\bX^1_s=dW_s                  \\
        d\bX^2_s=\bX^1_sds,\quad & \bX_0=\bx\in\R^{2d},
    \end{dcases}
\end{align}
the usual Duhamel expansion of $\rho$ is given by
\begin{align*}
    \rho(t,\by)=\int_{\R^{2d}}\bar{p}(0,t,\bx,\by)\mu_0(\bx)d\bx&-\int_0^t\int_{\R^{2d}}(\bb_1(s,\cdot)\ast\rho_s)(\bz)\cdot D_1\rho(s,\bz)\bar{p}(s,t,\bz,\by)d\bz ds\\
    &-\int_0^t\int_{\R^{2d}}(\bb_2(s,\cdot)\ast\rho_s)(\bz)\cdot D_2\rho(s,\bz)\bar{p}(s,t,\bz,\by)d\bz ds.
\end{align*}

See, e.g., \cite{CHAUDRUDERAYNAL2023HeatKernel} for a short overview of the Kolmogorov system \eqref{def-kolm-kinetic-sys}. This type of Duhamel representation without the integral involving $\bb_2$ was used, for example, in \cite{deraynal2022multidimensional,deraynal2022multidimensional,bahrii2025wellposednessstabledrivenmckeanvlasovstochastic} to study regularity properties of singular non-degenerate McKean-Vlasov equations. However, in our degenerate setting, this representation is not enough due to large time singularities occurring in the degenerate equation (see \cite[Theorem 1.4 (iii)]{CHAUDRUDERAYNAL2023HeatKernel}). Recalling that a Duhamel representation is a parametrix expansion around some well-understood density (proxy), one way to overcome the problem is to choose a suitable (more sophisticated) proxy to prove regularity estimates on $\rho$ directly. On the other hand, thanks to Proposition \ref{prop-schauder-linear}, we know that the degenerate backward Kolmogorov PDE associated with \eqref{def-sde-linear} is well-posed and satisfies Schauder estimates. This backward PDE is directly linked to the well-posedness of the linear system of stochastic equations \eqref{def-sde-linear}. Roughly speaking, we would like to obtain a similar theory for the non-linear forward Kolmogorov (Fokker-Planck) PDE associated with \eqref{def-mckean-simple}, which will allow us to address the well-posedness of \eqref{def-mckean-simple}.

\vspace{1mm}

In this work, through the fixed point procedure, which allows us to work with a linearized PDE, we establish the connection between the Fokker-Planck equation and the backward Kolmogorov equation by a simple change of variables, which allows us to invoke existing Schauder estimates from Proposition \ref{prop-schauder-linear} under the crucial condition that $\Div_{1:2}(\bb_j)=0$, $j=1,2$. This will lead to the a priori regularity results for the density of the SDE. Importantly, we are concerned only with the well-posedness and regularity properties of the PDE, which are invariant under a suitable change of variables. To make it more precise, introduce
\begin{align*}
    u(s,\by):=\rho(T-s,\by),
\end{align*}
where $\rho$ is a density of \eqref{def-mckean-simple} assuming it exists satisfying
\begin{align}
    \label{def-fk-pde}
    \begin{dcases}
        \big(\partial_s-\mathcal{L}+(\bb_1(s,\cdot)\ast\rho_s)(\by)\cdot D_1+\big(\by_{1}+(\bb_2(s,\cdot)\ast\rho_s)(\by)\big)\cdot D_2\big)\rho(s,\by)=0,\\
        \rho(0,\by)=\mu_0(\by),\quad (s,\by)\in(0,T]\times\R^{2d},
    \end{dcases}
\end{align}

Assume that $\Div_{1}(\bb_1)=\Div_{2}(\bb_2)=0$. Then the following identities hold for $u$:
\begin{gather*}
    u(T,\by)=\rho(0,\by)=\mu_0(\by),\quad -\partial_s u(s,\by)=\partial_r\rho(T-s,\by),\\
    \Big(-\mathcal{L}+(\bb_1(T-s,\cdot)\ast u_s)(\by)\cdot D_1+\by_1\cdot D_2+(\bb_2(T-s,\cdot)\ast u_s)(\by)\cdot D_2\Big)u(s,\by)\\
    =\Big(-\mathcal{L}+(-\bb_1(T-s,\cdot)\ast\rho_{T-s})(\by)\cdot D_1+\by_1\cdot D_2+(\bb_2(T-s,\cdot)\ast\rho_{T-s})(\by)\cdot D_2\Big)\rho(T-s,\by).
\end{gather*}

It follows that $u$ satisfies the following backward PDE
\begin{align}
    \label{def-kol-pde-reversed}
    \begin{dcases}
        \big(\partial_s+\mathcal{L}-(\bb_1(T-s,\cdot)\ast u_s)(\by)\cdot D_1-\by_1\cdot D_2-(\bb_2(T-s,\cdot)\ast u_s)(\by)\cdot D_2\big)u(s,\by)=0,\\
        u(T,\by)=\mu_0(\by),\quad (s,\by)\in[0,T)\times\R^{2d}.
    \end{dcases}
\end{align}

This PDE can technically be understood as a non-linear backward Kolmogorov equation. Importantly, it is not the backward PDE associated with \eqref{def-mckean-simple} since the degenerate interaction kernel is time-reversed. However, if \eqref{def-kol-pde-reversed} admits a unique solution and satisfies Schauder estimates, then the same holds for \eqref{def-fk-pde}. Note that the flipped sign does not affect the regularity estimates. Once we \emph{solve} the non-linear Fokker-Planck equation in the appropriate sense, i.e., once we show that its unique solution belongs to an appropriate Lebesgue-Hölder space, we can reconstruct a unique martingale solution of the non-linear stochastic differential equation \eqref{def-mckean-simple} by using standard tightness and identification of the limit argument, see Section \ref{section-martingale-pb}. 

\vspace{1mm}

Thus, we prove the well-posedness of the non-linear backward equation \eqref{def-kol-pde-reversed} as well as the regularity estimates. The chosen strategy for this is a fixed-point iteration, which we briefly explain here (see the next section for the detailed proof). Starting from the linear backward equation
\begin{align}
    \label{pde-bk-Kolmogorov-1}
    \begin{dcases}
        \big(\partial_s+\mathcal{L}+(-\bb_1(T-s,\cdot)\ast\mu_0)(\by)\cdot D_1+\big(-\by_{1}+(-\bb_2(T-s,\cdot)\ast\mu_0)(\by)\big)\cdot D_2\big)u^{(1)}(s,\by)=0,\\
        u^{(1)}(T,\by)=\mu_0(\by),
    \end{dcases}
\end{align}
which is weakly and mildly well-posed and satisfies Schauder estimates according to Proposition \ref{prop-schauder-linear} if for $j=1,2$, $\bb_j\in L^\infty_t(B^{\beta_j}_{1,1,\dist})$, $\mu_0\in C^{2+\gamma}_{\mathrm{b},\dist}$ and $\sum_{k=1}^{2}\|\bb_k\|_{L^\infty_{t}(B^{\beta_k}_{1,1,\dist})}\|\mu_0\|_{C^{2+\gamma}_{\mathrm{b},\dist}}$ is small enough, we define $u^{(i)}$, $i\geq1$ with $u^{(0)}=\mu_0$, as a solution to the linear backward equation given by
\begin{align}
    \label{pde-bk-Kolmogorov-i}
    \begin{dcases}
        \big(\partial_s+\mathcal{L}+(-\bb_1(T-s,\cdot)\ast u^{(i-1)}_s)(\by)\cdot D_1+\big(-\by_{1}+(-\bb_2(T-s,\cdot)\ast u^{(i-1)}_s)(\by)\big)\cdot D_2\big)u^{(i)}(s,\by)=0,\\
        u^{(i)}(T,\by)=\mu_0(\by).
    \end{dcases}
\end{align}

Note that the smallness condition on $\|\bb_2\|_{L^\infty_{t}(B^{\beta_2}_{1,1,\dist})}\|\mu_0\|_{C^{2+\gamma}_{\mathrm{b},\dist}}$ is needed to have the Hörmander type condition in Proposition \ref{prop-schauder-linear} satisfied whereas smallness of the sum $\sum_{k=1}^{2}\|\bb_k\|_{L^\infty_{t}(B^{\beta_k}_{1,1,\dist})}\|\mu_0\|_{C^{2+\gamma}_{\mathrm{b},\dist}}$ is needed for having \eqref{ineq-schauder-linear} of Proposition \ref{prop-schauder-linear}. Indeed, since the degenerate drift in \eqref{pde-bk-Kolmogorov-1} is of the form $-\by_{1}+(-\bb_2(T-s,\cdot)\ast\mu_0)(\by)$, the non-degenerate gradient of it is given by $-\Id+D_{\by_1}(-\bb_2(T-s,\cdot)\ast\mu_0)(\by)$. Therefore, if $\|\bb_2\|_{L^\infty_{t}(B^{\beta_2}_{1,1,\dist})}\|\mu_0\|_{C^{2+\gamma}_{\mathrm{b},\dist}}$ is small enough, then $D_{\by_1}(-\bb_2(T-s,\cdot)\ast\mu_0)(\by)$ can be uniformly controlled and can be viewed as a small perturbation of the identity matrix. Hence, in this case, the non-degenerate gradient of the degenerate drift is invertible and clearly belongs to some convex closed subset of $GL_d(\R)$.

\vspace{2mm}

For the input data as above, the PDE \eqref{pde-bk-Kolmogorov-i} satisfies the conditions of Proposition \ref{prop-schauder-linear} if $u^{(i-1)}\in L^\infty_{t}(C^{2+\gamma}_{\mathrm{b},\dist})$ and $\sum_{k=1}^{2}\|\bb_k\|_{L^\infty_{t}(B^{\beta_k}_{1,1,\dist})}\allowbreak\|u^{(i-1)}\|_{L^\infty_{t}(C^{2+\gamma}_{\mathrm{b},\dist})}$ is small enough. The regularity for $u^{(i-1)}$ follows again from Proposition \ref{prop-schauder-linear}, and we obtain well-posedness and regularity of \eqref{pde-bk-Kolmogorov-i} for the iteration $i\geq1$. In Lemma \ref{lemma-u-reg}, we prove uniform in $i\geq1$ Schauder estimates on $u^{(i)}$. We manage to obtain it thanks to the smallness condition on $\sum_{k=1}^{2}\|\bb_k\|_{L^\infty_{t}(B^{\beta_k}_{1,1,\dist})}\|\mu_0\|_{C^{2+\gamma}_{\mathrm{b},\dist}}$. At each iteration we obtain that the PDE admits a unique mild and weak solution satisfying a Duhamel formula. By showing that a suitable Duhamel expansion functional is a contraction map in a suitable Banach space in Lemma \ref{lemma-v-contraction}, we can conclude well-posedness and regularity of the non-linear PDE \eqref{def-kol-pde-reversed} by applying the Banach fixed point theorem. Showing that the map is a contraction requires additional regularity of $u^{(i)}$, which is shown in Lemma \ref{lemma-D2u-reg} under the additional assumption that $D_2\mu_0\in C^{\gamma}_{\mathrm{b},\dist}$. Finally, we obtain the well-posedness and the desired regularity estimates on the original non-linear Fokker-Planck equation by the reverse change of variable (Corollary \ref{prop-pde-fp}), which in turn will allow us to study the martingale problem of \eqref{def-mckean-simple}, see Section \ref{section-martingale-pb}.

\begin{remark}[On a different proof strategy]
    Herein, our proof relies on the fixed-point theorem for the underlying PDE. This is a constructive method that allows us, starting from a linear SDE, to obtain a well-posed linear SDE with an identified martingale solution at each iteration, along with regularity estimates on the corresponding PDE. This approach thus allows us to establish well-posedness of the non-linear SDE in the limit.

    \vspace{1mm}

    Another approach, which is also natural in the theory of well-posedness of equations, is to mollify the coefficients of the initial equation and to prove uniform estimates in the mollification parameter on the density of the process that satisfies a well-posed mollified Fokker-Planck equation. Importantly, one needs to expand the density around that of the linearized SDE using flows, since the Kolmogorov system is insufficient for the reasons discussed above. With the proper estimates, one can prove the existence and uniqueness of a solution to the limiting Fokker-Planck equation as well as the regularity estimates on the limiting solution. A good theory for this PDE would provide the machinery to prove the well-posedness of the martingale problem associated with the original McKean-Vlasov SDE. 

    \vspace{1mm}

    This strategy consists of several steps. Well-posedness of the mollified SDE could be shown using a similar argument as that in \cite{sznitman}. Well-posedness of the mollified Fokker-Planck equation admitting a Duhamel representation could be proved by adapting the argument of \cite{deraynal2022multidimensional}. The uniform estimates would be shown using the same techniques as in our work. Due to the non-linearity of the process, we would obtain a control of the type \eqref{ineq-u-i} below, which would yield the smallness condition on $\bb_k,\mu_0$ in the appropriate norms. The main difficulty would be showing that the sequence of mollified densities has a unique limit point, which amounts to showing that the sequence is Cauchy in the considered Banach space. Showing that it is Cauchy is comparable to showing that the iteration map in the fixed point approach is a contraction, and thus is not much simpler. However, contractivity estimates require a small time, whereas a proof that a sequence is Cauchy may not, a priori, require it. A small-time condition, nevertheless, may appear in the circular argument, which is needed to complete the demonstration about the fundamentality of the sequence.
\end{remark}

\section{Regularity estimates on the non-linear PDEs}
\label{section-pdes}

\subsection{Main results for the non-linear PDEs}
\label{section-pde-statement}

Let
\begin{gather}
    \label{def-tilde-b}
    \tilde{\bb}_{j,T}(s,\by):=-\bar{\bb}_{j,T}(T-s,\by)=-\bb_j(T-s,\by_1,\by_2).
\end{gather}

Note that $\|\tilde{\bb}_{j,T}\|_{L^\infty_t(B^{\gamma}_{1,1,\dist})}=\|\bb_j\|_{L^\infty_t(B^{\gamma}_{1,1,\dist})}$, $\gamma\in\R$, meaning that considered change of variable preserves the regularity. The following results are obtained on a suitable small time interval. They are later extended to an arbitrarily large time horizon by a usual reiteration procedure implemented in \cite[Section 7.1]{chaudruderaynalDegenerateSchauder}.

\begin{theorem}[Well-posedness and regularity of the backward Kolmogorov PDE]
    \label{prop-pde-bk}
    Under assumptions \eqref{conditions-b}, \eqref{conditions-b-addit}, \eqref{conditions-mu0} and \eqref{cond-beta-weak}, the non-linear backward Kolmogorov PDE
    \begin{align}
        \label{pde-nonlinear-kol}
        \begin{dcases}
            \big(\partial_s+\mathcal{L}+(\tilde{\bb}_{1,T}(s,\cdot)\ast u_s)(\by)\cdot D_1+\big(-\by_{1}+(\tilde{\bb}_{2,T}(s,\cdot)\ast u_s)(\by)\big)\cdot D_2\big)u(s,\by)=0,\\
            u(T,\by)=\mu_0(\by),\quad (s,\by)\in[0,T)\times\R^{2d},
        \end{dcases}
    \end{align}
    admits a unique weak solution $u\in L^\infty_t(C^{2+\gamma}_{\mathrm{b},\dist})$. Moreover, $u(s,\bx)d\bx$ belongs to $\mathcal{P}(\R^{2d})$ for all $s\in[0,T]$, and $D_2u\in L^\infty_t(C^{\gamma}_{\mathrm{b},\dist})$. Finally, there exist constants $C_1(T,\bb),C_2(T,\bb)>0$ such that
    \begin{align*}
        \|u\|_{L^\infty_t(C^{2+\gamma}_{\mathrm{b},\dist})}&\leq C_1(T,\bb)\|\mu_0\|_{C^{2+\gamma}_{\mathrm{b},\dist}},\quad \|D_2u\|_{L^\infty_t(C^{\gamma}_{\mathrm{b},\dist})}\leq C_2(T,\bb)\|D_2\mu_0\|_{C^{\gamma}_{\mathrm{b},\dist}}.
    \end{align*}
\end{theorem}

\begin{corollary}[Well-posedness and regularity of the Fokker-Planck PDE]
    \label{prop-pde-fp}
    Under assumptions \eqref{conditions-b}, \eqref{conditions-b-addit}, \eqref{conditions-mu0} and \eqref{cond-beta-weak}, the non-linear Fokker-Planck equation
    \begin{align}
        \label{pde-nonlinear-fp}
        \begin{dcases}
            \big(\partial_s-\mathcal{L}+(\bb_1(s,\cdot)\ast\rho_s)(\by)\cdot D_1+\big(\by_{1}+(\bb_2(s,\cdot)\ast\rho_s)(\by)\big)\cdot D_2\big)\rho(s,\by)=0,\\
            \rho(0,\by)=\mu_0(\by),\quad (s,\by)\in(0,T]\times\R^{2d},
        \end{dcases}
    \end{align}
    admits a unique weak solution $\rho\in L^\infty_t(C^{2+\gamma}_{\mathrm{b},\dist})$. Moreover, $\rho(s,\bx)d\bx$ belongs to $\mathcal{P}(\R^{2d})$ for all $s\in[0,T]$, and $D_2\rho\in L^\infty_t(C^{\gamma}_{\mathrm{b},\dist})$. Finally, there exist constants $C_1(T,\bb),C_2(T,\bb)>0$ such that
    \begin{align*}
        \|\rho\|_{L^\infty_t(C^{2+\gamma}_{\mathrm{b},\dist})}&\leq C_1(T,\bb)\|\mu_0\|_{C^{2+\gamma}_{\mathrm{b},\dist}},\quad \|D_2\rho\|_{L^\infty_t(C^{\gamma}_{\mathrm{b},\dist})}\leq C_2(T,\bb)\|D_2\mu_0\|_{C^{\gamma}_{\mathrm{b},\dist}}.
    \end{align*}

    \begin{proof}
        Follows from the change of variable $\rho(s,\by)=u(T-s,\by)$, \eqref{def-tilde-b} and Theorem \eqref{prop-pde-bk}.
    \end{proof}
\end{corollary}

\begin{remark}[On boundness of the convolution drift]
    \label{remark-drift-boundedness}
    Let us note carefully that both Proposition \ref{prop-schauder-linear} and \cite{ChdRMKineticChain} do not require the drifts $\bF_k(s,\by)=(\bb_k(s,\cdot)\ast\mu_s)(\by)$, $k=1,2$, to be bounded in the spatial variable but only Hölder continuous. Using the Besov framework presented in the current work, i.e., understanding a homogeneous Hölder space as a homogeneous Besov space and using the properties of Besov spaces, one could expect to obtain a result similar to Theorem \ref{thm-sde-wp} with $(\bb_k)_{k=1,2}$ such that
    \begin{align*}
        \bb_k\in L^\infty([0,T],\dot{B}^{-2+(k-1)}_{1,1,\dist}),
    \end{align*}
    which would be a stronger result in terms of regularity. 
    
    \vspace{1mm}

    In our proof, we strongly rely on the boundedness of the convolution drifts in Lemma \ref{lemma-v-contraction} when we show that the iterative density map is a contraction. More precisely, the problem is that in Lemma \ref{lemma-v-contraction} each convolution drift appears as a product with another function. The ultimate goal would be to separate the product terms so that the convolution drifts are treated as mere Hölder-continuous functions that are not bounded. This suggests that the product itself should be treated as a Hölder-continuous function. However, handling such a product without having its boundedness is not trivial. Thus, we treat the drifts as bounded Hölder-continuous functions. See, in particular, the proof of Lemma \ref{lemma-sup-source} where this appears.
\end{remark}

\begin{remark}[On generalization to $B^{\beta_k}_{p,q}$ instead of $B^{\beta_k}_{1,1}$]
    \label{remark-generalization}
    The proof strongly relies on Schauder estimates techniques used in \cite{chaudruderaynalDegenerateSchauder}. More precisely, we work with initial data in a Hölder space, and show that, at any time, the law of the equation remains in the same space. Working with Hölder functions specifically allows us to exploit the difference between such functions at different points. This is exactly what allows us to balance time singularities arising from the heat kernel. Cancellation techniques are also heavily used for the same reason. A possible proof for general Besov spaces could be investigated using the finite-difference characterization of Besov spaces and is left for future research.
\end{remark}

\subsection{Proof of Theorem \ref{prop-pde-bk}}
\label{section-pde-proof}

We assume herein that $T\ll1$. We start with the following linear (in the sense of McKean-Vlasov) SDE:
\begin{align}
    \label{sde-1-iteration}
    \begin{dcases}
        d\bX^{(1),1}_s=(\bb_1(s,\cdot)\ast\mu_0)(\bX^{(1)}_s)ds+dW_s\quad                                   \\
        d\bX^{(1),2}_s=\big(\bX^{(1),1}_s+(\bb_2(s,\cdot)\ast\mu_0)(\bX^{(1)}_s)\big)ds, & \bX^{(1)}_0\sim\mu_0\in\mathcal{P}(\R^{2d}),
    \end{dcases}
\end{align}
assuming that \eqref{conditions-b}, \eqref{conditions-b-addit}, \eqref{conditions-mu0} and \eqref{cond-beta-weak} hold. This is an equation in which the interaction kernels are convoluted with the initial measure $\mu_0$ instead of the law of the SDE itself, and thus it is linear. By the Young inequality \eqref{besov-prop-y-homog-anisotropic}, with $\theta_{\textnormal{weak}}^{j}$ defined in \eqref{def-theta-weak} and $\beta_j$ satisfying \eqref{cond-beta-weak} for $j=1,2$, we have that
\begin{align*}
    \begin{split}
        &\|\bb_j(s,\cdot)\ast\mu_0\|_{C^{\theta_{\textnormal{weak}}^{j}}_{\dist}}\leq C\|\bb_j(s,\cdot)\|_{B^{\beta_j}_{1,1}}\|\mu_0\|_{C^{2+\gamma}_{\mathrm{b},\dist}}<+\infty.
    \end{split}
\end{align*}

Moreover, from this bound it follows that
\begin{align*}
    \|(\bb_j(\cdot,\cdot)\ast\mu_0)(0)\|_{L^\infty_{t}}<+\infty,
\end{align*}
and we have that $(\bb_j\ast\mu_0)_{j=1,2}$ satisfy the regularity condition \eqref{cond-F} for the weak well-posedness. It is left to address the Hörmander-type condition \eqref{cond-Hormander}. Denote
\begin{align}
    \label{def-matrix-Hormander}
    H_0:=D_{\bx_1}\big(\bx_1+(\bb_2(s,\cdot)\ast\mu_0)(\bx)\big)=\Id+D_{\bx_1}(\bb_2(s,\cdot)\ast\mu_0)(\bx).
\end{align}

It is known that if
\begin{align}
    \label{ineq-matrix-Hormander-bounds}
    \Id-\varepsilon(\Id)(\Id)^T\leq |H_0|\leq\Id+\varepsilon(\Id)(\Id)^T,
\end{align}
where $(\Id)(\Id)^T$ is a $d\times d$ matrix of ones, $\varepsilon<\frac{1}{d}$ and the absolute value $|H_0|$ and the inequalities are understood entry-wise, the matrix $H_0$ is diagonally dominant and thus invertible. We have that for all $(s,\bx)\in[0,T]\times\R^{2d}$,
\begin{align*}
    |D_{\bx_1}(\bb_2(s,\cdot)\ast\mu_0)(\bx)|\leq\|D_{\bx_1}(\bb_2(s,\cdot)\ast\mu_0)\|_{L^\infty}\stackrel{\eqref{besov-prop-gradient-bound-anisotropic}}{\leq} C\|\bb_2(s,\cdot)\ast\mu_0\|_{B^{1+\gamma}_{\infty,\infty,\dist}}\\
    \stackrel{\eqref{besov-prop-y-anisotropic},\eqref{cond-beta}}{\leq} C\|\bb_2\|_{L^\infty_t(B^{\beta_2}_{1,1,\dist})}\|\mu_0\|_{C^{2+\gamma}_{\mathrm{b},\dist}}.
\end{align*}

Therefore, assuming that there exists $0<\varepsilon<\frac{1}{d}$ such that
\begin{align}
    \label{ineq-hormander-1}
    C\|\bb_2\|_{L^\infty_t(B^{\beta_2}_{1,1,\dist})}\|\mu_0\|_{C^{2+\gamma}_{\mathrm{b},\dist}}\leq\varepsilon,
\end{align}
we derive that \eqref{ineq-matrix-Hormander-bounds} holds and the matrix $H_0$ defined in \eqref{def-matrix-Hormander} is invertible and moreover there exists a closed convex subset $\mathcal{E}_1\subset GL_d(\R)$, a closed $\varepsilon$-neighborhood of $\Id$, so that $H_0\in\mathcal{E}_1$. Hence, the weak Hörmander condition \eqref{cond-Hormander} is satisfied, and \eqref{sde-1-iteration} is well-posed in a weak sense. Moreover, by \cite{CdRHMChainStrongWP}, at each $s\in(0,T]$, the law $\mu^{(1)}(s,\cdot)$ of the solution admits a density denoted by $\rho^{(1)}(s,\cdot)$, which satisfies the Fokker-Planck equation
\begin{align}
    \label{fp-pde-1-iteration}
    \begin{dcases}
        \big(\partial_s-\mathcal{L}+(\bb_1(s,\cdot)\ast\mu_0)(\by)\cdot D_1+\big(\by_{1}+(\bb_2(s,\cdot)\ast\mu_0)(\by)\big)\cdot D_2\big)\rho^{(1)}(s,\by)=0,\\
        \rho^{(1)}(0,\by)=\mu_0(\by).
    \end{dcases}
\end{align}

Introduce
\begin{align*}
    u^{(1)}(s,\by):=\rho^{(1)}(T-s,\by).
\end{align*}

Then, the following identities hold for $u$:
\begin{gather*}
    u^{(1)}(T,\by)=\rho^{(1)}(0,\by)=\mu_0(\by),\quad \partial_s u^{(1)}(s,\by)=-\partial_r\rho^{(1)}(T-s,\by),\\
    \Big(-\mathcal{L}+(\bb_1(T-s,\cdot)\ast\mu_0)(\by)\cdot D_1+\big(\by_{1}+(\bb_2(T-s,\cdot)\ast\mu_0)(\by)\big)\cdot D_2\Big)u^{(1)}(s,\by)\\
    =\Big(-\mathcal{L}+(\bb_1(T-s,\cdot)\ast\mu_0)(\by)\cdot D_1+\big(\by_{1}+(\bb_2(T-s,\cdot)\ast\mu_0)(\by)\big)\cdot D_2\Big)\rho^{(1)}(T-s,\by).
\end{gather*}

It follows that $u^{(1)}$ satisfies the following backward PDE
\begin{align}
    \label{back-pde-1-iteration}
    \begin{dcases}
        \big(\partial_s+\mathcal{L}+(\tilde{\bb}_{1,T}(s,\cdot)\ast\mu_0)(\by)\cdot D_1+\big(-\by_{1}+(\tilde{\bb}_{2,T}(s,\cdot)\ast\mu_0)(\by)\big)\cdot D_2\big)u^{(1)}(s,\by)=0,\\
        u^{(1)}(T,\by)=\mu_0(\by),
    \end{dcases}
\end{align}
recalling that $\tilde{\bb}_{j,T}(s,\by):=-\bb_j(T-s,\by)$. By Proposition \ref{prop-schauder-linear}, in particular thanks to the smallness condition \eqref{conditions-b-addit} (which implicitly contains \eqref{ineq-hormander-1}), equation \eqref{back-pde-1-iteration} satisfies the following Schauder estimate:
\begin{align*}
    \|u^{(1)}\|_{L^\infty_t(C^{2+\gamma}_{\mathrm{b},\dist})}\leq \bar{C}\|\mu_0\|_{C^{2+\gamma}_{\mathrm{b},\dist}}.
\end{align*}

Since
\begin{align*}
    \sup_{s\in[0,T]}\|u^{(1)}(s,\cdot)\|_{C^{2+\gamma}_{\mathrm{b},\dist}}=\sup_{s\in[0,T]}\|\rho^{(1)}(T-s,\cdot)\|_{C^{2+\gamma}_{\mathrm{b},\dist}}=\sup_{s\in[0,T]}\|\rho^{(1)}(s,\cdot)\|_{C^{2+\gamma}_{\mathrm{b},\dist}},
\end{align*}
we consequently have
\begin{align*}
    \|\rho^{(1)}\|_{L^\infty_t(C^{2+\gamma}_{\mathrm{b},\dist})}\leq \bar{C}\|\mu_0\|_{C^{2+\gamma}_{\mathrm{b},\dist}}.
\end{align*}

We observe that this change of variable in time flips the sign of the transport in \eqref{back-pde-1-iteration} compared to \eqref{fp-pde-1-iteration}. We emphasize that this does not create a problem for applying Proposition \ref{prop-schauder-linear}. For $i\geq2$, consider the SDE
\begin{align}
    \label{sde-i-iteration}
    \begin{dcases}
        d\bX^{(i),1}_s=(\bb_1(s,\cdot)\ast\mu_s^{(i-1)})(\bX^{(i)}_s)ds+dW_s\\
        d\bX^{(i),2}_s=\big(\bX^{(i),1}_s+(\bb_2(s,\cdot)\ast\mu^{(i-1)}_s)(\bX^{(i)}_s)\big)ds, & \bX^{(i)}_0\sim\mu_0\in\mathcal{P}(\R^{2d}),
    \end{dcases}
\end{align}
where $\mu_s^{(i-1)}=\text{Law}(\bX^{(i-1)}_s)$. More precisely, we have a linear SDE at iteration $i$ where the drifts are represented by a convolution with the law of the SDE of the iteration $i-1$. Similarly to the analysis at iteration $i=1$, equation \eqref{sde-i-iteration} is weakly well-posed under \eqref{conditions-b}-\eqref{cond-beta-weak} if $\mu_s^{(i-1)}$ is absolutely continuous so that its density $\rho^{(i-1)}_s$ satisfies
\begin{align*}
    \|\rho^{(i-1)}\|_{L^\infty_t(C^{2+\gamma}_{\mathrm{b},\dist})}<+\infty,
\end{align*}
as it will give us a bound on $\|\bb_j\ast \mu^{(i-1)}\|_{L^\infty_t(C^{\theta_{\textnormal{weak}}^{j}}_{\dist})}$, and if $|D_{\bx_1}(\bb_2(s,\cdot)\ast\mu^{(i-1)}_s)(\bx)|<\frac{1}{d}$ uniformly in $(s,\bx)\in[0,T]\times\R^{2d}$ so that $|H_{j-1}|=|\Id+D_{\bx_1}(\bb_2(s,\cdot)\ast\mu^{(i-1)}_s)(\bx)|$ satisfies \eqref{ineq-matrix-Hormander-bounds}. The corresponding Fokker-Planck equation for the density reads as
\begin{align*}
    \begin{dcases}
        \big(\partial_s-\mathcal{L}+(\bb_1(s,\cdot)\ast \rho^{(i-1)}_s)(\by)\cdot D_1+\big(\by_{1}+(\bb_2(s,\cdot)\ast \rho^{(i-1)}_s)(\by)\big)\cdot D_2\big)\rho^{(i)}(s,\by)=0,\\
        \rho^{(i)}(0,\by)=\mu_0(\by),
    \end{dcases}
\end{align*}
and the backward Kolmogorov equation (applying the same change of variable as before) is given by
\begin{align}
    \label{def-iterated-bk-pde}
    \begin{dcases}
        \big(\partial_s+\mathcal{L}+(\tilde{\bb}_{1,T}(s,\cdot)\ast u^{(i-1)}_s)(\by)\cdot D_1+\big(-\by_{1}+(\tilde{\bb}_{2,T}(s,\cdot)\ast u^{(i-1)}_s)(\by)\big)\cdot D_2\big)u^{(i)}(s,\by)=0,\\
        u^{(i)}(T,\by)=\mu_0(\by),
    \end{dcases}
\end{align}
with
\begin{align}
    \label{u-rho-change-variable}
    u^{(i)}(s,\by):=\rho^{(i)}(T-s,\by)
\end{align}

According to Proposition \ref{prop-schauder-linear}, \eqref{def-iterated-bk-pde} enjoys the Schauder estimates under \eqref{conditions-b}-\eqref{cond-beta-weak} if
\begin{align*}
    \|u^{(i-1)}\|_{L^\infty_t(C^{2+\gamma}_{\mathrm{b},\dist})}<+\infty,\quad \sum_{k=1}^{2}\|\bb_k\|_{L^\infty_{t}(B^{\beta_k}_{1,1,\dist})}\|u^{(i-1)}\|_{L^\infty_t(C^{2+\gamma}_{\mathrm{b},\dist})}\ll1.
\end{align*}

It is clear that starting from \eqref{sde-1-iteration}, we have a well-posed linearized SDE \eqref{sde-i-iteration} for each $i\geq1$ under an appropriate smallness condition on the coefficients (which will be shown to be uniformly controlled along the iteration) thanks to the change of variable given by \eqref{u-rho-change-variable}, which allows us to invoke the Schauder theory on the backward equation \eqref{def-iterated-bk-pde}. To pass to the non-linear equation, we apply the Banach fixed point theorem, for which we need to show that $u^{(i)}\in L^\infty_t(C^{2+\gamma}_{\mathrm{b},\dist})$ for all $i\geq1$ and that $u^{(i)}-u^{(i-1)}$ is a contraction in $u^{(i)}\in L^\infty_t(C^{2+\gamma-\varepsilon}_{\mathrm{b},\dist})$ for $\varepsilon\ll1$. The difference between the regularity of $u^{(i)}$ and that of $u^{(i)}-u^{(i-1)}$ is what will allow us to make the map contractive by making appear a small time $T$ to some power. This also means that we first obtain the well-posedness result in small time.

\vspace{1mm}

One of the delicate points is the uniformity of the weak Hörmander condition along the iteration. The smallness condition on $\|\bb_2\|_{L^\infty_t(B^{\beta_2}_{1,1,\dist})}\|u^{(i-1)}\|_{L^\infty_t(C^{2+\gamma}_{\mathrm{b},\dist})}$, which is needed for ensuring that the non-degenerate gradient of the degenerate drift remains a diagonally dominant perturbation of the identity matrix, is tightly linked to the smallness condition on $\sum_{k=1}^{2}\|\bb_k\|_{L^\infty_t(B^{\beta_k}_{1,1,\dist})}\allowbreak\|u^{(i-1)}\|_{L^\infty_t(C^{2+\gamma}_{\mathrm{b},\dist})}$. Precisely, depending on the dimension $d$ and relation between $\|\bb_2\|_{L^\infty_t(B^{\beta_2}_{1,1,\dist})}$ and $\|\bb_1\|_{L^\infty_t(B^{\beta_1}_{1,1,\dist})}$, we obtain slightly different smallness bound for the sum.

\subsubsection{Uniform estimates on the time-reversed density of the iterated equation in a Lebesgue-Hölder space}
\label{section-pde-proof-uniform}

The goal of this section is to obtain uniform Schauder estimates on $u^{(i)}$ in $L^\infty_t(C^{2+\gamma}_{\mathrm{b},\dist})$. 
\begin{lemma}[Uniform estimates on $\|u^{(i)}\|_{L^\infty_t(C^{2+\gamma}_{\mathrm{b},\dist})}$]
    \label{lemma-u-reg}
    Assume that for $j=1,2$, $\beta_j\geq-2+(j-1)$,
    \begin{align*}
        \bb_j\in L^\infty([0,T],B^{\beta_j}_{1,1,\dist}),\quad \Div_{1:2}(\bb_j)(s,\cdot)=0,\ \forall s\in[0,T],\quad \mu_0\in C^{2+\gamma}_{\mathrm{b},\dist}.
    \end{align*}

    Assume also that for $c_0\ll1$ positive, $\tilde{c}>1$, some $C>0$ and $T_0\ll1$, there exists a positive constant $C(\tilde{c},c_0,T_0,d)\ll1$ such that
    \begin{align}
        \label{ineq-b1b2-precise-small}
        \begin{split}
            &\sum_{k=1}^{2}\|\bb_k\|_{L^\infty_t(B^{\beta_k}_{1,1,\dist})}\|\mu_0\|_{C^{2+\gamma}_{\mathrm{b},\dist}}\leq C(\tilde{c},c_0,T_0,d).
        \end{split}
    \end{align}

    Then
    \begin{align*}
        \sup_{i\geq1}\|u^{(i)}\|_{L^\infty_t(C^{2+\gamma}_{\mathrm{b},\dist})}\leq C^1(T,\mu_0,\bb),
    \end{align*}
    for some explicit constant $C^1(T,\mu_0,\bb)\leq1$. Moreover, for all $i\geq1$,
    \begin{align*}
        \begin{split}
            &\sum_{k=1}^{2}\|\bb_k\|_{L^\infty_t(B^{\beta_k}_{1,1,\dist})}\|u^{(i)}\|_{L^\infty_t(C^{2+\gamma}_{\mathrm{b},\dist})}\leq C(\tilde{c},c_0,T_0,d).
        \end{split}
    \end{align*}
\end{lemma}

In the above lemma, condition \eqref{ineq-b1b2-precise-small} guarantees that $C^1(T,\mu_0,\bb)>0$. Let us also comment on the condition $\beta_j\geq-2+(j-1)$. It is natural to expect strict inequality under such conditions. However, a non-strict inequality is enough for the uniform estimates on $u^{(i)}$. Nevertheless, a strict inequality appears in the proof of the map being a contraction in Lemma \ref{lemma-v-contraction}. This margin in the regularity condition is needed to retrieve the small-time factor that makes the contraction property work.

\vspace{1mm}

We devote this section to proving the above lemma. The proof consists in applying Proposition \ref{prop-schauder-linear} to the iterated PDE \eqref{def-iterated-bk-pde} and finding the appropriate conditions for the uniformity of the control. First, let us state an important remark.

\begin{remark}[On refinement of the constant in the Schauder estimate \eqref{def-constant-linear-schauder}]
    \label{remark-refined-schauder-constant}
    In Proposition \ref{prop-schauder-linear}, we gave the expression for the constant $\bar{C}$ in \eqref{def-constant-linear-schauder} as stated in \cite{chaudruderaynalDegenerateSchauder}. Therein, heavy expressions were simplified, and constants of little importance were dropped. In particular, as stated, there is dependence on $\sum_{k=1}^{2}\|\bF_k\|_{L^\infty_t(C^{\theta_{\textnormal{weak}}^{k}}_{\dist})}$ only in the denominator of \eqref{def-constant-linear-schauder} where the knowledge of the value of this sum is critical to have a well-defined constant, i.e., a strictly positive constant. However, the dependency on $\sum_{k=1}^{2}\|\bF_k\|_{L^\infty_t(C^{\theta_{\textnormal{weak}}^{k}}_{\dist})}$ to some positive power in the proofs in \cite{chaudruderaynalDegenerateSchauder} appears also in the numerator of \eqref{def-constant-linear-schauder} and in front of the constant $c_0^{\frac{1+\gamma}{3}}$ in the denominator. The main reason for this is the use of Lemma \ref{lemma-flow-properties}, where the dependency is explicit. This dependency is crucial in our framework since we apply Proposition \ref{prop-schauder-linear} to the iterated linearized PDE with the drift $\bF_k=\tilde{\bb}_k\ast u^{(i-1)}$ depending on the previous iteration, and we aim to prove uniform in the iteration estimates. Thus, it is important to track all the dependencies on the drift. The refined constant $\bar{C}$ has the following form:
    \begin{align}
        \label{def-C-schauder-alpha2-refined}
        \bar{C}^{\frac{1}{N}}=\frac{A_{1}\vee A_{2}}{1-C\big(c_0^{-\frac{3}{2}+\frac{\gamma}{2}}+c_0^{\frac{\gamma}{2}}+T_0^{\frac{\gamma}{2}}\big)\sum_{k=1}^{2}\|\bF_k\|_{L^\infty_t(C^{\theta_{\textnormal{weak}}^{k}}_{\dist})}-A_{3}},
    \end{align}
    where
    \begin{align*}
        A_{1}&:=C\Bigg(c_0^{-\frac{3}{2}+\frac{\gamma}{2}}+c_0\sum_{k=1}^{2}\|\bF_k\|_{L^\infty_t(C^{\theta_{\textnormal{weak}}^{k}}_{\dist})}+\Big(\sum_{k=1}^{2}\|\bF_k\|_{L^\infty_t(C^{\theta_{\textnormal{weak}}^{k}}_{\dist})}\Big)^{\gamma}\Bigg)\\
        A_{2}&:=C\Bigg(c_0^{-\frac{3}{2}+\frac{\gamma}{2}}+c_0\Big(\sum_{k=1}^{2}\|\bF_k\|_{L^\infty_t(C^{\theta_{\textnormal{weak}}^{k}}_{\dist})}\Big)^{\gamma}\Bigg)\\
        A_{3}&:=C\Bigg[c_0\sum_{k=1}^{2}\|\bF_k\|_{L^\infty_t(C^{\theta_{\textnormal{weak}}^{k}}_{\dist})}+c_0^{\frac{\gamma}{3}}\Bigg(1+\Big(\sum_{k=1}^{2}\|\bF_k\|_{L^\infty_t(C^{\theta_{\textnormal{weak}}^{k}}_{\dist})}\Big)^{\gamma}\Bigg)\Bigg].
    \end{align*}

    The constant $A_{1}$ is related to $g$, whereas $A_{2}$ is related to $f$. Taking this into account, we are only concerned with $A_1$ and $A_3$ in this section, since the PDE \eqref{def-iterated-bk-pde} does not possess a source term. Note that these modifications do not affect the smallness condition on $\sum_{k=1}^{2}\|\bF_k\|_{L^\infty_t(C^{\theta_{\textnormal{weak}}^{k}}_{\dist})}$ stated in Proposition \ref{prop-schauder-linear}: this is still needed for the denominator to be strictly positive. Because of this smallness condition, the constants $A_{1},A_{3}$ can eventually be simplified (as shown in the proof below). However, it is still important to clearly state all the non-linear dependencies. We provide the important elements of the proof of these expressions in Appendix \ref{appendix-constant-proof}.
\end{remark}

With this remark in hand, we see that the main difficulty lies in understanding when $\|u^{(i)}\|_{L^\infty_t(C^{2+\gamma}_{\mathrm{b},\dist})}$ is bounded uniformly in $i\geq1$. Indeed, the dependency on the previous iteration $\|u^{(i-1)}\|_{L^\infty_t(C^{2+\gamma}_{\mathrm{b},\dist})}$ in \eqref{def-C-schauder-alpha2-refined} is highly non-linear, and so it is not simple to compare any two iterations.

\vspace{2mm}

Denote by $\bar{C}^{i}$, $i\geq1$,
\begin{align*}
    (\bar{C}^{i})^{\frac{1}{N}}:=\frac{A_{1}^{i}}{1-C\big(c_0^{-\frac{3}{2}+\frac{\gamma}{2}}+c_0^{\frac{\gamma}{2}}+T_0^{\frac{\gamma}{2}}\big)\sum_{k=1}^{2}\|\bb_k\|_{L^\infty_t(B^{\beta_k}_{1,1,\dist})}\|u^{(i-1)}\|_{L^\infty_t(C^{2+\gamma}_{\mathrm{b},\dist})}-A_{3}^{i}},
\end{align*}
with $N$ defined as in \eqref{def-N} and with $A_{1}^{i},A_{3}^{i}$ such that
\begin{align*}
    \begin{split} 
        A_{1}^{i}&:=C\Bigg(c_0^{-\frac{3}{2}+\frac{\gamma}{2}}+c_0\sum_{k=1}^{2}\|\bb_k\|_{L^\infty_t(B^{\beta_k}_{1,1,\dist})}\|u^{(i-1)}\|_{L^\infty_t(C^{2+\gamma}_{\mathrm{b},\dist})}+\Big(\sum_{k=1}^{2}\|\bb_k\|_{L^\infty_t(B^{\beta_k}_{1,1,\dist})}\|u^{(i-1)}\|_{L^\infty_t(C^{2+\gamma}_{\mathrm{b},\dist})}\Big)^{\gamma}\Bigg)\\
        A_{3}^{i}&:=C\Bigg[c_0\sum_{k=1}^{2}\|\bb_k\|_{L^\infty_t(B^{\beta_k}_{1,1,\dist})}\|u^{(i-1)}\|_{L^\infty_t(C^{2+\gamma}_{\mathrm{b},\dist})}+c_0^{\frac{\gamma}{3}}\Bigg(1+\Big(\sum_{k=1}^{2}\|\bb_k\|_{L^\infty_t(B^{\beta_k}_{1,1,\dist})}\|u^{(i-1)}\|_{L^\infty_t(C^{2+\gamma}_{\mathrm{b},\dist})}\Big)^{\gamma}\Bigg)\Bigg],
    \end{split}
\end{align*}
recalling from Remark \ref{remark-refined-schauder-constant} that we do not consider $A_{2}^{i}$ because there is no source term.

\vspace{1mm}

Assume $T$ is such that $N=1$, i.e., we work on the small time interval $[0,T_0]$. For each $i\geq1$, if
\begin{align}
    \label{ineq-denom-cond-i}
    1-C\big(c_0^{-\frac{3}{2}+\frac{\gamma}{2}}+c_0^{\frac{\gamma}{2}}+T_0^{\frac{\gamma}{2}}\big)\sum_{k=1}^{2}\|\bb_k\|_{L^\infty_t(B^{\beta_k}_{1,1,\dist})}\|u^{(i-1)}\|_{L^\infty_t(C^{2+\gamma}_{\mathrm{b},\dist})}-A_{3}^{i}>0,
\end{align}
and
\begin{align}
    \label{ineq-hormander-cond-i}
    \|\bb_2\|_{L^\infty_t(B^{\beta_2}_{1,1,\dist})}\|u^{(i-1)}\|_{L^\infty_t(C^{2+\gamma}_{\mathrm{b},\dist})}<\frac{1}{d},
\end{align}
then equation \eqref{def-iterated-bk-pde} is weakly and mildly well-posed by Proposition \ref{prop-schauder-linear} and the solution satisfies the Schauder estimate
\begin{align}
    \label{ineq-u-i}
    \|u^{(i)}\|_{L^\infty_t(C^{2+\gamma}_{\mathrm{b},\dist})}\leq\bar{C}^{i}\|\mu_0\|_{C^{2+\gamma}_{\mathrm{b},\dist}}.
\end{align}

We see that \eqref{ineq-denom-cond-i} and \eqref{ineq-hormander-cond-i} involve the previous iteration, which makes the analysis harder. We show, however, that under a suitable smallness condition on $\sum_{k=1}^{2}\|\bb_k\|_{L^\infty_t(B^{\beta_k}_{1,1,\dist})}\|\mu_0\|_{C^{2+\gamma}_{\mathrm{b},\dist}}$, the dependency on the previous iteration in $A_{1}^{i},A_{3}^{i}$ can be dropped, and $\|u^{(i)}\|_{L^\infty_t(C^{2+\gamma}_{\mathrm{b},\dist})}$ can be uniformly bounded by a convergent geometric series.

\vspace{3mm}

We start with $i=1$. Denote for simplicity
\begin{align*}
    C_{T_0}:=C\big(c_0^{-\frac{3}{2}+\frac{\gamma}{2}}+c_0^{\frac{\gamma}{2}}+T_0^{\frac{\gamma}{2}}\big),\quad C_{T_0,\bb}:=C_{T_0}\sum_{k=1}^{2}\|\bb_k\|_{L^\infty_t(B^{\beta_k}_{1,1,\dist})}.
\end{align*}

We emphasize that $C_{T_0}$ is large even for $T_0$ small, since $c_0$ is assumed to be much smaller one and thus $c_0^{-\frac{3}{2}+\frac{\gamma}{2}}\gg1$. Let $\tilde{c}>1$, $c_0\ll1$, and assume that $\sum_{k=1}^{2}\|\bb_k\|_{L^\infty_t(B^{\beta_k}_{1,1,\dist})}\|\mu_0\|_{C^{2+\gamma}_{\mathrm{b},\dist}}$ is such that
\begin{align}
    \label{cond-smallness-for-ineq-iter-1}
    1-C_{T_0,\bb}\|\mu_0\|_{C^{2+\gamma}_{\mathrm{b},\dist}}-Cc_0^{\frac{\gamma}{3}}\geq\frac{1}{\tilde{c}}>0.
\end{align}

Rewriting \eqref{cond-smallness-for-ineq-iter-1} as a condition on $\mu_0$ gives
\begin{align*}
    \|\mu_0\|_{C^{2+\gamma}_{\mathrm{b},\dist}}\leq\frac{\tilde{c}(1-Cc_0^{\frac{\gamma}{3}})-1}{\tilde{c}C_{T_0,\bb}}=:\frac{1}{Cd_{\text{cr}}(\tilde{c},c_0,T_0)\sum_{k=1}^{2}\|\bb_k\|_{L^\infty_t(B^{\beta_k}_{1,1,\dist})}},
\end{align*}
with $d_{\text{cr}}(\tilde{c},c_0,T_0):=\frac{\tilde{c}C_{T_0}}{C\big(\tilde{c}(1-Cc_0^{\frac{\gamma}{3}})-1\big)}$. The notation $d_{\text{cr}}$ stands for critical dimension in the sense that it will be compared to the dimension $d$. If additionally the parameters $c_0,\tilde{c}$ are such that
\begin{align}
    \label{cond-smallness-for-hormander-iter-params}
    d<d_{\text{cr}}(\tilde{c},c_0,T_0) \quad\text{ or }\quad d\geq d_{\text{cr}}(\tilde{c},c_0,T_0) \text{ and } \|\bb_2\|_{L^\infty_t(B^{\beta_2}_{1,1,\dist})}<\frac{d_{\text{cr}}(\tilde{c},c_0,T_0)}{d-d_{\text{cr}}(\tilde{c},c_0,T_0)}\|\bb_1\|_{L^\infty_t(B^{\beta_1}_{1,1,\dist})},
\end{align}
then, by mere computations, we have that the condition
\begin{align}
    \label{cond-smallness-for-hormander-iter-1}
    C\|\bb_2\|_{L^\infty_t(B^{\beta_2}_{1,1,\dist})}\|\mu_0\|_{C^{2+\gamma}_{\mathrm{b},\dist}}<\frac{1}{d}
\end{align}
is always fulfilled, since after rewriting \eqref{cond-smallness-for-hormander-iter-1} as a condition on $\|\mu_0\|_{C^{2+\gamma}_{\mathrm{b},\dist}}$, we have
\begin{align}
    \label{ineq-compare-unif-cond-dim-small}
    \frac{1}{Cd_{\text{cr}}(\tilde{c},c_0,T_0)\sum_{k=1}^{2}\|\bb_k\|_{L^\infty_t(B^{\beta_k}_{1,1,\dist})}}<\frac{1}{Cd\|\bb_2\|_{L^\infty_t(B^{\beta_2}_{1,1,\dist})}},
\end{align}

Note that a priori, the parameters $c_0,\tilde{c}$ can be tuned in such a way that the first condition of \eqref{cond-smallness-for-hormander-iter-params} always holds. We keep the second condition of \eqref{cond-smallness-for-hormander-iter-params} for the sake of generality, which can also provide more flexibility when choosing the parameters. Therefore, we assume that the conditions \eqref{cond-smallness-for-ineq-iter-1} and \eqref{cond-smallness-for-hormander-iter-params} hold. In particular, condition \eqref{cond-smallness-for-ineq-iter-1} implies that $\sum_{k=1}^{2}\|\bb_k\|_{L^\infty_t(B^{\beta_k}_{1,1,\dist})}\allowbreak\|\mu_0\|_{C^{2+\gamma}_{\mathrm{b},\dist}}\ll c_0<1$ since if we rewrite \eqref{cond-smallness-for-ineq-iter-1} with $C_{T_0}$ explicitly,
\begin{align*}
    \sum_{k=1}^{2}\|\bb_k\|_{L^\infty_t(B^{\beta_k}_{1,1,\dist})}\|\mu_0\|_{C^{2+\gamma}_{\mathrm{b},\dist}}&\leq\frac{1}{C_{T_0}}\Big(1-Cc_0^{\frac{\gamma}{3}}-\frac{1}{\tilde{c}}\Big)=\frac{1}{C\big(c_0^{-\frac{3}{2}+\frac{\gamma}{2}}+c_0^{\frac{\gamma}{2}}+T_0^{\frac{\gamma}{2}}\big)}\Big(1-Cc_0^{\frac{\gamma}{3}}-\frac{1}{\tilde{c}}\Big).
\end{align*}

By Proposition \ref{prop-schauder-linear}, this yields the well-posedness of the equation \eqref{back-pde-1-iteration}, and the solution satisfies
\begin{align*}
    \|u^{(1)}\|_{L^\infty_t(C^{2+\gamma}_{\mathrm{b},\dist})}\leq\bar{C}^{1}\|\mu_0\|_{C^{2+\gamma}_{\mathrm{b},\dist}}.
\end{align*}

At this iteration, the constants $A_{1}^{1},A_{3}^{1}$ are given by
\begin{align*}
    A_{1}^{1}&=C\Bigg(c_0^{-\frac{3}{2}+\frac{\gamma}{2}}+c_0\sum_{k=1}^{2}\|\bb_k\|_{L^\infty_t(B^{\beta_k}_{1,1,\dist})}\|\mu_0\|_{C^{2+\gamma}_{\mathrm{b},\dist}}+\Big(\sum_{k=1}^{2}\|\bb_k\|_{L^\infty_t(B^{\beta_k}_{1,1,\dist})}\|\mu_0\|_{C^{2+\gamma}_{\mathrm{b},\dist}}\Big)^{\gamma}\Bigg)\\
    A_{3}^{1}&=C\Bigg[c_0\sum_{k=1}^{2}\|\bb_k\|_{L^\infty_t(B^{\beta_k}_{1,1,\dist})}\|\mu_0\|_{C^{2+\gamma}_{\mathrm{b},\dist}}+c_0^{\frac{\gamma}{3}}\Bigg(1+\Big(\sum_{k=1}^{2}\|\bb_k\|_{L^\infty_t(B^{\beta_k}_{1,1,\dist})}\|\mu_0\|_{C^{2+\gamma}_{\mathrm{b},\dist}}\Big)^{\gamma}\Bigg)\Bigg].
\end{align*}

However, since $\sum_{k=1}^{2}\|\bb_k\|_{L^\infty_t(B^{\beta_k}_{1,1,\dist})}\|\mu_0\|_{C^{2+\gamma}_{\mathrm{b},\dist}}\ll c_0<1$, this suggests that the constants $A_{1}^{1},A_{3}^{1}$ can be somewhat simplified:
\begin{align}
    \label{ineq-iteration-A1-A3}
    A_{1}^{1}&\leq Cc_0^{-\frac{3}{2}+\frac{\gamma}{2}},\quad A_{3}^{1}\leq Cc_0^{\frac{\gamma}{3}},
\end{align}
and hence
\begin{align}
    \label{ineq-u-1-bound}
    \|u^{(1)}\|_{L^\infty_t(C^{2+\gamma}_{\mathrm{b},\dist})}\leq\frac{Cc_0^{-\frac{3}{2}+\frac{\gamma}{2}}\|\mu_0\|_{C^{2+\gamma}_{\mathrm{b},\dist}}}{1-C_{T_0,\bb}\|\mu_0\|_{C^{2+\gamma}_{\mathrm{b},\dist}}-Cc_0^{\frac{\gamma}{3}}}.
\end{align}

Next, note that under the condition \eqref{cond-smallness-for-ineq-iter-1}, we are in the setting to apply to the r.h.s. of \eqref{ineq-u-1-bound} the inequality of the type $\frac{1}{1-x_0}\leq1+\tilde{c}x_0$ with $x_0:=C_{T_0,\bb}\|\mu_0\|_{C^{2+\gamma}_{\mathrm{b},\dist}}+Cc_0^{\frac{\gamma}{3}}$ i.e., \eqref{cond-smallness-for-ineq-iter-1} fulfils $x_0\leq1-\frac{1}{\tilde{c}}$ meaning that $x_0$ is small enough. This implies that
\begin{align}
    \label{ineq-u1-expansion}
    \begin{split}
        \|u^{(1)}\|_{L^\infty_t(C^{2+\gamma}_{\mathrm{b},\dist})}&\leq Cc_0^{-\frac{3}{2}+\frac{\gamma}{2}}\|\mu_0\|_{C^{2+\gamma}_{\mathrm{b},\dist}}\Big(1+C_{T_0,\bb}\tilde{c}\|\mu_0\|_{C^{2+\gamma}_{\mathrm{b},\dist}}+C\tilde{c}c_0^{\frac{\gamma}{3}}\Big)\\
        &=Cc_0^{-\frac{3}{2}+\frac{\gamma}{2}}\|\mu_0\|_{C^{2+\gamma}_{\mathrm{b},\dist}}(1+C\tilde{c}c_0^{\frac{\gamma}{3}})+Cc_0^{-\frac{3}{2}+\frac{\gamma}{2}}C_{T_0,\bb}\tilde{c}\|\mu_0\|_{C^{2+\gamma}_{\mathrm{b},\dist}}^2.
    \end{split}
\end{align}

Now, assume by induction that at iteration $i-1$, $i\geq2$, it holds
\begin{align}
    \label{ineq-u-iminus1-expansion}
    \|u^{(i-1)}\|_{L^\infty_t(C^{2+\gamma}_{\mathrm{b},\dist})}&\leq (1+C\tilde{c}c_0^{\frac{\gamma}{3}})\sum_{j=1}^{i-1}\big(C_{T_0,\bb}\tilde{c}\big)^{j-1}\big(Cc_0^{-\frac{3}{2}+\frac{\gamma}{2}}\|\mu_0\|_{C^{2+\gamma}_{\mathrm{b},\dist}}\big)^{j}+\big(Cc_0^{-\frac{3}{2}+\frac{\gamma}{2}}C_{T_0,\bb}\tilde{c}\big)^{i-1}\|\mu_0\|_{C^{2+\gamma}_{\mathrm{b},\dist}}^{i}.
\end{align} 

Defining $x_{i-1}:=C_{T_0,\bb}\|u^{(i-1)}\|_{L^\infty_t(C^{2+\gamma}_{\mathrm{b},\dist})}+Cc_0^{\frac{\gamma}{3}}$, assume that $c_0$ is sufficiently small and $\tilde{c}$ is such that it holds
\begin{align}
    \label{cond-smallness-for-ineq-iter-i}
    1-C_{T_0,\bb}\|u^{(i-1)}\|_{L^\infty_t(C^{2+\gamma}_{\mathrm{b},\dist})}-Cc_0^{\frac{\gamma}{3}}\geq\frac{1}{\tilde{c}}>0.
\end{align}

Note that a sufficient condition for this can be found using \eqref{ineq-u-iminus1-expansion} and it follows from
\begin{align}
    \label{cond-smallness-for-ineq-iter-i-precise}
    (1+C\tilde{c}c_0^{\frac{\gamma}{3}})\sum_{j=1}^{i-1}\big(C_{T_0,\bb}\tilde{c}\big)^{j-1}\big(Cc_0^{-\frac{3}{2}+\frac{\gamma}{2}}\|\mu_0\|_{C^{2+\gamma}_{\mathrm{b},\dist}}\big)^{j}+\big(Cc_0^{-\frac{3}{2}+\frac{\gamma}{2}}C_{T_0,\bb}\tilde{c}\big)^{i-1}\|\mu_0\|_{C^{2+\gamma}_{\mathrm{b},\dist}}^{i}\leq\frac{1}{C_{T_0,\bb}}\Big(1-Cc_0^{\frac{\gamma}{3}}-\frac{1}{\tilde{c}}\Big).
\end{align}

Similarly to the reasoning in \eqref{ineq-iteration-A1-A3}, $A_{1}^{i},A_{3}^{i}$ can be simplified since $\sum_{k=1}^{2}\|\bb_k\|_{L^\infty_t(B^{\beta_k}_{1,1,\dist})}\|u^{(i-1)}\|_{L^\infty_t(C^{2+\gamma}_{\mathrm{b},\dist})}\ll c_0<1$. Then, from Proposition \ref{prop-schauder-linear}, from the inequality $x_{i-1}\leq1-\frac{1}{\tilde{c}}$ and from \eqref{ineq-u-iminus1-expansion},
\begin{align}
    \label{ineq-u-iplus1-expansion}
    \begin{split}
        \|u^{(i)}\|_{L^\infty_t(C^{2+\gamma}_{\mathrm{b},\dist})}&\leq Cc_0^{-\frac{3}{2}+\frac{\gamma}{2}}\|\mu_0\|_{C^{2+\gamma}_{\mathrm{b},\dist}}\Big(1+C_{T_0,\bb}\tilde{c}\|u^{(i-1)}\|_{L^\infty_t(C^{2+\gamma}_{\mathrm{b},\dist})}+C\tilde{c}c_0^{\frac{\gamma}{3}}\Big)\\
        &\leq (1+C\tilde{c}c_0^{\frac{\gamma}{3}})\sum_{j=1}^{i}\big(C_{T_0,\bb}\tilde{c}\big)^{j-1}\big(Cc_0^{-\frac{3}{2}+\frac{\gamma}{2}}\|\mu_0\|_{C^{2+\gamma}_{\mathrm{b},\dist}}\big)^{j}+\big(Cc_0^{-\frac{3}{2}+\frac{\gamma}{2}}C_{T_0,\bb}\tilde{c}\big)^{i}\|\mu_0\|_{C^{2+\gamma}_{\mathrm{b},\dist}}^{i+1}.
    \end{split}
\end{align}

Finally, we have that if there exist constants $c_0\ll1$, $\tilde{c}>1$ such that \eqref{cond-smallness-for-hormander-iter-params} holds and $\sum_{k=1}^{2}\|\bb_k\|_{L^\infty_t(B^{\beta_k}_{1,1,\dist})}\|\mu_0\|_{C^{2+\gamma}_{\mathrm{b},\dist}}$ is small enough so that the following system is satisfied
\begin{align}
    \label{cond-b-mu-smallness-system}
    \begin{dcases}
        \sum\limits_{j=1}^{+\infty}\big(C_{T_0,\bb}\tilde{c}\big)^{j-1}\big(Cc_0^{-\frac{3}{2}+\frac{\gamma}{2}}\|\mu_0\|_{C^{2+\gamma}_{\mathrm{b},\dist}}\big)^{j}<+\infty,\\[2pt]
        (1+C\tilde{c}c_0^{\frac{\gamma}{3}})\sum\limits_{j=1}^{+\infty}\big(C_{T_0,\bb}\tilde{c}\big)^{j-1}\big(Cc_0^{-\frac{3}{2}+\frac{\gamma}{2}}\|\mu_0\|_{C^{2+\gamma}_{\mathrm{b},\dist}}\big)^{j}\leq\frac{1}{C_{T_0,\bb}}\Big(1-Cc_0^{\frac{\gamma}{3}}-\frac{1}{\tilde{c}}\Big),
    \end{dcases}
\end{align}
i.e., if there exists a constant $0<C_0^1(\tilde{c},c_0,T_0,d)\ll1$,
\begin{align}
    \label{cond-b-mu-smallness}
    \sum_{k=1}^{2}\|\bb_k\|_{L^\infty_t(B^{\beta_k}_{1,1,\dist})}\|\mu_0\|_{C^{2+\gamma}_{\mathrm{b},\dist}}\leq C_0^1(\tilde{c},c_0,T_0,d),
\end{align}
then for any $i\geq1$ the equation \eqref{def-iterated-bk-pde} is well-posed and
\begin{align}
    \label{ineq-u-i-uniform-final}
    \begin{split}
        &\|u^{(i)}\|_{L^\infty_t(C^{2+\gamma}_{\mathrm{b},\dist})}\leq (1+C\tilde{c}c_0^{\frac{\gamma}{3}})\sum_{j=1}^{+\infty}\big(C_{T_0,\bb}\tilde{c}\big)^{j-1}\big(Cc_0^{-\frac{3}{2}+\frac{\gamma}{2}}\|\mu_0\|_{C^{2+\gamma}_{\mathrm{b},\dist}}\big)^{j}\\
        &=\frac{Cc_0^{-\frac{3}{2}+\frac{\gamma}{2}}\big(1+C\tilde{c}c_0^{\frac{\gamma}{3}}\big)\|\mu_0\|_{C^{2+\gamma}_{\mathrm{b},\dist}}}{1-Cc_0^{-\frac{3}{2}+\frac{\gamma}{2}}C_{T_0,\bb}\tilde{c}\|\mu_0\|_{C^{2+\gamma}_{\mathrm{b},\dist}}}\leq\frac{1}{C_{T_0,\bb}}\Big(1-Cc_0^{\frac{\gamma}{3}}-\frac{1}{\tilde{c}}\Big)=\frac{\tilde{c}\big(1-Cc_0^{\frac{\gamma}{3}}\big)-1}{\tilde{c}C_{T_0,\bb}}.
    \end{split}
\end{align}

Hence, we have obtained the estimate on $\|u^{(i)}\|_{L^\infty_t(C^{2+\gamma}_{\mathrm{b},\dist})}$ uniform in $i\geq1$ on a small time interval $[0,T_0]$. Eventually, this will allow us to obtain a well-posedness result for the non-linear PDE \eqref{pde-nonlinear-kol} and for the McKean-Vlasov SDE on some small time interval $[0,T_0']$ with $T_0'\leq T_0$. Clearly, we would like to extend this result for any time interval $[0,T']$ with $T'<+\infty$. The classical approach to this is to treat the limit solution $u$ to \eqref{pde-nonlinear-kol} on the time interval $[0,T_0']$ as an initial data of the equation on the time interval $[T_0',2T_0']$ and continuing so up to the given time horizon. In this way, $[0,T']=\cap_{j=0}^{N'-1}[jT_0',(j+1)T_0']$  with $N'=\lceil\frac{T'}{T_0'}\rceil$.

\vspace{1mm}

We have that the initial measure $\mu_0$ has to satisfy the smallness condition \eqref{cond-b-mu-smallness} so that \eqref{cond-b-mu-smallness-system} holds. This means that to obtain a solution on the time interval $[T_0',2T_0']$, we need that \eqref{cond-b-mu-smallness}, \eqref{cond-b-mu-smallness-system} hold if we replace $\mu_0$ by $u^{(i)}(T_0',\cdot)$, $\forall i\geq1$, which satisfies \eqref{ineq-u-i-uniform-final}, assuming w.l.o.g. that $T_0'$ is a Lebesgue point. More precisely, we have that if $c_0\ll1$, $\tilde{c}>1$ are such that \eqref{cond-smallness-for-hormander-iter-params} holds and $\sum_{k=1}^{2}\|\bb_k\|_{L^\infty_t(B^{\beta_k}_{1,1,\dist})}\|u^{(i)}(T_0',\cdot)\|_{C^{2+\gamma}_{\mathrm{b},\dist}}$ is small enough so that
\begin{align}
    \label{cond-b-u-i-smallness-system}
    \begin{dcases}
        \sum\limits_{j=1}^{+\infty}\big(C_{T_0,\bb}\tilde{c}\big)^{j-1}\big(Cc_0^{-\frac{3}{2}+\frac{\gamma}{2}}\|u^{(i)}(T_0',\cdot)\|_{C^{2+\gamma}_{\mathrm{b},\dist}}\big)^{j}<+\infty,\\[2pt]
        (1+C\tilde{c}c_0^{\frac{\gamma}{3}})\sum\limits_{j=1}^{+\infty}\big(C_{T_0,\bb}\tilde{c}\big)^{j-1}\big(Cc_0^{-\frac{3}{2}+\frac{\gamma}{2}}\|u^{(i)}(T_0',\cdot)\|_{C^{2+\gamma}_{\mathrm{b},\dist}}\big)^{j}\leq\frac{1}{C_{T_0,\bb}}\Big(1-Cc_0^{\frac{\gamma}{3}}-\frac{1}{\tilde{c}}\Big),
    \end{dcases}
\end{align}
then for any $i\geq1$ the equation \eqref{def-iterated-bk-pde} is well-posed on the time interval $[T_0',2T_0']$ and the uniform Schauder control holds similarly to \eqref{ineq-u-i-uniform-final}. It then remains to understand under what assumptions \eqref{cond-b-u-i-smallness-system} holds by exploiting the uniform control \eqref{ineq-u-i-uniform-final}. In fact, by pure algebraic computations, we show that \eqref{cond-b-u-i-smallness-system} follows directly from \eqref{ineq-u-i-uniform-final} under \eqref{cond-smallness-for-hormander-iter-params} and \eqref{cond-b-mu-smallness-system}.

\vspace{1mm}

Firstly, we have
\begin{align*}
    (1+C\tilde{c}c_0^{\frac{\gamma}{3}})\sum\limits_{j=1}^{+\infty}\big(C_{T_0,\bb}\tilde{c}\big)^{j-1}\big(Cc_0^{-\frac{3}{2}+\frac{\gamma}{2}}\|u^{(i)}(T_0',\cdot)\|_{C^{2+\gamma}_{\mathrm{b},\dist}}\big)^{j}\\
    =\frac{Cc_0^{-\frac{3}{2}+\frac{\gamma}{2}}\big(1+C\tilde{c}c_0^{\frac{\gamma}{3}}\big)\|u^{(i)}(T_0',\cdot)\|_{C^{2+\gamma}_{\mathrm{b},\dist}}}{1-Cc_0^{-\frac{3}{2}+\frac{\gamma}{2}}C_{T_0,\bb}\tilde{c}\|u^{(i)}(T_0',\cdot)\|_{C^{2+\gamma}_{\mathrm{b},\dist}}}\leq\frac{Cc_0^{-\frac{3}{2}+\frac{\gamma}{2}}\big(1+C\tilde{c}c_0^{\frac{\gamma}{3}}\big)\|u^{(i)}\|_{L^\infty_t(C^{2+\gamma}_{\mathrm{b},\dist})}}{1-Cc_0^{-\frac{3}{2}+\frac{\gamma}{2}}C_{T_0,\bb}\tilde{c}\|u^{(i)}\|_{L^\infty_t(C^{2+\gamma}_{\mathrm{b},\dist})}},
\end{align*}
and utilizing the final inequality of \eqref{ineq-u-i-uniform-final} on $\|u^{(i)}\|_{L^\infty_t(C^{2+\gamma}_{\mathrm{b},\dist})}$, we obtain
\begin{align}
    \label{ineq-2T0-bound-u-i}
    \frac{Cc_0^{-\frac{3}{2}+\frac{\gamma}{2}}\big(1+C\tilde{c}c_0^{\frac{\gamma}{3}}\big)\|u^{(i)}\|_{L^\infty_t(C^{2+\gamma}_{\mathrm{b},\dist})}}{1-Cc_0^{-\frac{3}{2}+\frac{\gamma}{2}}C_{T_0,\bb}\tilde{c}\|u^{(i)}\|_{L^\infty_t(C^{2+\gamma}_{\mathrm{b},\dist})}}\leq\frac{Cc_0^{-\frac{3}{2}+\frac{\gamma}{2}}\big(1+C\tilde{c}c_0^{\frac{\gamma}{3}}\big)\Big(\tilde{c}\big(1-Cc_0^{\frac{\gamma}{3}}\big)-1\Big)}{1-Cc_0^{-\frac{3}{2}+\frac{\gamma}{2}}\Big(\tilde{c}\big(1-Cc_0^{\frac{\gamma}{3}}\big)-1\Big)}\cdot\frac{1}{\tilde{c}C_{T_0,\bb}}.
\end{align}

Then, the second condition of \eqref{cond-b-u-i-smallness-system} can be fulfilled as soon as
\begin{align*}
    \frac{Cc_0^{-\frac{3}{2}+\frac{\gamma}{2}}\big(1+C\tilde{c}c_0^{\frac{\gamma}{3}}\big)\Big(\tilde{c}\big(1-Cc_0^{\frac{\gamma}{3}}\big)-1\Big)}{1-Cc_0^{-\frac{3}{2}+\frac{\gamma}{2}}\Big(\tilde{c}\big(1-Cc_0^{\frac{\gamma}{3}}\big)-1\Big)}\cdot\frac{1}{\tilde{c}C_{T_0,\bb}}\leq\frac{\tilde{c}\big(1-Cc_0^{\frac{\gamma}{3}}\big)-1}{\tilde{c}C_{T_0,\bb}}.
\end{align*}

Noting that the expression can be simplified, this inequality always holds as soon as
\begin{align*}
    1-C\Big(\tilde{c}\big(1-Cc_0^{\frac{\gamma}{3}}\big)-1\Big)<0,
\end{align*}
which is indeed true since $C>1$ is a general constant made large enough. Therefore, we have obtained that under \eqref{cond-smallness-for-hormander-iter-params} and \eqref{cond-b-mu-smallness-system},
\begin{align*}
    \|u^{(i)}\|_{L^\infty_t([T_0',2T_0'],C^{2+\gamma}_{\mathrm{b},\dist})}\leq\frac{\tilde{c}\big(1-Cc_0^{\frac{\gamma}{3}}\big)-1}{\tilde{c}C_{T_0,\bb}},\quad\forall i\geq1.
\end{align*}

Hence, following the same argument, this procedure can be done on any interval $[jT_0',(j+1)T_0']$, $j=0,...,N'-1$ under assumptions \eqref{cond-smallness-for-hormander-iter-params} and \eqref{cond-b-mu-smallness-system}.

\subsubsection{Additional regularity of the degenerate derivatives of the time-reversed density}
\label{section-pde-proof-uniform-derivative}

This section is devoted to stating and proving a result about the regularity of the degenerate derivatives of $D_2u^{(i)}$. This result is needed to show the contraction property of $u^{(i)}-u^{(i-1)}$, which is postponed to the next section.

\begin{lemma}[Regularity of $D_2u^{(i)}$]
    \label{lemma-D2u-reg}
    Let the assumptions of Lemma \ref{lemma-u-reg} hold. Assume also that $\mu_0$ is differentiable in $\bx_2$ and
    \begin{align*}
        D_2\mu_0\in C^{\gamma}_{\mathrm{b},\dist}.
    \end{align*}

    Then $u^{(i)}$ is differentiable in $\bx_2$ and there exists a constant $C^{\text{deg}}(T,\mu_0,\bb)$ such that
    \begin{align*}
        \sup_{i\geq1}\|D_2u^{(i)}\|_{L^\infty_t(C^{\gamma}_{\mathrm{b},\dist})}\leq C^{\text{deg}}(T,\mu_0,\bb).
    \end{align*}
\end{lemma}

Although the result may seem too strong at first sight, it is in fact a feature of the structure of the equation we consider. More precisely, this result is true thanks to the divergence-free property of the interaction kernels. To prove this result, we employ the techniques introduced in detail in \cite{chaudruderaynalDegenerateSchauder}. We briefly describe the objects and their properties we will need, and refer the interested reader to the cited works for more details. We also mention that the techniques presented here will be used in Appendix \ref{appendix-contraction-proof}.

\vspace{2mm}

To proceed, we mollify equation \eqref{def-iterated-bk-pde}. Namely, for $\varphi:\R^{2d}\to\R_+$ smooth such that $\int_{\R^{2d}}\varphi(\bz)d\bz =1$ and for $\varphi_m(\bz):=m^{2d}\varphi(\bz m)$ for $m\in\N$, $\bz \in\R^{2d}$, let
\begin{align*}
    \tilde{\bb}_{k,T,m}(s,\by)=\tilde{\bb}_{k,T}(s,\cdot)\ast\varphi_m(\by),\quad \mu_{0,m}(\by)=\mu_0\ast\varphi_m(\by).
\end{align*}

The corresponding mollified backward Kolmogorov equation, which is well-posed for any $m\in\N$ is given by
\begin{align}
    \label{eq-mollified-u}
    \begin{dcases}
        \big(\partial_s+\mathcal{L}+(\tilde{\bb}_{1,T,m}(s,\cdot)\ast u^{(i-1)}_{s,m})(\by)\cdot D_1+\big(-\by_{1}+(\tilde{\bb}_{2,T,m}(s,\cdot)\ast u^{(i-1)}_{s,m})(\by)\big)\cdot D_2\big)u^{(i)}_m(s,\by)=0,\\
        u^{(i)}_m(T,\by)=\mu_{0,m}(\by),\quad (s,\by)\in[0,T)\times\R^{2d}.
    \end{dcases}
\end{align}

Moreover, $u^{(i)}_m\in C^\infty([0,T]\times\R^{2d},\R)$. Note that by \cite{chaudruderaynalDegenerateSchauder},
\begin{align*}
    \|u^{(i)}_m\|_{L^\infty_t(C^{2+\gamma}_{\mathrm{b},\dist})}\leq \bar{C}\|\mu_0\|_{C^{2+\gamma}_{\mathrm{b},\dist}},
\end{align*}
and by Arzelà-Ascoli theorem together with \cite{ChdRMKineticChain} (see Lemma \ref{lemma-continuity} at the end of this section for the result on continuity in time of $u^{(i)}_{m_k}$), $(u^{(i)}_{m_k})_{k\geq1}$ converges uniformly to the unique limit $u^{(i)}\in L^\infty_t(C^{2+\gamma}_{\mathrm{b},\dist})$, which is exactly a mild and a weak solution to \eqref{def-iterated-bk-pde}.

\vspace{1mm}

From now on, we \emph{drop} the mollification index $m$ for readability.

\vspace{2mm}
\textbf{Deterministic flow, proxy and their properties.} For $i\geq1$ and $(\tau,\bXi)\in[0,T]\times\R^{2d}$ (so-called \emph{freezing parameters}), let
\begin{align}
    \label{def-flow}
    \begin{dcases}
        \dot{\btheta}^{(i),1}_{v,\tau}(\bXi)=(\tilde{\bb}_{1,T}(v,\cdot)\ast u^{(i-1)}_v)(\btheta^{(i)}_{v,\tau}(\bXi))\\
        \dot{\btheta}^{(i),2}_{v,\tau}(\bXi)=-\btheta^{(i),1}_{v,\tau}(\bXi)+(\tilde{\bb}_{2,T}(v,\cdot)\ast u^{(i-1)}_v)(\btheta^{(i)}_{v,\tau}(\bXi)),\quad v\in[0,T],\ \btheta^{(i)}_{\tau,\tau}(\bXi)=\bXi
    \end{dcases}
\end{align}
be the flow associated with the iterated SDE \eqref{sde-i-iteration}. This is not exactly the deterministic dynamics of \eqref{sde-i-iteration} because, for example, we have $\tilde{\bb}_{j,T}(v,\cdot)\ast u^{(i-1)}_v$ instead of $\bb_j(v,\cdot)\ast \rho^{(i-1)}_v$ for $j=1,2$. This is somehow the suitable flow to consider to prove the estimates on $u^{(i)}$. The SDE associated with \eqref{sde-i-iteration} linearized around $(\btheta_{v,\tau}(\bXi))_{v\in[0,T]}$ is then given by
\begin{align}
    \label{def-proxy}
    \begin{dcases}
        d\tilde{\bX}^{(i),(\tau,\bXi),1}_s=(\tilde{\bb}_{1,T}(v,\cdot)\ast u^{(i-1)}_v)(\btheta^{(i)}_{v,\tau}(\bXi))+dW_s\\
        d\tilde{\bX}^{(i),(\tau,\bXi),2}_s=\big(-\tilde{\bX}^{(i),(\tau,\bXi),1}_s+(\tilde{\bb}_{2,T}(s,\cdot)\ast u^{(i-1)}_s)(\btheta^{(i)}_{s,\tau}(\bXi))\\
        \quad+D_{\bx_1}(\tilde{\bb}_{2,T}(s,\cdot)\ast u^{(i-1)}_s)(\btheta^{(i)}_{s,\tau}(\bXi))(\tilde{\bX}^{(i),(\tau,\bXi),1}_s-\btheta^{(i),1}_{s,\tau}(\bXi))\big)ds,\quad \tilde{\bX}^{(i),(\tau,\bXi)}_t=\bx\in\R^{2d}.
    \end{dcases}
\end{align}

Here we use the convention that for $i=1$, $u^{(0)}=\mu_0$. Since we mollified the coefficients, the ODE \eqref{def-flow} admits a unique solution, and the SDE \eqref{def-proxy} admits a unique strong solution. The process $(\tilde{\bX}^{(i),(\tau,\bXi)}_s)_{s\in[t,T]}$ is our proxy. Let us state some important properties of the proxy.

\begin{lemma}[Properties of the proxy, \protect{\cite[Section 3]{chaudruderaynalDegenerateSchauder}}]
    \label{lemma-gaussian-density-bound}
    For fixed $i\geq1$, $(\tau,\bXi)\in[0,T]\times\R^{2d}$, the following statements hold.
    \begin{enumerate}[ref=\thelemma.(\arabic*)]
        \item\label{sublemma-proxy-1} (Existence of a density) The process $\tilde{\bX}^{(i),(\tau,\bXi)}_s$ admits a density for every time $s\in(t,T]$.
        \begin{align*}
            \tilde{p}^{(i),(\tau,\bXi)}(t,s,\bx,\by):=\frac{1}{(2\pi)^{d}\det(\tilde{\bK}^{(i),(\tau,\bXi)}_{s,t})^\frac{1}{2}}\exp\Bigg(-\frac{1}{2}\Big\langle(\tilde{\bK}^{(i),(\tau,\bXi)}_{s,t})^{-1}(\bm^{(i),(\tau,\bXi)}_{s,t}(\bx)-y),(\bm^{(i),(\tau,\bXi)}_{s,t}(\bx)-y)\Big\rangle\Bigg),
        \end{align*}
        where $\bm^{(i),(\tau,\bXi)}_{s,t}(\bx)$ is the mean of $\tilde{\bX}^{(i),(\tau,\bXi)}_s$ given by
        \begin{align*}
            \bm^{(i),(\tau,\bXi)}_{s,t}(\bx)&=(\bm^{(i),(\tau,\bXi),1}_{s,t}(\bx),\bm^{(i),(\tau,\bXi),2}_{s,t}(\bx))
        \end{align*} 
        with 
        \begin{align}
            \label{def-mean}
            \begin{split}
                \bm^{(i),(\tau,\bXi),1}_{s,t}(\bx)&=\bx_1+\int_t^s(\tilde{\bb}_{1,T}(v,\cdot)\ast u^{(i-1)}_v)(\btheta^{(i)}_{v,\tau}(\bXi))dv,\\
                \bm^{(i),(\tau,\bXi),2}_{s,t}(\bx)&=\bx_2+\int_t^s\Big(-\bm^{(i),(\tau,\bXi),1}_{v,t}(\bx)+(\tilde{\bb}_{2,T}(v,\cdot)\ast u^{(i-1)}_v)(\btheta^{(i)}_{v,\tau}(\bXi))\\
                &\quad+D_{\bx_1}(\tilde{\bb}_{2,T}(v,\cdot)\ast u^{(i-1)}_v)(\btheta^{(i)}_{v,\tau}(\bXi))\big(\bm^{(i),(\tau,\bXi),1}_{v,t}(\bx)-\btheta^{(i),1}_{v,\tau}(\bXi)\big)\Big)dv,
            \end{split}
        \end{align}
        and $\tilde{\bK}^{(i),(\tau,\bXi)}_{s,t}$ is the covariance matrix of $\tilde{\bX}^{(i),(\tau,\bXi)}_s$. The covariance matrix has the following scaling property: uniformly in $(\tau,\bXi)\in[0,T]\times\R^{2d}$ and in $0\leq t<v\leq s\leq T$ for some constant $c>0$, it holds that
        \begin{align}
            \label{ineq-covariance}
            c^{-1}(v-t)^{-1}|\mathbb{T}_{v-t}\zeta|^2\leq\langle\tilde{\bK}^{(i),(\tau,\bXi)}_{v,t}\zeta,\zeta\rangle\leq c(v-t)^{-1}|\mathbb{T}_{v-t}\zeta|^2,\quad \forall\zeta\in\R^{2d},
        \end{align}
        where $\mathbb{T}_{v-t}$ is the intrinsic scale matrix on $\R^{2d}\times\R^{2d}$ given by
        \begin{align*}
            [\mathbb{T}_{v-t}]_{i,j}=
            \begin{dcases}
                (v-t)^{i}\mathbf{I}_{d,d},\quad & i=j,\\
                \mathbf{0}_{d,d},\quad & i\neq j.
            \end{dcases}
        \end{align*}

        \item\label{sublemma-proxy-2} (Smoothing effect) There exists a constant $C>0$ such that for $\eta\geq0$, $\varrho=(\varrho_1,\varrho_2)\in\N^2$, $\vartheta=(\vartheta_1,\vartheta_2)\in\N^2$ such that $|\varrho+\vartheta|=\sum_{j=1}^{2}(\varrho_j+\vartheta_j)\leq3$,
        \begin{align}
            \label{ineq-proxy-smoothing}
            &\int_{\R^{2d}}|D^{\varrho}_{\by}D^{\vartheta}_{\bx}\tilde{p}^{(i),(\tau,\bXi)}(t,s,\bx,\by)|\dist(\by,\bm^{(i),(\tau,\bXi)}_{s,t}(\bx))^{\eta}d\by \leq C(s-t)^{-\sum_{k=1}^{2}(\varrho_k+\vartheta_k)(k-\frac{1}{2})+\frac{\eta}{2}},
        \end{align}
        where $D^{\varrho}_{\by}D^{\vartheta}_{\bx}=D^{\varrho_1}_{\by_1}D^{\varrho_2}_{\by_2}D^{\vartheta_1}_{\bx_1}D^{\vartheta_2}_{\bx_2}$. Moreover, for $\varphi\in C^{\gamma}_{\dist}(\R^{2d},\R)$, $\gamma\in(0,1)$,
        \begin{align}
            \label{ineq-proxy-semigroup-smoothing}
            |D^{\vartheta}_{\bx}\tilde{P}^{(i),(\tau,\bXi)}_{s,t}\varphi(\bx)|\Big|_{(\tau,\bXi)=(t,\bx)}\leq C\|\varphi\|_{C^{\gamma}_{\dist}}(s-t)^{-\sum_{k=1}^{2}\vartheta_k(k-\frac{1}{2})+\frac{\gamma}{2}},
        \end{align}
        where $\tilde{P}^{(i),(\tau,\bXi)}$ denotes the semigroup associated with \eqref{def-proxy}.

        \item (Diagonal bound) There exists $C>0$ such that if $(t,s,\bx,\bx',\by)\in[0,T]\times[0,T]\times\R^{2d}\times\R^{2d}\times\R^{2d}$, $0\leq t<s\leq T$, are such that $s-t\geq c_0\dist(\bx,\bx')$ for $c_0\in(0,1)$ and $\varrho=(\varrho_1,\varrho_2)\in\N^2$, $\vartheta=(\vartheta_1,\vartheta_2)\in\N^2$ such that $|\varrho+\vartheta|=\sum_{j=1}^{2}(\varrho_j+\vartheta_j)\leq3$, then for $\lambda\in[0,1]$,
        \begin{align}
            \label{ineq-proxy-diag-bound}
            |D^{\varrho}_{\by}D^{\vartheta}_{\bx}\tilde{p}^{(i),(\tau,\bXi)}(t,s,\bx+\lambda(\bx'-\bx),\by)|\leq C|D^{\varrho}_{\by}D^{\vartheta}_{\bx}\tilde{p}^{(i),(\tau,\bXi)}(t,s,\bx,\by)|.
        \end{align}

        \item (Antisymmetry of the degenerate derivative) For any $(t,s,\bx,\by)\in[0,T]\times[0,T]\times\R^{2d}\times\R^{2d}$ with $t<s$ and any $(\tau,\bXi)\in[0,T]\times\R^{2d}$,
        \begin{align}
            \label{ineq-proxy-scaling}
            D_{\bx_2}\tilde{p}^{(i),(\tau,\bXi)}(t,s,\bx,\by)=-D_{\by_2}\tilde{p}^{(i),(\tau,\bXi)}(t,s,\bx,\by).
        \end{align}

    \end{enumerate}

\end{lemma}

The transition density $\tilde{p}^{(i),(\tau,\bXi)}$ satisfies the following backward Kolmogorov equation:
\begin{align}
    \label{pde-limit-proxy-density-i}
    \begin{dcases}
        \Big(\partial_t+\mathcal{L}+(\tilde{\bb}_{1,T}(t,\cdot)\ast u^{(i-1)}_t)(\btheta^{(i)}_{t,\tau}(\bXi))\cdot D_{\bx_1}+\big(-\bx_{1}+(\tilde{\bb}_{2,T}(t,\cdot)\ast u^{(i-1)}_t)(\btheta^{(i)}_{t,\tau}(\bXi))\\
        \quad+D_{\bx_1}(\tilde{\bb}_{2,T}(t,\cdot)\ast u^{(i-1)}_t)(\btheta^{(i)}_{t,\tau}(\bXi))(\bx_1-\btheta^{(i),1}_{t,\tau}(\bXi))\big)\cdot D_{\bx_2}\Big)\tilde{p}^{(i),(\tau,\bXi)}(t,s,\bx,\by)=0,\\
        \tilde{p}^{(i),(\tau,\bXi)}(t,s,\cdot,\by)\xrightarrow[t\to s]{}\delta_{\by}(\cdot),
    \end{dcases}
\end{align}
and the following forward Kolmogorov equation:
\begin{align}
    \label{pde-limit-proxy-density-forward-i}
    \begin{dcases}
        \Big(\partial_s-\mathcal{L}+(\tilde{\bb}_{1,T}(s,\cdot)\ast u^{(i-1)}_s)(\btheta^{(i)}_{s,\tau}(\bXi))\cdot D_{\by_1}+\big(-\by_{1}\cdot D_{\by_2}+(\tilde{\bb}_{2,T}(s,\cdot)\ast u^{(i-1)}_s)(\btheta^{(i)}_{s,\tau}(\bXi))\\
        \quad+D_{\by_1}(\tilde{\bb}_{2,T}(s,\cdot)\ast u^{(i-1)}_s)(\btheta^{(i)}_{s,\tau}(\bXi))(\by_1-\btheta^{(i),1}_{s,\tau}(\bXi))\big)\cdot D_{\by_2}\Big)\tilde{p}^{(i),(\tau,\bXi)}(t,s,\bx,\by)=0,\\
        \tilde{p}^{(i),(\tau,\bXi)}(t,s,\bx,\cdot)\xrightarrow[s\to t]{}\delta_{\bx}(\cdot).
    \end{dcases}
\end{align}

We also have that $u^{(i)}$ satisfies the following Duhamel formula:
\begin{align}
    \label{def-u-i-duhamel}
    u^{(i)}(t,\bx)&=\int_{\R^{2d}}\tilde{p}^{(i),(\tau,\bXi)}(t,T,\bx,\by)\mu_{0}(\by)d\by+\int_t^T \int_{\R^{2d}}\tilde{p}^{(i),(\tau,\bXi)}(t,s,\bx,\by)\big(\mathcal{L}^{(i)}_s-\tilde{\mathcal{L}}^{(i),(\tau,\bXi)}_s\big)u^{(i)}(s,\by)d\by ds,
\end{align}
where
\begin{align}
    \label{def-L-i}
    \mathcal{L}^{(i)}_s=\mathcal{L}+(\tilde{\bb}_{1,T}(s,\cdot)\ast u^{(i-1)}_{s})(\by)\cdot D_1+\big(-\by_{1}+(\tilde{\bb}_{2,T}(s,\cdot)\ast u^{(i-1)}_{s})(\by)\big)\cdot D_2
\end{align}
and 
\begin{align}
    \label{def-L-i-pert}
    \begin{split} 
        \tilde{\mathcal{L}}^{(i),(\tau,\bXi)}_s=\mathcal{L}+(\tilde{\bb}_{1,T}(s,\cdot)\ast u^{(i-1)}_{s})(\btheta^{(i)}_{s,\tau}(\bXi))\cdot D_1+\big(-\by_{1}+(\tilde{\bb}_{2,T}(s,\cdot)\ast u^{(i-1)}_{s})(\btheta^{(i)}_{s,\tau}(\bXi))\\
        +D_{\bx_1}(\tilde{\bb}_{2,T}(s,\cdot)\ast u^{(i-1)}_s)(\btheta^{(i)}_{s,\tau}(\bXi))(\by_1-\btheta^{(i),1}_{s,\tau}(\bXi))\big)\cdot D_2.
    \end{split}
\end{align}

Let us state a couple of the important features of the flow \eqref{def-flow} that will be used in the sequel.

\begin{lemma}[Important property of the flow, \protect{\cite[(2.15)]{chaudruderaynalDegenerateSchauder}}]
    \label{lemma-flow-mean}
    Let $t,s\in[0,T]$, $t<s$, $\bx\in\R^{2d}$. Then for $(\tau,\bXi)=(t,\bx)$,
    \begin{align*}
        \bm^{(i),(\tau,\bXi)}_{s,t}(\bx)=\btheta^{(i)}_{s,\tau}(\bXi).
    \end{align*}
\end{lemma}

\begin{lemma}[Controls on the flow, \protect{\cite[Lemma 7,8]{chaudruderaynalDegenerateSchauder}}]
    \label{lemma-flow-properties}
    Let $0\leq t\leq s\leq T$, $\bx,\bx'\in\R^{2d}$. Then for any $i\geq1$, there exists $C_1,C_2>0$ such that
    \begin{align}
        \label{ineq-dist-flow}
        \dist(\btheta^{(i)}_{s,t}(\bx),\btheta^{(i)}_{s,t}(\bx'))\leq C_1\sum_{k=1}^{2}\|\tilde{\bb}_{k,T}\ast u^{(i-1)}\|_{L^\infty_t(C^{\theta_{\textnormal{weak}}^{k}}_{\dist})}\Big(\dist(\bx,\bx')+(s-t)^{\frac{1}{2}}\Big)
    \end{align}
    and
    \begin{align*}
        \dist(\bm^{(i),(t,\bx')}_{t_0,t}(\bx'),\bm^{(i),(t,\bx)}_{t_0,t}(\bx'))\leq C_2c_0^{\frac{1}{3}}\sum_{k=1}^{2}\|\tilde{\bb}_{k,T}\ast u^{(i-1)}\|_{L^\infty_t(C^{\theta_{\textnormal{weak}}^{k}}_{\dist})}\dist(\bx,\bx'),
    \end{align*}
    where $t_0=\big(t+c_0\dist(\bx,\bx')^{2}\big)\wedge T$ and $\theta_{\textnormal{weak}}^{k}$ is defined in \eqref{def-theta-weak}.
\end{lemma}

Note that in the control \eqref{ineq-dist-flow}, the homogeneous metric appearing on the r.h.s. is expected, as the mollified coefficients are Lipschitz. The time contribution appears due to the fact that the original coefficients are not smooth enough and the time factor guarantees the uniformity of the estimates in the compactness argument, see also \cite[Appendix A]{chaudruderaynalDegenerateSchauder} for more details. We emphasize that in the above lemma the dependency on $\sum_{k=1}^{2}\|\tilde{\bb}_{k,T}\ast u^{(i-1)}\|_{L^\infty_t(C^{\theta_{\textnormal{weak}}^{k}}_{\dist})}$ is present. It is important in view of Remark \ref{remark-refined-schauder-constant}. We also note that we often tacitly use Lemma \ref{lemma-flow-mean}, making it explicit. Clearly, the freezing parameters will often be chosen so that results such as \eqref{ineq-proxy-smoothing}, \eqref{ineq-proxy-semigroup-smoothing} of Lemma \ref{lemma-gaussian-density-bound} or Lemma \ref{lemma-flow-properties} can be applied.

\vspace{1mm}

The goal of this section is to show that, assuming that $D_2\mu_0\in C^{\gamma}_{\mathrm{b},\dist}$, one has Schauder type estimates on $\|D_2u^{(i)}\|_{L^\infty_t(C^{\gamma}_{\mathrm{b},\dist})}$. Due to the structure of the equation \eqref{eq-mollified-u} and the assumption $\Div_{2}(\bb_1)=\Div_{1}(\bb_1)=0$, the control on the degenerate derivative $\|D_2u^{(i)}\|_{L^\infty_t(C^{\gamma}_{\mathrm{b},\dist})}$ depends only on the assumption that $D_2\mu_0\in C^{\gamma}_{\mathrm{b},\dist}$. Indeed, differentiating \eqref{eq-mollified-u} in $\by_2$ and exploiting the divergence free property of $(\bb_k)_{k=1,2}$, we obtain the following equation:
\begin{align*}
    \begin{dcases}
        \big(\partial_s+\mathcal{L}+(\tilde{\bb}_{1,T}(s,\cdot)\ast u^{(i-1)}_{s})(\by)\cdot D_1+\big(-\by_{1}+(\tilde{\bb}_{2,T}(s,\cdot)\ast u^{(i-1)}_{s})(\by)\big)\cdot D_2\big)D_2u(s,\by)=0,\\
        D_2u(T,\by)=D_2\mu_{0}(\by),\quad (s,\by)\in[0,T)\times\R^{2d}.
    \end{dcases}
\end{align*}

\vspace{2mm}

Introduce the following notation:
\begin{align}
    \label{def-delta-b_k}
    \begin{split}
        \Delta_{\bb_1}^{(i)}(s,\btheta^{(i)}_{s,\tau}(\bXi),\by,u^{(i-1)})&:=(\tilde{\bb}_{1,T}(s,\cdot)\ast u^{(i-1)}_s)(\by)-(\tilde{\bb}_{1,T}(s,\cdot)\ast u^{(i-1)}_s)(\btheta^{(i)}_{s,\tau}(\bXi)),\\
        \Delta_{\bb_2}^{(i)}(s,\btheta^{(i)}_{s,\tau}(\bXi),\by,u^{(i-1)})&:=(\tilde{\bb}_{2,T}(s,\cdot)\ast u^{(i-1)}_s)(\by)-(\tilde{\bb}_{2,T}(s,\cdot)\ast u^{(i-1)}_s)(\btheta^{(i)}_{s,\tau}(\bXi))\\
        &\quad-D_{\bx_1}(\tilde{\bb}_{2,T}(s,\cdot)\ast u^{(i-1)}_s)(\btheta^{(i)}_{s,\tau}(\bXi))(\by_1-\btheta^{(i),1}_{s,\tau}(\bXi)).
    \end{split}
\end{align}
Then, we can write
\begin{align*}
    \big(\mathcal{L}^{(i)}_s-\tilde{\mathcal{L}}^{(i),(\tau,\bXi)}_s\big)\varphi(s,\by)=\sum_{k=1}^{2}\Delta_{\bb_k}^{(i)}(s,\btheta^{(i)}_{s,\tau}(\bXi),\by,u^{(i-1)})\cdot D_k\varphi(s,\by).
\end{align*}

Importantly, since $\tilde{\bb}_{k,T}(s,\cdot)\ast u^{(i-1)}_s\in C^{(k-1)+\gamma}$ according to assumption \eqref{conditions-b} on $\bb_k$ and thanks to Lemma \ref{lemma-u-reg},
\begin{align}
    \label{ineq-kernel-holder-bound}
    \begin{split}
        |\Delta_{\bb_k}^{(i)}(s,\btheta^{(i)}_{s,\tau}(\bXi),\by,u^{(i-1)})|&\leq\|\tilde{\bb}_{k,T}(s,\cdot)\ast u^{(i-1)}_s\|_{C^{(k-1)+\gamma}_{\dist}}\dist(\by,\btheta^{(i)}_{s,\tau}(\bXi))^{(k-1)+\gamma}\\
        &\stackrel{\eqref{besov-prop-y-homog-anisotropic}}{\leq}C\|\bb_k\|_{L^\infty_t(B^{\beta_k}_{1,1,\dist})}\|u^{(i-1)}\|_{L^\infty_t(C^{2+\gamma}_{\mathrm{b},\dist})}\dist(\by,\btheta^{(i)}_{s,\tau}(\bXi))^{(k-1)+\gamma}.
    \end{split}
\end{align}

\vspace{2mm}
\textbf{The Duhamel expansion of $D_2u^{(i)}$.} Differentiating $u^{(i)}$ in $\bx_2$, we get the following Duhamel formula for $D_2u^{(i)}$:
\begin{align}
    \label{def-duhamel-Dn-u}
    \begin{split}
        D_2u^{(i)}(t,\bx)&=\int_{\R^{2d}}D_{\bx_2}\tilde{p}^{(i),(\tau,\bXi)}(t,T,\bx,\by)\mu_0(\by)d\by \\
        &\quad+\int_t^T \int_{\R^{2d}}D_{\bx_2}\tilde{p}^{(i),(\tau,\bXi)}(t,s,\bx,\by)\big(\mathcal{L}^{(i)}_s-\tilde{\mathcal{L}}^{(i),(\tau,\bXi)}_s\big)u^{(i)}(s,\by)d\by ds.
    \end{split}
\end{align}

\vspace{1mm}

By definition \eqref{def-anisotropic-homogeneous-holder}, we have to control the following norms:
\begin{align*}
    \begin{split}
        \|D_2u^{(i)}\|_{L^\infty_t(C^{\gamma}_{\mathrm{b},\dist})}&=\sup_{(t,\bx)\in[0,T]\times\R^{2d}}|D_2u^{(i)}(t,\bx)|+\sup_{t\in[0,T]}[D_2u^{(i)}(t,\cdot)]_{\gamma,\dist}.
    \end{split}
\end{align*}

\paragraph{\textbullet\ Control on the supremum norm.} 
\leavevmode\newline

We summarize the control on the supremum norm of $u^{(i)}$ in the following lemma.
\begin{lemma}
    \label{lemma-Dn-u-sup}
    There exists $C>0$ such that for any $i\geq1$,
    \begin{align*}
        \|D_2u^{(i)}\|_{L^\infty_t(L^\infty_{\bx})}\leq \|D_2\mu_0\|_{L^\infty}+C\sum_{k=1}^{2}\|\bb_k\|_{L^\infty_t(B^{\beta_k}_{1,1,\dist})}\|u^{(i-1)}\|_{L^\infty_t(C^{2+\gamma}_{\mathrm{b},\dist})}\|D_2u^{(i)}\|_{L^\infty_t(L^\infty_{\bx})}T^{\frac{\gamma}{2}}.
    \end{align*}

    \begin{proof}
        From the Duhamel formula we have
        \begin{align*}
            |D_2u^{(i)}(t,\bx)|&\leq\Big|\int_{\R^{2d}}D_{\bx_2}\tilde{p}^{(i),(\tau,\bXi)}(t,T,\bx,\by)\mu_0(\by)d\by \Big|\\
            &+\sum_{k=1}^{2}\Big|\int_t^T\int_{\R^{2d}}D_{\bx_2}\tilde{p}^{(i),(\tau,\bXi)}(t,s,\bx,\by)\Delta_{\bb_k}^{(i)}(s,\btheta^{(i)}_{s,\tau}(\bXi),\by,u^{(i-1)})\cdot D_{\by_k}u^{(i)}(s,\by)d\by ds\Big|.
        \end{align*}

        To bound the term with the initial measure, we use \ref{ineq-proxy-scaling}, i.e., the fact that
        \begin{align*}
            D_{\bx_2}\tilde{p}^{(i),(\tau,\bXi)}(t,s,\bx,\by)=-D_{\by_2}\tilde{p}^{(i),(\tau,\bXi)}(t,s,\bx,\by),
        \end{align*} 
        and then we integrate by parts:
        \begin{align*}
            \Big|\int_{\R^{2d}}D_{\bx_2}\tilde{p}^{(i),(\tau,\bXi)}(t,T,\bx,\by)\mu_0(\by)d\by \Big|\Bigg|_{(\tau,\bXi)=(t,\bx)}&=\Big|\int_{\R^{2d}}\tilde{p}^{(i),(\tau,\bXi)}(t,T,\bx,\by)D_{\by_2}\mu_0(\by)d\by \Big|\Bigg|_{(\tau,\bXi)=(t,\bx)}\leq \|D_2\mu_0\|_{L^\infty}.
        \end{align*}

        To bound the perturbation term, we proceed similarly by using \ref{ineq-proxy-scaling}, integrating by parts twice and using the fact that $\Div_{1:2}(\bb_k)=0$, $k=1,2$:
        \begin{align}
            \label{eq-Du-n-supremum-pert}
            \begin{split}
                &\Big|\int_t^T\int_{\R^{2d}}D_{\bx_2}\tilde{p}^{(i),(\tau,\bXi)}(t,s,\bx,\by)\Delta_{\bb_k}^{(i)}(s,\btheta^{(i)}_{s,\tau}(\bXi),\by,u^{(i-1)})\cdot D_{\by_k}u^{(i)}(s,\by)d\by ds\Big|\\
                &=\Big|\int_t^T\int_{\R^{2d}}D_{\by_k}\tilde{p}^{(i),(\tau,\bXi)}(t,s,\bx,\by)\Delta_{\bb_k}^{(i)}(s,\btheta^{(i)}_{s,\tau}(\bXi),\by,u^{(i-1)})\cdot D_{\by_2}u^{(i)}(s,\by)d\by ds\Big|.
            \end{split}
        \end{align}

        We see that this manipulation allowed us to obtain the same index for the kernel and the derivative of the proxy. By \eqref{ineq-proxy-smoothing} in Lemma \ref{lemma-gaussian-density-bound}, we see that for $k=2$, the corresponding time singularity appearing after the differentiation of the proxy becomes non-integrable. However, having the term $\Delta_{\bb_k}^{(i)}$ allows us to profit from the regularity of $\bb_k\ast u^{(i-1)}$ \eqref{ineq-kernel-holder-bound}, which for $k=2$ is enough to compensate the singularity of the heat kernel. This is in particular possible due to the right choice of the spatial freezing point $\bXi=\bx$, which permits us to be in the framework of Lemma \ref{lemma-flow-mean}. And so, by using Lemma \ref{lemma-gaussian-density-bound} and \eqref{ineq-kernel-holder-bound} and by taking our the supremum norm of $D_{\by_2}u^{(i)}$, we obtain
        \begin{align*}
            &\Big|\int_t^T\int_{\R^{2d}}D_{\by_k}\tilde{p}^{(i),(\tau,\bXi)}(t,s,\bx,\by)\Delta_{\bb_k}^{(i)}(s,\btheta^{(i)}_{s,\tau}(\bXi),\by,u^{(i-1)})\cdot D_{\by_2}u^{(i)}(s,\by)d\by ds\Big|\Bigg|_{(\tau,\bXi)=(t,\bx)}\\
            &\leq C\|\bb_k\|_{L^\infty_t(B^{\beta_k}_{1,1,\dist})}\|u^{(i-1)}\|_{L^\infty_t(C^{2+\gamma}_{\mathrm{b},\dist})}\|D_2u^{(i)}\|_{L^\infty_t(L^\infty_{\bx})}\int_t^T\int_{\R^{2d}}|D_{\by_k}\tilde{p}^{(i),(\tau,\bXi)}(t,s,\bx,\by)|\dist(\by,\btheta^{(i)}_{s,\tau}(\bXi))^{(k-1)+\gamma}d\by ds\Bigg|_{(\tau,\bXi)=(t,\bx)}\\
            &\leq C\|\bb_k\|_{L^\infty_t(B^{\beta_k}_{1,1,\dist})}\|u^{(i-1)}\|_{L^\infty_t(C^{2+\gamma}_{\mathrm{b},\dist})}\|D_2u^{(i)}\|_{L^\infty_t(L^\infty_{\bx})}\int_t^T(s-t)^{-(k-\frac{1}{2})+\frac{(k-1)+\gamma}{2}}ds\\
            &\leq C\|\bb_k\|_{L^\infty_t(B^{\beta_k}_{1,1,\dist})}\|u^{(i-1)}\|_{L^\infty_t(C^{2+\gamma}_{\mathrm{b},\dist})}\|D_2u^{(i)}\|_{L^\infty_t(L^\infty_{\bx})}(T-t)^{\frac{\gamma}{2}}.
        \end{align*}
    \end{proof}
\end{lemma}

\paragraph{\textbullet\ Control on the Hölder modulus.} 
\leavevmode\newline

Let $\bx,\bx'\in\R^{2d}$, $0\leq t<T$. To study the Hölder modulus, we have to take into account the position of the spatial points $\bx,\bx'$ w.r.t. the characteristic time scale $(T-t)^{\frac{1}{2}}$. There are two main regimes: the globally off-diagonal one ($T-t<c_0\dist(\bx,\bx')^2$) and the globally diagonal one ($T-t\geq c_0\dist(\bx,\bx')^2$) for $c_0\in(0,1)$ small enough. Depending on the regime, we use different techniques to derive the desired controls. Moreover, recalling that the Duhamel expansion \eqref{def-duhamel-Dn-u} depends on the freezing points, the corresponding choice should be made according to the regime. In the off-diagonal regime, the spatial points are far from the characteristic time scale, and so, roughly speaking, the expansion of the differences involving two different points (for example, $|\tilde{p}^{(i),(\tau,\bXi)}(t,T,\bx,\by)-\tilde{p}^{(i),(\tau,\bXi')}(t,T,\bx',\by)|$) does not lead to any gain. Therefore, in this case one choses the freezing points $\bXi,\bXi'$ being equal to $\bx,\bx'$ respectively, and the terms involving $\tilde{p}^{(i),(\tau,\bXi)}(t,T,\bx,\by)$ and $\tilde{p}^{(i),(\tau,\bXi')}(t,T,\bx',\by)$ are treated separately (see, for example, \eqref{ineq-Dn-u-off-diag} below).

In the globally diagonal regime, we also need to take into account the position of the spatial points w.r.t. the local time in the perturbation in the Duhamel formula \eqref{def-duhamel-Dn-u}. This, in turn, leads to local off-diagonal and local diagonal regimes. While the local off-diagonal is handled identically to the global off-diagonal, in the local diagonal one we rely on a Taylor expansion of the differences involving two different points (for example, $|\tilde{p}^{(i),(\tau,\bXi)}(t,T,\bx,\by)-\tilde{p}^{(i),(\tau,\tilde{\bXi}')}(t,T,\bx',\by)|$ as before) by taking the same spatial freezing point $\bXi=\tilde{\bXi}'=\bx$ (see \eqref{eq-Du-n-pert-diag} below). This change of a freezing point between the local regimes leads to an additional discontinuity term, which is handled similarly to the term with the initial data (see \eqref{def-Dnu-x'} below for the precise expression).

\vspace{1mm}
\textbf{$\blacktriangleright$}
Consider first the globally off-diagonal regime, $T-t<c_0\dist(\bx,\bx')^2$. In this setting, we aim at deriving a time control, and the spatial regularity will follow automatically. From the Duhamel formula \eqref{def-duhamel-Dn-u}, we write
\begin{align}
    \label{ineq-Du-n-holder-off-diag-duhamel}
    \begin{split}
        &|D_2u^{(i)}(t,\bx)-D_2u^{(i)}(t,\bx')|\\
        &\leq\Big|\int_{\R^{2d}}\big(D_{\bx_2}\tilde{p}^{(i),(\tau,\bXi)}(t,T,\bx,\by)-D_{\bx_2}\tilde{p}^{(i),(\tau,\bXi')}(t,T,\bx',\by)\big)\mu_0(\by)d\by \Big|\Bigg|_{(\tau,\bXi,\bXi')=(t,\bx,\bx')}\\
        &\quad+\sum_{k=1}^{2}\Big|\int_t^T \int_{\R^{2d}}D_{\bx_2}\tilde{p}^{(i),(\tau,\bXi)}(t,s,\bx,\by)\Delta_{\bb_k}^{(i)}(s,\btheta^{(i)}_{s,\tau}(\bXi),\by,u^{(i-1)})\cdot D_{\by_k}u^{(i)}(s,\by)d\by ds\Big|\Bigg|_{(\tau,\bXi)=(t,\bx)}\\
        &\quad+\sum_{k=1}^{2}\Big|\int_t^T \int_{\R^{2d}}D_{\bx_2}\tilde{p}^{(i),(\tau,\bXi')}(t,s,\bx',\by)\Delta_{\bb_k}^{(i)}(s,\btheta^{(i)}_{s,\tau}(\bXi'),\by,u^{(i-1)})\cdot D_{\by_k}u^{(i)}(s,\by)d\by ds\Big|\Bigg|_{(\tau,\bXi')=(t,\bx')}.
    \end{split}
\end{align}

The initial data term is handled using \ref{ineq-proxy-scaling} and integration by parts:
\begin{align}
    \label{eq-Du-n-holder-init-off-diag}
    \begin{split}
        &\Big|\int_{\R^{2d}}\big(D_{\bx_2}\tilde{p}^{(i),(\tau,\bXi)}(t,T,\bx,\by)-D_{\bx_2}\tilde{p}^{(i),(\tau,\bXi')}(t,T,\bx',\by)\big)\mu_0(\by)d\by \Big|\Bigg|_{(\tau,\bXi,\bXi')=(t,\bx,\bx')}\\
        &=\Big|\int_{\R^{2d}}\big(\tilde{p}^{(i),(\tau,\bXi)}(t,T,\bx,\by)-\tilde{p}^{(i),(\tau,\bXi')}(t,T,\bx',\by)\big)D_{\by_2}\mu_0(\by)d\by \Big|\Bigg|_{(\tau,\bXi,\bXi')=(t,\bx,\bx')}.
    \end{split}
\end{align}

Then, by adding and subtracting $D_{\by_2}\mu_0(\btheta^{(i)}_{T,\tau}(\bXi))+D_{\by_2}\mu_0(\btheta^{(i)}_{T,\tau}(\bXi'))$, we can write it the following way:
\begin{align}
    \label{ineq-Du-n-holder-off-diag-mu}
    \begin{split}
        &\Big|\int_{\R^{2d}}\big(\tilde{p}^{(i),(\tau,\bXi)}(t,T,\bx,\by)-\tilde{p}^{(i),(\tau,\bXi')}(t,T,\bx',\by)\big)D_{\by_2}\mu_0(\by)d\by \Big|\Bigg|_{(\tau,\bXi,\bXi')=(t,\bx,\bx')}\\
        &\leq\Big|\int_{\R^{2d}}\tilde{p}^{(i),(\tau,\bXi)}(t,T,\bx,\by)\big(D_{\by_2}\mu_0(\by)-D_{\by_2}\mu_0(\btheta^{(i)}_{T,\tau}(\bXi))\big)d\by \Big|\Bigg|_{(\tau,\bXi)=(t,\bx)}\\
        &\quad+\Big|\int_{\R^{2d}}\tilde{p}^{(i),(\tau,\bXi')}(t,T,\bx',\by)\big(D_{\by_2}\mu_0(\by)-D_{\by_2}\mu_0(\btheta^{(i)}_{T,\tau}(\bXi'))\big)d\by \Big|\Bigg|_{(\tau,\bXi')=(t,\bx')}\\
        &\quad+\Big|D_{\by_2}\mu_0(\btheta^{(i)}_{T,\tau}(\bXi))-D_{\by_2}\mu_0(\btheta^{(i)}_{T,\tau}(\bXi'))\Big|\Bigg|_{(\tau,\bXi,\bXi')=(t,\bx,\bx')}.
    \end{split}
\end{align}

Using the Hölder regularity of $D_{\by_2}\mu_0$ and \eqref{ineq-proxy-smoothing} in Lemma \ref{lemma-gaussian-density-bound}, the first two terms of \eqref{ineq-Du-n-holder-off-diag-mu} are controlled as follows:
\begin{align*}
    &\Big|\int_{\R^{2d}}\tilde{p}^{(i),(\tau,\bXi)}(t,T,\bx,\by)\big(D_{\by_2}\mu_0(\by)-D_{\by_2}\mu_0(\btheta^{(i)}_{T,\tau}(\bXi))\big)d\by \Big|\Bigg|_{(\tau,\bXi)=(t,\bx)}\\
    &\quad+\Big|\int_{\R^{2d}}\tilde{p}^{(i),(\tau,\bXi')}(t,T,\bx',\by)\big(D_{\by_2}\mu_0(\by)-D_{\by_2}\mu_0(\btheta^{(i)}_{T,\tau}(\bXi'))\big)d\by \Big|\Bigg|_{(\tau,\bXi')=(t,\bx')}\\
    &\leq\|D_2\mu_0\|_{C^{\gamma}_{\dist}}\Bigg(\int_{\R^{2d}}\tilde{p}^{(i),(\tau,\bXi)}(t,T,\bx,\by)\dist(\by,\btheta^{(i)}_{T,\tau}(\bXi))^{\gamma}\Bigg|_{(\tau,\bXi)=(t,\bx)}d\by +\int_{\R^{2d}}\tilde{p}^{(i),(\tau,\bXi')}(t,T,\bx',\by)\dist(\by,\btheta^{(i)}_{T,\tau}(\bXi'))^{\gamma}d\by \Bigg|_{(\tau,\bXi')=(t,\bx')}\Bigg)\\
    &\leq2C(T-t)^{\frac{\gamma}{2}}\|D_2\mu_0\|_{C^{\gamma}_{\dist}}\leq2Cc_0^{\frac{\gamma}{2}}\dist(\bx,\bx')^{\gamma}\|D_2\mu_0\|_{C^{\gamma}_{\dist}},
\end{align*}
where the last inequality follows from the fact that $T-t<c_0\dist(\bx,\bx')^2$. For the last term in \eqref{ineq-Du-n-holder-off-diag-mu}, using the Hölder regularity of $D_2\mu_0$, we obtain
\begin{align*}
    &\Big|D_{\by_2}\mu_0(\btheta^{(i)}_{T,\tau}(\bXi))-D_{\by_2}\mu_0(\btheta^{(i)}_{T,\tau}(\bXi'))\Big|\Bigg|_{(\tau,\bXi,\bXi')=(t,\bx,\bx')}\\
    &\leq\|D_2\mu_0\|_{C^{\gamma}_{\dist}}\dist(\btheta^{(i)}_{T,\tau}(\bx),\btheta^{(i)}_{T,\tau}(\bx'))^{\gamma}\\
    &\stackrel{\text{Lemma }\ref{lemma-flow-properties}}{\leq}C\Big(\sum_{k=1}^{2}\|\bb_k\|_{L^\infty_t(B^{\beta_k}_{1,1,\dist})}\Big)^{\gamma}\|u^{(i-1)}\|_{L^\infty_t(C^{2+\gamma}_{\mathrm{b},\dist})}^{\gamma}\|D_2\mu_0\|_{C^{\gamma}_{\dist}}\Big(\dist(\bx,\bx')^{\gamma}+(T-t)^{\frac{\gamma}{2}}\Big)\\
    &\leq C\big(1+c_0^{\frac{\gamma}{2}}\big)\Big(\sum_{k=1}^{2}\|\bb_k\|_{L^\infty_t(B^{\beta_k}_{1,1,\dist})}\Big)^{\gamma}\|u^{(i-1)}\|_{L^\infty_t(C^{2+\gamma}_{\mathrm{b},\dist})}^{\gamma}\|D_2\mu_0\|_{C^{\gamma}_{\dist}}\dist(\bx,\bx')^{\gamma},
\end{align*}
where in the last inequality follows again from the regime we are in. Finally, substituting these two estimates into \eqref{ineq-Du-n-holder-off-diag-mu}, we derive
\begin{align}
    \label{ineq-Dn-u-off-diag-terminal}
    \begin{split}
        &\Big|\int_{\R^{2d}}\big(D_{\bx_2}\tilde{p}^{(i),(\tau,\bXi)}(t,T,\bx,\by)-D_{\bx_2}\tilde{p}^{(i),(\tau,\bXi')}(t,T,\bx',\by)\big)\mu_0(\by)d\by \Big|\Bigg|_{(\tau,\bXi,\bXi')=(t,\bx,\bx')}\\
        &\leq C\Big(\sum_{k=1}^{2}\|\bb_k\|_{L^\infty_t(B^{\beta_k}_{1,1,\dist})}\Big)^{\gamma}\|u^{(i-1)}\|_{L^\infty_t(C^{2+\gamma}_{\mathrm{b},\dist})}^{\gamma}\|D_2\mu_0\|_{C^{\gamma}_{\dist}}\dist(\bx,\bx')^{\gamma}.
    \end{split}
\end{align}

Above, we absorbed $c_0^{\frac{\gamma}{2}}$ into $C$ as a negligible constant. For the perturbation terms in \eqref{ineq-Du-n-holder-off-diag-duhamel}, we act the same way as for the supremum norm in Lemma \ref{lemma-Dn-u-sup} using additionally the fact that $T-t<c_0\dist(\bx,\bx')^2$, which leads to
\begin{align}
    \label{ineq-Dn-u-off-diag}
    \begin{split}
        &\sum_{k=1}^{2}\Big|\int_t^T \int_{\R^{2d}}D_{\bx_2}\tilde{p}^{(i),(\tau,\bXi)}(t,s,\bx,\by)\Delta_{\bb_k}^{(i)}(s,\btheta^{(i)}_{s,\tau}(\bXi),\by,u^{(i-1)})\cdot D_{\by_k}u^{(i)}(s,\by)d\by ds\Big|\Bigg|_{(\tau,\bXi)=(t,\bx)}\\
        &\quad+\sum_{k=1}^{2}\Big|\int_t^T \int_{\R^{2d}}D_{\bx_2}\tilde{p}^{(i),(\tau,\bXi')}(t,s,\bx',\by)\Delta_{\bb_k}^{(i)}(s,\btheta^{(i)}_{s,\tau}(\bXi'),\by,u^{(i-1)})\cdot D_{\by_k}u^{(i)}(s,\by)d\by ds\Big|\Bigg|_{(\tau,\bXi')=(t,\bx')}\\
        &\leq 2C\sum_{k=1}^{2}\|\bb_k\|_{L^\infty_t(B^{\beta_k}_{1,1,\dist})}\|u^{(i-1)}\|_{L^\infty_t(C^{2+\gamma}_{\mathrm{b},\dist})}\|D_2u^{(i)}\|_{L^\infty_t(L^\infty_{\bx})}(T-t)^{\frac{\gamma}{2}}\\
        &\leq 2Cc_0^{\frac{\gamma}{2}}\sum_{k=1}^{2}\|\bb_k\|_{L^\infty_t(B^{\beta_k}_{1,1,\dist})}\|u^{(i-1)}\|_{L^\infty_t(C^{2+\gamma}_{\mathrm{b},\dist})}\|D_2u^{(i)}\|_{L^\infty_t(L^\infty_{\bx})}\dist(\bx,\bx')^{\gamma}.
    \end{split}
\end{align}

Therefore, putting together \eqref{ineq-Dn-u-off-diag-terminal} and \eqref{ineq-Dn-u-off-diag} in the globally off-diagonal regime the control on the Hölder modulus reads
\begin{align}
    \label{ineq-Du-n-off-diag-final}
    \begin{split}
        &\sup_{\stackrel{(t,\bx,\bx')\in[0,T]\times\R^{2d}\times\R^{2d}:}{T-t<c_0\dist(\bx,\bx')^2}}|D_2u^{(i)}(t,\bx)-D_2u^{(i)}(t,\bx')|\dist(\bx,\bx')^{-\gamma}\\
        &\leq C\Big(\sum_{k=1}^{2}\|\bb_k\|_{L^\infty_t(B^{\beta_k}_{1,1,\dist})}\Big)^{\gamma}\|u^{(i-1)}\|_{L^\infty_t(C^{2+\gamma}_{\mathrm{b},\dist})}^{\gamma}\|D_2\mu_0\|_{C^{\gamma}_{\dist}}+Cc_0^{\frac{\gamma}{2}}\sum_{k=1}^{2}\|\bb_k\|_{L^\infty_t(B^{\beta_k}_{1,1,\dist})}\|u^{(i-1)}\|_{L^\infty_t(C^{2+\gamma}_{\mathrm{b},\dist})}\|D_2u^{(i)}\|_{L^\infty_t(L^\infty_{\bx})}.
    \end{split}
\end{align}

\vspace{1mm}
\textbf{$\blacktriangleright$} Now, let us handle the global diagonal regime, $T-t\geq c_0\dist(\bx,\bx')^2$. As briefly discussed at the beginning of the section, in this regime we have to handle local diagonal and off-diagonal regimes, which introduce an additional freezing point, denoted $\bXi'$. The analysis is similar to that in \cite{chaudruderaynalDegenerateSchauder}. To this end, let $t_0\in[t,T]$ be the time when the local regime changes and the freezing point $\bXi'$ changes into $\tilde{\bXi}'$. This time is
given by
\begin{align}
    \label{def-t-0}
    t_0=\big(t+c_0\dist(\bx,\bx')^2\big)\wedge T.
\end{align}

From the inequality \eqref{ineq-distance-property}, we also have that for $\bx_j,\bx'_j\in\R^{d}$, $j=1,2$, being the $j$-th coordinates of $\bx,\bx'\in\R^{2d}$, and for some $\eta\in(0,1)$,
\begin{align}
    \label{ineq-diag-space-time-bound}
    \sum_{j=1}^{2}|\bx'_j-\bx_j|(t_0-t)^{-(j-\frac{1}{2})+\frac{\eta}{2}}\leq C\sum_{j=1}^{2}c_0^{-(j-\frac{1}{2})+\frac{\eta}{2}}\dist(\bx,\bx')^{1+2(j-1)}\dist(\bx,\bx')^{-2(j-\frac{1}{2})+\eta}\leq Cc_0^{-\frac{3}{2}+\frac{\eta}{2}}\dist(\bx,\bx')^{\eta},
\end{align}
and similarly for $T-t\geq c_0\dist(\bx,\bx')^2$ since $-(j-\frac{1}{2})+\frac{\eta}{2}<0$,
\begin{align}
    \label{ineq-diag-space-time-bound-2}
    \sum_{j=1}^{2}|\bx'_j-\bx_j|(T-t)^{-(j-\frac{1}{2})+\frac{\eta}{2}}\leq Cc_0^{-\frac{3}{2}+\frac{\eta}{2}}\dist(\bx,\bx')^\eta,
\end{align}

These inequalities will be used for the local diagonal terms. Taking $\eta=\gamma$, we see that the exponents are balanced out precisely to have $\gamma$ at the end, which is needed for the $\gamma$-Hölder modulus. Now, write
\begin{align}
    \label{def-Dnu-x'}
    \begin{split}
    &D_2u^{(i)}(t,\bx')\\
    &=\int_{\R^{2d}}D_{\bx_2}\tilde{p}^{(i),(\tau,\tilde{\bXi}')}(t,T,\bx',\by)\mu_0(\by)d\by +\int_{\R^{2d}}\big(D_{\bx_2}\tilde{p}^{(i),(\tau,\bXi')}(t,t_0,\bx',\by)-D_{\bx_2}\tilde{p}^{(i),(\tau,\tilde{\bXi}')}(t,t_0,\bx',\by)\big)u^{(i)}(t_0,\by)d\by \\
    &\quad+\int_t^{t_0}\int_{\R^{2d}}D_{\bx_2}\tilde{p}^{(i),(\tau,\bXi')}(t,s,\bx,\by)\big(\mathcal{L}^{(i)}_s-\tilde{\mathcal{L}}^{(i),(\tau,\bXi')}_s\big)u^{(i)}(s,\by)d\by ds\\
    &\quad+\int_{t_0}^T\int_{\R^{2d}}D_{\bx_2}\tilde{p}^{(i),(\tau,\tilde{\bXi}')}(t,s,\bx,\by)\big(\mathcal{L}^{(i)}_s-\tilde{\mathcal{L}}^{(i),(\tau,\tilde{\bXi}')}_s\big)u^{(i)}(s,\by)d\by ds.
    \end{split}
\end{align}

This follows from the Duhamel formula and splitting the time interval into $[t,t_0]$ and $[t_0,T]$. Then the difference in the Hölder modulus of the first-order derivative in $\bx_2$ is written as follows:
\begin{align*}
    \begin{split}
        |D_2u^{(i)}(t,\bx)-D_2u^{(i)}(t,\bx')|&\leq|D_{\bx_2}\Delta_\text{terminal}^{\bXi,\tilde{\bXi}'}(t,T,\bx,\bx')|+|D_{\bx_2}\Delta_\text{discont}^{\bXi',\tilde{\bXi}'}(t,t_0,\bx')|\\
        &\quad+|D_{\bx_2}\Delta_\text{pert-off-diag}^{\bXi,\bXi'}(t,t_0,\bx,\bx')|+|D_{\bx_2}\Delta_\text{pert-diag}^{\bXi,\tilde{\bXi}'}(t_0,T,\bx,\bx')|
    \end{split}
\end{align*}
with the following notations:
\begin{itemize}
    \item The terminal data term in the global diagonal regime is defined as
    \begin{align*}
        &D_{\bx_2}\Delta_\text{terminal}^{\bXi,\tilde{\bXi}'}(t_0,T,\bx,\bx'):=\int_{\R^{2d}}\big(D_{\bx_2}\tilde{p}^{(i),(\tau,\bXi)}(t,T,\bx,\by)-D_{\bx_2}\tilde{p}^{(i),(\tau,\tilde{\bXi}')}(t,T,\bx',\by)\big)\mu_0(\by)d\by,
    \end{align*}
    \item The discontinuity term where the change of regime happens writes as
    \begin{align*}
        D_{\bx_2}\Delta_\text{discont}^{\bXi',\tilde{\bXi}'}(t,t_0,\bx'):=\int_{\R^{2d}}\big( D_{\bx_2}\tilde{p}^{(i),(\tau,\bXi')}(t,t_0,\bx',\by)- D_{\bx_2}\tilde{p}^{(i),(\tau,\tilde{\bXi}')}(t,t_0,\bx',\by)\big)u^{(i)}(t_0,\by)d\by,
    \end{align*}
    \item The perturbation term in the global off-diagonal regime is defined as
    \begin{align*}
        &D_{\bx_2}\Delta_\text{pert-off-diag}^{\bXi,\bXi'}(t,t_0,\bx,\bx')\\
        &:=\sum_{k=1}^{2}\Big[\int_t^{t_0}\int_{\R^{2d}} D_{\bx_2}\tilde{p}^{(i),(\tau,\bXi)}(t,s,\bx,\by)\Delta_{\bb_k}^{(i)}(s,\btheta^{(i)}_{s,\tau}(\bXi),\by,u^{(i-1)})\cdot D_ku^{(i)}(s,\by)d\by ds\\
        &\quad-\int_t^{t_0}\int_{\R^{2d}} D_{\bx_2}\tilde{p}^{(i),(\tau,\bXi')}(t,s,\bx',\by)\Delta_{\bb_k}^{(i)}(t,s,\btheta^{(i)}_{s,\tau}(\bXi'),\by,u^{(i-1)})\cdot D_ku^{(i)}(s,\by)d\by ds\Big],
    \end{align*}
    \item The perturbation term in the global diagonal regime is defined as
    \begin{align*}
        &D_{\bx_2}\Delta_\text{pert-diag}^{\bXi,\tilde{\bXi}'}(t_0,T,\bx,\bx')\\
        &:=\sum_{k=1}^{2}\Big[\int_{t_0}^T\int_{\R^{2d}} D_{\bx_2}\tilde{p}^{(i),(\tau,\bXi)}(t,s,\bx,\by)\Delta_{\bb_k}^{(i)}(s,\btheta^{(i)}_{s,\tau}(\bXi),\by,u^{(i-1)})\cdot D_ku^{(i)}(s,\by)d\by ds\\
        &\quad-\int_{t_0}^T\int_{\R^{2d}} D_{\bx_2}\tilde{p}^{(i),(\tau,\tilde{\bXi}')}(t,s,\bx',\by)\Delta_{\bb_k}^{(i)}(t,s,\btheta^{(i)}_{s,\tau}(\tilde{\bXi}'),\by,u^{(i-1)})\cdot D_ku^{(i)}(s,\by)d\by ds\Big].
    \end{align*}
\end{itemize}

We now now three spatial freezing parameters $\bXi,\bXi',\tilde{\bXi}'$ to describe the globally diagonal regime. The two parameters $\bXi,\bXi'$, used for locally off-diagonal regime, are chosen as it was done in the globally off-diagonal regime, whereas $\bXi,\tilde{\bXi}'$ are chosen so that $\bXi=\tilde{\bXi}'$.

\quad\textbf{Control on $D_{\bx_2}\Delta_\text{terminal}^{\bXi,\tilde{\bXi}'}(t_0,T,\bx,\bx')$.} By \eqref{ineq-proxy-scaling}, integration by parts and Taylor expansion, we have
\begin{align*}
    &\Big|\int_{\R^{2d}}\big(D_{\bx_2}\tilde{p}^{(i),(\tau,\bXi)}(t,T,\bx,\by)-D_{\bx_2}\tilde{p}^{(i),(\tau,\tilde{\bXi}')}(t,T,\bx',\by)\big)\mu_0(\by)d\by \Big|\Bigg|_{(\tau,\bXi,\tilde{\bXi}')=(t,\bx,\bx)}\\
    &=\Big|\int_{\R^{2d}}\big(\tilde{p}^{(i),(\tau,\bXi)}(t,T,\bx,\by)-\tilde{p}^{(i),(\tau,\bXi)}(t,T,\bx',\by)\big)D_{\by_2}\mu_0(\by)d\by \Big|\Bigg|_{(\tau,\bXi)=(t,\bx)}\\
    &=\Big|\int_{\R^{2d}}\int_0^1D\tilde{p}^{(i),(\tau,\bXi)}(t,T,\bx+\lambda(\bx'-\bx),\by)\cdot(\bx'-\bx)D_{\by_2}\mu_0(\by)d\lambda d\by \Big|\Bigg|_{(\tau,\bXi)=(t,\bx)}.
\end{align*}

We use the cancellation to make appear the difference of $D_{\by_2}\mu_0$ and later we profite from the Hölder continuity of $D_{\by_2}\mu_0$ to write
\begin{align*}
    &\Big|\int_{\R^{2d}}\int_0^1D\tilde{p}^{(i),(\tau,\bXi)}(t,T,\bx+\lambda(\bx'-\bx),\by)\cdot(\bx'-\bx)D_{\by_2}\mu_0(\by)d\lambda d\by \Big|\Bigg|_{(\tau,\bXi)=(t,\bx)}\\
    &=\Big|\int_{\R^{2d}}\int_0^1D\tilde{p}^{(i),(\tau,\bXi)}(t,T,\bx+\lambda(\bx'-\bx),\by)\cdot(\bx'-\bx)\big(D_{\by_2}\mu_0(\by)-D_{\by_2}\mu_0(\bm^{(i),(\tau,\bXi)}_{T,t}(\bx+\lambda(\bx'-\bx)))\big)d\lambda d\by \Big|\Bigg|_{(\tau,\bXi)=(t,\bx)}\\
    &\leq\|D_2\mu_0\|_{C^{\gamma}_{\dist}}\int_{\R^{2d}}\int_0^1\sum_{j=1}^{2}|D_{\bx_j}\tilde{p}^{(i),(\tau,\bXi)}(t,T,\bx+\lambda(\bx'-\bx),\by)||\bx'_j-\bx_j|\dist(\by,\bm^{(i),(\tau,\bXi)}_{T,t}(\bx+\lambda(\bx'-\bx)))^{\gamma}d\lambda d\by \Bigg|_{(\tau,\bXi)=(t,\bx)}.
\end{align*}

Note that here we can make $D_{\by_2}\mu_0$ appear evaluated at any point independent of $\by $ meaning that we make it compatible with the proxy without additional difficulties in the sense of Lemma \ref{lemma-flow-mean}. Utilizing then \eqref{ineq-proxy-smoothing} from Lemma \ref{lemma-gaussian-density-bound}, we obtain
\begin{align*}
    &\int_{\R^{2d}}\int_0^1\sum_{j=1}^{2}|D_{\bx_j}\tilde{p}^{(i),(\tau,\bXi)}(t,T,\bx+\lambda(\bx'-\bx),\by)||\bx'_j-\bx_j|\dist(\by,\bm^{(i),(\tau,\bXi)}_{T,t}(\bx+\lambda(\bx'-\bx)))^{\gamma}d\lambda d\by \Bigg|_{(\tau,\bXi)=(t,\bx)}\\
    &\leq C\sum_{j=1}^{2}(T-t)^{-(j-\frac{1}{2})+\frac{\gamma}{2}}|\bx'_j-\bx_j|\leq Cc_0^{-\frac{3}{2}+\frac{\gamma}{2}}\dist(\bx,\bx')^{\gamma},
\end{align*}
where the last line follows from \eqref{ineq-diag-space-time-bound-2} for $\eta=\gamma$. Hence,
\begin{align}
    \label{ineq-Du-n-terminal-diag-final}
    |D_{\bx_2}\Delta_\text{terminal}^{\bXi,\tilde{\bXi}'}(t_0,T,\bx,\bx')|\leq Cc_0^{-\frac{3}{2}+\frac{\gamma}{2}}\|D_2\mu_0\|_{C^{\gamma}_{\dist}}\dist(\bx,\bx')^{\gamma}.
\end{align}

\quad\textbf{Control on $D_{\bx_2}\Delta_\text{pert-off-diag}^{\bXi,\bXi'}(t,t_0,\bx,\bx')$.} This term is estimated the same way as the globally off-diagonal perturbation \eqref{ineq-Dn-u-off-diag}:
\begin{align}
    \label{ineq-Du-n-pert-loc-off-diag-final}
    \begin{split}
        |D_{\bx_2}\Delta_\text{pert-off-diag}^{\bXi,\bXi'}(t,t_0,\bx,\bx')|&\leq 2C\sum_{k=1}^{2}\|\bb_k\|_{L^\infty_t(B^{\beta_k}_{1,1,\dist})}\|u^{(i-1)}\|_{L^\infty_t(C^{2+\gamma}_{\mathrm{b},\dist})}\|D_2u^{(i)}\|_{L^\infty_t(L^\infty_{\bx})}(t_0-t)^{\frac{\gamma}{2}}\\
        &= 2Cc_0^{\frac{\gamma}{2}}\sum_{k=1}^{2}\|\bb_k\|_{L^\infty_t(B^{\beta_k}_{1,1,\dist})}\|u^{(i-1)}\|_{L^\infty_t(C^{2+\gamma}_{\mathrm{b},\dist})}\|D_2u^{(i)}\|_{L^\infty_t(L^\infty_{\bx})}\dist(\bx,\bx')^{\gamma},
    \end{split}
\end{align}
thanks to the definition \eqref{def-t-0} of $t_0$.

\quad\textbf{Control on $D_{\bx_2}\Delta_\text{pert-diag}^{\bXi,\tilde{\bXi}'}(t_0,T,\bx,\bx')$.} For $k=1,2$ and choosing $(\tau,\bXi,\tilde{\bXi}')=(t,\bx,\bx)$, we rewrite $|D_{\bx_2}\Delta_\text{pert-diag}^{\bXi,\tilde{\bXi}'}(t_0,T,\bx,\bx')|$ as
\begin{align}
    \label{eq-Du-n-pert-diag}
    \begin{split}
        &\Big|\int_{t_0}^T\int_{\R^{2d}} D_{\bx_2}\tilde{p}^{(i),(\tau,\bXi)}(t,s,\bx,\by)\Delta_{\bb_k}^{(i)}(s,\btheta^{(i)}_{s,\tau}(\bXi),\by,u^{(i-1)})\cdot D_ku^{(i)}(s,\by)d\by ds\\
        &\quad-\int_{t_0}^T\int_{\R^{2d}} D_{\bx_2}\tilde{p}^{(i),(\tau,\tilde{\bXi}')}(t,s,\bx',\by)\Delta_{\bb_k}^{(i)}(t,s,\btheta^{(i)}_{s,\tau}(\tilde{\bXi}'),\by,u^{(i-1)})\cdot D_ku^{(i)}(s,\by)d\by ds\Big|\Bigg|_{(\tau,\bXi,\tilde{\bXi}')=(t,\bx,\bx)}\\
        &=\Big|\int_{t_0}^T\int_{\R^{2d}}\big(D_{\bx_2}\tilde{p}^{(i),(\tau,\bXi)}(t,s,\bx,\by)-D_{\bx_2}\tilde{p}^{(i),(\tau,\bXi)}(t,s,\bx',\by)\big)\Delta_{\bb_k}^{(i)}(s,\btheta^{(i)}_{s,\tau}(\bXi),\by,u^{(i-1)})\cdot D_ku^{(i)}(s,\by)d\by ds\Big|\Bigg|_{(\tau,\bXi)=(t,\bx)}.
    \end{split}
\end{align}

By Taylor expansion, \ref{ineq-proxy-scaling} and integration by parts applied twice recalling the divergence free property of $\bb_k$,
\begin{align*}
    &\Big|\int_{t_0}^T\int_{\R^{2d}}\big(D_{\bx_2}\tilde{p}^{(i),(\tau,\bXi)}(t,s,\bx,\by)-D_{\bx_2}\tilde{p}^{(i),(\tau,\bXi)}(t,s,\bx',\by)\big)\Delta_{\bb_k}^{(i)}(s,\btheta^{(i)}_{s,\tau}(\bXi),\by,u^{(i-1)})\cdot D_ku^{(i)}(s,\by)d\by ds\Big|\Bigg|_{(\tau,\bXi)=(t,\bx)}\\
    &=\Big|\int_{t_0}^T\int_{\R^{2d}}\int_0^1DD_{\by_k}\tilde{p}^{(i),(\tau,\bXi)}(t,s,\bx+\lambda(\bx'-\bx),\by)\cdot(\bx'-\bx)\Delta_{\bb_k}^{(i)}(s,\btheta^{(i)}_{s,\tau}(\bXi),\by,u^{(i-1)})\cdot D_{\by_2}u^{(i)}(s,\by)d\lambda d\by ds\Big|\Bigg|_{(\tau,\bXi)=(t,\bx)}.
\end{align*}

Notice that, similarly to \eqref{eq-Du-n-supremum-pert}, we have made the same index appear for the density of the proxy and the interaction kernel, which allows us to balance out the time singularities. Moreover, the expansion made an additional derivative appear, which will eventually be balanced out by $\bx -\bx'$. Finally, we note that the diagonal bound \eqref{ineq-proxy-diag-bound} for the proxy is essential here. More precisely, by \eqref{ineq-kernel-holder-bound} and \eqref{ineq-proxy-diag-bound}, we get
\begin{align*}
    &\Big|\int_{t_0}^T\int_{\R^{2d}}\int_0^1DD_{\by_k}\tilde{p}^{(i),(\tau,\bXi)}(t,s,\bx+\lambda(\bx'-\bx),\by)\cdot(\bx'-\bx)\Delta_{\bb_k}^{(i)}(s,\btheta^{(i)}_{s,\tau}(\bXi),\by,u^{(i-1)})\cdot D_{\by_2}u^{(i)}(s,\by)d\lambda d\by ds\Big|\Bigg|_{(\tau,\bXi)=(t,\bx)}\\
    &\leq C\|\bb_k\|_{L^\infty_t(B^{\beta_k}_{1,1,\dist})}\|u^{(i-1)}\|_{L^\infty_t(C^{2+\gamma}_{\mathrm{b},\dist})}\|D_2u^{(i)}\|_{L^\infty_t(L^\infty_{\bx})}\\
    &\quad\cdot\int_{t_0}^T\int_{\R^{2d}}\int_0^1\sum_{j=1}^{2}|D_{\bx_j}D_{\by_k}\tilde{p}^{(i),(\tau,\bXi)}(t,s,\bx+\lambda(\bx'-\bx),\by)||\bx'_j-\bx_j|\dist(\by,\btheta^{(i)}_{s,\tau}(\bXi))^{(k-1)+\gamma}d\lambda d\by ds\Bigg|_{(\tau,\bXi)=(t,\bx)}\\
    &\leq C\|\bb_k\|_{L^\infty_t(B^{\beta_k}_{1,1,\dist})}\|u^{(i-1)}\|_{L^\infty_t(C^{2+\gamma}_{\mathrm{b},\dist})}\|D_2u^{(i)}\|_{L^\infty_t(L^\infty_{\bx})}\\
    &\quad\cdot\int_{t_0}^T\int_{\R^{2d}}\int_0^1\sum_{j=1}^{2}|D_{\bx_j}D_{\by_k}\tilde{p}^{(i),(\tau,\bXi)}(t,s,\bx,\by)||\bx'_j-\bx_j|\dist(\by,\btheta^{(i)}_{s,\tau}(\bXi))^{(k-1)+\gamma}d\lambda d\by ds\Bigg|_{(\tau,\bXi)=(t,\bx)}.
\end{align*}

For the freezing point $\bXi=\bx$, thanks to Lemma \ref{lemma-flow-mean}, we can apply \eqref{ineq-proxy-smoothing} from Lemma \ref{lemma-gaussian-density-bound}:
\begin{align*}
    &\int_{t_0}^T\int_{\R^{2d}}\int_0^1\sum_{j=1}^{2}|D_{\bx_j}D_{\by_k}\tilde{p}^{(i),(\tau,\bXi)}(t,s,\bx,\by)||\bx'_j-\bx_j|\dist(\by,\btheta^{(i)}_{s,\tau}(\bXi))^{(k-1)+\gamma}d\lambda d\by ds\Bigg|_{(\tau,\bXi)=(t,\bx)}\\
    &\leq\sum_{j=1}^{2}|\bx'_j-\bx_j|\int_{t_0}^T(s-t)^{-(j-\frac{1}{2})-(k-\frac{1}{2})+\frac{k-1}{2}+\frac{\gamma}{2}}ds\\
    &\leq\sum_{j=1}^{2}|\bx'_j-\bx_j|(t_0-t)^{-(j-\frac{1}{2})+\frac{\gamma}{2}}.
\end{align*}

And finally, from \eqref{ineq-diag-space-time-bound} with $\eta=\gamma$ applied to the last identity, we obtain
\begin{align}
    \label{ineq-Du-n-pert-loc-diag-final}
    |D_{\bx_2}\Delta_\text{pert-diag}^{\bXi,\tilde{\bXi}'}(t_0,T,\bx,\bx')|\leq Cc_0^{-\frac{3}{2}+\frac{\gamma}{2}}\sum_{k=1}^{2}\|\bb_k\|_{L^\infty_t(B^{\beta_k}_{1,1,\dist})}\|u^{(i-1)}\|_{L^\infty_t(C^{2+\gamma}_{\mathrm{b},\dist})}\|D_2u^{(i)}\|_{L^\infty_t(L^\infty_{\bx})}\dist(\bx,\bx')^{\gamma}.
\end{align}

\quad\textbf{Control on $D_{\bx_2}\Delta_\text{discont}^{\bXi',\tilde{\bXi}'}(t,t_0,\bx')$.} This term can be bounded similarly to the term \eqref{eq-Du-n-holder-init-off-diag} with the initial data in the globally off-diagonal regime up to a change in the freezing points. Precisely, by \ref{ineq-proxy-scaling} and by integration by parts,
\begin{align*}
    &\Big|\int_{\R^{2d}}\big( D_{\bx_2}\tilde{p}^{(i),(\tau,\bXi')}(t,t_0,\bx',\by)- D_{\bx_2}\tilde{p}^{(i),(\tau,\tilde{\bXi}')}(t,t_0,\bx',\by)\big)u^{(i)}(t_0,\by)d\by \Big|\Bigg|_{(\tau,\bXi',\tilde{\bXi}')=(t,\bx',\bx)}\\
    &=\Big|\int_{\R^{2d}}\big(\tilde{p}^{(i),(\tau,\bXi')}(t,t_0,\bx',\by)-\tilde{p}^{(i),(\tau,\bXi)}(t,t_0,\bx',\by)\big)D_{\by_2}u^{(i)}(t_0,\by)d\by \Big|\Bigg|_{(\tau,\bXi',\bXi)=(t,\bx',\bx)}.
\end{align*}

Similarly to \eqref{ineq-Du-n-holder-off-diag-mu} by adding and subtracting $D_{\by_2}u^{(i)}(t_0,\bm^{(i),(\tau,\bXi')}_{t_0,t}(\bx'))+D_{\by_2}u^{(i)}(t_0,\bm^{(i),(\tau,\bXi)}_{t_0,t}(\bx'))$, we get
\begin{align}
    \label{ineq-Du-n-discontinuity}
    \begin{split}
        &\Big|\int_{\R^{2d}}\big(\tilde{p}^{(i),(\tau,\bXi')}(t,t_0,\bx',\by)-\tilde{p}^{(i),(\tau,\bXi)}(t,t_0,\bx',\by)\big)D_{\by_2}u^{(i)}(t_0,\by)d\by \Big|\Bigg|_{(\tau,\bXi')=(t,\bx')}\\
        &\leq\Big|\int_{\R^{2d}}\tilde{p}^{(i),(\tau,\bXi')}(t,t_0,\bx',\by)\big(D_{\by_2}u^{(i)}(t_0,\by)-D_{\by_2}u^{(i)}(t_0,\bm^{(i),(\tau,\bXi')}_{t_0,t}(\bx'))\big)d\by \Big|\Bigg|_{(\tau,\bXi')=(t,\bx')}\\
        &\quad+\Big|\int_{\R^{2d}}\tilde{p}^{(i),(\tau,\bXi)}(t,t_0,\bx',\by)\big(D_{\by_2}u^{(i)}(t_0,\by)-D_{\by_2}u^{(i)}(t_0,\bm^{(i),(\tau,\bXi)}_{t_0,t}(\bx'))\big)d\by \Big|\Bigg|_{(\tau,\bXi)=(t,\bx)}\\
        &\quad+\Big|D_{\by_2}u^{(i)}(t_0,\bm^{(i),(\tau,\bXi')}_{t_0,t}(\bx'))-D_{\by_2}u^{(i)}(t_0,\bm^{(i),(\tau,\bXi)}_{t_0,t}(\bx'))\Big|\Bigg|_{(\tau,\bXi',\bXi)=(t,\bx',\bx)}.
    \end{split}
\end{align}

By Lemma \ref{lemma-gaussian-density-bound}, the first two terms of \eqref{ineq-Du-n-discontinuity} are bounded using the Hölder regularity of $D_{\by_2}u^{(i)}$ and \eqref{ineq-proxy-smoothing} from Lemma \ref{lemma-gaussian-density-bound}:
\begin{align*}
    &\Big|\int_{\R^{2d}}\tilde{p}^{(i),(\tau,\bXi')}(t,t_0,\bx',\by)\big(D_{\by_2}u^{(i)}(t_0,\by)-D_{\by_2}u^{(i)}(t_0,\bm^{(i),(\tau,\bXi')}_{t_0,t}(\bx'))\big)d\by \Big|\Bigg|_{(\tau,\bXi')=(t,\bx')}\\
    &\quad+\Big|\int_{\R^{2d}}\tilde{p}^{(i),(\tau,\bXi)}(t,t_0,\bx',\by)\big(D_{\by_2}u^{(i)}(t_0,\by)-D_{\by_2}u^{(i)}(t_0,\bm^{(i),(\tau,\bXi)}_{t_0,t}(\bx'))\big)d\by \Big|\Bigg|_{(\tau,\bXi)=(t,\bx)}\\
    &\leq 2C\|D_2u^{(i)}\|_{L^\infty_t(C^{\gamma}_{\dist})}(t_0-t)^{\frac{\gamma}{2}}\leq 2Cc_0^{\frac{\gamma}{2}}\|D_2u^{(i)}\|_{L^\infty_t(C^{\gamma}_{\dist})}\dist(\bx,\bx')^{\gamma}.
\end{align*}

For the last term in \eqref{ineq-Du-n-discontinuity}, Lemma \ref{lemma-flow-properties} is used:
\begin{align*}
    &\Big|D_{\by_2}u^{(i)}(t_0,\bm^{(i),(\tau,\bXi')}_{t_0,t}(\bx'))-D_{\by_2}u^{(i)}(t_0,\bm^{(i),(\tau,\bXi)}_{t_0,t}(\bx'))\Big|\Bigg|_{(\tau,\bXi,\bXi)=(t,\bx',\bx)}\\
    &\leq\|D_2u^{(i)}\|_{L^\infty_t(C^{\gamma}_{\dist})}\dist(\bm^{(i),(\tau,\bXi')}_{t_0,t}(\bx'),\bm^{(i),(\tau,\bXi)}_{t_0,t}(\bx'))^{\gamma}\Bigg|_{(\tau,\bXi,\bXi)=(t,\bx',\bx)}\\
    &\leq Cc_0^{\frac{\gamma}{3}}\Big(\sum_{k=1}^{2}\|\bb_k\|_{L^\infty_t(B^{\beta_k}_{1,1,\dist})}\Big)^{\gamma}\|u^{(i-1)}\|_{L^\infty_t(C^{2+\gamma}_{\mathrm{b},\dist})}^{\gamma}\|D_2u^{(i)}\|_{L^\infty_t(C^{\gamma}_{\dist})}\dist(\bx,\bx')^{\gamma}.
\end{align*}

And therefore,
\begin{align}
    \label{ineq-Du-n-discontinuity-final}
    |D_{\bx_2}\Delta_\text{discont}^{\bXi',\tilde{\bXi}'}(t,t_0,\bx')|\leq Cc_0^{\frac{\gamma}{3}}\Bigg(1+\Big(\sum_{k=1}^{2}\|\bb_k\|_{L^\infty_t(B^{\beta_k}_{1,1,\dist})}\Big)^{\gamma}\|u^{(i-1)}\|_{L^\infty_t(C^{2+\gamma}_{\mathrm{b},\dist})}^{\gamma}\Bigg)\|D_2u^{(i)}\|_{L^\infty_t(C^{\gamma}_{\dist})}\dist(\bx,\bx')^{\gamma}.
\end{align}

Therefore, combining \eqref{ineq-Du-n-terminal-diag-final}, \eqref{ineq-Du-n-pert-loc-off-diag-final}, \eqref{ineq-Du-n-pert-loc-diag-final}, \eqref{ineq-Du-n-discontinuity-final}, in the globally diagonal regime the control reads
\begin{align}
    \label{ineq-Du-n-diag-final}
    \begin{split}
        &\sup_{\stackrel{(t,\bx,\bx')\in[0,T]\times\R^{2d}\times\R^{2d}:}{T-t\geq c_0\dist(\bx,\bx')^2}}|D_2u^{(i)}(t,\bx)-D_2u^{(i)}(t,\bx')|\dist(\bx,\bx')^{-\gamma}\\
        &\leq Cc_0^{-\frac{3}{2}+\frac{\gamma}{2}}\|D_2\mu_0\|_{C^{\gamma}_{\dist}}+C\Big(c_0^{-\frac{3}{2}+\frac{\gamma}{2}}+c_0^{\frac{\gamma}{2}}\Big)\sum_{k=1}^{2}\|\bb_k\|_{L^\infty_t(B^{\beta_k}_{1,1,\dist})}\|u^{(i-1)}\|_{L^\infty_t(C^{2+\gamma}_{\mathrm{b},\dist})}\|D_2u^{(i)}\|_{L^\infty_t(L^\infty_{\bx})}\\
        &\quad+Cc_0^{\frac{\gamma}{3}}\Bigg(1+\Big(\sum_{k=1}^{2}\|\bb_k\|_{L^\infty_t(B^{\beta_k}_{1,1,\dist})}\Big)^{\gamma}\|u^{(i-1)}\|_{L^\infty_t(C^{2+\gamma}_{\mathrm{b},\dist})}^{\gamma}\Bigg)\|D_2u^{(i)}\|_{L^\infty_t(C^{\gamma}_{\dist})}.
    \end{split}
\end{align}

The final bound on the $\|D_2u^{(i)}\|_{L^\infty_t(C^{\gamma}_{\mathrm{b},\dist})}$ is then given by writing together Lemma \ref{lemma-Dn-u-sup} and controls \eqref{ineq-Du-n-off-diag-final}, \eqref{ineq-Du-n-diag-final}:
\begin{align*}
    \begin{split}
        \|D_2u^{(i)}\|_{L^\infty_t(C^{\gamma}_{\mathrm{b},\dist})}&\leq C\Bigg(c_0^{-\frac{3}{2}+\frac{\gamma}{2}}+\Big(\sum_{k=1}^{2}\|\bb_k\|_{L^\infty_t(B^{\beta_k}_{1,1,\dist})}\Big)^{\gamma}\|u^{(i-1)}\|_{L^\infty_t(C^{2+\gamma}_{\mathrm{b},\dist})}^{\gamma}\Bigg)\|D_2\mu_0\|_{C^{\gamma}_{\mathrm{b},\dist}}\\
        &\quad+C\Big(c_0^{-\frac{3}{2}+\frac{\gamma}{2}}+c_0^{\frac{\gamma}{2}}+T^{\frac{\gamma}{2}}\Big)\sum_{k=1}^{2}\|\bb_k\|_{L^\infty_t(B^{\beta_k}_{1,1,\dist})}\|u^{(i-1)}\|_{L^\infty_t(C^{2+\gamma}_{\mathrm{b},\dist})}\|D_2u^{(i)}\|_{L^\infty_t(C^{\gamma}_{\mathrm{b},\dist})}\\
        &\quad+Cc_0^{\frac{\gamma}{3}}\Bigg(1+\Big(\sum_{k=1}^{2}\|\bb_k\|_{L^\infty_t(B^{\beta_k}_{1,1,\dist})}\Big)^{\gamma}\|u^{(i-1)}\|_{L^\infty_t(C^{2+\gamma}_{\mathrm{b},\dist})}^{\gamma}\Bigg)\|D_2u^{(i)}\|_{L^\infty_t(C^{\gamma}_{\dist})}.
    \end{split}
\end{align*}

Thanks to the smallness condition on the coefficients given by \eqref{ineq-b1b2-precise-small}, the inequality can be circularized. Additionally, as we have uniform in $i\geq1$ estimate on $\|u^{(i-1)}\|_{L^\infty_t(C^{2+\gamma}_{\mathrm{b},\dist})}$ from Lemma \ref{lemma-u-reg}, we deduce that there exists a constant $C^{\deg}(T,\mu_0,\bb)$ so that $\sup_{i\geq1}\|D_2u^{(i)}\|_{L^\infty_t(C^{\gamma}_{\mathrm{b},\dist})}\leq C^{\deg}(T,\mu_0,\bb)$. Recalling that the estimate was conducted for the mollified density, we can conclude by the compactness argument. We end this section by stating the continuity of $u^{(i)}$ on compacts of $[0,T]\times\R^{2d}$, a result needed for invoking the Arzelà-Ascoli theorem, which is demonstrated in Appendix \ref{appendix-continuity}. The continuity of $D_2u^{(i)}$ can then be demonstrated using the same arguments.

\begin{lemma}[Continuity in time of $u^{(i)}$]
    \label{lemma-continuity}
    The map $(t,\bx)\mapsto u^{(i)}_m(t,\bx)$ is continuous on $[0,T]\times K$ for any compact $K\subset\R^{2d}$ uniformly in $m\in\N$.
\end{lemma}

Repeating the arguments of the proof of Lemma \ref{lemma-continuity}, we can also establish uniform continuity of $D_{\bx_1}u^{(i)}_m,D_{\bx_1}^2u^{(i)}_m$. Thanks to this lemma and Lemma \ref{lemma-u-reg}, which gives uniform estimates on $(u^{(i)}_m)_{m\geq1}$ in $L^\infty_t(C^{2+\gamma}_{\mathrm{b},\dist})$, we can retrieve a converging subsequence of $(u^{(i)}_m)_{m\geq1}$ in $L^\infty([0,T],C^{2+\gamma-\varepsilon}_{\mathrm{b},\dist}(K))$, $\varepsilon\ll1$, by interpolation and Arzelà-Ascoli theorem, such that its limit $u^{(i)}$ admits first and second order derivatives in $\bx_1$. Moreover, integrating by parts in the degenerate perturbation of the mollified Duhamel representation (to get rid of $D_{\bx_2}u^{(i)}$), $u^{(i)}$ can be shown to satisfy the Duhamel representation \eqref{def-u-i-duhamel}. Finally, $u^{(i)}$ belongs to $L^\infty_t(C^{2+\gamma}_{\mathrm{b},\dist})$, which follows from the analysis of \cite{chaudruderaynalDegenerateSchauder} applied to the well-defined function $u^{(i)}$.


\subsubsection{Contractivity of the time-reversed density of the iterated equation in a Lebesgue-Hölder space}
\label{section-pde-proof-contraction}

Next lemma is the contraction property result.
\begin{lemma}[Contractivity of $u^{(i)}-u^{(i-1)}$ in $L^\infty_t(C^{2+\gamma-\varepsilon}_{\mathrm{b},\dist})$]
    \label{lemma-v-contraction}
    Let assumptions of Lemma \ref{lemma-D2u-reg} hold. Assume also that $T\ll1$. Then there exists a constant $C^{\text{contr}}(T,\mu_0,\bb)$ such that for each $i\geq1$ and any $\varepsilon\ll1$,
    \begin{align*}
        \|u^{(i)}-u^{(i-1)}\|_{L^\infty_t(C^{2+\gamma-\varepsilon}_{\mathrm{b},\dist})}\leq C^{\text{contr}}(T,\mu_0,\bb) T^{\frac{\varepsilon}{2}}\|u^{(i-1)}-u^{(i-2)}\|_{L^\infty_t(C^{2+\gamma-\varepsilon}_{\mathrm{b},\dist})}.
    \end{align*}
\end{lemma}

Let us note that the regularity of $D_2u^{(i)}$ represented by Lemma \ref{lemma-D2u-reg} is needed to show that Lemma \ref{lemma-v-contraction} holds. This comes from the fact that when handling the PDE satisfied by $u^{(i)}-u^{(i-1)}$, the term $-\sum_{k=1}^{2}(\tilde{\bb}_{k,T}(s,\cdot)\ast(u^{(i-1)}_s-u^{(i-2)}_s))(\by)\cdot D_ku^{(i-1)}(s,\by)$ becomes the source term of the PDE. In the Duhamel formula, when $k=2$, the singularity coming from the degenerate derivative in the direction $\by_2$ is too strong and cannot be overcome without additional regularity assumptions on the coefficients of the system. To make it more precise, we introduce
\begin{align*}
    v^{i,i-1}(s,\by)&:=(u^{(i)}-u^{(i-1)})(s,\by).
\end{align*}

Then, from the well-posedness of the iterated backward equation \eqref{def-iterated-bk-pde} for each $i\geq1$, we have that $v^{i,i-1}$ satisfies
\begin{align*}
    \begin{dcases}
        \big(\partial_s+\mathcal{L}-\by_{1}\cdot D_2\big)v^{i,i-1}(s,\by)+\sum_{k=1}^{2}(\tilde{\bb}_{k,T}(s,\cdot)\ast u^{(i-1)}_s)(\by)\cdot D_ku^{(i)}(s,\by)\\
        \quad-\sum_{k=1}^{2}(\tilde{\bb}_{k,T}(s,\cdot)\ast u^{(i-2)}_s)(\by)\cdot D_ku^{(i-1)}(s,\by)=0,\\
        v^{i,i-1}(T,\by)=0,
    \end{dcases}
\end{align*}

Adding and subtracting $\sum_{k=1}^{2}(\tilde{\bb}_{k,T}(s,\cdot)\ast u^{(i-1)}_s)(\by)\cdot D_ku^{(i-1)}(s,\by)$ in the source term, we obtain
\begin{align*}
    \begin{dcases}
        \Big(\partial_s+\mathcal{L}+(\tilde{\bb}_{1,T}(s,\cdot)\ast u^{(i-1)}_s)(\by)\cdot D_1+\big(-\by_{1}+(\tilde{\bb}_{2,T}(s,\cdot)\ast u^{(i-1)}_s)(\by)\big)\cdot D_2\Big)v^{i,i-1}(s,\by)\\
        \quad=-\sum_{k=1}^{2}(\tilde{\bb}_{k,T}(s,\cdot)\ast v^{i-1,i-2}_s)(\by)\cdot D_ku^{(i-1)}(s,\by),\\
        v^{i,i-1}(T,\by)=0.
    \end{dcases}
\end{align*}

We denote
\begin{align*}
    f^{i-1,i-2}(s,\by):=\sum_{k=1}^{2}(\tilde{\bb}_{k,T}(s,\cdot)\ast v^{i-1,i-2}_s)(\by)\cdot D_ku^{(i-1)}(s,\by).
\end{align*}

This source term is the main term for retrieving the contractivity of our map. To obtain the desired control on the norm $\|v^{i,i-1}\|_{L^\infty_t(C^{2+\gamma-\varepsilon}_{\mathrm{b},\dist})}$, we reproduce the machinery of \cite{chaudruderaynalDegenerateSchauder} that proved Proposition \ref{prop-schauder-linear}. Several distinctions make a direct application of Proposition \ref{prop-schauder-linear} subtle. We aim at obtaining the control on $v^{i,i-1}$ in $L^\infty_t(C^{2+\gamma-\varepsilon}_{\mathrm{b},\dist})$ by exploiting the fact that $u^{(i)}$ belongs to $L^\infty_t(C^{2+\gamma}_{\mathrm{b},\dist})$, $\forall i\geq1$. This difference of regularity is exactly what allows us to extract a small time factor in front of $\|v^{i-1,i-2}\|_{L^\infty_t(C^{2+\gamma-\varepsilon}_{\mathrm{b},\dist})}$, which allows us to conclude the contraction property. While the techniques are the same as those in the mentioned articles, the regularity difference slightly changes the appearing exponents in the final estimate. And so, for the sake of rigor and completeness, we detail the proof in Appendix \ref{appendix-contraction-proof}.

\subsubsection{Well-posedness and regularity of the non-linear backward Kolmogorov equation}
\label{section-pde-proof-conclusion}

The following lemma gives a Duhamel representation for the non-linear PDE \eqref{pde-linear-kol}, which defines some useful properties of $u$.

\begin{lemma}[Fixed point of the Duhamel functional]
    \label{lemma-fixed-point}
    There exists a unique fixed point $u\in L^\infty_t(C^{2+\gamma-\varepsilon}_{\mathrm{b},\dist})$ of the functional
    \begin{align}
        \begin{split}
            \label{Phi-fixed-point-functional}
            &\Phi(u)(t,\bx):=\int_{\R^{2d}}\tilde{p}^{(\tau,\bXi),u}(t,T,\bx,\by)\mu_0(\by)d\by +\int_t^T\int_{\R^{2d}}\tilde{p}^{(\tau,\bXi),u}(t,s,\bx,\by)\big(\mathcal{L}_s-\tilde{\mathcal{L}}^{(\tau,\bXi)}_s\big)u(s,\by)d\by ds,
        \end{split}
    \end{align}
    and
    \begin{align*}
        u=\lim_{i\to\infty}u^{(i)} \text{ in } L^\infty_t(C^{2+\gamma-\varepsilon}_{\mathrm{b},\dist}).
    \end{align*}

    Above, $\mathcal{L}_s,\tilde{\mathcal{L}}^{(\tau,\bXi)}_s$ are the operators given by
    \begin{align*}
        \mathcal{L}_s=\mathcal{L}+(\tilde{\bb}_{1,T}(s,\cdot)\ast u_s)(\by)\cdot D_1+\big(-\by_{1}+(\tilde{\bb}_{2,T}(s,\cdot)\ast u_s)(\by)\big)\cdot D_2
    \end{align*}
    and 
    \begin{align*}
        \tilde{\mathcal{L}}^{(\tau,\bXi)}_s=\mathcal{L}+(\tilde{\bb}_{1,T}(s,\cdot)\ast u_s)(\btheta^{u}_{s,\tau}(\bXi))\cdot D_1+\big(-\by_{1}+(\tilde{\bb}_{2,T}(s,\cdot)\ast u_s)(\btheta^{u}_{s,\tau}(\bXi))\\
        +D_{\bx_1}(\tilde{\bb}_{2,T}(s,\cdot)\ast u_s)(\btheta^{u}_{s,\tau}(\bXi))(\by_1-\btheta^{1,u}_{s,\tau}(\bXi))\big)\cdot D_2,
    \end{align*}
    where $\btheta^{u}_{s,\tau}(\bXi)$ is a solution to
    \begin{align*}
        \begin{dcases}
            \dot{\btheta}^{1,u}_{v,\tau}(\bXi)=(\tilde{\bb}_{1,T}(v,\cdot)\ast u_v)(\btheta^{u}_{v,\tau}(\bXi))\\
            \dot{\btheta}^{2,u}_{v,\tau}(\bXi)=-\btheta^{1,u}_{v,\tau}(\bXi)+(\tilde{\bb}_{2,T}(v,\cdot)\ast u_v)(\btheta^{u}_{v,\tau}(\bXi)),\quad v\in[0,T],\ \btheta^{u}_{\tau,\tau}(\bXi)=\bXi,
        \end{dcases}
    \end{align*}
    and $\tilde{p}^{(\tau,\bXi),u}$ denotes a transition probability density of
    \begin{align}
        \label{sde-limit-proxy}
        \begin{dcases}
            d\tilde{\bX}^{(\tau,\bXi),1,u}_s=(\tilde{\bb}_{1,T}(s,\cdot)\ast u_s)(\btheta^{u}_{s,\tau}(\bXi))+dW_s\\
            d\tilde{\bX}^{(\tau,\bXi),2,u}_s=\big(-\tilde{\bX}^{(\tau,\bXi),1,u}_s+(\tilde{\bb}_{2,T}(s,\cdot)\ast u_s)(\btheta^{u}_{s,\tau}(\bXi))\\
            \quad+D_{\bx_1}(\tilde{\bb}_{2,T}(s,\cdot)\ast u_s)(\btheta^{u}_{s,\tau}(\bXi))(\tilde{\bX}^{(\tau,\bXi),1,u}_s-\btheta^{1,u}_{s,\tau}(\bXi))\big)ds,\quad \tilde{\bX}^{(\tau,\bXi),u}_t=\bx\in\R^{2d}.
        \end{dcases}
    \end{align}

    Moreover, $u\in L^\infty_t(C^{2+\gamma}_{\mathrm{b},\dist})$, $D_2u\in L^\infty_t(C^{\gamma}_{\mathrm{b},\dist})$ and
    \begin{align}
        \label{ineq-u-limit-1}
        \|u\|_{L^\infty_t(C^{2+\gamma}_{\mathrm{b},\dist})}\leq C^1(T,\mu_0,\bb),\quad \|D_2u\|_{L^\infty_t(C^{\gamma}_{\mathrm{b},\dist})}\leq C^{deg}(T,\mu_0,\bb),
    \end{align}
    where $C^1(T,\mu_0,\bb),C^{deg}(T,\mu_0,\bb)$ are given by Lemma \ref{lemma-u-reg} and Lemma \ref{lemma-D2u-reg} respectively and
    \begin{align*}
        u(t,\cdot)\geq0,\quad \int_{\R^{2d}}u(t,\bx)d\bx=1,\quad \forall t\in[0,T].
    \end{align*}

    \begin{proof}
        By Lemma \ref{lemma-u-reg}, $u^{(i)}:u^{(i-1)}\in L^\infty_t(C^{2+\gamma}_{\mathrm{b},\dist})\mapsto\Phi(u^{(i-1)})\in L^\infty_t(C^{2+\gamma}_{\mathrm{b},\dist})$, and by Lemma \ref{lemma-v-contraction} $u^{(i)}-u^{(i-1)}=\Phi(u^{(i-1)}-u^{(i-2)})$ is a contraction map on the Banach space $L^\infty_t(C^{2+\gamma-\varepsilon}_{\mathrm{b},\dist})$. Therefore, by the Banach fixed point theorem, $\Phi$ admits a unique fixed point such that $\Phi(u)=u$ and it is given by $u=\lim_{i\to+\infty}u^{(i)}$.
        
        \vspace{2mm}
        
        Inequality \eqref{ineq-u-limit-1} then follows from the uniformity of this estimate for $u^{(i)}$. Positivity of $u(t,\cdot)$ follows from the fact that $u^{(i)}(t,\cdot)\geq0$ uniformly in $i$. Finally, by the Fubini theorem we have
        \begin{align*}
            \int_{\R^{2d}}\int_{\R^{2d}}\tilde{p}^{(\tau,\bXi),u}(t,T,\bx,\by)\mu_0(\by)d\by d\bx=\int_{\R^{2d}}\Big(\int_{\R^{2d}}\tilde{p}^{(\tau,\bXi),u}(t,T,\bx,\by)d\bx\Big)\mu_0(\by)d\by =1,
        \end{align*}
        and defining similarly to \eqref{def-delta-b_k}
        \begin{align}
            \label{def-delta-b_k-limit}
            \begin{split}
                \Delta_{\bb_1}(s,\btheta^{u}_{s,\tau}(\bXi),\by,u)&:=(\tilde{\bb}_{1,T}(s,\cdot)\ast u_s)(\by)-(\tilde{\bb}_{1,T}(s,\cdot)\ast u_s)(\btheta^{u}_{s,\tau}(\bXi)),\\
                \Delta_{\bb_2}(s,\btheta^{u}_{s,\tau}(\bXi),\by,u)&:=(\tilde{\bb}_{2,T}(s,\cdot)\ast u_s)(\by)-(\tilde{\bb}_{2,T}(s,\cdot)\ast u_s)(\btheta^{u}_{s,\tau}(\bXi))\\
                &\quad-D_{\bx_1}(\tilde{\bb}_{2,T}(s,\cdot)\ast u_s)(\btheta^{u}_{s,\tau}(\bXi))(\by_1-\btheta^{1,u}_{s,\tau}(\bXi)).
            \end{split}
        \end{align}
        we have
        \begin{align*}
            &\int_{\R^{2d}}\int_t^T\int_{\R^{2d}}\tilde{p}^{(\tau,\bXi),u}(t,s,\bx,\by)\Delta_{\bb_k}(s,\btheta^{u}_{s,\tau}(\bXi),\by,u)\cdot D_{\by_k}u(s,\by)d\by dsd\bx\\
            &=\int_{\R^{2d}}\int_t^T\int_{\R^{2d}}D_{\by_k}\tilde{p}^{(\tau,\bXi),u}(t,s,\bx,\by)\cdot\Delta_{\bb_k}(s,\btheta^{u}_{s,\tau}(\bXi),\by,u)u(s,\by)d\by dsd\bx\\
            &=\int_t^T\int_{\R^{2d}}\Big(\int_{\R^{2d}}D_{\by_k}\tilde{p}^{(\tau,\bXi),u}(t,s,\bx,\by)d\bx\Big)\cdot\Delta_{\bb_k}(s,\btheta^{u}_{s,\tau}(\bXi),\by,u)u(s,\by)d\by ds=0.
        \end{align*}

        Thus,
        \begin{align*}
            \int_{\R^{2d}}u(t,\bx)d\bx=1,\quad \forall t\in[0,T].
        \end{align*}

        \vspace{2mm}

        Finally, to conclude that \eqref{ineq-u-limit-1} holds, it is enough to notice that under the assumed smallness conditions, the analysis of Sections \ref{section-pde-proof-uniform}-\ref{section-pde-proof-uniform-derivative} can be repeated on $u$. 
    \end{proof}
\end{lemma}

\begin{lemma}[Existence of a solution to the non-linear backward PDE]
    \label{lemma-solution-existence}
    The non-linear equation \eqref{pde-nonlinear-kol} admits a weak and mild solution.

    \begin{proof}
        
        To show that $u$ satisfies the PDE \eqref{pde-nonlinear-kol} in a weak sense, we use the representation of $u$ given by the functional $\Phi$ in \eqref{Phi-fixed-point-functional}. We first rewrite the perturbation in the semigroup form using notation \eqref{def-delta-b_k-limit}:
        \begin{align}
            \label{def-duhamel-limit}
            u(t,\bx)&=\int_{\R^{2d}}\tilde{p}^{(\tau,\bXi),u}(t,T,\bx,\by)\mu_0(\by)d\by +\sum_{k=1}^{2}\int_t^T\tilde{P}^{(\tau,\bXi)}_{s,t}\big((\Delta_{\bb_k}(s,\btheta^{u}_{s,\tau}(\bXi),\cdot,u))\cdot D_{k}u(s,\cdot)\big)(\bx)ds.
        \end{align}

        We differentiate $u$ in $t$ in a weak sense and use the above representation for $u$: for $\varphi\in C^\infty_c((0,T]\times\R^{2d},\R)$,
        \begin{align*}
            \int_0^T\int_{\R^{2d}}u(t,\bx)\partial_t\varphi(t,\bx)d\bx dt&=\int_0^T\int_{\R^{2d}}\Big(\int_{\R^{2d}}\tilde{p}^{(\tau,\bXi),u}(t,T,\bx,\by)\mu_0(\by)d\by \Big)\partial_t\varphi(t,\bx)d\bx dt\\
            &\quad+\sum_{k=1}^{2}\int_0^T\int_{\R^{2d}}\Big(\int_t^T\tilde{P}^{(\tau,\bXi)}_{s,t}\big((\Delta_{\bb_k}(s,\btheta^{u}_{s,\tau}(\bXi),\cdot,u))\cdot D_{k}u(s,\cdot)\big)(\bx)ds\Big)\partial_t\varphi(t,\bx)d\bx dt.
        \end{align*}

        The Fubini theorem and integration by parts yield
        \begin{align*}
            \begin{split}
            \int_0^T\int_{\R^{2d}}u(t,\bx)\partial_t\varphi(t,\bx)d\bx dt&=\int_{\R^{2d}}\mu_0(\bx)\varphi(T,\bx)d\bx -\int_0^T\int_{\R^{2d}}\partial_t\Big(\int_{\R^{2d}}\tilde{p}^{(\tau,\bXi),u}(t,T,\bx,\by)\mu_0(\by)d\by \Big)\varphi(t,\bx)d\bx dt\\
            &\quad-\sum_{k=1}^{2}\int_0^T\int_{\R^{2d}}\partial_t\Big(\int_t^T\tilde{P}^{(\tau,\bXi)}_{s,t}\big((\Delta_{\bb_k}(s,\btheta^{u}_{s,\tau}(\bXi),\cdot,u))\cdot D_{k}u(s,\cdot)\big)(\bx)ds\Big)\varphi(t,\bx)d\bx dt.
            \end{split}
        \end{align*}

        The Leibniz integral rule gives that
        \begin{align}
            \label{eq-weak-leibniz-init}
            \int_0^T\int_{\R^{2d}}\partial_t\Big(\int_{\R^{2d}}\tilde{p}^{(\tau,\bXi),u}(t,T,\bx,\by)\mu_0(\by)d\by \Big)\varphi(t,\bx)d\bx dt=\int_0^T\int_{\R^{2d}}\Big(\int_{\R^{2d}}\partial_t\tilde{p}^{(\tau,\bXi),u}(t,T,\bx,\by)\mu_0(\by)d\by \Big)\varphi(t,\bx)d\bx dt.
        \end{align}

        Using the property of the semigroup we act similarly for the perturbation terms:
        \begin{align}
            \label{eq-weak-leibniz-pert}
            \begin{split}
                &\int_0^T\int_{\R^{2d}}\partial_t\Big(\int_t^T\tilde{P}^{(\tau,\bXi)}_{s,t}(\Delta_{\bb_k}(s,\btheta^{u}_{s,\tau}(\bXi),\bx,u))\cdot D_{k}u(s,\by)ds\Big)\varphi(t,\bx)d\bx dt\\
                &=-\int_0^T\int_{\R^{2d}}\Delta_{\bb_k}(t,\btheta^{u}_{t,\tau}(\bXi),\bx,u)\cdot D_{\bx_k}u(t,\bx)\varphi(t,\bx)d\bx dt\\
                &\quad+\int_0^T\int_{\R^{2d}}\Big(\int_t^T\int_{\R^{2d}}\partial_t\tilde{p}^{(\tau,\bXi),u}(t,s,\bx,\by)(\Delta_{\bb_k}(s,\btheta^{u}_{s,\tau}(\bXi),\by,u))\cdot D_{\by_k}u(s,\by)d\by ds\Big)\varphi(t,\bx)d\bx dt.
            \end{split}
        \end{align}

        Therefore,
        \begin{align}
            \label{partial-t-u-duhamel}
            \begin{split}
                &\int_0^T\int_{\R^{2d}}u(t,\bx)\partial_t\varphi(t,\bx)d\bx dt\\
                &=\int_{\R^{2d}}\mu_0(\bx)\varphi(T,\bx)d\bx -\int_0^T\int_{\R^{2d}}\Big(\int_{\R^{2d}}\partial_t\tilde{p}^{(\tau,\bXi),u}(t,T,\bx,\by)\mu_0(\by)d\by \Big)\varphi(t,\bx)d\bx dt\\
                &\quad+\sum_{k=1}^{2}\int_0^T\int_{\R^{2d}}\Delta_{\bb_k}(t,\btheta^{u}_{t,\tau}(\bXi),\bx,u)\cdot D_{\bx_k}u(t,\bx)\varphi(t,\bx)d\bx dt\\
                &\quad-\sum_{k=1}^{2}\int_0^T\int_{\R^{2d}}\Big(\int_t^T\int_{\R^{2d}}\partial_t\tilde{p}^{(\tau,\bXi),u}(t,s,\bx,\by)\Delta_{\bb_k}(s,\btheta^{u}_{s,\tau}(\bXi),\by,u)\cdot D_{\by_k}u(s,\by)d\by ds\Big)\varphi(t,\bx)d\bx dt.
            \end{split}
        \end{align}
        
        To proceed, we use the fact that $\tilde{p}^{(\tau,\bXi),u}(t,s,\bx,\by)$ is the density of \eqref{sde-limit-proxy} and it satisfies the backward Kolmogorov equation
        \begin{align*}
            \begin{dcases}
                \Big(\partial_t+\mathcal{L}+(\tilde{\bb}_{1,T}(t,\cdot)\ast u_t)(\btheta^{u}_{t,\tau}(\bXi))\cdot D_{\bx_1}+\big(-\bx_{1}+(\tilde{\bb}_{2,T}(t,\cdot)\ast u_t)(\btheta^{u}_{t,\tau}(\bXi))\\
                \quad+D_{\bx_1}(\tilde{\bb}_{2,T}(t,\cdot)\ast u_t)(\btheta^{u}_{t,\tau}(\bXi))(\bx_1-\btheta^{1,u}_{t,\tau}(\bXi))\big)\cdot D_{\bx_2}\Big)\tilde{p}^{(\tau,\bXi),u}(t,s,\bx,\by)=0,\\
                \tilde{p}^{(\tau,\bXi),u}(t,s,\cdot,\by)\xrightarrow[t\to s]{}\delta_{\by}(\cdot),
            \end{dcases}
        \end{align*}
        This means we can write the second term with the perturbation in \eqref{eq-weak-leibniz-pert} as
        \begin{align*}
            &\int_t^T\int_{\R^{2d}}\partial_t\tilde{p}^{(\tau,\bXi),u}(t,s,\bx,\by)\Delta_{\bb_k}(s,\btheta^{u}_{s,\tau}(\bXi),\by,u)\cdot D_{\by_k}u(s,\by)d\by ds\\
            &=-\Big(\mathcal{L}+(\tilde{\bb}_{1,T}(t,\cdot)\ast u_t)(\btheta^{u}_{t,\tau}(\bXi))\cdot D_{\bx_1}+\big(-\bx_{1}+(\tilde{\bb}_{2,T}(t,\cdot)\ast u_t)(\btheta^{u}_{t,\tau}(\bXi))\\
            &\qquad+D_{\bx_1}(\tilde{\bb}_{2,T}(t,\cdot)\ast u_t)(\btheta^{u}_{t,\tau}(\bXi))(\bx_1-\btheta^{1,u}_{t,\tau}(\bXi))\big)\cdot D_{\bx_2}\Big)\int_t^T\int_{\R^{2d}}\tilde{p}^{(\tau,\bXi),u}(t,s,\bx,\by)\Delta_{\bb_k}(s,\btheta^{u}_{s,\tau}(\bXi),\by,u)\cdot D_{\by_k}u(s,\by)d\by ds,
        \end{align*}
        and the term with the initial measure in \eqref{eq-weak-leibniz-init} as
        \begin{align*}
            &\int_{\R^{2d}}\partial_t\tilde{p}^{(\tau,\bXi),u}(t,T,\bx,\by)\mu_0(\by)d\by \\
            &=-\Big(\mathcal{L}+(\tilde{\bb}_{1,T}(t,\cdot)\ast u_t)(\btheta^{u}_{t,\tau}(\bXi))\cdot D_{\bx_1}+\big(-\bx_{1}+(\tilde{\bb}_{2,T}(t,\cdot)\ast u_t)(\btheta^{u}_{t,\tau}(\bXi))\\
            &\qquad+D_{\bx_1}(\tilde{\bb}_{2,T}(t,\cdot)\ast u_t)(\btheta^{u}_{t,\tau}(\bXi))(\bx_1-\btheta^{1,u}_{t,\tau}(\bXi))\big)\cdot D_{\bx_2}\Big)\int_{\R^{2d}}\tilde{p}^{(\tau,\bXi),u}(t,T,\bx,\by)\mu_0(\by)d\by .
        \end{align*}
        Combining the above two identities and using the Duhamel representation \eqref{Phi-fixed-point-functional}, we obtain
        \begin{align}
            \label{partial-t-u-pde}
            \begin{split}
            &\int_{\R^{2d}}\partial_t\tilde{p}^{(\tau,\bXi),u}(t,T,\bx,\by)\mu_0(\by)d\by +\sum_{k=1}^{2}\int_t^T\int_{\R^{2d}}\partial_t\tilde{p}^{(\tau,\bXi),u}(t,s,\bx,\by)\Delta_{\bb_k}(s,\btheta^{u}_{s,\tau}(\bXi),\by,u)\cdot D_{\by_k}u(s,\by)d\by ds\\
            &=-\Big(\mathcal{L}+(\tilde{\bb}_{1,T}(t,\cdot)\ast u_t)(\btheta^{u}_{t,\tau}(\bXi))\cdot D_{\bx_1}+\big(-\bx_{1}+(\tilde{\bb}_{2,T}(t,\cdot)\ast u_t)(\btheta^{u}_{t,\tau}(\bXi))\\
            &\qquad+D_{\bx_1}(\tilde{\bb}_{2,T}(t,\cdot)\ast u_t)(\btheta^{u}_{t,\tau}(\bXi))(\bx_1-\btheta^{1,u}_{t,\tau}(\bXi))\big)\cdot D_{\bx_2}\Big)\Phi(u)(t,\bx)\\
            &=-\Big(\mathcal{L}+(\tilde{\bb}_{1,T}(t,\cdot)\ast u_t)(\btheta^{u}_{t,\tau}(\bXi))\cdot D_{\bx_1}+\big(-\bx_{1}+(\tilde{\bb}_{2,T}(t,\cdot)\ast u_t)(\btheta^{u}_{t,\tau}(\bXi))\\
            &\qquad+D_{\bx_1}(\tilde{\bb}_{2,T}(t,\cdot)\ast u_t)(\btheta^{u}_{t,\tau}(\bXi))(\bx_1-\btheta^{1,u}_{t,\tau}(\bXi))\big)\cdot D_{\bx_2}\Big)u(t,\bx).
            \end{split}
        \end{align}
        Thus, substituting \eqref{partial-t-u-pde} into \eqref{partial-t-u-duhamel}, the terms evaluated at $\btheta^{u}_{t,\tau}(\bXi)$ are cancelled out:
        \begin{align*}
                &\int_0^T\int_{\R^{2d}}u(t,\bx)\partial_t\varphi(t,\bx)d\bx dt\\
                &=\int_{\R^{2d}}\mu_0(\bx)\varphi(T,\bx)d\bx+\sum_{k=1}^{2}\int_0^T\int_{\R^{2d}}\Delta_{\bb_k}(t,\btheta^{u}_{t,\tau}(\bXi),\bx,u)\cdot D_{\bx_k}u(t,\bx)\varphi(t,\bx)d\bx dt\\
                &\quad+\int_0^T\int_{\R^{2d}}\Big(\mathcal{L}+(\tilde{\bb}_{1,T}(t,\cdot)\ast u_t)(\btheta^{u}_{t,\tau}(\bXi))\cdot D_{\bx_1}+\big(-\bx_{1}+(\tilde{\bb}_{2,T}(t,\cdot)\ast u_t)(\btheta^{u}_{t,\tau}(\bXi))\\
                &\qquad+D_{\bx_1}(\tilde{\bb}_{2,T}(t,\cdot)\ast u_t)(\btheta^{u}_{t,\tau}(\bXi))(\bx_1-\btheta^{1,u}_{t,\tau}(\bXi))\big)\cdot D_{\bx_2}\Big)u(t,\bx)\varphi(t,\bx)d\bx dt\\
                &=\int_{\R^{2d}}\mu_0(\bx)\varphi(T,\bx)d\bx\\
                &\quad+\int_0^T\int_{\R^{2d}}\Big(\mathcal{L}+(\tilde{\bb}_{1,T}(t,\cdot)\ast u_t)(\bx)\cdot D_{\bx_1}+\big(-\bx_{1}+(\tilde{\bb}_{2,T}(t,\cdot)\ast u_t)(\bx)\big)\cdot D_{\bx_2}\Big)u(t,\bx)\varphi(t,\bx)d\bx dt.
        \end{align*}

        Regrouping the terms we obtained
        \begin{align*}
            0&=\int_{\R^{2d}}\mu_0(\bx)\varphi(T,\bx)d\bx -\int_0^T\int_{\R^{2d}}u(t,\bx)\partial_t\varphi(t,\bx)d\bx dt\\
            &\quad+\int_0^T\int_{\R^{2d}}\Big(\mathcal{L}+(\tilde{\bb}_{1,T}(t,\cdot)\ast u_t)(\bx)\cdot D_{\bx_1}+\big(-\bx_{1}+(\tilde{\bb}_{2,T}(t,\cdot)\ast u_t)(\bx)\big)\cdot D_{\bx_2}\Big)u(t,\bx)\varphi(t,\bx)d\bx dt\\
            &=\int_{\R^{2d}}\mu_0(\bx)\varphi(T,\bx)d\bx\\
            &\quad-\int_0^T\int_{\R^{2d}}u(t,\bx)\Big(\partial_t-(\mathcal{L})^{*}+(\tilde{\bb}_{1,T}(t,\cdot)\ast u_t)(\bx)\cdot D_{\bx_1}+\big(-\bx_{1}+(\tilde{\bb}_{2,T}(t,\cdot)\ast u_t)(\bx)\big)\cdot D_{\bx_2}\Big)\varphi(t,\bx)d\bx dt,
        \end{align*}
        which is exactly the weak formulation of \eqref{pde-nonlinear-kol}.

        \vspace{2mm}

        \textbullet\ To show that $u$ admits the classical Duhamel representation (i.e., the expansion around the density of the Kolmogorov kinetic system) of \eqref{pde-nonlinear-kol}, we start with noting that from the previous analysis, for any $t\in(0,T)$, $\varphi\in C^\infty_c((0,T]\times\R^{2d},\R)$,
        \begin{align*}
            \int_{\R^{2d}}u(t,\by)\varphi(t,\by)d\by&=\int_{\R^{2d}}\mu_0(\by)\varphi(T,\by)d\by \\
            &\quad-\int_t^T\int_{\R^{2d}}u(s,\by)\Big(\partial_s-\mathcal{L}+(\tilde{\bb}_{1,T}(s,\cdot)\ast u_s)(\by)\cdot D_{\by_1}+\big(-\by_{1}+(\tilde{\bb}_{2,T}(s,\cdot)\ast u_s)(\by)\big)\cdot D_{\by_2}\Big)\varphi(s,\by)d\by ds.
        \end{align*}

        Consider the forward equation
        \begin{align*}
            &\big(\partial_s-\mathcal{L}-\by_{1}\cdot D_{\by_2}\big)\tilde{p}(t,s,\bx,\by)=0,\quad \tilde{p}(t,s,\bx,\cdot)\xrightarrow[s\to t]{}\delta_x.
        \end{align*}

        With $f$ being a bounded, smooth function on $\R^{2d}$ with bounded derivatives, $\tilde{\varphi}(s,\by)=\int_{\R^{2d}}\tilde{p}(t,s,\bx,\by)f(\bx)d\bx$ solves
        \begin{align*}
            &\big(\partial_s-\mathcal{L}-\by_{1}\cdot D_{\by_2}\big)\tilde{\varphi}(s,\by)=0,\quad \tilde{\varphi}(t,\cdot)=f(\cdot),\quad s\geq t.
        \end{align*}

        Define $\varphi(s,\by):=\tilde{\varphi}(s,\by)\chi_{K}(\by)$, where $K\in\R_+$ and $\chi_{K}:\R^{2d}\to\R$ is some smooth cutoff function such that $\chi_{K}(\by)\xrightarrow[K\to+\infty]{}1$, $\forall y\in\R^{2d}$. In this way, we indeed have that $\varphi\in C^\infty_c((0,T]\times\R^{2d},\R)$. Then
        \begin{gather*}
            \int_{\R^{2d}}u(t,\by)\varphi(t,\by)d\by=\int_{\R^{2d}}u(t,\by)f(\by)\chi_{K}(\by)d\by,\\
            \int_{\R^{2d}}\mu_0(\by)\varphi(T,\by)d\by=\int_{\R^{2d}}\mu_0(\by)\chi_{K}(\by)\int_{\R^{2d}}\tilde{p}(t,T,\bx,\by)f(\bx)d\bx d\by=\int_{\R^{2d}}f(\bx)\int_{\R^{2d}}\tilde{p}(t,T,\bx,\by)\mu_0(\by)\chi_{K}(\by)d\by d\bx,
        \end{gather*}
        and
        \begin{align*}
            &\int_t^T\int_{\R^{2d}}u(s,\by)\Big(\partial_s-\mathcal{L}+(\tilde{\bb}_{1,T}(s,\cdot)\ast u_s)(\by)\cdot D_{\by_1}+\big(-\by_{1}+(\tilde{\bb}_{2,T}(s,\cdot)\ast u_s)(\by)\big)\cdot D_{\by_2}\Big)\varphi(s,\by)d\by ds\\
            &=\int_t^T\int_{\R^{2d}}u(s,\by)\Big(\sum_{k=1}^{2}(\tilde{\bb}_{k,T}(s,\cdot)\ast u_s)(\by)\cdot D_{\by_k}\Big)\chi_{K}(\by)\int_{\R^{2d}}\tilde{p}(t,s,\bx,\by)f(\bx)d\bx d\by ds\\
            &=\int_{\R^{2d}}f(\bx)\int_t^T\int_{\R^{2d}}u(s,\by)\Big(\sum_{k=1}^{2}(\tilde{\bb}_{k,T}(s,\cdot)\ast u_s)(\by)\cdot D_{\by_k}\Big)\tilde{p}(t,s,\bx,\by)\chi_{K}(\by)d\by dsd\bx.
        \end{align*}
 
        Above, we used Fubini theorem, which is justified by applying integration by parts and using Lemma \ref{lemma-D2u-reg}. Therefore,
        \begin{align*}
            &\int_{\R^{2d}}f(\bx)u(t,\bx)\chi_{K}(\bx)d\bx\\
            &=\int_{\R^{2d}}f(\bx)\Big(\int_{\R^{2d}}\tilde{p}(t,T,\bx,\by)\mu_0(\by)\chi_{K}(\by)d\by-\sum_{k=1}^{2}\int_t^T\int_{\R^{2d}}u(s,\by)(\tilde{\bb}_{k,T}(s,\cdot)\ast u_s)(\by)\cdot D_{\by_k}\tilde{p}(t,s,\bx,\by)\chi_{K}(\by)d\by ds\Big)d\bx\\
            &\quad-\int_{\R^{2d}}f(\bx)\sum_{k=1}^{2}\int_t^T\int_{\R^{2d}}u(s,\by)(\tilde{\bb}_{k,T}(s,\cdot)\ast u_s)(\by)\cdot D_{\by_k}\chi_{K}(\by)\tilde{p}(t,s,\bx,\by)d\by dsd\bx.
        \end{align*}

        By a density argument, the argument extends to $f$ being bounded measurable, and we obtain that for all $t\in[0,T]$ and a.e. $\bx\in\R^{2d}$,
        \begin{align*}
            u(t,\bx)\chi_{K}(\bx)&=\int_{\R^{2d}}\tilde{p}(t,T,\bx,\by)\mu_0(\by)\chi_{K}(\by)d\by-\sum_{k=1}^{2}\int_t^T\int_{\R^{2d}}u(s,\by)(\tilde{\bb}_{k,T}(s,\cdot)\ast u_s)(\by)\cdot D_{\by_k}\tilde{p}(t,s,\bx,\by)\chi_{K}(\by)d\by ds\\
            &\quad-\sum_{k=1}^{2}\int_t^T\int_{\R^{2d}}u(s,\by)(\tilde{\bb}_{k,T}(s,\cdot)\ast u_s)(\by)\cdot D_{\by_k}\chi_{K}(\by)\tilde{p}(t,s,\bx,\by)d\by ds.
        \end{align*}

        Lastly, to get rid of the cutoff function, we want to take the limit in $K$ and apply the dominated convergence theorem. The last term above involving $D_{\by_k}\chi_{K}(\by)$ vanishes since, when $K$ is large enough, the interval on which $D_{\by_k}\chi_{K}(\by)$ is not zero but is finite (for example, $[K,K+1]$) gets leveraged by the vanishing tails of the Gaussian kernel $\tilde{p}(t,s,\bx,\by)$. Eventually, we conclude that for all $t\in[0,T]$ and a.e. $\bx\in\R^{2d}$,
        \begin{align*}
            u(t,\bx)&=\int_{\R^{2d}}\tilde{p}(t,T,\bx,\by)\mu_0(\by)d\by +\sum_{k=1}^{2}\int_t^T\int_{\R^{2d}}u(s,\by)(\tilde{\bb}_{k,T}(s,\cdot)\ast u_s)(\by)\cdot D_{\by_k}\tilde{p}(t,s,\bx,\by)d\by ds.
        \end{align*}
        which is the mild formulation of \eqref{pde-nonlinear-kol}.
    \end{proof}
\end{lemma}

\begin{lemma}[Uniqueness of a solution]
    \label{lemma-solution-uniqueness}
    The weak solution to \eqref{pde-nonlinear-kol} is unique in $L^\infty_t(C^{2+\gamma-\varepsilon}_{\mathrm{b},\dist})$.

    \begin{proof}
        We show that any weak solution $u$ to the equation \eqref{pde-nonlinear-kol} with appropriate regularity satisfies the representation \eqref{def-duhamel-limit}. Then uniqueness of a weak solution follows from the uniqueness of the fixed point of \eqref{Phi-fixed-point-functional}.

        \vspace{1mm}

        Let $u\in L^\infty_t(C^{2+\gamma-\varepsilon}_{\mathrm{b},\dist})$ be a weak solution of \eqref{pde-nonlinear-kol}, i.e., for any $\varphi\in C^\infty_c((0,T]\times\R^{2d},\R)$ it satisfies
        \begin{align*}
            &\int_{\R^{2d}}u(t,\by)\varphi(t,\by)d\by=\int_{\R^{2d}}\mu_0(\by)\varphi(T,\by)d\by \\
            &-\int_t^T\int_{\R^{2d}}u(s,\by)\Big(\partial_s-(\mathcal{L})^{*}+(\tilde{\bb}_{1,T}(s,\cdot)\ast u_s)(\by)\cdot D_{\by_1}+\big(-\by_{1}\cdot D_{\by_2}+(\tilde{\bb}_{2,T}(s,\cdot)\ast u_s)(\by)\cdot D_{\by_2}\big)\Big)\varphi(s,\by)d\by ds.
        \end{align*}

        Take $\varphi(s,\by)=\chi_{K}(\by)\int_{\R^{2d}}\tilde{p}^{(\tau,\bXi),u}(t,s,\bx,\by)f(\bx)d\bx$, where $\chi_{K}:\R^{2d}\to\R$ being a smooth cutoff function as in the proof of Lemma \ref{lemma-solution-existence} with $K\in\R_+$ converging pointwise to $1$ as $K$ goes to $+\infty$, and where $\tilde{p}^{(\tau,\bXi),u}(t,s,\bx,\by)$ satisfying the forward equation
        \begin{align*}
            \begin{dcases}
                \Big(\partial_s-\mathcal{L}+(\tilde{\bb}_{1,T}(s,\cdot)\ast u_s)(\btheta^{u}_{s,\tau}(\bXi))\cdot D_{\by_1}+\big(-\by_{1}\cdot D_{\by_2}+(\tilde{\bb}_{2,T}(s,\cdot)\ast u_s)(\btheta^{u}_{s,\tau}(\bXi))\\
                \quad+D_{\by_1}(\tilde{\bb}_{2,T}(s,\cdot)\ast u_s)(\btheta^{u}_{s,\tau}(\bXi))(\by_1-\btheta^{1,u}_{s,\tau}(\bXi))\big)\cdot D_{\by_2}\Big)\tilde{p}^{(\tau,\bXi),u}(t,s,\bx,\by)=0,\\
                \tilde{p}^{(\tau,\bXi),u}(t,s,\bx,\cdot)\xrightarrow[s\to t]{}\delta_{\bx}(\cdot).
            \end{dcases}
        \end{align*}
        Writing $\varphi$ explicitly, by Fubini's theorem the initial data term rewrites as
        \begin{align*}
            \int_{\R^{2d}}\mu_0(\by)\varphi(T,\by)d\by &=\int_{\R^{2d}}\mu_0(\by)\chi_{K}(\by)\int_{\R^{2d}}\tilde{p}^{(\tau,\bXi),u}(t,T,\bx,\by)f(\bx)d\bx d\by \\
            &=\int_{\R^{2d}}f(\bx)\int_{\R^{2d}}\tilde{p}^{(\tau,\bXi),u}(t,T,\bx,\by)\mu_0(\by)\chi_{K}(\by)d\by d\bx.
        \end{align*}

        For the perturbation term, we write
        \begin{align*}
            &\int_t^T\int_{\R^{2d}}u(s,\by)\Big(\partial_s-(\mathcal{L})^{*}+(\tilde{\bb}_{1,T}(s,\cdot)\ast u_s)(\by)\cdot D_{\by_1}+\big(-\by_{1}\cdot D_{\by_2}+(\tilde{\bb}_{2,T}(s,\cdot)\ast u_s)(\by)\cdot D_{\by_2}\big)\Big)\varphi(s,\by)d\by ds\\
            &=\int_t^T\int_{\R^{2d}}u(s,\by)\Big(\partial_s-(\mathcal{L})^{*}+(\tilde{\bb}_{1,T}(s,\cdot)\ast u_s)(\btheta^{u}_{s,\tau}(\bXi))\cdot D_{\by_1}+\big(-\by_{1}\cdot D_{\by_2}+(\tilde{\bb}_{2,T}(s,\cdot)\ast u_s)(\btheta^{u}_{s,\tau}(\bXi))\\
            &\quad+D_{\by_1}(\tilde{\bb}_{2,T}(s,\cdot)\ast u_s)(\btheta^{u}_{s,\tau}(\bXi))(\by_1-\btheta^{1,u}_{s,\tau}(\bXi))\big)\cdot D_{\by_2}\Big)\varphi(s,\by)d\by ds\\
            &\quad+\sum_{k=1}^{2}\int_t^T\int_{\R^{2d}}u(s,\by)\Delta_{\bb_k}(s,\btheta^{u}_{s,\tau}(\bXi),\by,u)\cdot D_{\by_k}\varphi(s,\by)d\by ds.
        \end{align*}

        Using the explicit representation of $\phi$ and Fubini theorem, we obtain
        \begin{align*}
            &\int_t^T\int_{\R^{2d}}u(s,\by)\Big(\partial_s-(\mathcal{L})^{*}+(\tilde{\bb}_{1,T}(s,\cdot)\ast u_s)(\by)\cdot D_{\by_1}+\big(-\by_{1}\cdot D_{\by_2}+(\tilde{\bb}_{2,T}(s,\cdot)\ast u_s)(\by)\cdot D_{\by_2}\big)\Big)\varphi(s,\by)d\by ds\\
            &=\int_{\R^{2d}}f(\bx)\sum_{k=1}^{2}\int_t^T\int_{\R^{2d}}u(s,\by)\Delta_{\bb_k}(s,\btheta^{u}_{s,\tau}(\bXi),\by,u)\cdot D_{\by_k}\tilde{p}^{(\tau,\bXi),u}(t,s,\bx,\by)\chi_{K}(\by)d\by dsd\bx\\
            &\quad+\int_{\R^{2d}}f(\bx)\sum_{k=1}^{2}\int_t^T\int_{\R^{2d}}u(s,\by)\Delta_{\bb_k}(s,\btheta^{u}_{s,\tau}(\bXi),\by,u)\cdot D_{\by_k}\chi_{K}(\by)\tilde{p}^{(\tau,\bXi),u}(t,s,\bx,\by)d\by dsd\bx.
        \end{align*}
        Finally, we obtained
        \begin{align*}
            &\int_{\R^{2d}}f(\bx)u(t,\bx)\chi_{K}(\bx)d\bx \\
            &=\int_{\R^{2d}}f(\bx)\Big(\int_{\R^{2d}}\tilde{p}^{(\tau,\bXi),u}(t,T,\bx,\by)\mu_0(\by)\chi_{K}(\by)d\by+\sum_{k=1}^{2}\int_t^T\int_{\R^{2d}}u(s,\by)\Delta_{\bb_k}(s,\btheta^{u}_{s,\tau}(\bXi),\by,u)\cdot D_{\by_k}\tilde{p}^{(\tau,\bXi),u}(t,s,\bx,\by)\chi_{K}(\by)d\by ds\Big)d\bx\\
            &\quad+\int_{\R^{2d}}f(\bx)\sum_{k=1}^{2}\int_t^T\int_{\R^{2d}}u(s,\by)\Delta_{\bb_k}(s,\btheta^{u}_{s,\tau}(\bXi),\by,u)\cdot D_{\by_k}\chi_{K}(\by)\tilde{p}^{(\tau,\bXi),u}(t,s,\bx,\by)d\by dsd\bx.
        \end{align*}

        By a density argument and by the dominated convergence theorem as it was done in the proof of Lemma \ref{lemma-solution-existence} together with integration by parts, we deduce that for all $t\in[0,T]$ and almost all $\bx\in\R^{2d}$, $u$ satisfies the unique representation \eqref{Phi-fixed-point-functional}.

    \end{proof}
\end{lemma}

\vspace{2mm}

We have obtained a well-posedness result for \eqref{pde-nonlinear-kol} given by Theorem \ref{prop-pde-bk} on a suitably small time interval $[0,T]$ so that Lemma \ref{lemma-u-reg} and Lemma \ref{lemma-v-contraction} hold. Now, considering an arbitrary time interval $[0,T']$, $T'<+\infty$, Lemma \ref{lemma-u-reg}, Lemma \ref{lemma-v-contraction}, Lemma \ref{lemma-D2u-reg}, Lemma \ref{lemma-fixed-point}, Lemma \ref{lemma-solution-existence} and Lemma \ref{lemma-solution-uniqueness} hold true on any $[kT,(k+1)T]$ for $k\in\llbracket 0,N-1 \rrbracket$ with $N$ s.t. $NT\leq T'$. Indeed, we have that the solution $u$ on $[0,T]$ evaluated at $T$ satisfies the smallness condition \eqref{ineq-b1b2-precise-small}, which means that $u_T$ can be set as the initial data to the PDE on the interval $[T,2T]$. Hence, continuing the iteration, we obtain the global well-posedness. See \cite[Section 7.1]{chaudruderaynalDegenerateSchauder} for the details.

\section{The non-linear martingale problem. Weak and strong well-posedness}
\label{section-martingale-pb}

Introduce the following space
\begin{align*}
    \Omega:=\mathcal{C}([0,T],\R^{2d}).
\end{align*}

\begin{proposition}[Well-posedness of the non-linear martingale problem]
    \label{prop-martingale-pb-wp}
    There exists a unique probability measure $\Prob\in\mathcal{P}(\Omega)$ solving the martingale problem associated with the McKean-Vlasov SDE \eqref{def-mckean-simple}.
    
    \begin{proof}
        We obtain well-posedness of the non-linear martingale problem by showing that the sequence of laws of $(\bX^{(i)})_{i\geq1}$ solving
        \begin{align}
            \label{sde-main-iterated}
            \begin{dcases}
                d\bX^{(i),1}_s=(\bb_1(s,\cdot)\ast\mu^{(i-1)}_s)(\bX^{(i)}_s)ds+dW_s\\
                d\bX^{(i),2}_s=\big(\bX^{(i),1}_s+(\bb_2(s,\cdot)\ast\mu^{(i-1)}_s)(\bX^{(i)}_s)\big)ds, \quad \bX^{(i)}_0\sim\mu_0
            \end{dcases}
        \end{align}
        is tight. This allows us to extract a converging subsequence, to show that any limit point solves the corresponding non-linear martingale problem and to prove that the limit is unique. All these points strongly rely on Proposition \ref{prop-pde-fp}, i.e., on the estimates of the non-linear Fokker-Planck equation \eqref{pde-nonlinear-fp} and its fixed point construction.

        \vspace{2mm}
        \textbf{Tightness of $(\bX^{(i)})_{i\geq1}$.} Let $\Prob^i\in\mathcal{P}(\Omega)$ be the martingale solution to the iterated SDE \eqref{sde-main-iterated}.

        \vspace{1mm}

        For $\lambda>1$ applying the Kolmogorov tightness criterion and using the uniform estimate on $\mu^{(i-1)}$, which follows from Lemma \ref{lemma-u-reg}, we have
        \begin{align*}
            &\Exp^{\Prob^i}[|\bX^{(i)}_s-\bX^{(i)}_t|^\lambda]\\
            &\leq C\Bigg(\sum_{k=1}^{2}\Exp^{\Prob^i}\Big[\Big|\int_t^s(\bb_k(r,\cdot)\ast\mu^{(i-1)}_r)(\bX^{(i)}_r)dr\Big|^\lambda\Big]+\Exp^{\Prob^i}[|W_s-W_t|^\lambda]+\Exp^{\Prob^i}\Big[\Big|\int_t^sW_r dr\Big|^\lambda\Big]\Bigg)\\
            &\leq C|s-t|^{\frac{3\lambda}{2}},
        \end{align*}
        which ensures that $(\Prob^i)_{i\geq1}$ is tight in $\Omega$ and that there exists a converging subsequence $(\Prob^{i_\ell})_{\ell\geq0}$, $\Prob:=\lim_{\ell\to\infty}\Prob^{i_\ell}$.

        \vspace{2mm}
        \textbf{Any limit point solves the non-linear martingale problem.} To prove this, we need to show that
        \begin{itemize}
            \item $\Prob\circ \bX^{-1}(0)=\mu_0$,
            \item For any $f\in C^1([0,T],C^2(\R^{2d}))$,
                \begin{align*}
                    &\Bigg(f(t,\bX_t)-f(0,\bX_0)\\
                    &\quad-\int_0^t\Big(\partial_s+\mathcal{L}+(\bb_1(s,\cdot)\ast(\Prob\circ \bX^{-1}_s))(\bX_s)\cdot\nabla_1+\big(\bX^{1}_r+(\bb_2(s,\cdot)\ast(\Prob\circ \bX^{-1}_s))(\bX_s)\big)\cdot\nabla_2\Big)f(s,\bX_s)ds\Bigg)_{0\leq t\leq T}
                \end{align*}
                is a $\Prob$-martingale.
        \end{itemize}
        Since $\|\rho-\rho^{(i_\ell)}\|_{L^\infty_t(C^{2+\gamma-\varepsilon}_{\mathrm{b},\dist})}\xrightarrow[\ell\to+\infty]{}0$, where $\rho$ is the solution to the limit Fokker-Planck equation \eqref{pde-nonlinear-fp}, then
        \begin{align*}
            \Prob^{i_\ell}(s,d\bx)=\rho^{(i_\ell)}(s,\bx)d\bx\xrightarrow[\ell\to+\infty]{}\rho(s,\bx)d\bx=\Prob(s,d\bx)\quad\text{ in }L^\infty_t(C^{2+\gamma-\varepsilon}_{\mathrm{b},\dist}).
        \end{align*}

        This implies that for $s=0$,
        \begin{align*}
            \Prob(0,d\bx)=\rho(0,\bx)d\bx=\mu_0(\bx)d\bx.
        \end{align*}

        Next, by the Young inequality \eqref{besov-prop-y-homog-anisotropic}, we obtain that for $k=1,2$,
        \begin{gather*}
            \|\bb_k\ast\mu^{i_\ell}-\bb_k\ast\mu\|_{L^\infty_t(C^{\theta_{\textnormal{weak}}^{k}}_{\dist})}\leq C\|\bb_k\|_{L^\infty_t(B^{\beta_k}_{1,1,\dist})}\|\mu^{i_\ell}-\mu\|_{L^\infty_t(C^{2+\gamma-\varepsilon}_{\mathrm{b},\dist})}\xrightarrow[\ell\to+\infty]{}0.
        \end{gather*}

        The strong convergence implies the weak convergence: $\forall\varphi\in C^\infty_0([0,T]\times\R^{2d},\R^{2d})$,
        \begin{align*}
            &\sum_{k=1}^{2}\int_0^T\int_{\R^{2d}}\Big((\bb_k(s,\cdot)\ast\mu^{i_\ell}_s)(\bx)\Big)\cdot\varphi(s,\bx)d\bx ds\xrightarrow[\ell\to+\infty]{}\sum_{k=1}^{2}\int_0^T\int_{\R^{2d}}\Big((\bb_k(s,\cdot)\ast\mu_s)(\bx)\Big)\cdot\varphi(s,\bx)d\bx ds,
        \end{align*}
        By \cite[Lemma 5.1]{markov-processes-conv}, this is sufficient to conlude that $\Prob$ solves the limit non-linear martingale problem as for all $0\leq t_1\leq...\leq t_n\leq t\leq s\leq T$, $\Phi_1,...,\Phi_n\in C_b(\R^{2d},\R^{2d})$,
        \begin{align*}
            0&=\lim_{\ell\to+\infty}\Exp^{\Prob^{i_\ell}}\Big[\prod_{j=1}^{n}\Phi_j(X_{t_j})\sum_{k=1}^{2}\int_t^s\Big((\bb_k(v,\cdot)\ast\mu^{i_\ell}_v)(X_v)\cdot\nabla_k\Big) f(v,X_v)dv\Big]\\
            &=\Exp^{\Prob}\Big[\prod_{j=1}^{n}\Phi_j(X_{t_j})\sum_{k=1}^{2}\int_t^s\Big((\bb_k(v,\cdot)\ast\mu_v)(X_v)\cdot\nabla_k\Big) f(v,X_v)dv\Big],
        \end{align*}

        which is exactly the martingale property.

        \vspace{2mm}
        \textbf{Uniqueness of the limit point.} From the uniqueness of a solution to the non-linear Fokker-Planck equation \eqref{pde-nonlinear-fp}, we have that for any time $s\in[0,T]$ the drifts $(\bb_k\ast\mu_s)_{k=1,2}$ are determined uniquely. Then, understanding the drifts as linear drifts with the fixed time marginal law, we have to check that the drifts satisfy \ref{cond-F}, \eqref{cond-F1-F2-time}, \ref{cond-Hormander} (appearing in \cite[Theorem 1]{ChdRMKineticChain}). Firstly, we need that $\|\bb_k\ast\mu\|_{L^\infty_t(C^{\theta_{\textnormal{weak}}^{k}}_{\dist})}<+\infty$, which holds because by the Young inequality \eqref{besov-prop-y-homog-anisotropic}
        \begin{align*}
            \|\bb_k\ast\mu\|_{L^\infty_t(C^{\theta_{\textnormal{weak}}^{k}}_{\dist})}\leq C\|\bb_k\|_{L^\infty_t(B^{\beta_k}_{1,1,\dist})}\|\mu\|_{L^\infty_t(C^{2+\gamma-\varepsilon}_{\mathrm{b},\dist})}.
        \end{align*}

        The boundedness of $\bb_k\ast\mu$ trivially holds from the above control. Finally, for the Hörmander type condition, we define
        \begin{align*}
            H:=D_{\bx_1}\big(\bx_1+(\bb_2(s,\cdot)\ast\mu_s)(\bx)\big)=\Id+D_{\bx_1}(\bb_2(s,\cdot)\ast\mu_s)(\bx).
        \end{align*}

        Since 
        \begin{align*}
            |D_{\bx_1}(\bb_2(s,\cdot)\ast\mu_s)(\bx)|\stackrel{\eqref{besov-prop-y-anisotropic},\eqref{besov-prop-gradient-bound-anisotropic}}{\leq}C\|\bb_2\|_{L^\infty_t(B^{\beta_2}_{1,1,\dist})}\|\mu\|_{L^\infty_t(C^{2+\gamma-\varepsilon}_{\mathrm{b},\dist})}<\frac{1}{d},
        \end{align*}
        where the last inequality follows from the uniform control. Hence, the uniqueness of the martingale solution is concluded.
    \end{proof}
\end{proposition}

\vspace{2mm}
\textbf{Strong well-posedness of the McKean-Vlasov SDE \eqref{def-mckean-simple}.} The strong well-posedness of \eqref{def-mckean-simple} requires more regular drifts, see \eqref{def-theta-strong-F1}, \eqref{def-theta-strong-F2}. For this, Besov spaces with mixed regularity are of particular use.

\vspace{1mm}

If $\bb_1,\bb_2$ are such that \eqref{conditions-b} hold, i.e., if
\begin{align*}
    \bb_1\in L^\infty_t(B^{\beta_1}_{1,1,\dist}),\quad \bb_2\in L^\infty_t(B^{\beta_2}_{1,1,\dist}),
\end{align*}
with $\beta_1,\beta_2$ satisfying \eqref{cond-beta-weak}, we immediately have weak well-posedness of \eqref{def-mckean-simple} by the previous analysis. If additionally
\begin{align*}
    \bb_1,\bb_2\in L^\infty_t(B^{(\beta_{\textnormal{str}}^{2},\beta_{\textnormal{str}}^{\dist})}_{1,1,\bx_2,\dist}),
\end{align*}
with
\begin{align}
    \label{def-beta-strong-prf}
    \beta_{\textnormal{str}}^{2}=2+\gamma-\eta,\quad \beta_{\textnormal{str}}^{\dist}=-2-\gamma+\eta,\qquad \eta>0,
\end{align}
then, \eqref{def-mckean-simple} is strongly well-posed. Indeed, for $k=1,2$, we have
\begin{align*}
    &\|\bb_k(s,\cdot)\ast\mu_s\|_{C^{\frac{2+\gamma}{3}}_{\bx_2}}=\|\bb_k(s,\cdot)\ast\mu_s\|_{B^{\frac{2+\gamma}{3}}_{\infty,\infty,\bx_2}}\stackrel{\eqref{besov-prop-mixed-embedding}}{\leq}C\|\bb_k(s,\cdot)\ast\mu_s\|_{B^{(2+\gamma-\eta,\eta)}_{\infty,\infty,\bx_2,\dist}}\leq C\|\bb_k(s,\cdot)\|_{B^{(\beta_{\textnormal{str}}^{2},\beta_{\textnormal{str}}^{\dist})}_{1,1,\bx_2,\dist}}\|\mu_s\|_{C^{2+\gamma}_{\mathrm{b},\dist}},\quad \forall s\in[0,T],
\end{align*}
with $\beta_{\textnormal{str}}^{2},\beta_{\textnormal{str}}^{\dist}$ satisfying \eqref{def-beta-strong-prf}, and where the last inequality follows from the same reasoning as in the proof of \cite[Lemma 4.7]{hao2023secondorderfractionalmeanfield}, using the commutativity property of the convolution and the definition of the mixed space. Therefore,
\begin{align*}
    \|\bb_k\ast\mu\|_{L^\infty_t(C^{\frac{2+\gamma}{3}}_{\bx_2})}\leq C\|\bb_k\|_{L^\infty_t(B^{(\beta_{\textnormal{str}}^{2},\beta_{\textnormal{str}}^{\dist})}_{1,1,\bx_2,\dist})}\|\mu\|_{L^\infty_t(C^{2+\gamma}_{\mathrm{b},\dist})},
\end{align*}
meaning that the drifts satisfy the additional regularity condition required for strong well-posedness provided by \cite[Theorem 1]{CdRHMChainStrongWP}.

\appendix

\section{Proof of Lemma \ref{lemma-v-contraction}}
\label{appendix-contraction-proof}

Recall that 
\begin{align}
    \label{pde-contraction}
    \begin{dcases}
        \big(\partial_s+\mathcal{L}+(\tilde{\bb}_{1,T}(s,\cdot)\ast u^{(i-1)}_s)(\by)\cdot D_1+\big(-\by_{1}+(\tilde{\bb}_{2,T}(s,\cdot)\ast u^{(i-1)}_s)(\by)\big)\cdot D_2\big)v^{i,i-1}(s,\by)=-f^{i-1,i-2}(s,\by),\\
        v^{i,i-1}(T,\by)=0,
    \end{dcases}
\end{align}
where
\begin{align}
    \label{def-f-iteration}
    f^{i-1,i-2}(s,\by):=\sum_{k=1}^{2}(\tilde{\bb}_{k,T}(s,\cdot)\ast v^{i-1,i-2}_s)(\by)\cdot D_ku^{(i-1)}(s,\by).
\end{align}

To prove Lemma \ref{lemma-v-contraction}, we use the same techniques developed in Section \ref{section-pde-proof-uniform-derivative} for proving Lemma \ref{lemma-D2u-reg}. Thus, to avoid repetition, we refer the reader to Section \ref{section-pde-proof-uniform-derivative} for explanations about off-diagonal and diagonal regimes, the choice of the freezing points, etc.

\vspace{2mm}
\textbf{The Duhamel expansion of $v^{i,i-1}$ and proof of Lemma \ref{lemma-v-contraction}.} We now expand $v^{i,i-1}$ around the density of the process $\tilde{\bX}^{(i)}_s$, and we get the following Duhamel formula for $v^{i,i-1}$:
\begin{align*}
    v^{i,i-1}(t,\bx)&=\int_t^T\int_{\R^{2d}}\tilde{p}^{(i),(\tau,\bXi)}(t,s,\bx,\by)f^{i-1,i-2}(s,\by)d\by ds+\int_t^T \int_{\R^{2d}}\tilde{p}^{(i),(\tau,\bXi)}(t,s,\bx,\by)\big(\mathcal{L}^{(i)}_s-\tilde{\mathcal{L}}^{(i),(\tau,\bXi)}_s\big)v^{i,i-1}(s,\by)d\by ds,
\end{align*}
where $f^{i-1,i-2}$ is defined in \eqref{def-f-iteration}, and $\mathcal{L}^{(i)}_s,\tilde{\mathcal{L}}^{(i),(\tau,\bXi)}_s$ are defined in \eqref{def-L-i}, \eqref{def-L-i-pert} respectively.

\vspace{1mm}

To prove the lemma, we use the objects and notation introduced in Section \ref{section-pde-proof-uniform-derivative}. We are also going to use cancellation properties of the proxy, controls on the covariance matrix, and some other properties of the proxy proved in the mentioned article. The cancellation techniques are proved in \cite[Proposition 5]{chaudruderaynalDegenerateSchauder}. With respect to other properties used, we will refer to the statements in the corresponding literature when needed. Lastly, we mention that $\tilde{p}^{(i),(\tau,\bXi)}(t,s,\bx,\by)$ satisfies the following backward Kolmogorov equation \eqref{pde-limit-proxy-density-i} and the forward Kolmogorov equation \eqref{pde-limit-proxy-density-forward-i}.

\vspace{1mm}

Recalling definition \eqref{def-anisotropic-homogeneous-holder}, it can be seen that when $2+\gamma-\varepsilon>2$, i.e. for $\varepsilon<\gamma$, the desired norm of $v^{i,i-1}$ can controlled in the following way:
\begin{align}
    \label{ineq-v-alpha-2-norm}
    \begin{split}
        \|v^{i,i-1}\|_{L^\infty_t(C^{2+\gamma-\varepsilon}_{\mathrm{b},\dist})}&\leq\sup_{(t,\bx)\in[0,T]\times\R^{2d}}\Big(|v^{i,i-1}(t,\bx)|+|D_{1}v^{i,i-1}(t,\bx)|+|D^2_{1}v^{i,i-1}(t,\bx)|\Big)\\
        &\quad+\sup_{t\in[0,T]}[D^2_{1}v^{i,i-1}(t,\cdot)]_{\gamma-\varepsilon,\dist}+\sup_{(t,\bx_1)\in[0,T]\times\R^d}[v^{i,i-1}(t,\bx_1,\cdot)]_{2+\gamma-\varepsilon,\dist}.
    \end{split}
\end{align}

\paragraph{\textbullet\ Control on the supremum norms.} 
\leavevmode\newline

Recalling the notation for $\Delta_{\bb_k}^{(i)}(s,\btheta^{(i)}_{s,\tau}(\bXi),\by,u^{(i-1)})$, $k=1,2$, introduced in \eqref{def-delta-b_k}, we prove the following auxiliary lemmas.

\begin{lemma}[General control on the non-degenerate perturbation]
    \label{lemma-sup-nondeg-pert}
    For all $i\geq1$, $\bx,\by \in\R^{2d}$, $t,s\in[0,T]$ such that $t<s$, and $\vartheta=(\vartheta_1,\vartheta_2)\in\N^2$ with $0\leq|\vartheta|\leq3$, there exists $C>0$ such that
    \begin{align*}
        &\Big|\int_{\R^{2d}}D^{\vartheta}_{\bx}\tilde{p}^{(i),(\tau,\bXi)}(t,s,\bx,\by)\Delta_{\bb_1}^{(i)}(t,s,\btheta^{(i)}_{s,\tau}(\bXi),\by,u^{(i-1)})\cdot D_1v^{i,i-1}(s,\by)d\by \Big|\Bigg|_{(\tau,\bXi)=(t,\bx)}\\
        &\leq C\|\bb_1\|_{L^\infty_t(B^{\beta_1}_{1,1,\dist})}\|u^{(i-1)}\|_{L^\infty_t(C^{2+\gamma-\varepsilon}_{\mathrm{b},\dist})}\|v^{i,i-1}\|_{L^\infty_t(C^{2+\gamma-\varepsilon}_{\mathrm{b},\dist})}(s-t)^{-\sum_{j=1}^{2}\vartheta_j(j-\frac{1}{2})+\frac{\gamma}{2}}.
    \end{align*}

    \begin{proof}
        Firstly, from \eqref{ineq-kernel-holder-bound}, we have
        \begin{align*}
            |\Delta_{\bb_1}^{(i)}(t,s,\btheta^{(i)}_{s,\tau}(\bXi),\by,u^{(i-1)})|\leq C\|\bb_1\|_{L^\infty_t(B^{\beta_1}_{1,1,\dist})}\|u^{(i-1)}\|_{L^\infty_t(C^{2+\gamma}_{\mathrm{b},\dist})}\dist(\by,\btheta^{(i)}_{s,\tau}(\bXi))^\gamma.
        \end{align*}

        Then, we can write
        \begin{align*}
            &\Big|\int_{\R^{2d}}D^{\vartheta}_{\bx}\tilde{p}^{(i),(\tau,\bXi)}(t,s,\bx,\by)\Delta_{\bb_1}^{(i)}(t,s,\btheta^{(i)}_{s,\tau}(\bXi),\by,u^{(i-1)})\cdot D_1v^{i,i-1}(s,\by)d\by \Big|\Bigg|_{(\tau,\bXi)=(t,\bx)}\\
            &\leq C\|\bb_1\|_{L^\infty_t(B^{\beta_1}_{1,1,\dist})}\|u^{(i-1)}\|_{L^\infty_t(C^{2+\gamma}_{\mathrm{b},\dist})}\|D_1v^{i,i-1}(s,\cdot)\|_{L^\infty}\int_{\R^{2d}}|D^{\vartheta}_{\bx}\tilde{p}^{(i),(\tau,\bXi)}(t,s,\bx,\by)|\dist(\by,\btheta^{(i)}_{s,\tau}(\bXi))^\gamma d\by \Bigg|_{(\tau,\bXi)=(t,\bx)},
        \end{align*}
        and using \eqref{ineq-proxy-smoothing} from Lemma \ref{lemma-gaussian-density-bound}, we derive
        \begin{align*}
            &\Big|\int_{\R^{2d}}D^{\vartheta}_{\bx}\tilde{p}^{(i),(\tau,\bXi)}(t,s,\bx,\by)\Delta_{\bb_1}^{(i)}(t,s,\btheta^{(i)}_{s,\tau}(\bXi),\by,u^{(i-1)})\cdot D_1v^{i,i-1}(s,\by)d\by \Big|\Bigg|_{(\tau,\bXi)=(t,\bx)}\\
            &\leq C\|\bb_1\|_{L^\infty_t(B^{\beta_1}_{1,1,\dist})}\|u^{(i-1)}\|_{L^\infty_t(C^{2+\gamma}_{\mathrm{b},\dist})}\|v^{i,i-1}\|_{L^\infty_t(C^{2+\gamma-\varepsilon}_{\mathrm{b},\dist})}(s-t)^{-\sum_{j=1}^{2}\vartheta_j(j-\frac{1}{2})+\frac{\gamma}{2}}.
        \end{align*}
    \end{proof}
\end{lemma}

\begin{lemma}[General control on the degenerate perturbations]
    \label{lemma-sup-deg-pert}
    For all $i\geq1$, $\bx,\by \in\R^{2d}$, $t,s\in[0,T]$ such that $t<s$, and $\vartheta=(\vartheta_1,\vartheta_2)\in\N^2$ with $0\leq|\vartheta|\leq3$, there exists $C>0$ such that for any $\varepsilon\ll1$,
    \begin{align*}
        &\Big|\int_{\R^{2d}}D^\vartheta_{\bx}\tilde{p}^{(i),(\tau,\bXi)}(t,s,\bx,\by)\Delta_{\bb_2}^{(i)}(s,\btheta^{(i)}_{s,\tau}(\bXi),\by,u^{(i-1)})\cdot D_2v^{i,i-1}(s,\by)d\by \Big|\Bigg|_{(\tau,\bXi)=(t,\bx)}\\
        &\leq C\|\bb_2\|_{L^\infty_t(B^{\beta_k}_{1,1,\dist})}\|u^{(i-1)}\|_{L^\infty_t(C^{2+\gamma}_{\mathrm{b},\dist})}\|v^{i,i-1}\|_{L^\infty_t(C^{2+\gamma-\varepsilon}_{\mathrm{b},\dist})}(s-t)^{-\sum_{j=1}^{2}\vartheta_j(j-\frac{1}{2})+\frac{\gamma-\varepsilon}{2}}.
    \end{align*}

    \begin{proof}
        We integrate by parts recalling that $\bb_k$ are divergence free and we apply Besov duality in the second coordinate: 
        \begin{align*}
            &\Big|\int_{\R^{2d}}D^\vartheta_{\bx}\tilde{p}^{(i),(\tau,\bXi)}(t,s,\bx,\by)\Delta_{\bb_2}^{(i)}(s,\btheta^{(i)}_{s,\tau}(\bXi),\by,u^{(i-1)})\cdot D_2v^{i,i-1}(s,\by)d\by \Big|\Bigg|_{(\tau,\bXi)=(t,\bx)}\\
            &=\Big|\int_{\R^{2d}}D_{\by_2}D^\vartheta_{\bx}\tilde{p}^{(i),(\tau,\bXi)}(t,s,\bx,\by)\otimes\Delta_{\bb_2}^{(i)}(s,\btheta^{(i)}_{s,\tau}(\bXi),\by,u^{(i-1)})v^{i,i-1}(s,\by)d\by \Big|\Bigg|_{(\tau,\bXi)=(t,\bx)}\\
            &\leq\int_{\R^{d}}\Big\|D_{\by_2}D^\vartheta_{\bx}\tilde{p}^{(i),(\tau,\bXi)}(t,s,\bx,\by_1,\cdot)\otimes\Delta_{\bb_2}^{(i)}(t,s,\btheta^{(i)}_{s,\tau}(\bXi),\by_1,\cdot,u^{(i-1)})\Big\|_{B^{-\frac{2+\gamma-\varepsilon}{3}}_{1,1}}\|v^{i,i-1}(s,\by_1,\cdot)\|_{B^{\frac{2+\gamma-\varepsilon}{3}}_{\infty,\infty}}d\by_1\Bigg|_{(\tau,\bXi)=(t,\bx)}.
        \end{align*}

        A control on
        \begin{align*}
            \Big\|D_{\by_2}D^\vartheta_{\bx}\tilde{p}^{(i),(\tau,\bXi)}(t,s,\bx,\by_1,\cdot)\otimes\Delta_{\bb_2}^{(i)}(t,s,\btheta^{(i)}_{s,\tau}(\bXi),\by_1,\cdot,u^{(i-1)})\Big\|_{B^{-\frac{2+\gamma-\varepsilon}{3}}_{1,1}}\Bigg|_{(\tau,\bXi)=(t,\bx)}
        \end{align*}
        is obtained identically to \cite[Lemma 11]{chaudruderaynalDegenerateSchauder} by increasing the Besov regularity by $\frac{\varepsilon}{3}$. We note that this is not a direct consequence of \cite[Lemma 11]{chaudruderaynalDegenerateSchauder} by replacing $\gamma$ with $\gamma-\varepsilon$ because we need to keep the $1+\gamma$ regularity of the drift $\tilde{b}_{2,T}(s,\cdot)\ast u^{(i-1)}_s$ and not $1+\gamma-\varepsilon$. However, this change of regularity only affects the choice of the cutting level in the thermic characterization of Besov norm. Indeed, in this case, denoting here by $\beta_k'$ the constant that is denoted by $\beta_k$ in \cite[Lemma 11, (4.16)]{chaudruderaynalDegenerateSchauder} to avoid confusion with the regularity of the kernel, we will have
        \begin{align*}
            \beta_2'=\frac{3(1+\varepsilon)}{1+\varepsilon-\gamma}.
        \end{align*}

        One can check by direct computations that for small $\varepsilon$, this choice of $\beta_k$ remains suitable. Therefore,
        \begin{align*}
            &\int_{\R^{d}}\Big\|D_{\by_2}D^\vartheta_{\bx}\tilde{p}^{(i),(\tau,\bXi)}(t,s,\bx,\by_1,\cdot)\otimes\Delta_{\bb_2}^{(i)}(t,s,\btheta^{(i)}_{s,\tau}(\bXi),\by_1,\cdot,u^{(i-1)})\Big\|_{B^{-\frac{2+\gamma-\varepsilon}{3}}_{1,1}}\|v^{i,i-1}(s,\by_1,\cdot)\|_{B^{\frac{2+\gamma-\varepsilon}{3}}_{\infty,\infty}}d\by_1\Bigg|_{(\tau,\bXi)=(t,\bx)}\\
            &\leq C\|\bb_k\|_{L^\infty_t(B^{\beta_k}_{1,1,\dist})}\|u^{(i-1)}\|_{L^\infty_t(C^{2+\gamma}_{\mathrm{b},\dist})}\|v^{i,i-1}\|_{L^\infty_t(C^{2+\gamma-\varepsilon}_{\mathrm{b},\dist})}(s-t)^{-\sum_{j=1}^{2}\vartheta_j(j-\frac{1}{2})+\frac{\gamma-\varepsilon}{2}},
        \end{align*}
        and the result follows.
        
    \end{proof}
\end{lemma}

\begin{lemma}(General control on the source term)
    \label{lemma-sup-source}
    For all $i\geq1$, $\bx,\by \in\R^{2d}$, $t,s\in[0,T]$ such that $t<s$, and $\vartheta=(\vartheta_1,\vartheta_2)\in\N^2$ with $1\leq|\vartheta|\leq2$, there exists $C>0$ such that
    \begin{align*}
        &\Big|\int_{\R^{2d}}D^\vartheta_{\bx}\tilde{p}^{(i),(\tau,\bXi)}(t,s,\bx,\by)f^{i-1,i-2}(s,\by)d\by \Big|\Bigg|_{(\tau,\bXi)=(t,\bx)}\\
        &\leq C\sum_{k=1}^{2}\|\bb_k\|_{L^\infty_t(B^{\beta_k}_{1,1,\dist})}\|D_{k}u^{(i-1)}\|_{L^\infty_t(C^{\gamma}_{\mathrm{b},\dist})}\|v^{i-1,i-2}\|_{L^\infty_t(C^{2+\gamma-\varepsilon}_{\mathrm{b},\dist})}(s-t)^{-\sum_{j=1}^{2}\vartheta_j(j-\frac{1}{2})+\frac{\gamma}{2}}.
    \end{align*}
    
    \begin{proof}
        We rewrite the integral in the semigroup form:
        \begin{align*}
            &\Big|\int_{\R^{2d}}D^\vartheta_{\bx}\tilde{p}^{(i),(\tau,\bXi)}(t,s,\bx,\by)f^{i-1,i-2}(s,\by)d\by \Big|\Bigg|_{(\tau,\bXi)=(t,\bx)}\leq\sum_{k=1}^{2}\Big|D^{\vartheta}_{\bx}\tilde{P}^{(i),(\tau,\bXi)}_{t,s}\big((\tilde{\bb}_{k,T}(s,\cdot)\ast v^{i-1,i-2}_s)(\cdot)\cdot D_ku^{(i-1)}(s,\cdot)\big)(\bx)\Big|\Bigg|_{(\tau,\bXi)=(t,\bx)}.
        \end{align*}

        Applying \eqref{ineq-proxy-semigroup-smoothing} from Lemma \ref{lemma-gaussian-density-bound} for $k$ fixed, which requires in particular the regularity of $D_2u^{(i-1)}(s,\cdot)$ when $k=2$, we obtain
        \begin{align*}
            &\Big|D^{\vartheta}_{\bx}\tilde{P}^{(i),(\tau,\bXi)}_{t,s}\big((\tilde{\bb}_{k,T}(s,\cdot)\ast v^{i-1,i-2}_s)(\cdot)\cdot D_ku^{(i-1)}(s,\cdot)\big)(\bx)\Big|\Bigg|_{(\tau,\bXi)=(t,\bx)}\\
            &\leq\|(\tilde{\bb}_{k,T}(s,\cdot)\ast v^{i-1,i-2}_s)(\cdot)\cdot D_ku^{(i-1)}(s,\cdot)\|_{C^{\gamma}_{\dist}}(s-t)^{-\sum_{j=1}^{2}\vartheta_j(j-\frac{1}{2})+\frac{\gamma}{2}}\\
            &\leq C\|\tilde{\bb}_{k,T}(s,\cdot)\ast v^{i-1,i-2}_s\|_{C^{\gamma}_{\mathrm{b},\dist}}\|D_ku^{(i-1)}(s,\cdot)\|_{C^{\gamma}_{\mathrm{b},\dist}}(s-t)^{-\sum_{j=1}^{2}\vartheta_j(j-\frac{1}{2})+\frac{\gamma}{2}}\\
            &\stackrel{\eqref{besov-prop-y-homog-anisotropic}}{\leq} C\|\bb_k\|_{L^\infty_t(B^{\beta_k}_{1,1,\dist})}\|v^{i-1,i-2}\|_{L^\infty_t(C^{2+\gamma-\varepsilon}_{\mathrm{b},\dist})}\|D_ku^{(i-1)}\|_{L^\infty_t(C^{\gamma}_{\mathrm{b},\dist})}(s-t)^{-\sum_{j=1}^{2}\vartheta_j(j-\frac{1}{2})+\frac{\gamma}{2}}.
        \end{align*}

        Note that above, the regularity of $D_{2}u^{(i-1)}$ is guaranteed by Lemma \ref{lemma-D2u-reg} and $\|D_{1}u^{(i-1)}\|_{L^\infty_t(C^{\gamma}_{\mathrm{b},\dist})}$ is simply controlled by $\|u^{(i-1)}\|_{L^\infty_t(C^{2+\gamma}_{\mathrm{b},\dist})}$. Therefore,
        \begin{align*}
            &\Big|\int_{\R^{2d}}D^\vartheta_{\bx}\tilde{p}^{(i),(\tau,\bXi)}(t,s,\bx,\by)f^{i-1,i-2}(s,\by)d\by \Big|\Bigg|_{(\tau,\bXi)=(t,\bx)}\\
            &\leq C\sum_{k=1}^{2}\|\bb_k\|_{L^\infty_t(B^{\beta_k}_{1,1,\dist})}\|D_{k}u^{(i-1)}\|_{L^\infty_t(C^{\gamma}_{\mathrm{b},\dist})}\|v^{i-1,i-2}\|_{L^\infty_t(C^{2+\gamma-\varepsilon}_{\mathrm{b},\dist})}(s-t)^{-\sum_{j=1}^{2}\vartheta_j(j-\frac{1}{2})+\frac{\gamma}{2}}.
        \end{align*}

    \end{proof}
\end{lemma}

We have the following result for the supremum norms of \eqref{ineq-v-alpha-2-norm}.

\begin{lemma}[Control on the supremum norms]
    \label{lemma-v-sup-norms}
    Let $i\geq1$, $\bx\in\R^{2d}$, $t\in[0,T]$ be fixed. There exists $C>0$ such that for any $\varepsilon>0$ small:
    \begin{align*}
        &|v^{i,i-1}(t,\bx)|+|D_{1}v^{i,i-1}(t,\bx)|+|D^2_{1}v^{i,i-1}(t,\bx)|\\
        &\leq C\Big(\sum_{k=1}^{2}\|\bb_k\|_{L^\infty_t(B^{\beta_k}_{1,1,\dist})}\|D_{k}u^{(i-1)}\|_{L^\infty_t(C^{\gamma}_{\mathrm{b},\dist})}\|v^{i-1,i-2}\|_{L^\infty_t(C^{2+\gamma-\varepsilon}_{\mathrm{b},\dist})}\\
        &\quad+\sum_{k=1}^{2}\|\bb_k\|_{L^\infty_t(B^{\beta_k}_{1,1,\dist})}\|u^{(i-1)}\|_{L^\infty_t(C^{\gamma}_{\mathrm{b},\dist})}\|v^{i,i-1}\|_{L^\infty_t(C^{2+\gamma-\varepsilon}_{\mathrm{b},\dist})}\Big)(T-t)^{\frac{\gamma-\varepsilon}{2}}.
    \end{align*}

    \begin{proof}
        Let us handle the term $|D^2_{1}v^{i,i-1}(t,\bx)|$. Using the Duhamel representation, we write
        \begin{align*}
            |D^2_{1}v^{i,i-1}(t,\bx)|&\leq\Big|\int_t^T\int_{\R^{2d}}D^2_{\bx_1}\tilde{p}^{(i),(\tau,\bXi)}(t,s,\bx,\by)f^{i-1,i-2}(s,\by)d\by ds\Big|\\
            &\quad+\sum_{k=1}^{2}\Big|\int_t^T\int_{\R^{2d}}D^2_{\bx_1}\tilde{p}^{(i),(\tau,\bXi)}(t,s,\bx,\by)\Delta_{\bb_k}^{(i)}(s,\btheta^{(i)}_{s,\tau}(\bXi),\by,u^{(i-1)})\cdot D_kv^{i,i-1}(s,\by)d\by ds\Big|.
        \end{align*}

        Then, applying Lemma \ref{lemma-sup-nondeg-pert}, \ref{lemma-sup-deg-pert} and \ref{lemma-sup-source} with $\vartheta=(2,0)$, we obtain
        \begin{align}
            \label{ineq-D2v-1}
            \begin{split}
                |D^2_{1}v^{i,i-1}(t,\bx)|&\leq C\Bigg(\sum_{k=1}^{2}\|\bb_k\|_{L^\infty_t(B^{\beta_k}_{1,1,\dist})}\|D_{k}u^{(i-1)}\|_{L^\infty_t(C^{\gamma}_{\mathrm{b},\dist})}\|v^{i-1,i-2}\|_{L^\infty_t(C^{2+\gamma-\varepsilon}_{\mathrm{b},\dist})}\\
                &\quad+\sum_{k=1}^{2}\|\bb_k\|_{L^\infty_t(B^{\beta_k}_{1,1,\dist})}\|u^{(i-1)}\|_{L^\infty_t(C^{2+\gamma}_{\mathrm{b},\dist})}\|v^{i,i-1}\|_{L^\infty_t(C^{2+\gamma-\varepsilon}_{\mathrm{b},\dist})}\Bigg)\int_t^T(s-t)^{-1+\frac{\gamma-\varepsilon}{2}}ds\\
                &\leq C\Big(\sum_{k=1}^{2}\|\bb_k\|_{L^\infty_t(B^{\beta_k}_{1,1,\dist})}\|D_{k}u^{(i-1)}\|_{L^\infty_t(C^{\gamma}_{\mathrm{b},\dist})}\|v^{i-1,i-2}\|_{L^\infty_t(C^{2+\gamma-\varepsilon}_{\mathrm{b},\dist})}\\
                &\quad+\sum_{k=1}^{2}\|\bb_k\|_{L^\infty_t(B^{\beta_k}_{1,1,\dist})}\|u^{(i-1)}\|_{L^\infty_t(C^{2+\gamma}_{\mathrm{b},\dist})}\|v^{i,i-1}\|_{L^\infty_t(C^{2+\gamma-\varepsilon}_{\mathrm{b},\dist})}\Big)(T-t)^{\frac{\gamma-\varepsilon}{2}}.
            \end{split}
        \end{align}

        The approach for bounding $|D_{1}v^{i,i-1}(t,\bx)|$ stays the same. We apply Lemma \ref{lemma-sup-nondeg-pert}, \ref{lemma-sup-deg-pert} and \ref{lemma-sup-source} with $\vartheta=(1,0)$:
        \begin{align*}
            &|D_{1}v^{i,i-1}(t,\bx)|\\
            &\leq\Big|\int_t^T\int_{\R^{2d}}D_{\bx_1}\tilde{p}^{(i),(\tau,\bXi)}(t,s,\bx,\by)f^{i-1,i-2}(s,\by)d\by ds\Big|\\
            &\quad+\sum_{k=1}^{2}\Big|\int_t^T\int_{\R^{2d}}D_{\bx_1}\tilde{p}^{(i),(\tau,\bXi)}(t,s,\bx,\by)\Delta_{\bb_k}^{(i)}(s,\btheta^{(i)}_{s,\tau}(\bXi),\by,u^{(i-1)})\cdot D_kv^{i,i-1}(s,\by)d\by ds\Big|\\
            &\leq C\Bigg(\sum_{k=1}^{2}\|\bb_k\|_{L^\infty_t(B^{\beta_k}_{1,1,\dist})}\|D_{k}u^{(i-1)}\|_{L^\infty_t(C^{\gamma}_{\mathrm{b},\dist})}\|v^{i-1,i-2}\|_{L^\infty_t(C^{2+\gamma-\varepsilon}_{\mathrm{b},\dist})}\\
            &\quad+\sum_{k=1}^{2}\|\bb_k\|_{L^\infty_t(B^{\beta_k}_{1,1,\dist})}\|u^{(i-1)}\|_{L^\infty_t(C^{2+\gamma}_{\mathrm{b},\dist})}\|v^{i,i-1}\|_{L^\infty_t(C^{2+\gamma-\varepsilon}_{\mathrm{b},\dist})}\Bigg)\int_t^T(s-t)^{-\frac{1}{2}+\frac{\gamma-\varepsilon}{2}}ds\\
            &=C\Big(\sum_{k=1}^{2}\|\bb_k\|_{L^\infty_t(B^{\beta_k}_{1,1,\dist})}\|D_{k}u^{(i-1)}\|_{L^\infty_t(C^{\gamma}_{\mathrm{b},\dist})}\|v^{i-1,i-2}\|_{L^\infty_t(C^{2+\gamma-\varepsilon}_{\mathrm{b},\dist})}\\
        &\quad+\sum_{k=1}^{2}\|\bb_k\|_{L^\infty_t(B^{\beta_k}_{1,1,\dist})}\|u^{(i-1)}\|_{L^\infty_t(C^{2+\gamma}_{\mathrm{b},\dist})}\|v^{i,i-1}\|_{L^\infty_t(C^{2+\gamma-\varepsilon}_{\mathrm{b},\dist})}\Big)(T-t)^{\frac{1}{2}+\frac{\gamma-\varepsilon}{2}}.
        \end{align*}

        The control on $|v^{i,i-1}(t,\bx)|$ is trivial.

    \end{proof}

\end{lemma}

\paragraph{\textbullet\ Control on the Hölder moduli.} 
\leavevmode\newline

The following Lemma is controls on the Hölder norms in \eqref{ineq-v-alpha-2-norm}. 

\begin{lemma}
    \label{lemma-v-holder-moduli}
    Let $c_0\in(0,1)$ be fixed. For $\varepsilon\ll1$, there exists $C>0$ such that
    \begin{align}
        \label{ineq-D2v-1-full-holder-final}
        \begin{split}
            &\sup_{t\in[0,T]}[D^2_{1}v^{i,i-1}(t,\cdot)]_{\gamma-\varepsilon,\dist}+\sup_{(t,\bx_1)\in[0,T]\times\R^d}[v^{i,i-1}(t,\bx_1,\cdot)]_{2+\gamma-\varepsilon,\dist}\\
            &\leq C\Bigg(c_0^{-\frac{3}{2}+\frac{\gamma-\varepsilon}{2}}+c_0^{1-\frac{\varepsilon}{2}}\Big(\sum_{k=1}^{2}\|\bb_k\|_{L^\infty_t(B^{\beta_k}_{1,1,\dist})}\Big)^{\gamma}\|u^{(i-1)}\|_{L^\infty_t(C^{2+\gamma}_{\mathrm{b},\dist})}^{\gamma}\Bigg)\\
            &\quad\cdot\sum_{k=1}^{2}\|\bb_k\|_{L^\infty_t(B^{\beta_k}_{1,1,\dist})}\|D_{k}u^{(i-1)}\|_{L^\infty_t(C^{\gamma}_{\mathrm{b},\dist})}\|v^{i-1,i-2}\|_{L^\infty_t(C^{2+\gamma-\varepsilon}_{\mathrm{b},\dist})}T^{\frac{\varepsilon}{2}}\\
            &\quad+C\Big(c_0^{-\frac{3}{2}+\frac{\gamma-\varepsilon}{2}}+c_0^{\frac{\gamma-\varepsilon}{2}}\Big)\sum_{k=1}^{2}\|\bb_k\|_{L^\infty_t(B^{\beta_k}_{1,1,\dist})}\|u^{(i-1)}\|_{L^\infty_t(C^{2+\gamma}_{\mathrm{b},\dist})}\|v^{i,i-1}\|_{L^\infty_t(C^{2+\gamma-\varepsilon}_{\mathrm{b},\dist})}\\
            &\quad+C\Bigg[c_0^{1-\frac{\varepsilon}{2}}\sum_{k=1}^{2}\|\bb_k\|_{L^\infty_t(B^{\beta_k}_{1,1,\dist})}\|u^{(i-1)}\|_{L^\infty_t(C^{2+\gamma}_{\mathrm{b},\dist})}T^{\frac{\varepsilon}{2}}\\
            &\quad+Cc_0^{\frac{\gamma-\varepsilon}{3}}\Bigg(1+\Big(\sum_{k=1}^{2}\|\bb_k\|_{L^\infty_t(B^{\beta_k}_{1,1,\dist})}\Big)^{\gamma-\varepsilon}\|u^{(i-1)}\|_{L^\infty_t(C^{2+\gamma}_{\mathrm{b},\dist})}^{\gamma-\varepsilon}\Bigg)\Bigg]\|v^{i,i-1}\|_{L^\infty_t(C^{2+\gamma-\varepsilon}_{\dist ,\mathrm{b}})}.
        \end{split}
    \end{align}

\end{lemma}

Above, we keep all the dependencies on the previous iteration $u^{(i-1)}$ for the sake of precision. However, thanks to Lemma \ref{lemma-u-reg}, we know that $\sum_{k=1}^{2}\|\bb_k\|_{L^\infty_t(B^{\beta_k}_{1,1,\dist})}\|u^{(i-1)}\|_{L^\infty_t(C^{2+\gamma}_{\mathrm{b},\dist})}$ is uniformly small, in particular, smaller than one, and so this dependency can be eventually dropped in \eqref{ineq-D2v-1-full-holder-final}.

\vspace{1mm}

Note that from Lemma \ref{lemma-v-sup-norms} and Lemma \ref{lemma-v-holder-moduli}, we can derive a final estimate on the norms \eqref{ineq-v-alpha-2-norm}. Indeed, thanks to the smallness condition on $\sum_{k=1}^{2}\|\bb_k\|_{L^\infty_t(B^{\beta_k}_{1,1,\dist})}\|\mu_0\|_{C^{2+\gamma}_{\mathrm{b},\dist}}$ derived in Lemma \ref{lemma-u-reg}, the terms can be circularized. We devote the rest of this subsection to proving this lemma.

\leavevmode\newline
\textbf{Control on $[D^2_{1}v^{i,i-1}(t,\cdot)]_{\gamma-\varepsilon,\dist}$.} 

\vspace{1mm}
\textbf{$\blacktriangleright$} Consider the globally off-diagonal regime, i.e. when $T-t<c_0\dist(\bx,\bx')^2$. From the Duhamel formula, we have
\begin{align*}
    \begin{split}
    &|D^2_{1}v^{i,i-1}(t,\bx)-D^2_{1}v^{i,i-1}(t,\bx')|\\
    &\leq\Big|\int_t^T\int_{\R^{2d}}\big(D^2_{\bx_1}\tilde{p}^{(i),(\tau,\bXi)}(t,s,\bx,\by)-D^2_{\bx_1}\tilde{p}^{(i),(\tau,\bXi')}(t,s,\bx',\by)\big)f^{i-1,i-2}(s,\by)d\by ds\Big|\Bigg|_{(\tau,\bXi,\bXi')=(t,\bx,\bx')}\\
    &\quad+\Big|\int_t^T \int_{\R^{2d}}D^2_{\bx_1}\tilde{p}^{(i),(\tau,\bXi)}(t,s,\bx,\by)\big(\mathcal{L}^{(i)}_s-\tilde{\mathcal{L}}^{(i),(\tau,\bXi)}_s\big)v^{i,i-1}(s,\by)d\by ds\Big|\Bigg|_{(\tau,\bXi)=(t,\bx)}\\
    &\quad+\Big|\int_t^T \int_{\R^{2d}}D^2_{\bx_1}\tilde{p}^{(i),(\tau,\bXi')}(t,s,\bx',\by)\big(\mathcal{L}^{(i)}_s-\tilde{\mathcal{L}}^{(i),(\tau,\bXi')}_s\big)v^{i,i-1}(s,\by)d\by ds\Big|\Bigg|_{(\tau,\bXi')=(t,\bx')}.
    \end{split}
\end{align*}

In this regime, we simply use the triangle inequality and Lemma \ref{lemma-sup-source} with $\vartheta=(2,0)$ for the source term:
\begin{align}
    \label{ineq-D2v-1-source-off-diag}
    \begin{split}
        &\Big|\int_t^T\int_{\R^{2d}}\big(D^2_{\bx_1}\tilde{p}^{(i),(\tau,\bXi)}(t,s,\bx,\by)-D^2_{\bx_1}\tilde{p}^{(i),(\tau,\bXi')}(t,s,\bx',\by)\big)f^{i-1,i-2}(s,\by)d\by ds\Big|\Bigg|_{(\tau,\bXi,\bXi')=(t,\bx,\bx')}\\
        &\leq\Big|\int_t^T\int_{\R^{2d}}D^2_{\bx_1}\tilde{p}^{(i),(\tau,\bXi)}(t,s,\bx,\by)f^{i-1,i-2}(s,\by)d\by ds\Big|\Bigg|_{(\tau,\bXi)=(t,\bx)}\\
        &\quad+\Big|\int_t^T\int_{\R^{2d}}D^2_{\bx_1}\tilde{p}^{(i),(\tau,\bXi')}(t,s,\bx',\by)f^{i-1,i-2}(s,\by)d\by ds\Big|\Bigg|_{(\tau,\bXi')=(t,\bx')}\\
        &\leq 2C\sum_{k=1}^{2}\|\bb_k\|_{L^\infty_t(B^{\beta_k}_{1,1,\dist})}\|D_{k}u^{(i-1)}\|_{L^\infty_t(C^{\gamma}_{\mathrm{b},\dist})}\|v^{i-1,i-2}\|_{L^\infty_t(C^{2+\gamma-\varepsilon}_{\mathrm{b},\dist})}(T-t)^{\frac{\gamma}{2}}\\
        &\leq 2Cc_0^{\frac{\gamma-\varepsilon}{2}}\sum_{k=1}^{2}\|\bb_k\|_{L^\infty_t(B^{\beta_k}_{1,1,\dist})}\|D_{k}u^{(i-1)}\|_{L^\infty_t(C^{\gamma}_{\mathrm{b},\dist})}\|v^{i-1,i-2}\|_{L^\infty_t(C^{2+\gamma-\varepsilon}_{\mathrm{b},\dist})}\dist(\bx,\bx')^{\gamma-\varepsilon}(T-t)^{\frac{\varepsilon}{2}}.
    \end{split}
\end{align}

Note that we made appear the small time $(T-t)^{\frac{\varepsilon}{2}}$ by reducing the spatial regularity by $\varepsilon$. Similarly, we apply Lemma \ref{lemma-sup-nondeg-pert} and \ref{lemma-sup-deg-pert} to the perturbation non-degenerate and degenerate terms respectively:
\begin{align*}
    &\Big|\int_t^T \int_{\R^{2d}}D^2_{\bx_1}\tilde{p}^{(i),(\tau,\bXi)}(t,s,\bx,\by)\big(\mathcal{L}^{(i)}_s-\tilde{\mathcal{L}}^{(i),(\tau,\bXi)}_s\big)v^{i,i-1}(s,\by)d\by ds\Big|\Bigg|_{(\tau,\bXi)=(t,\bx)}\\
    &\quad+\Big|\int_t^T \int_{\R^{2d}}D^2_{\bx_1}\tilde{p}^{(i),(\tau,\bXi')}(t,s,\bx',\by)\big(\mathcal{L}^{(i)}_s-\tilde{\mathcal{L}}^{(i),(\tau,\bXi')}_s\big)v^{i,i-1}(s,\by)d\by ds\Big|\Bigg|_{(\tau,\bXi')=(t,\bx')}\\
    &\leq 2C\sum_{k=1}^{2}\|\bb_k\|_{L^\infty_t(B^{\beta_k}_{1,1,\dist})}\|u^{(i-1)}\|_{L^\infty_t(C^{2+\gamma}_{\mathrm{b},\dist})}\|v^{i,i-1}\|_{L^\infty_t(C^{2+\gamma-\varepsilon}_{\mathrm{b},\dist})}(T-t)^{\frac{\gamma-\varepsilon}{2}}\\
    &\leq 2Cc_0^{\frac{\gamma-\varepsilon}{2}}\sum_{k=1}^{2}\|\bb_k\|_{L^\infty_t(B^{\beta_k}_{1,1,\dist})}\|u^{(i-1)}\|_{L^\infty_t(C^{2+\gamma}_{\mathrm{b},\dist})}\|v^{i,i-1}\|_{L^\infty_t(C^{2+\gamma-\varepsilon}_{\mathrm{b},\dist})}\dist(\bx,\bx')^{\gamma-\varepsilon}.
\end{align*}

Therefore, in the off-diagonal regime, we obtain
\begin{align}
    \label{ineq-D2v-1-off-diag-final}
    \begin{split}
        &\sup_{\stackrel{(t,\bx,\bx')\in[0,T]\times\R^{2d}\times\R^{2d}:}{T-t<c_0\dist(\bx,\bx')^2}}|D^2_{1}v^{i,i-1}(t,\bx)-D^2_{1}v^{i,i-1}(t,\bx')|\dist(\bx,\bx')^{-(\gamma-\varepsilon)}\\
        &\leq Cc_0^{\frac{\gamma-\varepsilon}{2}}\Bigg(\sum_{k=1}^{2}\|\bb_k\|_{L^\infty_t(B^{\beta_k}_{1,1,\dist})}\|D_{k}u^{(i-1)}\|_{L^\infty_t(C^{\gamma}_{\mathrm{b},\dist})}\|v^{i-1,i-2}\|_{L^\infty_t(C^{2+\gamma-\varepsilon}_{\mathrm{b},\dist})}T^{\frac{\varepsilon}{2}}\\
        &\quad+\sum_{k=1}^{2}\|\bb_k\|_{L^\infty_t(B^{\beta_k}_{1,1,\dist})}\|u^{(i-1)}\|_{L^\infty_t(C^{2+\gamma}_{\mathrm{b},\dist})}\|v^{i,i-1}\|_{L^\infty_t(C^{2+\gamma-\varepsilon}_{\mathrm{b},\dist})}\Bigg).
    \end{split}
\end{align}

Note that as always we obtained a small constant $c_0^{\frac{\gamma-\varepsilon}{2}}$ in the above expression, which is natural for the off-diagonal regime.

\vspace{1mm}
\textbf{$\blacktriangleright$} Now, let us handle the global diagonal regime, i.e. when $T-t\geq c_0\dist(\bx,\bx')^2$. The analysis is similar to that in \cite{chaudruderaynalDegenerateSchauder} and of Section \ref{section-pde-proof-uniform-derivative}. Let $t_0\in[t,T]$ be the cutting time when the freezing point $\bXi'$ changes into $\tilde{\bXi}'$:
\begin{align*}
    t_0=\big(t+c_0\dist(\bx,\bx')^2\big)\wedge T.
\end{align*}

Similarly to \eqref{def-Dnu-x'}, write
\begin{align}
    \label{def-u-x'}
    \begin{split}
    &v^{i,i-1}(t,\bx')\\
    &=\int_t^{t_0}\int_{\R^{2d}}\tilde{p}^{(i),(\tau,\bXi')}(t,s,\bx',\by)f^{i-1,i-2}(s,\by)d\by ds+\int_{t_0}^T\int_{\R^{2d}}\tilde{p}^{(i),(\tau,\tilde{\bXi}')}(t,s,\bx',\by)f^{i-1,i-2}(s,\by)d\by ds\\
    &\quad+\int_{\R^{2d}}\big(\tilde{p}^{(i),(\tau,\bXi')}(t,t_0,\bx',\by)-\tilde{p}^{(i),(\tau,\tilde{\bXi}')}(t,t_0,\bx',\by)\big)v^{i,i-1}(t_0,\by)d\by \\
    &\quad+\int_t^{t_0} \int_{\R^{2d}}\tilde{p}^{(i),(\tau,\bXi')}(t,s,\bx,\by)\big(\mathcal{L}^{(i)}_s-\tilde{\mathcal{L}}^{(i),(\tau,\bXi')}_s\big)v^{i,i-1}(s,\by)d\by ds\\
    &\quad+\int_{t_0}^T \int_{\R^{2d}}\tilde{p}^{(i),(\tau,\tilde{\bXi}')}(t,s,\bx,\by)\big(\mathcal{L}^{(i)}_s-\tilde{\mathcal{L}}^{(i),(\tau,\tilde{\bXi}')}_s\big)v^{i,i-1}(s,\by)d\by ds.
    \end{split}
\end{align}

This follows from the Duhamel formula and splitting the time interval into $[t,t_0]$ and $[t_0,T]$. Then, the difference in the Hölder modulus of the second order derivative in $x_1$ is written as follows:
\begin{align}
    \label{ineq-D2-v-difference}
    \begin{split}
        &|D^2_{1}v^{i,i-1}(t,\bx)-D^2_{1}v^{i,i-1}(t,\bx')|\\
        &\leq|D^{2}_{\bx_1}\Delta_\text{source-off-diag}^{\bXi,\bXi'}(t,t_0,\bx,\bx')|+|D^{2}_{\bx_1}\Delta_\text{source-diag}^{\bXi,\tilde{\bXi}'}(t_0,T,\bx,\bx')|+|D^{2}_{\bx_1}\Delta_\text{discont}^{\bXi',\tilde{\bXi}'}(t,t_0,\bx')|\\
        &\quad+|D^{2}_{\bx_1}\Delta_\text{pert-off-diag}^{\bXi,\bXi'}(t,t_0,\bx,\bx')|+|D^{2}_{\bx_1}\Delta_\text{pert-diag}^{\bXi,\tilde{\bXi}'}(t_0,T,\bx,\bx')|
    \end{split}
\end{align}
with the following notations:
\begin{itemize}
    \item The source term in the local off-diagonal regime is defined as
    \begin{align*}
        &D^{2}_{\bx_1}\Delta_\text{source-off-diag}^{\bXi,\bXi'}(t,t_0,\bx,\bx'):=\int_t^{t_0}\int_{\R^{2d}}\big( D^{2}_{\bx_1}\tilde{p}^{(i),(\tau,\bXi)}(t,s,\bx,\by)- D^{2}_{\bx_1}\tilde{p}^{(i),(\tau,\bXi')}(t,s,\bx',\by)\big)f^{i-1,i-2}(s,\by)d\by ds,
    \end{align*}
    \item The source term in the local diagonal regime is defined as
    \begin{align*}
        &D^{2}_{\bx_1}\Delta_\text{source-diag}^{\bXi,\tilde{\bXi}'}(t_0,T,\bx,\bx'):=\int_{t_0}^{T}\int_{\R^{2d}}\big( D^{2}_{\bx_1}\tilde{p}^{(i),(\tau,\bXi)}(t,s,\bx,\by)- D^{2}_{\bx_1}\tilde{p}^{(i),(\tau,\tilde{\bXi}')}(t,s,\bx',\by)\big)f^{i-1,i-2}(s,\by)d\by ds,
    \end{align*}
    \item The discontinuity term writes as
    \begin{align*}
        D^{2}_{\bx_1}\Delta_\text{discont}^{\bXi',\tilde{\bXi}'}(t,t_0,\bx'):=\int_{\R^{2d}}\big( D^{2}_{\bx_1}\tilde{p}^{(i),(\tau,\bXi')}(t,t_0,\bx',\by)- D^{2}_{\bx_1}\tilde{p}^{(i),(\tau,\tilde{\bXi}')}(t,t_0,\bx',\by)\big)v^{i,i-1}(t_0,\by)d\by,
    \end{align*}
    \item The perturbation term in the global off-diagonal regime is defined as
    \begin{align*}
        D^{2}_{\bx_1}\Delta_\text{pert-off-diag}^{\bXi,\bXi'}(t,t_0,\bx,\bx')&:=\Big[\int_t^{t_0}\int_{\R^{2d}} D^{2}_{\bx_1}\tilde{p}^{(i),(\tau,\bXi)}(t,s,\bx,\by)\Delta_{\bb_1}^{(i)}(t,s,\btheta^{(i)}_{s,\tau}(\bXi),\by,u^{(i-1)})\cdot D_1v^{i,i-1}(s,\by)d\by ds\\
        &\quad-\int_t^{t_0}\int_{\R^{2d}} D^{2}_{\bx_1}\tilde{p}^{(i),(\tau,\bXi')}(t,s,\bx',\by)\Delta_{\bb_1}^{(i)}(t,s,\btheta^{(i)}_{s,\tau}(\bXi'),\by,u^{(i-1)})\cdot D_1v^{i,i-1}(s,\by)d\by ds\Big]\\
        &\quad+\Big[\int_t^{t_0}\int_{\R^{2d}} D^{2}_{\bx_1}\tilde{p}^{(i),(\tau,\bXi)}(t,s,\bx,\by)\Delta_{\bb_2}^{(i)}(s,\btheta^{(i)}_{s,\tau}(\bXi),\by,u^{(i-1)})\cdot D_2v^{i,i-1}(s,\by)d\by ds\\
        &\quad-\int_t^{t_0}\int_{\R^{2d}} D^{2}_{\bx_1}\tilde{p}^{(i),(\tau,\bXi')}(t,s,\bx',\by)\Delta_{\bb_2}^{(i)}(t,s,\btheta^{(i)}_{s,\tau}(\bXi'),\by,u^{(i-1)})\cdot D_2v^{i,i-1}(s,\by)d\by ds\Big]\\
        &=:D^{2}_{\bx_1}\Delta_\text{pert-off-diag-nondeg}^{\bXi,\bXi'}(t,t_0,\bx,\bx')+D^{2}_{\bx_1}\Delta_\text{pert-off-diag-deg}^{\bXi,\bXi'}(t,t_0,\bx,\bx'),
    \end{align*}
    \item The perturbation term in the global diagonal regime is defined as
    \begin{align*}
        D^{2}_{\bx_1}\Delta_\text{pert-diag}^{\bXi,\tilde{\bXi}'}(t_0,T,\bx,\bx')&:=\Big[\int_{t_0}^T\int_{\R^{2d}} D^{2}_{\bx_1}\tilde{p}^{(i),(\tau,\bXi)}(t,s,\bx,\by)\Delta_{\bb_1}^{(i)}(t,s,\btheta^{(i)}_{s,\tau}(\bXi),\by,u^{(i-1)})\cdot D_1v^{i,i-1}(s,\by)d\by ds\\
        &\quad-\int_{t_0}^T\int_{\R^{2d}} D^{2}_{\bx_1}\tilde{p}^{(i),(\tau,\tilde{\bXi}')}(t,s,\bx',\by)\Delta_{\bb_1}^{(i)}(t,s,\btheta^{(i)}_{s,\tau}(\tilde{\bXi}'),\by,u^{(i-1)})\cdot D_1v^{i,i-1}(s,\by)d\by ds\Big]\\
        &\quad+\Big[\int_{t_0}^T\int_{\R^{2d}} D^{2}_{\bx_1}\tilde{p}^{(i),(\tau,\bXi)}(t,s,\bx,\by)\Delta_{\bb_2}^{(i)}(s,\btheta^{(i)}_{s,\tau}(\bXi),\by,u^{(i-1)})\cdot D_2v^{i,i-1}(s,\by)d\by ds\\
        &\quad-\int_{t_0}^T\int_{\R^{2d}} D^{2}_{\bx_1}\tilde{p}^{(i),(\tau,\tilde{\bXi}')}(t,s,\bx',\by)\Delta_{\bb_2}^{(i)}(t,s,\btheta^{(i)}_{s,\tau}(\tilde{\bXi}'),\by,u^{(i-1)})\cdot D_2v^{i,i-1}(s,\by)d\by ds\Big]\\
        &=:D^{2}_{\bx_1}\Delta_\text{pert-diag-deg}^{\bXi,\tilde{\bXi}'}(t_0,T,\bx,\bx')+D^{2}_{\bx_1}\Delta_\text{pert-diag-nondeg}^{\bXi,\tilde{\bXi}'}(t_0,T,\bx,\bx').
    \end{align*}
\end{itemize}

\quad\textbf{Control on $D^{2}_{\bx_1}\Delta_\text{source-off-diag}^{\bXi,\bXi'}(t,t_0,\bx,\bx')$.} The local off-diagonal source term is handled identically to the globally off-diagonal source term \eqref{ineq-D2v-1-source-off-diag} up to the change of the final time from $T$ to $t_0$ and using $t_0-t=c_0\dist(\bx,\bx')^{2}$:
\begin{align*}
    &|D^{2}_{\bx_1}\Delta_\text{source-off-diag}^{\bXi,\bXi'}(t,t_0,\bx,\bx')|\leq\Big|\int_t^{t_0}\int_{\R^{2d}}D^{2}_{\bx_1}\tilde{p}^{(i),(\tau,\bXi)}(t,s,\bx,\by)f^{i-1,i-2}(s,\by)d\by ds\Big|\Bigg|_{(\tau,\bXi)=(t,\bx)}\\
    &\quad+\Big|\int_t^{t_0}\int_{\R^{2d}}D^{2}_{\bx_1}\tilde{p}^{(i),(\tau,\bXi')}(t,s,\bx',\by)f^{i-1,i-2}(s,\by)d\by ds\Big|\Bigg|_{(\tau,\bXi')=(t,\bx')}\\
    &\leq 2C\sum_{k=1}^{2}\|\bb_k\|_{L^\infty_t(B^{\beta_k}_{1,1,\dist})}\|D_{k}u^{(i-1)}\|_{L^\infty_t(C^{\gamma}_{\mathrm{b},\dist})}\|v^{i-1,i-2}\|_{L^\infty_t(C^{2+\gamma-\varepsilon}_{\mathrm{b},\dist})}(t_0-t)^{\frac{\gamma}{2}}\\
    &=2Cc_0^{\frac{\gamma-\varepsilon}{2}}\sum_{k=1}^{2}\|\bb_k\|_{L^\infty_t(B^{\beta_k}_{1,1,\dist})}\|D_{k}u^{(i-1)}\|_{L^\infty_t(C^{\gamma}_{\mathrm{b},\dist})}\|v^{i-1,i-2}\|_{L^\infty_t(C^{2+\gamma-\varepsilon}_{\mathrm{b},\dist})}\dist(\bx,\bx')^{\gamma-\varepsilon}(T-t)^{\frac{\varepsilon}{2}},
\end{align*}
Therefore,
\begin{align}
    \label{ineq-D2v-1-source-loc-off-diag-final}
    \begin{split}
        &\sup_{\stackrel{(t,\bx,\bx')\in[0,T]\times\R^{2d}\times\R^{2d}:}{T-t\geq c_0\dist(\bx,\bx')^2}}|D^{2}_{\bx_1}\Delta_\text{source-off-diag}^{\bXi,\bXi'}(t,t_0,\bx,\bx')|\dist(\bx,\bx')^{-(\gamma-\varepsilon)}\\
        &\leq Cc_0^{\frac{\gamma-\varepsilon}{2}}\sum_{k=1}^{2}\|\bb_k\|_{L^\infty_t(B^{\beta_k}_{1,1,\dist})}\|D_{k}u^{(i-1)}\|_{L^\infty_t(C^{\gamma}_{\mathrm{b},\dist})}\|v^{i-1,i-2}\|_{L^\infty_t(C^{2+\gamma-\varepsilon}_{\mathrm{b},\dist})}T^{\frac{\varepsilon}{2}}.
    \end{split}
\end{align}

\quad\textbf{Control on $D^{2}_{\bx_1}\Delta_\text{source-diag}^{\bXi,\tilde{\bXi}'}(t_0,T,\bx,\bx')$.} Recall first that from \eqref{def-f-iteration},
\begin{align}
    \label{ineq-f-holder-bound}
    \|f^{i-1,i-2}\|_{L^\infty_t(C^{\gamma}_{\dist})}\leq C\sum_{k=1}^{2}\|\bb_k\|_{L^\infty_t(B^{\beta_k}_{1,1,\dist})}\|D_ku^{(i-1)}\|_{L^\infty_t(C^{\gamma}_{\mathrm{b},\dist})}\|v^{i-1,i-2}\|_{L^\infty_t(C^{2+\gamma-\varepsilon}_{\mathrm{b},\dist})}.
\end{align} 

We use the Taylor expansion, the cancellation argument (see \cite[Proposition 5]{chaudruderaynalDegenerateSchauder}), \eqref{ineq-proxy-smoothing} from Lemma \ref{lemma-gaussian-density-bound} and \eqref{ineq-f-holder-bound}:
\begin{align*}
    &\Big|\int_{t_0}^{T}\int_{\R^{2d}}\big(D^{2}_{\bx_1}\tilde{p}^{(i),(\tau,\bXi)}(t,s,\bx,\by)-D^{2}_{\bx_1}\tilde{p}^{(i),(\tau,\tilde{\bXi}')}(t,s,\bx',\by)\big)f^{i-1,i-2}(s,\by)d\by ds\Big|\Bigg|_{(\tau,\bXi,\tilde{\bXi}')=(t,\bx,\bx)}\\
    &=\Big|\int_{t_0}^{T}\int_{\R^{2d}}\int_0^1DD^{2}_{\bx_1}\tilde{p}^{(i),(\tau,\bXi)}(t,s,\bx+\lambda(\bx'-\bx),\by)\cdot(\bx'-\bx)f^{i-1,i-2}(s,\by)d\lambda d\by ds\Big|\Bigg|_{(\tau,\bXi)=(t,\bx)}\\
    &=\Big|\int_{t_0}^{T}\int_{\R^{2d}}\int_0^1DD^{2}_{\bx_1}\tilde{p}^{(i),(\tau,\bXi)}(t,s,\bx+\lambda(\bx'-\bx),\by)\cdot(\bx'-\bx)\big(f^{i-1,i-2}(s,\by)-f^{i-1,i-2}(s,\bm^{(i),(\tau,\bXi)}_{s,t}(\bx+\lambda(\bx'-\bx)))\big)d\lambda d\by ds\Big|\Bigg|_{(\tau,\bXi)=(t,\bx)}\\
    &\leq \sum_{j=1}^{2}|\bx'_j-\bx_j|\int_{t_0}^{T}\|f^{i-1,i-2}(s,\cdot)\|_{C^\gamma_{\dist}}\int_0^1\int_{\R^{2d}}|D_{\bx_j}D^{2}_{\bx_1}\tilde{p}^{(i),(\tau,\bXi)}(t,s,\bx+\lambda(\bx'-\bx),\by)|\dist(\by,\bm^{(i),(\tau,\bXi)}_{s,t}(\bx+\lambda(\bx'-\bx)))^{\gamma}d\by d\lambda ds\Bigg|_{(\tau,\bXi)=(t,\bx)}\\
    &\leq C\sum_{k=1}^{2}\|\bb_k\|_{L^\infty_t(B^{\beta_k}_{1,1,\dist})}\|D_ku^{(i-1)}\|_{L^\infty_t(C^{\gamma}_{\mathrm{b},\dist})}\|v^{i-1,i-2}\|_{L^\infty_t(C^{2+\gamma-\varepsilon}_{\mathrm{b},\dist})}\sum_{j=1}^{2}|\bx'_j-\bx_j|\int_{t_0}^{T}(s-t)^{-1-(j-\frac{1}{2})+\frac{\gamma}{2}}ds\\
    &\leq C\sum_{k=1}^{2}\|\bb_k\|_{L^\infty_t(B^{\beta_k}_{1,1,\dist})}\|D_ku^{(i-1)}\|_{L^\infty_t(C^{\gamma}_{\mathrm{b},\dist})}\|v^{i-1,i-2}\|_{L^\infty_t(C^{2+\gamma-\varepsilon}_{\mathrm{b},\dist})}\sum_{j=1}^{2}|\bx'_j-\bx_j|(t_0-t)^{-(j-\frac{1}{2})+\frac{\gamma}{2}}.
\end{align*}

Using \eqref{ineq-diag-space-time-bound-2} with $\eta=\gamma-\varepsilon$ for the last sum above, we conclude
\begin{align*}
    &|D^{2}_{\bx_1}\Delta_\text{source-diag}^{\bXi,\tilde{\bXi}'}(t_0,T,\bx,\bx')|\\
    &\leq Cc_0^{-\frac{3}{2}+\frac{\gamma-\varepsilon}{2}}\sum_{k=1}^{2}\|\bb_k\|_{L^\infty_t(B^{\beta_k}_{1,1,\dist})}\|D_ku^{(i-1)}\|_{L^\infty_t(C^{2+\gamma}_{\mathrm{b},\dist})}\|v^{i-1,i-2}\|_{L^\infty_t(C^{2+\gamma-\varepsilon}_{\mathrm{b},\dist})}\dist(\bx,\bx')^{\gamma-\varepsilon}(T-t)^{\frac{\varepsilon}{2}},
\end{align*}
and
\begin{align}
    \label{ineq-D2v-1-source-loc-diag-final}
    \begin{split}
        &\sup_{\stackrel{(t,\bx,\bx')\in[0,T]\times\R^{2d}\times\R^{2d}:}{T-t\geq c_0\dist(\bx,\bx')^2}}|D^{2}_{\bx_1}\Delta_\text{source-diag}^{\bXi,\tilde{\bXi}'}(t_0,T,\bx,\bx')|\dist(\bx,\bx')^{-(\gamma-\varepsilon)}\\
        &\leq Cc_0^{-\frac{3}{2}+\frac{\gamma-\varepsilon}{2}}\sum_{k=1}^{2}\|\bb_k\|_{L^\infty_t(B^{\beta_k}_{1,1,\dist})}\|D_ku^{(i-1)}\|_{L^\infty_t(C^{\gamma}_{\mathrm{b},\dist})}\|v^{i-1,i-2}\|_{L^\infty_t(C^{2+\gamma-\varepsilon}_{\mathrm{b},\dist})}T^{\frac{\varepsilon}{2}}.
    \end{split}
\end{align}

\quad\textbf{Control on $D^{2}_{\bx_1}\Delta_\text{pert-off-diag}^{\bXi,\bXi'}(t,t_0,\bx,\bx')$.} The local off-diagonal regime perturbation is treated as the global off-diagonal regime. Namely, for the non-degenerate part we use Lemma \ref{lemma-sup-nondeg-pert}:
\begin{align*}
    &|D^{2}_{\bx_1}\Delta_\text{pert-off-diag-nondeg}^{\bXi,\bXi'}(t,t_0,\bx,\bx')|\\
    &\leq\Big|\int_t^{t_0}\int_{\R^{2d}} D^{2}_{\bx_1}\tilde{p}^{(i),(\tau,\bXi)}(t,s,\bx,\by)\Delta_{\bb_1}^{(i)}(t,s,\btheta^{(i)}_{s,\tau}(\bXi),\by,u^{(i-1)})\cdot D_1v^{i,i-1}(s,\by)d\by ds\Big|\Bigg|_{(\tau,\bXi)=(t,\bx)}\\
    &\quad+\Big|\int_t^{t_0}\int_{\R^{2d}} D^{2}_{\bx_1}\tilde{p}^{(i),(\tau,\bXi')}(t,s,\bx',\by)\Delta_{\bb_1}^{(i)}(t,s,\btheta^{(i)}_{s,\tau}(\bXi'),\by,u^{(i-1)})\cdot D_1v^{i,i-1}(s,\by)d\by ds\Big|\Bigg|_{(\tau,\bXi')=(t,\bx')}\\
    &\leq2C\|\bb_1\|_{L^\infty_t(B^{\beta_1}_{1,1,\dist})}\|u^{(i-1)}\|_{L^\infty_t(C^{2+\gamma-\varepsilon}_{\mathrm{b},\dist})}\|v^{i,i-1}\|_{L^\infty_t(C^{2+\gamma-\varepsilon}_{\mathrm{b},\dist})}(t_0-t)^{\frac{\gamma-\varepsilon}{2}}(t_0-t)^{\frac{\varepsilon}{2}}\\
    &\leq2Cc_0^{\frac{\gamma-\varepsilon}{2}}\|\bb_1\|_{L^\infty_t(B^{\beta_1}_{1,1,\dist})}\|u^{(i-1)}\|_{L^\infty_t(C^{2+\gamma-\varepsilon}_{\mathrm{b},\dist})}\|v^{i,i-1}\|_{L^\infty_t(C^{2+\gamma-\varepsilon}_{\mathrm{b},\dist})}\dist(\bx,\bx')^{\gamma-\varepsilon}(T-t)^{\frac{\varepsilon}{2}}.
\end{align*}

Similarly, for the degenerate part Lemma \ref{lemma-sup-deg-pert} is used:
\begin{align*}
    &|D^{2}_{\bx_1}\Delta_\text{pert-off-diag-deg}^{\bXi,\bXi'}(t,t_0,\bx,\bx')|\\
    &\leq\Bigg(\Big|\int_t^{t_0}\int_{\R^{2d}} D^{2}_{\bx_1}\tilde{p}^{(i),(\tau,\bXi)}(t,s,\bx,\by)\Delta_{\bb_2}^{(i)}(s,\btheta^{(i)}_{s,\tau}(\bXi),\by,u^{(i-1)})\cdot D_2v^{i,i-1}(s,\by)d\by ds\Big|\Bigg|_{(\tau,\bXi)=(t,\bx)}\\
    &\quad+\Big|\int_t^{t_0}\int_{\R^{2d}} D^{2}_{\bx_1}\tilde{p}^{(i),(\tau,\bXi')}(t,s,\bx',\by)\Delta_{\bb_2}^{(i)}(t,s,\btheta^{(i)}_{s,\tau}(\bXi'),\by,u^{(i-1)})\cdot D_2v^{i,i-1}(s,\by)d\by ds\Big|\Bigg|_{(\tau,\bXi')=(t,\bx')}\Bigg)\\
    &\leq2C\|\bb_2\|_{L^\infty_t(B^{\beta_2}_{1,1,\dist})}\|u^{(i-1)}\|_{L^\infty_t(C^{2+\gamma}_{\mathrm{b},\dist})}\|v^{i,i-1}\|_{L^\infty_t(C^{2+\gamma-\varepsilon}_{\mathrm{b},\dist})}(t_0-t)^{\frac{\gamma-\varepsilon}{2}}\\
    &\leq2Cc_0^{\frac{\gamma-\varepsilon}{2}}\|\bb_2\|_{L^\infty_t(B^{\beta_2}_{1,1,\dist})}\|u^{(i-1)}\|_{L^\infty_t(C^{2+\gamma}_{\mathrm{b},\dist})}\|v^{i,i-1}\|_{L^\infty_t(C^{2+\gamma-\varepsilon}_{\mathrm{b},\dist})}\dist(\bx,\bx')^{\gamma-\varepsilon}.
\end{align*}

Combining the two estimates, we get
\begin{align}
    \label{ineq-D2v-1-pert-loc-off-diag-final}
    \begin{split}
        &\sup_{\stackrel{(t,\bx,\bx')\in[0,T]\times\R^{2d}\times\R^{2d}:}{T-t\geq c_0\dist(\bx,\bx')^2}}|D^{2}_{\bx_1}\Delta_\text{pert-off-diag}^{\bXi,\bXi'}(t,t_0,\bx,\bx')|\dist(\bx,\bx')^{-(\gamma-\varepsilon)}\\
        &\leq Cc_0^{\frac{\gamma-\varepsilon}{2}}\sum_{k=1}^{2}\|\bb_k\|_{L^\infty_t(B^{\beta_k}_{1,1,\dist})}\|u^{(i-1)}\|_{L^\infty_t(C^{2+\gamma}_{\mathrm{b},\dist})}\|v^{i,i-1}\|_{L^\infty_t(C^{2+\gamma-\varepsilon}_{\mathrm{b},\dist})}.
    \end{split}
\end{align}

\quad\textbf{Control on $D^{2}_{\bx_1}\Delta_\text{pert-diag-nondeg}^{\bXi,\tilde{\bXi}'}(t_0,T,\bx,\bx')$.} The approach here is similar to that used for $D^{2}_{\bx_1}\Delta_\text{source-diag}^{\bXi,\tilde{\bXi}'}(t_0,T,\bx,\bx')$. More precisely, we first use the Taylor expansion:
\begin{align*}
    &|D^{2}_{\bx_1}\Delta_\text{pert-diag-nondeg}^{\bXi,\tilde{\bXi}'}(t_0,T,\bx,\bx')|\\
    &=\Big|\int_{t_0}^T\int_{\R^{2d}}\int_0^1DD^{2}_{\bx_1}\tilde{p}^{(i),(\tau,\bXi)}(t,s,\bx+\lambda(\bx'-\bx),\by)\cdot(\bx'-\bx)\Delta_{\bb_1}^{(i)}(t,s,\btheta^{(i)}_{s,\tau}(\bXi),\by,u^{(i-1)})\cdot D_1v^{i,i-1}(s,\by)d\lambda d\by ds\Big|\Bigg|_{(\tau,\bXi)=(t,\bx)}.
\end{align*}

Recalling the bound on $|\Delta_{\bb_1}^{(i)}(t,s,\btheta^{(i)}_{s,\tau}(\bXi),\by,u^{(i-1)})|$ from \eqref{ineq-kernel-holder-bound}, we write
\begin{align*}
    &|D^{2}_{\bx_1}\Delta_\text{pert-diag-nondeg}^{\bXi,\tilde{\bXi}'}(t_0,T,\bx,\bx')|\\
    &\leq C\|\bb_1\|_{L^\infty_t(B^{\beta_1}_{1,1,\dist})}\|u^{(i-1)}\|_{L^\infty_t(C^{2+\gamma}_{\mathrm{b},\dist})}\|D_1v^{i,i-1}\|_{L^\infty_t(L^\infty_x)}\sum_{j=1}^{2}|\bx'_j-\bx_j|\\
    &\quad\cdot\int_{t_0}^T\int_0^1\int_{\R^{2d}}|D_{\bx_j}D^{2}_{\bx_1}\tilde{p}^{(i),(\tau,\bXi)}(t,s,\bx+\lambda(\bx'-\bx),\by)|\dist(\by,\btheta^{(i)}_{s,\tau}(\bXi))^{\gamma}d\by d\lambda ds\Bigg|_{(\tau,\bXi)=(t,\bx)}.
\end{align*}

From the diagonal bound on the proxy \eqref{ineq-proxy-diag-bound} from Lemma \ref{lemma-gaussian-density-bound} and eventually from \eqref{ineq-proxy-smoothing},
\begin{align*}
    &\int_{t_0}^T\int_0^1\int_{\R^{2d}}|D_{\bx_j}D^{2}_{\bx_1}\tilde{p}^{(i),(\tau,\bXi)}(t,s,\bx+\lambda(\bx'-\bx),\by)|\dist(\by,\btheta^{(i)}_{s,\tau}(\bXi))^{\gamma}d\by d\lambda ds\Bigg|_{(\tau,\bXi)=(t,\bx)}\\
    &\leq C\int_{t_0}^T\int_{\R^{2d}}|D_{\bx_j}D^{2}_{\bx_1}\tilde{p}^{(i),(\tau,\bXi)}(t,s,\bx,\by)|\dist(\by,\btheta^{(i)}_{s,\tau}(\bXi))^{\gamma}d\by ds\Bigg|_{(\tau,\bXi)=(t,\bx)}\\
    &\leq C(t_0-t)^{-(j-\frac{1}{2})+\frac{\gamma}{2}}.
\end{align*}

Then, from \eqref{ineq-diag-space-time-bound-2} for $\eta=\gamma-\varepsilon$,
\begin{align}
    \label{ineq-D2v-1-pert-nondeg-loc-diag-final}
    \begin{split}
        &\sup_{\stackrel{(t,\bx,\bx')\in[0,T]\times\R^{2d}\times\R^{2d}:}{T-t\geq c_0\dist(\bx,\bx')^2}}|D^{2}_{\bx_1}\Delta_\text{pert-diag-nondeg}^{\bXi,\tilde{\bXi}'}(t_0,T,\bx,\bx')|\dist(\bx,\bx')^{-(\gamma-\varepsilon)}\\
        &\leq Cc_0^{-\frac{3}{2}+\frac{\gamma-\varepsilon}{2}}\|\bb_1\|_{L^\infty_t(B^{\beta_1}_{1,1,\dist})}\|u^{(i-1)}\|_{L^\infty_t(C^{2+\gamma}_{\mathrm{b},\dist})}\|v^{i,i-1}\|_{L^\infty_t(C^{2+\gamma-\varepsilon}_{\mathrm{b},\dist})}T^{\frac{\varepsilon}{2}}.
    \end{split}
\end{align}

In analogy with the discontinuity term for $D_2u^{(i)}$, see, e.g., \eqref{ineq-Du-n-discontinuity}, since $c_0$ has to be small, $c_0\ll1$ (in particular, to balance the discontinuity term $D^{2}_{\bx_1}\Delta_\text{discont}^{\bXi',\tilde{\bXi}'}(t,t_0,\bx')$, see \eqref{ineq-D2v-1-discontinuity-final} below), and $-\frac{3}{2}+\frac{\gamma-\varepsilon}{2}<0$ for $\gamma\in(0,1)$, $\varepsilon\ll1$, we have that $c_0^{-\frac{3}{2}+\frac{\gamma-\varepsilon}{2}}\gg1$. To obtain a reasonable estimate on $\|v^{i,i-1}\|_{L^\infty_t(C^{2+\gamma-\varepsilon}_{\mathrm{b},\dist})}$, the expression has to be circularized, and therefore we see that a smallness condition on $\|\bb_1\|_{L^\infty_t(B^{\beta_1}_{1,1,\dist})}\|u^{(i-1)}\|_{L^\infty_t(C^{2+\gamma}_{\mathrm{b},\dist})}$ is needed similarly to Lemma \ref{lemma-u-reg}.

\vspace{1mm}

\quad\textbf{Control on $D^{2}_{\bx_1}\Delta_\text{pert-diag-deg}^{\bXi,\tilde{\bXi}'}(t_0,T,\bx,\bx')$.} We first use Taylor expansion:
\begin{align*}
    &|D^{2}_{\bx_1}\Delta_\text{pert-diag-deg}^{\bXi,\tilde{\bXi}'}(t_0,T,\bx,\bx')|\\
    &\leq\Big|\int_{t_0}^T\int_{\R^{2d}}\int_0^1DD^{2}_{\bx_1}\tilde{p}^{(i),(\tau,\bXi)}(t,s,\bx+\lambda(\bx'-\bx),\by)\cdot(\bx'-\bx)\Delta_{\bb_2}^{(i)}(s,\btheta^{(i)}_{s,\tau}(\bXi),\by,u^{(i-1)})\cdot D_2v^{i,i-1}(s,\by)d\lambda d\by ds\Big|\Bigg|_{(\tau,\bXi)=(t,\bx)}.
\end{align*}

Then applying Lemma \ref{lemma-sup-deg-pert} and using \eqref{ineq-diag-space-time-bound} with $\eta=\gamma-\varepsilon$ yields
\begin{align*}
    &|D^{2}_{\bx_1}\Delta_\text{pert-diag-deg}^{\bXi,\tilde{\bXi}'}(t_0,T,\bx,\bx')|\\
    &\leq C\|\bb_2\|_{L^\infty_t(B^{\beta_2}_{1,1,\dist})}\|u^{(i-1)}\|_{L^\infty_t(C^{2+\gamma}_{\mathrm{b},\dist})}\|v^{i,i-1}\|_{L^\infty_t(C^{2+\gamma-\varepsilon}_{\mathrm{b},\dist})}\sum_{j=1}^{2}|\bx'_j-\bx_j|\int_{t_0}^{T}(s-t)^{-1-(j-\frac{1}{2})+\frac{\gamma-\varepsilon}{2}}ds\\
    &\leq Cc_0^{-\frac{3}{2}+\frac{\gamma-\varepsilon}{2}}\|\bb_2\|_{L^\infty_t(B^{\beta_2}_{1,1,\dist})}\|u^{(i-1)}\|_{L^\infty_t(C^{2+\gamma}_{\mathrm{b},\dist})}\|v^{i,i-1}\|_{L^\infty_t(C^{2+\gamma-\varepsilon}_{\mathrm{b},\dist})}\dist(\bx,\bx')^{\gamma-\varepsilon}.
\end{align*}

Hence,
\begin{align}
    \label{ineq-D2v-1-pert-deg-loc-diag-final}
    \begin{split}
        &\sup_{\stackrel{(t,\bx,\bx')\in[0,T]\times\R^{2d}\times\R^{2d}:}{T-t\geq c_0\dist(\bx,\bx')^2}}|D^{2}_{\bx_1}\Delta_\text{pert-diag-deg}^{\bXi,\tilde{\bXi}'}(t_0,T,\bx,\bx')|\dist(\bx,\bx')^{-(\gamma-\varepsilon)}\\
        &\leq Cc_0^{-\frac{3}{2}+\frac{\gamma-\varepsilon}{2}}\|\bb_2\|_{L^\infty_t(B^{\beta_2}_{1,1,\dist})}\|u^{(i-1)}\|_{L^\infty_t(C^{2+\gamma}_{\mathrm{b},\dist})}\|v^{i,i-1}\|_{L^\infty_t(C^{2+\gamma-\varepsilon}_{\mathrm{b},\dist})}.
    \end{split}
\end{align}

\quad\textbf{Control on $D^{2}_{\bx_1}\Delta_\text{discont}^{\bXi',\tilde{\bXi}'}(t,t_0,\bx')$.} This term is handled similarly to that in \cite[Lemma 17]{chaudruderaynalDegenerateSchauder}. We write it in full detail to emphasize the differences and to be clear with the notations. We rewrite the term in the following way:
\begin{align*}
    &\Big|\int_{\R^{2d}}\big( D^{2}_{\bx_1}\tilde{p}^{(i),(\tau,\bXi')}(t,t_0,\bx',\by)- D^{2}_{\bx_1}\tilde{p}^{(i),(\tau,\tilde{\bXi}')}(t,t_0,\bx',\by)\big)v^{i,i-1}(t_0,\by)d\by \Big|\Bigg|_{(\tau,\bXi',\tilde{\bXi}')=(t,\bx',\bx)}\\
    &\leq\Bigg|\int_{\R^{2d}}D^{2}_{\bx_1}\tilde{p}^{(i),(\tau,\bXi')}(t,t_0,\bx',\by)\big(v^{i,i-1}(t_0,\by)-v^{i,i-1}(t_0,\by_1,\bm^{(i),(\tau,\bXi'),2}_{t_0,t}(\bx'))\big)d\by \\
    &\quad-\int_{\R^{2d}}D^{2}_{\bx_1}\tilde{p}^{(i),(\tau,\tilde{\bXi}')}(t,t_0,\bx',\by)\big(v^{i,i-1}(t_0,\by)-v^{i,i-1}(t_0,\by_1,\bm^{(i),(\tau,\tilde{\bXi}'),2}_{t_0,t}(\bx'))\big)d\by \Bigg|\Bigg|_{(\tau,\bXi',\tilde{\bXi}')=(t,\bx',\bx)}\\
    &\quad+\Bigg|\int_{\R^{2d}}D^{2}_{\bx_1}\tilde{p}^{(i),(\tau,\bXi')}(t,t_0,\bx',\by)\int_0^1(1-\lambda)\trace\Big(\big(D^{2}_{\bx_1}v^{i,i-1}(t_0,\bm^{(i),(\tau,\bXi'),1}_{t_0,t}(\bx')\\
    &\qquad+\lambda(\by_1-\bm^{(i),(\tau,\bXi'),1}_{t_0,t}(\bx')),\bm^{(i),(\tau,\bXi'),2}_{t_0,t}(\bx'))-D^{2}_{\bx_1}v^{i,i-1}(t_0,\bm^{(i),(\tau,\bXi')}_{t_0,t}(\bx'))\big)(\by_1-\bm^{(i),(\tau,\bXi'),1}_{t_0,t}(\bx'))^{\otimes2}\Big)d\lambda d\by \\
    &\qquad-\int_{\R^{2d}}D^{2}_{\bx_1}\tilde{p}^{(i),(\tau,\tilde{\bXi}')}(t,t_0,\bx',\by)\int_0^1(1-\lambda)\trace\Big(\big(D^{2}_{\bx_1}v^{i,i-1}(t_0,\bm^{(i),(\tau,\tilde{\bXi}'),1}_{t_0,t}(\bx')\\
    &\qquad+\lambda(\by_1-\bm^{(i),(\tau,\tilde{\bXi}'),1}_{t_0,t}(\bx')),\bm^{(i),(\tau,\tilde{\bXi}'),2}_{t_0,t}(\bx'))-D^{2}_{\bx_1}v^{i,i-1}(t_0,\bm^{(i),(\tau,\tilde{\bXi}')}_{t_0,t}(\bx'))\big)(\by_1-\bm^{(i),(\tau,\tilde{\bXi}'),1}_{t_0,t}(\bx'))^{\otimes2}\Big)d\lambda d\by \Bigg|\Bigg|_{(\tau,\bXi',\tilde{\bXi}')=(t,\bx',\bx)}\\
    &\quad+\frac{1}{2}\Bigg|\int_{\R^{2d}}D^{2}_{\bx_1}\tilde{p}^{(i),(\tau,\bXi')}(t,t_0,\bx',\by)\trace\Big(D^{2}_{\bx_1}v^{i,i-1}(t_0,\bm^{(i),(\tau,\bXi')}_{t_0,t}(\bx'))(\by_1-\bm^{(i),(\tau,\bXi'),1}_{t_0,t}(\bx'))^{\otimes2}\Big)d\by \\
    &\qquad-\int_{\R^{2d}}D^{2}_{\bx_1}\tilde{p}^{(i),(\tau,\tilde{\bXi}')}(t,t_0,\bx',\by)\trace\Big(D^{2}_{\bx_1}v^{i,i-1}(t_0,\bm^{(i),(\tau,\tilde{\bXi}')}_{t_0,t}(\bx'))(\by_1-\bm^{(i),(\tau,\tilde{\bXi}'),1}_{t_0,t}(\bx'))^{\otimes2}\Big)d\by \Bigg|\Bigg|_{(\tau,\bXi',\tilde{\bXi}')=(t,\bx',\bx)}\\
    &=:\Big(|D^{2}_{\bx_1}\Delta_\text{discont-1}^{\bXi',\tilde{\bXi}'}(t,t_0,\bx')|+|D^{2}_{\bx_1}\Delta_\text{discont-2}^{\bXi',\tilde{\bXi}'}(t,t_0,\bx')|+|D^{2}_{\bx_1}\Delta_\text{discont-3}^{\bXi',\tilde{\bXi}'}(t,t_0,\bx')|\Big)\Bigg|_{(\tau,\bXi',\tilde{\bXi}')=(t,\bx',\bx)}.
\end{align*}

To handle the first term, we simply profit from the Hölder regularity of $v^{i,i-1}$ in the degenerate variables and use \eqref{ineq-proxy-smoothing} of Lemma \ref{lemma-gaussian-density-bound}:
\begin{align*}
    |D^{2}_{\bx_1}\Delta_\text{discont-1}^{\bXi',\tilde{\bXi}'}(t,t_0,\bx')|&\leq\|v^{i,i-1}(t_0,\cdot)\|_{C^{2+\gamma-\varepsilon}_{\dist}}\Big(\int_{\R^{2d}}|D^{2}_{\bx_1}\tilde{p}^{(i),(\tau,\bXi')}(t,t_0,\bx',\by)|\dist(\by,\bm^{(i),(\tau,\bXi')}_{t_0,t}(\bx'))^{2+\gamma-\varepsilon}d\by \\
    &\quad+\int_{\R^{2d}}|D^{2}_{\bx_1}\tilde{p}^{(i),(\tau,\tilde{\bXi}')}(t,t_0,\bx',\by)|\dist(\by,\bm^{(i),(\tau,\tilde{\bXi}')}_{t_0,t}(\bx'))^{2+\gamma-\varepsilon}d\by \Big)\Bigg|_{(\tau,\bXi',\tilde{\bXi}')=(t,\bx',\bx)}\\
    &\leq 2C\|v^{i,i-1}\|_{L^\infty_t(C^{2+\gamma-\varepsilon}_{\mathrm{b},\dist})}(t_0-t)^{\frac{\gamma-\varepsilon}{2}}\\
    &=2Cc_0^{\frac{\gamma-\varepsilon}{2}}\|v^{i,i-1}\|_{L^\infty_t(C^{2+\gamma-\varepsilon}_{\mathrm{b},\dist})}\dist(\bx,\bx')^{\gamma-\varepsilon}.
\end{align*}

In the estimation of $|D^{2}_{\bx_1}\Delta_\text{discont-2}^{\bXi',\tilde{\bXi}'}(t,t_0,\bx')|$ we use \cite[Proposition 5]{chaudruderaynalDegenerateSchauder} and Lemma \ref{lemma-gaussian-density-bound}:
\begin{align*}
    |D^{2}_{\bx_1}\Delta_\text{discont-2}^{\bXi',\tilde{\bXi}'}(t,t_0,\bx')|&\leq C\|D^{2}_{1}v^{i,i-1}(t_0,\cdot)\|_{C^{\gamma-\varepsilon}_{\dist}}(t_0-t)^{-1}\Big(\int_{\R^{2d}}\bar{p}^{(i),(\tau,\bXi')}(t,t_0,\bx',\by)|\by_1-\bm^{(i),(\tau,\bXi'),1}_{t_0,t}(\bx')|^{2+\gamma-\varepsilon}d\by \\
    &\quad+\int_{\R^{2d}}\bar{p}^{(i),(\tau,\tilde{\bXi}')}(t,t_0,\bx',\by)|(\by_1-\bm^{(i),(\tau,\tilde{\bXi}'),1}_{t_0,t}(\bx'))|^{2+\gamma-\varepsilon}d\by \Big)\Bigg|_{(\tau,\bXi',\tilde{\bXi}')=(t,\bx',\bx)}\\
    &\leq C\|v^{i,i-1}\|_{L^\infty_t(C^{2+\gamma-\varepsilon}_{\dist})}(t_0-t)^{\frac{\gamma-\varepsilon}{2}}\\
    &=2Cc_0^{\frac{\gamma-\varepsilon}{2}}\|v^{i,i-1}\|_{L^\infty_t(C^{2+\gamma-\varepsilon}_{\mathrm{b},\dist})}\dist(\bx,\bx')^{\gamma-\varepsilon}.
\end{align*}

To estimate $|D^{2}_{\bx_1}\Delta_\text{discont-3}^{\bXi',\tilde{\bXi}'}(t,t_0,\bx')|$, we first rewrite it as follows:
\begin{align*}
    &|D^{2}_{\bx_1}\Delta_\text{discont-3}^{\bXi',\tilde{\bXi}'}(t,t_0,\bx')|\\
    &\leq\frac{1}{2}\Bigg|\int_{\R^{2d}}D^{2}_{\bx_1}\tilde{p}^{(i),(\tau,\bXi')}(t,t_0,\bx',\by)\trace\Big(D^{2}_{\bx_1}v^{i,i-1}(t_0,\bm^{(i),(\tau,\bXi')}_{t_0,t}(\bx'))-D^{2}_{\bx_1}v^{i,i-1}(t_0,\bm^{(i),(\tau,\tilde{\bXi}')}_{t_0,t}(\bx'))(\by_1-\bm^{(i),(\tau,\bXi'),1}_{t_0,t}(\bx'))^{\otimes2}\Big)\Bigg|\\
    &\quad+\frac{1}{2}\Bigg|\int_{\R^{2d}}D^{2}_{\bx_1}\tilde{p}^{(i),(\tau,\bXi')}(t,t_0,\bx',\by)\trace\Big(D^{2}_{\bx_1}v^{i,i-1}(t_0,\bm^{(i),(\tau,\tilde{\bXi}')}_{t_0,t}(\bx'))(\by_1-\bm^{(i),(\tau,\bXi'),1}_{t_0,t}(\bx'))^{\otimes2}\Big)d\by \\
    &\qquad-\int_{\R^{2d}}D^{2}_{\bx_1}\tilde{p}^{(i),(\tau,\tilde{\bXi}')}(t,t_0,\bx',\by)\trace\Big(D^{2}_{\bx_1}v^{i,i-1}(t_0,\bm^{(i),(\tau,\tilde{\bXi}')}_{t_0,t}(\bx'))(\by_1-\bm^{(i),(\tau,\tilde{\bXi}'),1}_{t_0,t}(\bx'))^{\otimes2}\Big)d\by \Bigg|\\
    &=:|D^{2}_{\bx_1}\Delta_\text{discont-3-1}^{\bXi',\tilde{\bXi}'}(t,t_0,\bx')|+|D^{2}_{\bx_1}\Delta_\text{discont-3-2}^{\bXi',\tilde{\bXi}'}(t,t_0,\bx')|.
\end{align*}

For the term $|D^{2}_{\bx_1}\Delta_\text{discont-3-1}^{\bXi',\tilde{\bXi}'}(t,t_0,\bx')|$ by \cite[Proposition 5, (3.17)]{chaudruderaynalDegenerateSchauder} and Lemma \ref{lemma-gaussian-density-bound}, we have
\begin{align*}
    &|D^{2}_{\bx_1}\Delta_\text{discont-3-1}^{\bXi',\tilde{\bXi}'}(t,t_0,\bx')|=2|D^{2}_{\bx_1}v^{i,i-1}(t_0,\bm^{(i),(\tau,\bXi')}_{t_0,t}(\bx'))-D^{2}_{\bx_1}v^{i,i-1}(t_0,\bm^{(i),(\tau,\tilde{\bXi}')}_{t_0,t}(\bx'))|.
\end{align*}

The term $|D^{2}_{\bx_1}\Delta_\text{discont-3-2}^{\bXi',\tilde{\bXi}'}(t,t_0,\bx')|$ is equal to zero because each integral is equal to $2D^{2}_{\bx_1}v^{i,i-1}(t_0,\bm^{(i),(\tau,\tilde{\bXi}')}_{t_0,t}(\bx'))$ from \cite[Proposition 5, (3.17)]{chaudruderaynalDegenerateSchauder}. And so, exploiting Lemma \ref{lemma-flow-properties} we get
\begin{align*}
    &|D^{2}_{\bx_1}\Delta_\text{discont-3}^{\bXi',\tilde{\bXi}'}(t,t_0,\bx')|\\
    &=C|D^{2}_{\bx_1}v^{i,i-1}(t_0,\bm^{(i),(\tau,\bXi')}_{t_0,t}(\bx'))-D^{2}_{\bx_1}v^{i,i-1}(t_0,\bm^{(i),(\tau,\tilde{\bXi}')}_{t_0,t}(\bx'))|\\
    &\leq C\|D^{2}_{\bx_1}v^{i,i-1}(t_0,\cdot)\|_{C^{\gamma-\varepsilon}_{\dist}}\dist(\bm^{(i),(\tau,\bXi')}_{t_0,t}(\bx'),\bm^{(i),(\tau,\tilde{\bXi}')}_{t_0,t}(\bx'))^{\gamma-\varepsilon}\\
    &\leq Cc_0^{\frac{\gamma-\varepsilon}{3}}\|v^{i,i-1}\|_{L^\infty_t(C^{2+\gamma-\varepsilon}_{\dist})}\Big(\sum_{k=1}^{2}\|\bb_k\|_{L^\infty_t(B^{\beta_k}_{1,1,\dist})}\Big)^{\gamma-\varepsilon}\|u^{(i-1)}\|_{L^\infty_t(C^{2+\gamma}_{\mathrm{b},\dist})}^{\gamma-\varepsilon}\dist(\bx,\bx')^{\gamma-\varepsilon}.
\end{align*}

Importantly, unlike in \cite{chaudruderaynalDegenerateSchauder}, here we keep track of the dependency on the drift of the system. This cannot be dropped because of the non-linear structure of the original equation. Thus,
\begin{align}
    \label{ineq-D2v-1-discontinuity-final}
    \begin{split}
        &\sup_{\stackrel{(t,\bx,\bx')\in[0,T]\times\R^{2d}\times\R^{2d}:}{T-t\geq c_0\dist(\bx,\bx')^2}}|D^{2}_{\bx_1}\Delta_\text{discont}^{\bXi',\tilde{\bXi}'}(t,t_0,\bx')|\dist(\bx,\bx')^{-(\gamma-\varepsilon)}\\
        &\leq Cc_0^{\frac{\gamma-\varepsilon}{3}}\Bigg(1+\Big(\sum_{k=1}^{2}\|\bb_k\|_{L^\infty_t(B^{\beta_k}_{1,1,\dist})}\Big)^{\gamma-\varepsilon}\|u^{(i-1)}\|_{L^\infty_t(C^{2+\gamma}_{\mathrm{b},\dist})}^{\gamma-\varepsilon}\Bigg)\|v^{i,i-1}\|_{L^\infty_t(C^{2+\gamma-\varepsilon}_{\dist})}.
    \end{split}
\end{align}

Combining \eqref{ineq-D2v-1-source-loc-off-diag-final}, \eqref{ineq-D2v-1-source-loc-diag-final}, \eqref{ineq-D2v-1-pert-loc-off-diag-final}, \eqref{ineq-D2v-1-pert-deg-loc-diag-final}, \eqref{ineq-D2v-1-pert-nondeg-loc-diag-final} and \eqref{ineq-D2v-1-discontinuity-final}, we obtain
\begin{align}
    \label{ineq-D2v-1-diag-final}
    \begin{split}
        &\sup_{\stackrel{(t,\bx,\bx')\in[0,T]\times\R^{2d}\times\R^{2d}:}{T-t\geq c_0\dist(\bx,\bx')^2}}|D^2_{1}v^{i,i-1}(t,\bx)-D^2_{1}v^{i,i-1}(t,\bx')|\dist(\bx,\bx')^{-(\gamma-\varepsilon)}\\
        &\leq C\Big(c_0^{-\frac{3}{2}+\frac{\gamma-\varepsilon}{2}}+c_0^{\frac{\gamma-\varepsilon}{2}}\Big)\sum_{k=1}^{2}\|\bb_k\|_{L^\infty_t(B^{\beta_k}_{1,1,\dist})}\|D_{k}u^{(i-1)}\|_{L^\infty_t(C^{\gamma}_{\mathrm{b},\dist})}\|v^{i-1,i-2}\|_{L^\infty_t(C^{2+\gamma-\varepsilon}_{\mathrm{b},\dist})}T^{\frac{\varepsilon}{2}}\\
        &\quad+C\Big(c_0^{-\frac{3}{2}+\frac{\gamma-\varepsilon}{2}}+c_0^{\frac{\gamma-\varepsilon}{2}}\Big)\sum_{k=1}^{2}\|\bb_k\|_{L^\infty_t(B^{\beta_k}_{1,1,\dist})}\|u^{(i-1)}\|_{L^\infty_t(C^{2+\gamma}_{\mathrm{b},\dist})}\|v^{i,i-1}\|_{L^\infty_t(C^{2+\gamma-\varepsilon}_{\mathrm{b},\dist})}\\
        &\quad+Cc_0^{\frac{\gamma-\varepsilon}{3}}\Bigg(1+\Big(\sum_{k=1}^{2}\|\bb_k\|_{L^\infty_t(B^{\beta_k}_{1,1,\dist})}\Big)^{\gamma-\varepsilon}\|u^{(i-1)}\|_{L^\infty_t(C^{2+\gamma}_{\mathrm{b},\dist})}^{\gamma-\varepsilon}\Bigg)\|v^{i,i-1}\|_{L^\infty_t(C^{2+\gamma-\varepsilon}_{\dist})}.
    \end{split}
\end{align}

Finally, from \eqref{ineq-D2v-1-off-diag-final} and \eqref{ineq-D2v-1-diag-final} we obtain that globally,
\begin{align}
    \label{ineq-D2v-1-holder-final}
    \begin{split}
        &\sup_{t\in[0,T]}[D^2_{1}v^{i,i-1}(t,\cdot)]_{\gamma-\varepsilon,\dist}\\
        &\leq C\Big(c_0^{-\frac{3}{2}+\frac{\gamma-\varepsilon}{2}}+c_0^{\frac{\gamma-\varepsilon}{2}}\Big)\sum_{k=1}^{2}\|\bb_k\|_{L^\infty_t(B^{\beta_k}_{1,1,\dist})}\|D_{k}u^{(i-1)}\|_{L^\infty_t(C^{\gamma}_{\mathrm{b},\dist})}\|v^{i-1,i-2}\|_{L^\infty_t(C^{2+\gamma-\varepsilon}_{\mathrm{b},\dist})}T^{\frac{\varepsilon}{2}}\\
        &\quad+C\Big(c_0^{-\frac{3}{2}+\frac{\gamma-\varepsilon}{2}}+c_0^{\frac{\gamma-\varepsilon}{2}}\Big)\sum_{k=1}^{2}\|\bb_k\|_{L^\infty_t(B^{\beta_k}_{1,1,\dist})}\|u^{(i-1)}\|_{L^\infty_t(C^{2+\gamma}_{\mathrm{b},\dist})}\|v^{i,i-1}\|_{L^\infty_t(C^{2+\gamma-\varepsilon}_{\mathrm{b},\dist})}\\
        &\quad+Cc_0^{\frac{\gamma-\varepsilon}{3}}\Bigg(1+\Big(\sum_{k=1}^{2}\|\bb_k\|_{L^\infty_t(B^{\beta_k}_{1,1,\dist})}\Big)^{\gamma-\varepsilon}\|u^{(i-1)}\|_{L^\infty_t(C^{2+\gamma}_{\mathrm{b},\dist})}^{\gamma-\varepsilon}\Bigg)\|v^{i,i-1}\|_{L^\infty_t(C^{2+\gamma-\varepsilon}_{\dist})}.
    \end{split}
\end{align}

\leavevmode\newline

\textbf{Control on $[v^{i,i-1}(t,\bx_1,\cdot)]_{2+\gamma-\varepsilon,\dist}$.} The only term that is handled differently is the discontinuity term appearing in the diagonal regime. As before, we consider separately globally off-diagonal and diagonal regimes. 

\vspace{1mm}
\textbf{$\blacktriangleright$} Assume first that $t,\bx,\bx'\in[0,T]\times\R^{2d}\times\R^{2d}$, $\bx_1=\bx_1'$, $\bx_1\neq\bx_2'$, are such that $T-t<c_0\dist(\bx,\bx')^2$, i.e., consider the off-diagonal regime. From the Duhamel formula, we have
\begin{align*}
    \begin{split}
        &|v^{i,i-1}(t,\bx)-v^{i,i-1}(t,\bx')|\\
        &\leq\Big|\int_t^T\int_{\R^{2d}}\big(\tilde{p}^{(i),(\tau,\bXi)}(t,s,\bx,\by)-\tilde{p}^{(i),(\tau,\bXi')}(t,s,\bx',\by)\big)f^{i-1,i-2}(s,\by)d\by ds\Big|\Bigg|_{(\tau,\bXi,\bXi')=(t,\bx,\bx')}\\
        &\quad+\Big|\int_t^T \int_{\R^{2d}}\tilde{p}^{(i),(\tau,\bXi)}(t,s,\bx,\by)\big(\mathcal{L}^{(i)}_s-\tilde{\mathcal{L}}^{(i),(\tau,\bXi)}_s\big)v^{i,i-1}(s,\by)d\by ds\Big|\Bigg|_{(\tau,\bXi)=(t,\bx)}\\
        &\quad+\Big|\int_t^T \int_{\R^{2d}}\tilde{p}^{(i),(\tau,\bXi')}(t,s,\bx',\by)\big(\mathcal{L}^{(i)}_s-\tilde{\mathcal{L}}^{(i),(\tau,\bXi')}_s\big)v^{i,i-1}(s,\by)d\by ds\Big|\Bigg|_{(\tau,\bXi')=(t,\bx')}.
    \end{split}
\end{align*}

Unlike in the estimation of $[D^2_1v^{i,i-1}(t,\bx_1,\cdot)]_{\gamma-\varepsilon,\dist}$, we cannot simply apply Lemma \ref{lemma-sup-source} as it requires at least a first order derivative of the proxy for the cancellation techniques to be applicable in the proof. Instead, we adapt the proof of \cite[Lemma 15]{chaudruderaynalDegenerateSchauder} by rewriting the source term:
\begin{align*}
    &\Big|\int_t^T\int_{\R^{2d}}\big(\tilde{p}^{(i),(\tau,\bXi)}(t,s,\bx,\by)-\tilde{p}^{(i),(\tau,\bXi')}(t,s,\bx',\by)\big)f^{i-1,i-2}(s,\by)d\by ds\Big|\Bigg|_{(\tau,\bXi,\bXi')=(t,\bx,\bx')}\\
    &\leq\Big|\int_t^T\int_{\R^{2d}}\tilde{p}^{(i),(\tau,\bXi)}(t,s,\bx,\by)\big(f^{i-1,i-2}(s,\by)-f^{i-1,i-2}(s,\btheta^{(i)}_{s,\tau}(\bXi))\big)d\by ds\Big|\Bigg|_{(\tau,\bXi)=(t,\bx)}\\
    &\quad+\Big|\int_t^T\int_{\R^{2d}}\tilde{p}^{(i),(\tau,\bXi')}(t,s,\bx',\by)\big(f^{i-1,i-2}(s,\by)-f^{i-1,i-2}(s,\btheta^{(i)}_{s,\tau}(\bXi'))\big)d\by ds\Big|\Bigg|_{(\tau,\bXi')=(t,\bx')}\\
    &\quad+\Big|\int_t^T\big(f^{i-1,i-2}(s,\btheta^{(i)}_{s,\tau}(\bXi))-f^{i-1,i-2}(s,\btheta^{(i)}_{s,\tau}(\bXi'))\big)ds\Big|\Bigg|_{(\tau,\bXi,\bXi')=(t,\bx,\bx')}.
\end{align*}

The first term above is controled by using the Hölder regularity of $f^{i,i-1}$ given by \eqref{ineq-f-holder-bound} and \eqref{ineq-proxy-smoothing} of Lemma \ref{lemma-gaussian-density-bound}:
\begin{align*}
    &\Big|\int_t^T\int_{\R^{2d}}\tilde{p}^{(i),(\tau,\bXi)}(t,s,\bx,\by)\big(f^{i-1,i-2}(s,\by)-f^{i-1,i-2}(s,\btheta^{(i)}_{s,\tau}(\bXi))\big)d\by ds\Big|\Bigg|_{(\tau,\bXi)=(t,\bx)}\\
    &\leq \sum_{k=1}^{2}\|\bb_k\|_{L^\infty_t(B^{\beta_k}_{1,1,\dist})}\|D_ku^{(i-1)}\|_{L^\infty_t(C^{\gamma}_{\mathrm{b},\dist})}\|v^{i-1,i-2}\|_{L^\infty_t(C^{2+\gamma-\varepsilon}_{\mathrm{b},\dist})}\int_t^T\int_{\R^{2d}}\tilde{p}^{(i),(\tau,\bXi)}(t,s,\bx,\by)\dist(\by,\btheta^{(i)}_{s,\tau}(\bXi))^{\gamma}d\by ds\Bigg|_{(\tau,\bXi)=(t,\bx)}\\
    &\leq C\sum_{k=1}^{2}\|\bb_k\|_{L^\infty_t(B^{\beta_k}_{1,1,\dist})}\|D_ku^{(i-1)}\|_{L^\infty_t(C^{\gamma}_{\mathrm{b},\dist})}\|v^{i-1,i-2}\|_{L^\infty_t(C^{2+\gamma-\varepsilon}_{\mathrm{b},\dist})}\int_t^T(s-t)^{\frac{\gamma}{2}}ds\\
    &\leq Cc_0^{1+\frac{\gamma-\varepsilon}{2}}\sum_{k=1}^{2}\|\bb_k\|_{L^\infty_t(B^{\beta_k}_{1,1,\dist})}\|D_ku^{(i-1)}\|_{L^\infty_t(C^{\gamma}_{\mathrm{b},\dist})}\|v^{i-1,i-2}\|_{L^\infty_t(C^{2+\gamma-\varepsilon}_{\mathrm{b},\dist})}\dist(\bx,\bx')^{2+\gamma-\varepsilon}(T-t)^{\frac{\varepsilon}{2}}.
\end{align*}

The same bound holds for the second term with the freezing point $\bXi'=\bx'$. To bound the third term, we use \eqref{ineq-f-holder-bound} and Lemma \ref{lemma-flow-properties}:
\begin{align*}
    &\Big|\int_t^T\big(f^{i-1,i-2}(s,\btheta^{(i)}_{s,\tau}(\bXi))-f^{i-1,i-2}(s,\btheta^{(i)}_{s,\tau}(\bXi'))\big)ds\Big|\Bigg|_{(\tau,\bXi,\bXi')=(t,\bx,\bx')}\\
    &\leq\int_t^T\|f^{i-1,i-2}(s,\cdot)\|_{C^{\gamma}_{\dist}}\dist(\btheta^{(i)}_{s,\tau}(\bXi),\btheta^{(i)}_{s,\tau}(\bXi'))^{\gamma}ds\Bigg|_{(\tau,\bXi,\bXi')=(t,\bx,\bx')}\\
    &\leq C\sum_{k=1}^{2}\|\bb_k\|_{L^\infty_t(B^{\beta_k}_{1,1,\dist})}\|D_ku^{(i-1)}\|_{L^\infty_t(C^{\gamma}_{\mathrm{b},\dist})}\|v^{i-1,i-2}\|_{L^\infty_t(C^{2+\gamma-\varepsilon}_{\mathrm{b},\dist})}\Big(\sum_{k=1}^{2}\|\tilde{\bb}_{k,T}\ast u^{(i-1)}\|_{L^\infty_t(C^{\theta_{\textnormal{weak}}^{k}}_{\dist})}\Big)^{\gamma}\\
    &\quad\cdot(T-t)\Big((T-t)^{\frac{\gamma}{2}}+\dist(\bx,\bx')^{\gamma}\Big)\\
    &\leq C\big(c_0^{1+\frac{\gamma-\varepsilon}{2}}+c_0^{1-\frac{\varepsilon}{2}}\big)\sum_{k=1}^{2}\|\bb_k\|_{L^\infty_t(B^{\beta_k}_{1,1,\dist})}\|D_ku^{(i-1)}\|_{L^\infty_t(C^{\gamma}_{\mathrm{b},\dist})}\|v^{i-1,i-2}\|_{L^\infty_t(C^{2+\gamma-\varepsilon}_{\mathrm{b},\dist})}\Big(\sum_{k=1}^{2}\|\bb_k\|_{L^\infty_t(B^{\beta_k}_{1,1,\dist})}\Big)^{\gamma}\\
    &\quad\cdot\|u^{(i-1)}\|_{L^\infty_t(C^{2+\gamma}_{\mathrm{b},\dist})}^{\gamma}\dist(\bx,\bx')^{2+\gamma-\varepsilon}(T-t)^{\frac{\varepsilon}{2}}\\
    &\leq Cc_0^{1-\frac{\varepsilon}{2}}\sum_{k=1}^{2}\|\bb_k\|_{L^\infty_t(B^{\beta_k}_{1,1,\dist})}\|D_ku^{(i-1)}\|_{L^\infty_t(C^{\gamma}_{\mathrm{b},\dist})}\|v^{i-1,i-2}\|_{L^\infty_t(C^{2+\gamma-\varepsilon}_{\mathrm{b},\dist})}\Big(\sum_{k=1}^{2}\|\bb_k\|_{L^\infty_t(B^{\beta_k}_{1,1,\dist})}\Big)^{\gamma}\\
    &\quad\cdot\|u^{(i-1)}\|_{L^\infty_t(C^{2+\gamma}_{\mathrm{b},\dist})}^{\gamma}\dist(\bx,\bx')^{2+\gamma-\varepsilon}(T-t)^{\frac{\varepsilon}{2}}.
\end{align*}

Then,
\begin{align}
    \label{ineq-v-source-off-diag}
    \begin{split}
        &\Big|\int_t^T\int_{\R^{2d}}\big(\tilde{p}^{(i),(\tau,\bXi)}(t,s,\bx,\by)-\tilde{p}^{(i),(\tau,\bXi')}(t,s,\bx',\by)\big)f^{i-1,i-2}(s,\by)d\by ds\Big|\Bigg|_{(\tau,\bXi,\bXi')=(t,\bx,\bx')}\\
        &\leq C\Bigg(c_0^{1+\frac{\gamma-\varepsilon}{2}}+c_0^{1-\frac{\varepsilon}{2}}\Big(\sum_{k=1}^{2}\|\bb_k\|_{L^\infty_t(B^{\beta_k}_{1,1,\dist})}\Big)^{\gamma}\|u^{(i-1)}\|_{L^\infty_t(C^{2+\gamma}_{\mathrm{b},\dist})}^{\gamma}\Bigg)\sum_{k=1}^{2}\|\bb_k\|_{L^\infty_t(B^{\beta_k}_{1,1,\dist})}\|D_ku^{(i-1)}\|_{L^\infty_t(C^{\gamma}_{\mathrm{b},\dist})}\\
        &\quad\cdot\|v^{i-1,i-2}\|_{L^\infty_t(C^{2+\gamma-\varepsilon}_{\mathrm{b},\dist})}\dist(\bx,\bx')^{2+\gamma-\varepsilon}(T-t)^{\frac{\varepsilon}{2}}.
    \end{split}
\end{align}

For the perturbation term, we apply Lemma \ref{lemma-sup-nondeg-pert} with $\vartheta=0$ to the non-degenerate part and Lemma \ref{lemma-sup-deg-pert} to the degenerate part:
\begin{align}
    \label{ineq-v-pert-off-diag}
    \begin{split}
        &\Big|\int_t^T \int_{\R^{2d}}\tilde{p}^{(i),(\tau,\bXi)}(t,s,\bx,\by)\big(\mathcal{L}^{(i)}_s-\tilde{\mathcal{L}}^{(i),(\tau,\bXi)}_s\big)v^{i,i-1}(s,\by)d\by ds\Big|\\
        &\leq\Big|\int_t^T\int_{\R^{2d}}\tilde{p}^{(i),(\tau,\bXi)}(t,s,\bx,\by)\Delta_{\bb_1}^{(i)}(t,s,\btheta^{(i)}_{s,\tau}(\bXi),\by,u^{(i-1)})\cdot D_1v^{i,i-1}(s,\by)d\by ds\Big|\Bigg|_{(\tau,\bXi)=(t,\bx)}\\
        &\quad+\Big|\int_t^T\int_{\R^{2d}}\tilde{p}^{(i),(\tau,\bXi)}(t,s,\bx,\by)\Delta_{\bb_2}^{(i)}(s,\btheta^{(i)}_{s,\tau}(\bXi),\by,u^{(i-1)})\cdot D_2v^{i,i-1}(s,\by)d\by ds\Big|\Bigg|_{(\tau,\bXi)=(t,\bx)}\\
        &\leq C\|\bb_1\|_{L^\infty_t(B^{\beta_1}_{1,1,\dist})}\|u^{(i-1)}\|_{L^\infty_t(C^{2+\gamma-\varepsilon}_{\mathrm{b},\dist})}\|v^{i,i-1}\|_{L^\infty_t(C^{2+\gamma-\varepsilon}_{\mathrm{b},\dist})}(T-t)^{1+\frac{\gamma-\varepsilon}{2}}(T-t)^{\frac{\varepsilon}{2}}\\
        &\quad+C\|\bb_2\|_{L^\infty_t(B^{\beta_2}_{1,1,\dist})}\|u^{(i-1)}\|_{L^\infty_t(C^{2+\gamma}_{\mathrm{b},\dist})}\|v^{i,i-1}\|_{L^\infty_t(C^{2+\gamma-\varepsilon}_{\mathrm{b},\dist})}(T-t)^{1+\frac{\gamma-\varepsilon}{2}}\\
        &\leq Cc_0^{1+\frac{\gamma-\varepsilon}{2}}\sum_{k=1}^{2}\|\bb_k\|_{L^\infty_t(B^{\beta_k}_{1,1,\dist})}\|u^{(i-1)}\|_{L^\infty_t(C^{2+\gamma-\varepsilon}_{\mathrm{b},\dist})}\|v^{i,i-1}\|_{L^\infty_t(C^{2+\gamma-\varepsilon}_{\mathrm{b},\dist})}\dist(\bx,\bx')^{2+\gamma-\varepsilon}.
    \end{split}
\end{align}

Combining the estimates \eqref{ineq-v-source-off-diag} and \eqref{ineq-v-pert-off-diag}, we derive
\begin{align*}
    &\sup_{\stackrel{(t,\bx,\bx')\in[0,T]\times\R^{2d}\times\R^{2d}:}{T-t<c_0\dist(\bx,\bx')^2}}|v^{i,i-1}(t,\bx)-v^{i,i-1}(t,\bx')|\dist(\bx,\bx')^{-(2+\gamma-\varepsilon)}\\
    &\leq Cc_0^{1-\frac{\varepsilon}{2}}\Bigg(1+\Big(\sum_{k=1}^{2}\|\bb_k\|_{L^\infty_t(B^{\beta_k}_{1,1,\dist})}\Big)^{\gamma}\|u^{(i-1)}\|_{L^\infty_t(C^{2+\gamma}_{\mathrm{b},\dist})}^{\gamma}\Bigg)\sum_{k=1}^{2}\|\bb_k\|_{L^\infty_t(B^{\beta_k}_{1,1,\dist})}\|D_ku^{(i-1)}\|_{L^\infty_t(C^{\gamma}_{\mathrm{b},\dist})}\|v^{i-1,i-2}\|_{L^\infty_t(C^{2+\gamma-\varepsilon}_{\mathrm{b},\dist})}T^{\frac{\varepsilon}{2}}\\
    &\quad+Cc_0^{1+\frac{\gamma-\varepsilon}{2}}\sum_{k=1}^{2}\|\bb_k\|_{L^\infty_t(B^{\beta_k}_{1,1,\dist})}\|u^{(i-1)}\|_{L^\infty_t(C^{2+\gamma}_{\mathrm{b},\dist})}\|v^{i,i-1}\|_{L^\infty_t(C^{2+\gamma-\varepsilon}_{\mathrm{b},\dist})}.
\end{align*}

\vspace{1mm}
\textbf{$\blacktriangleright$} Now, let us handle the global diagonal regime, i.e. when $T-t\geq c_0\dist(\bx,\bx')^2$. Let $\bx=(\bx_1,\bx_2),\bx'=(\bx_1,\bx_2')\in\R^{2d}$, i.e., $\bx$ and $\bx'$ coincide in the first variable. Using expression \eqref{def-u-x'} for $v^{i,i-1}(\bx')$, we write similarly to \eqref{ineq-D2-v-difference}:
\begin{align*}
    |v^{i,i-1}(\bx)-v^{i,i-1}(\bx')|&\leq|\Delta_\text{source-off-diag}^{\bXi,\bXi'}(t,t_0,\bx,\bx')|+|\Delta_\text{source-diag}^{\bXi,\tilde{\bXi}'}(t_0,T,\bx,\bx')|+|\Delta_\text{discont}^{\bXi',\tilde{\bXi}'}(t,t_0,\bx')|\\
    &\quad+|\Delta_\text{pert-off-diag}^{\bXi,\bXi'}(t,t_0,\bx,\bx')|+|\Delta_\text{pert-diag}^{\bXi,\tilde{\bXi}'}(t_0,T,\bx,\bx')|,
\end{align*}
where the terms above are defined as in \eqref{ineq-D2-v-difference} but without the second order derivative in $\bx_1$.

\vspace{1mm}
\quad\textbf{Control on $\Delta_\text{source-off-diag}^{\bXi,\bXi'}(t,t_0,\bx,\bx')$.} This term is handled like the globally off-diagonal source term \eqref{ineq-v-source-off-diag} using additionally the definition \eqref{def-t-0} of $t_0$:
\begin{align}
    \label{ineq-v-source-loc-off-diag-final}
    \begin{split}
        &\sup_{\stackrel{(t,\bx,\bx')\in[0,T]\times\R^{2d}\times\R^{2d}:}{T-t\geq c_0\dist(\bx,\bx')^2}}|\Delta_\text{source-off-diag}^{\bXi,\bXi'}(t,t_0,\bx,\bx')|\dist(\bx,\bx')^{-(2+\gamma-\varepsilon)}\\
        &\leq Cc_0^{1-\frac{\varepsilon}{2}}\Bigg(1+\Big(\sum_{k=1}^{2}\|\bb_k\|_{L^\infty_t(B^{\beta_k}_{1,1,\dist})}\Big)^{\gamma}\|u^{(i-1)}\|_{L^\infty_t(C^{2+\gamma}_{\mathrm{b},\dist})}^{\gamma}\Bigg)\sum_{k=1}^{2}\|\bb_k\|_{L^\infty_t(B^{\beta_k}_{1,1,\dist})}\|D_ku^{(i-1)}\|_{L^\infty_t(C^{\gamma}_{\mathrm{b},\dist})}\|v^{i-1,i-2}\|_{L^\infty_t(C^{2+\gamma-\varepsilon}_{\mathrm{b},\dist})}T^{\frac{\varepsilon}{2}}.
    \end{split}
\end{align}

\quad\textbf{Control on $\Delta_\text{source-diag}^{\bXi,\tilde{\bXi}'}(t_0,T,\bx,\bx')$.} Here, we can still profit from the cancellation tools after writing Taylor expansion and cancellation in the second variable:
\begin{align*}
    &\Big|\int_{t_0}^{T}\int_{\R^{2d}}\big(\tilde{p}^{(i),(\tau,\bXi)}(t,s,\bx,\by)-\tilde{p}^{(i),(\tau,\tilde{\bXi}')}(t,s,\bx',\by)\big)f^{i-1,i-2}(s,\by)d\by ds\Big|\Bigg|_{(\tau,\bXi,\tilde{\bXi}')=(t,\bx,\bx)}\\
    &=\Big|\int_{t_0}^{T}\int_{\R^{2d}}\int_0^1D_{\bx_2}\tilde{p}^{(i),(\tau,\bXi)}(t,s,\bx+\lambda(\bx'-\bx),\by)\cdot(\bx'_2-\bx_2)\big(f^{i-1,i-2}(s,\by)-f^{i-1,i-2}(s,\by_1,\bm^{(i),(\tau,\bXi),2}_{s,t}(\bx+\lambda(\bx'-\bx)))\big)d\lambda d\by ds\Big|\Bigg|_{(\tau,\bXi)=(t,\bx)}\\
    &\leq |\bx'_2-\bx_2|\int_{t_0}^{T}\|f^{i-1,i-2}(s,\cdot)\|_{C^\gamma_{\mathrm{b},\dist}}\int_0^1\int_{\R^{2d}}|D_{\bx_2}\tilde{p}^{(i),(\tau,\bXi)}(t,s,\bx+\lambda(\bx'-\bx),\by)|\dist(\by,\bm^{(i),(\tau,\bXi)}_{s,t}(\bx+\lambda(\bx'-\bx)))^{\gamma}d\by d\lambda ds\Bigg|_{(\tau,\bXi)=(t,\bx)}\\
    &\leq C\sum_{k=1}^{2}\|\bb_k\|_{L^\infty_t(B^{\beta_k}_{1,1,\dist})}\|D_ku^{(i-1)}\|_{L^\infty_t(C^{\gamma}_{\mathrm{b},\dist})}\|v^{i-1,i-2}\|_{L^\infty_t(C^{2+\gamma-\varepsilon}_{\mathrm{b},\dist})}|\bx'_2-\bx_2|\int_{t_0}^{T}(s-t)^{-\frac{3}{2}+\frac{\gamma}{2}}ds,
\end{align*}
where Lemma \ref{lemma-gaussian-density-bound} was used for the last inequality. Using \eqref{ineq-diag-space-time-bound} with $\eta=\gamma-\varepsilon$ and $j=2$, we obtain
\begin{align}
    \label{ineq-v-source-loc-diag-final}
    \begin{split}
        &\sup_{\stackrel{(t,\bx,\bx')\in[0,T]\times\R^{2d}\times\R^{2d}:}{T-t\geq c_0\dist(\bx,\bx')^2}}|\Delta_\text{source-diag}^{\bXi,\tilde{\bXi}'}(t_0,T,\bx,\bx')|\dist(\bx,\bx')^{-(2+\gamma-\varepsilon)}\\
        &\leq Cc_0^{-\frac{3}{2}+\frac{\gamma-\varepsilon}{2}}\sum_{k=1}^{2}\|\bb_k\|_{L^\infty_t(B^{\beta_k}_{1,1,\dist})}\|D_ku^{(i-1)}\|_{L^\infty_t(C^{\gamma}_{\mathrm{b},\dist})}\|v^{i-1,i-2}\|_{L^\infty_t(C^{2+\gamma-\varepsilon}_{\mathrm{b},\dist})}T^{\frac{\varepsilon}{2}}.
    \end{split}
\end{align}

\quad\textbf{Control on $\Delta_\text{pert-off-diag}^{\bXi,\bXi'}(t,t_0,\bx,\bx')$.} Identically to the globally off-diagonal regime, we easily have
\begin{align}
    \label{ineq-v-pert-loc-off-diag-final}
    \begin{split}
        &\sup_{\stackrel{(t,\bx,\bx')\in[0,T]\times\R^{2d}\times\R^{2d}:}{T-t\geq c_0\dist(\bx,\bx')^2}}|\Delta_\text{pert-off-diag}^{\bXi,\bXi'}(t,t_0,\bx,\bx')|\dist(\bx,\bx')^{-(2+\gamma-\varepsilon)}\\
        &\leq Cc_0^{1+\frac{\gamma-\varepsilon}{2}}\sum_{k=1}^{2}\|\bb_k\|_{L^\infty_t(B^{\beta_k}_{1,1,\dist})}\|u^{(i-1)}\|_{L^\infty_t(C^{2+\gamma}_{\mathrm{b},\dist})}\|v^{i,i-1}\|_{L^\infty_t(C^{2+\gamma-\varepsilon}_{\mathrm{b},\dist})}.
    \end{split}
\end{align}

\quad\textbf{Control on $\Delta_\text{pert-diag-nondeg}^{\bXi,\tilde{\bXi}'}(t_0,T,\bx,\bx')$.} Similarly to $D^2_1\Delta_\text{pert-diag-nondeg}^{\bXi,\tilde{\bXi}'}(t_0,T,\bx,\bx')$, we have
\begin{align*}
    &|\Delta_\text{pert-diag-nondeg}^{\bXi,\tilde{\bXi}'}(t_0,T,\bx,\bx')|\\
    &=\Big|\int_{t_0}^T\int_{\R^{2d}}\int_0^1D_{\bx_2}\tilde{p}^{(i),(\tau,\bXi)}(t,s,\bx+\lambda(\bx'-\bx),\by)\cdot(\bx'_2-\bx_2)\otimes\Delta_{\bb_1}^{(i)}(t,s,\btheta^{(i)}_{s,\tau}(\bXi),\by,u^{(i-1)})\cdot D_1v^{i,i-1}(s,\by)d\lambda d\by ds\Big|\Bigg|_{(\tau,\bXi)=(t,\bx)}\\
    &\leq|\bx'_2-\bx_2|\int_{t_0}^T\|\tilde{\bb}_{1,T}(s,\cdot)\ast u^{(i-1)}_s\|_{C^{\gamma}_{\dist}}\\
    &\quad\cdot\int_0^1\int_{\R^{2d}}|D_{\bx_2}\tilde{p}^{(i),(\tau,\bXi)}(t,s,\bx+\lambda(\bx'-\bx),\by)|\dist(\by,\btheta^{(i)}_{s,\tau}(\bXi))^{\gamma}|D_1v^{i,i-1}(s,\by)|d\by d\lambda ds\Bigg|_{(\tau,\bXi)=(t,\bx)}\\
    &\leq C\|\bb_1\|_{L^\infty_t(B^{\beta_1}_{1,1,\dist})}\|u^{(i-1)}\|_{L^\infty_t(C^{2+\gamma-\varepsilon}_{\mathrm{b},\dist})}\|D_1v^{i,i-1}\|_{L^\infty_t(L^\infty_x)}|\bx'_2-\bx_2|\int_{t_0}^T(s-t)^{-\frac{3}{2}+\frac{\gamma}{2}}ds,
\end{align*}
where we used \ref{ineq-proxy-scaling} and \eqref{ineq-proxy-smoothing} of Lemma \ref{lemma-gaussian-density-bound}. The control \eqref{ineq-diag-space-time-bound} on the sum in the last identity with $\eta=\gamma-\varepsilon$, $j=2$, yields
\begin{align}
    \label{ineq-v-nondeg-pert-loc-diag-final}
    \begin{split}
        &\sup_{\stackrel{(t,\bx,\bx')\in[0,T]\times\R^{2d}\times\R^{2d}:}{T-t\geq c_0\dist(\bx,\bx')^2}}|\Delta_\text{pert-diag-nondeg}^{\bXi,\tilde{\bXi}'}(t_0,T,\bx,\bx')|\dist(\bx,\bx')^{-(2+\gamma-\varepsilon)}\\
        &\leq Cc_0^{-\frac{3}{2}+\frac{\gamma-\varepsilon}{2}}\|\bb_1\|_{L^\infty_t(B^{\beta_1}_{1,1,\dist})}\|u^{(i-1)}\|_{L^\infty_t(C^{2+\gamma}_{\mathrm{b},\dist})}\|v^{i,i-1}\|_{L^\infty_t(C^{2+\gamma-\varepsilon}_{\mathrm{b},\dist})}T^{\frac{\varepsilon}{2}},
    \end{split}
\end{align}
similarly to \eqref{ineq-v-source-loc-diag-final}.

\quad\textbf{Control on $\Delta_\text{pert-diag-deg}^{\bXi,\tilde{\bXi}'}(t_0,T,\bx,\bx')$.} Similarly to \eqref{ineq-D2v-1-pert-deg-loc-diag-final}, from Lemma \ref{lemma-sup-deg-pert} and \eqref{ineq-diag-space-time-bound},
\begin{align*}
    &|\Delta_\text{pert-diag-deg}^{\bXi,\tilde{\bXi}'}(t_0,T,\bx,\bx')|\\
    &\leq\Big|\int_{t_0}^T\int_{\R^{2d}}\int_0^1D_{\bx_2}\tilde{p}^{(i),(\tau,\bXi)}(t,s,\bx+\lambda(\bx'_2-\bx_2),\by)\cdot(\bx'-\bx)\Delta_{\bb_2}^{(i)}(s,\btheta^{(i)}_{s,\tau}(\bXi),\by,u^{(i-1)})\cdot D_2v^{i,i-1}(s,\by)d\lambda d\by ds\Big|\Bigg|_{(\tau,\bXi)=(t,\bx)}\\
    &\leq C\|\bb_2\|_{L^\infty_t(B^{\beta_2}_{1,1,\dist})}\|u^{(i-1)}\|_{L^\infty_t(C^{2+\gamma}_{\mathrm{b},\dist})}\|v^{i,i-1}\|_{L^\infty_t(C^{2+\gamma-\varepsilon}_{\mathrm{b},\dist})}|\bx'_2-\bx_2|\int_{t_0}^{T}(s-t)^{-\frac{3}{2}+\frac{\gamma-\varepsilon}{2}}ds\\
    &\leq Cc_0^{-\frac{3}{2}+\frac{\gamma-\varepsilon}{2}}\|\bb_2\|_{L^\infty_t(B^{\beta_2}_{1,1,\dist})}\|u^{(i-1)}\|_{L^\infty_t(C^{2+\gamma}_{\mathrm{b},\dist})}\|v^{i,i-1}\|_{L^\infty_t(C^{2+\gamma-\varepsilon}_{\mathrm{b},\dist})}\dist(\bx,\bx')^{2+\gamma-\varepsilon}.
\end{align*}

And so,
\begin{align}
    \label{ineq-v-deg-pert-loc-diag-final}
    \begin{split}
        &\sup_{\stackrel{(t,\bx,\bx')\in[0,T]\times\R^{2d}\times\R^{2d}:}{T-t\geq c_0\dist(\bx,\bx')^2}}|\Delta_\text{pert-diag-deg}^{\bXi,\tilde{\bXi}'}(t_0,T,\bx,\bx')|\dist(\bx,\bx')^{-(2+\gamma-\varepsilon)}\\
        &\leq Cc_0^{-\frac{3}{2}+\frac{\gamma-\varepsilon}{2}}\|\bb_2\|_{L^\infty_t(B^{\beta_2}_{1,1,\dist})}\|u^{(i-1)}\|_{L^\infty_t(C^{2+\gamma}_{\mathrm{b},\dist})}\|v^{i,i-1}\|_{L^\infty_t(C^{2+\gamma-\varepsilon}_{\mathrm{b},\dist})}.
    \end{split}
\end{align}

\quad\textbf{Control on $\Delta_\text{discont}^{\bXi',\tilde{\bXi}'}(t,t_0,\bx')$.} We perform the same tranform as for $D^2_1\Delta_\text{discont}^{\bXi',\tilde{\bXi}'}(t,t_0,\bx')$:
\begin{align*}
    &\Big|\int_{\R^{2d}}\big(\tilde{p}^{(i),(\tau,\bXi')}(t,t_0,\bx',\by)-\tilde{p}^{(i),(\tau,\tilde{\bXi}')}(t,t_0,\bx',\by)\big)v^{i,i-1}(t_0,\by)d\by \Big|\Bigg|_{(\tau,\bXi',\tilde{\bXi}')=(t,\bx',\bx)}\\
    &\leq\Bigg|\int_{\R^{2d}}\tilde{p}^{(i),(\tau,\bXi')}(t,t_0,\bx',\by)\big(v^{i,i-1}(t_0,\by)-v^{i,i-1}(t_0,\by_1,\bm^{(i),(\tau,\bXi'),2}_{t_0,t}(\bx'))\big)d\by \\
    &\quad-\int_{\R^{2d}}\tilde{p}^{(i),(\tau,\tilde{\bXi}')}(t,t_0,\bx',\by)\big(v^{i,i-1}(t_0,\by)-v^{i,i-1}(t_0,\by_1,\bm^{(i),(\tau,\tilde{\bXi}'),2}_{t_0,t}(\bx'))\big)d\by \Bigg|\Bigg|_{(\tau,\bXi',\tilde{\bXi}')=(t,\bx',\bx)}\\
    &\quad+\Bigg|\int_{\R^{2d}}\tilde{p}^{(i),(\tau,\bXi')}(t,t_0,\bx',\by)\int_0^1(1-\lambda)\trace\Big(\big(D^{2}_{\bx_1}v^{i,i-1}(t_0,\bm^{(i),(\tau,\bXi'),1}_{t_0,t}(\bx')\\
    &\qquad+\lambda(\by_1-\bm^{(i),(\tau,\bXi'),1}_{t_0,t}(\bx')),\bm^{(i),(\tau,\bXi'),2}_{t_0,t}(\bx'))-D^{2}_{\bx_1}v^{i,i-1}(t_0,\bm^{(i),(\tau,\bXi')}_{t_0,t}(\bx'))\big)(\by_1-\bm^{(i),(\tau,\bXi'),1}_{t_0,t}(\bx'))^{\otimes2}\Big)d\lambda d\by \\
    &\qquad-\int_{\R^{2d}}\tilde{p}^{(i),(\tau,\tilde{\bXi}')}(t,t_0,\bx',\by)\int_0^1(1-\lambda)\trace\Big(\big(D^{2}_{\bx_1}v^{i,i-1}(t_0,\bm^{(i),(\tau,\tilde{\bXi}'),1}_{t_0,t}(\bx')\\
    &\qquad+\lambda(\by_1-\bm^{(i),(\tau,\tilde{\bXi}'),1}_{t_0,t}(\bx')),\bm^{(i),(\tau,\tilde{\bXi}'),2}_{t_0,t}(\bx'))-D^{2}_{\bx_1}v^{i,i-1}(t_0,\bm^{(i),(\tau,\tilde{\bXi}')}_{t_0,t}(\bx'))\big)(\by_1-\bm^{(i),(\tau,\tilde{\bXi}'),1}_{t_0,t}(\bx'))^{\otimes2}\Big)d\lambda d\by \Bigg|\Bigg|_{(\tau,\bXi',\tilde{\bXi}')=(t,\bx',\bx)}\\
    &\quad+\frac{1}{2}\Bigg|\int_{\R^{2d}}\tilde{p}^{(i),(\tau,\bXi')}(t,t_0,\bx',\by)\trace\Big(D^{2}_{\bx_1}v^{i,i-1}(t_0,\bm^{(i),(\tau,\bXi')}_{t_0,t}(\bx'))(\by_1-\bm^{(i),(\tau,\bXi'),1}_{t_0,t}(\bx'))^{\otimes2}\Big)d\by \\
    &\qquad-\int_{\R^{2d}}\tilde{p}^{(i),(\tau,\tilde{\bXi}')}(t,t_0,\bx',\by)\trace\Big(D^{2}_{\bx_1}v^{i,i-1}(t_0,\bm^{(i),(\tau,\tilde{\bXi}')}_{t_0,t}(\bx'))(\by_1-\bm^{(i),(\tau,\tilde{\bXi}'),1}_{t_0,t}(\bx'))^{\otimes2}\Big)d\by \Bigg|\Bigg|_{(\tau,\bXi',\tilde{\bXi}')=(t,\bx',\bx)}\\
    &=:\Big(|\Delta_\text{discont-1}^{\bXi',\tilde{\bXi}'}(t,t_0,\bx')|+|\Delta_\text{discont-2}^{\bXi',\tilde{\bXi}'}(t,t_0,\bx')|+|\Delta_\text{discont-3}^{\bXi',\tilde{\bXi}'}(t,t_0,\bx')|\Big)\Bigg|_{(\tau,\bXi',\tilde{\bXi}')=(t,\bx',\bx)}.
\end{align*}

Here, we seek for time gain since time and space are equivalent. The terms $|\Delta_\text{discont-1}^{\bXi',\tilde{\bXi}'}(t,t_0,\bx')|$ and $|\Delta_\text{discont-2}^{\bXi',\tilde{\bXi}'}(t,t_0,\bx')|$ are handled as previously by applying Lemma \ref{lemma-gaussian-density-bound}:
\begin{align*}
    |\Delta_\text{discont-1}^{\bXi',\tilde{\bXi}'}(t,t_0,\bx')|&\leq\|v^{i,i-1}(t_0,\cdot)\|_{C^{2+\gamma-\varepsilon}_{\dist}}\Big(\int_{\R^{2d}}\tilde{p}^{(i),(\tau,\bXi')}(t,t_0,\bx',\by)\dist(\by,\btheta^{(i)}_{t_0,\tau}(\bXi'))^{2+\gamma-\varepsilon}d\by \\
    &\quad+\int_{\R^{2d}}\tilde{p}^{(i),(\tau,\tilde{\bXi}')}(t,t_0,\bx',\by)\dist(\by,\btheta^{(i)}_{t_0,\tau}(\tilde{\bXi}'))^{2+\gamma-\varepsilon}d\by \Big)\Bigg|_{(\tau,\bXi',\tilde{\bXi}')=(t,\bx',\bx)}\\
    &\leq 2C\|v^{i,i-1}\|_{L^\infty_t(C^{2+\gamma-\varepsilon}_{\mathrm{b},\dist})}(t_0-t)^{1+\frac{\gamma-\varepsilon}{2}}\\
    &=2Cc_0^{1+\frac{\gamma-\varepsilon}{2}}\|v^{i,i-1}\|_{L^\infty_t(C^{2+\gamma-\varepsilon}_{\mathrm{b},\dist})}\dist(\bx,\bx')^{2+\gamma-\varepsilon}
\end{align*}
and
\begin{align*}
    |\Delta_\text{discont-2}^{\bXi',\tilde{\bXi}'}(t,t_0,\bx')|&\leq C\|D^{2}_{1}v^{i,i-1}(t_0,\cdot)\|_{C^{\gamma-\varepsilon}_{\dist}}\Big(\int_{\R^{2d}}\bar{p}^{(i),(\tau,\bXi')}(t,t_0,\bx',\by)|\by_1-\btheta^{(i),1}_{t_0,\tau}(\bXi')|^{2+\gamma-\varepsilon}d\by \\
    &\quad+\int_{\R^{2d}}\bar{p}^{(i),(\tau,\tilde{\bXi}')}(t,t_0,\bx',\by)|\by_1-\btheta^{(i),1}_{t_0,\tau}(\tilde{\bXi}')|^{2+\gamma-\varepsilon}d\by \Big)\Bigg|_{(\tau,\bXi',\tilde{\bXi}')=(t,\bx',\bx)}\\
    &\leq C\|v^{i,i-1}\|_{L^\infty_t(C^{2+\gamma-\varepsilon}_{\dist})}(t_0-t)^{1+\frac{\gamma-\varepsilon}{2}}\\
    &=2Cc_0^{1+\frac{\gamma-\varepsilon}{2}}\|v^{i,i-1}\|_{L^\infty_t(C^{2+\gamma-\varepsilon}_{\mathrm{b},\dist})}\dist(\bx,\bx')^{2+\gamma-\varepsilon}.
\end{align*}

The third term $|\Delta_\text{discont-3}^{\bXi',\tilde{\bXi}'}(t,t_0,\bx')|$ writes as follows:
\begin{align*}
    |\Delta_\text{discont-3}^{\bXi',\tilde{\bXi}'}(t,t_0,\bx')|&=\frac{1}{2}\Big|\trace\Big(D^{2}_{\bx_1}v^{i,i-1}(\btheta^{(i)}_{t_0,\tau}(\bXi))[\tilde{\bK}^{\bXi'}_{t_0,t}]_{1,1}-D^{2}_{\bx_1}v^{i,i-1}(\btheta^{(i)}_{t_0,\tau}(\tilde{\bXi}'))[\tilde{\bK}^{\tilde{\bXi}'}_{t_0,t}]_{1,1}\Big)\Big|\\
    &\leq\frac{1}{2}\Big|\trace\Big(\big(D^{2}_{\bx_1}v^{i,i-1}(t_0,\btheta^{(i)}_{t_0,\tau}(\bXi'))-D^{2}_{\bx_1}v^{i,i-1}(t_0,\btheta^{(i)}_{t_0,\tau}(\tilde{\bXi}'))\big)[\tilde{\bK}^{\bXi'}_{t_0,t}]_{1,1}\Big)\Big|\\
    &\quad+\frac{1}{2}\Big|\trace\Big(D^{2}_{\bx_1}v^{i,i-1}(t_0,\btheta^{(i)}_{t_0,\tau}(\tilde{\bXi}'))\big([\tilde{\bK}^{\bXi'}_{t_0,t}]_{1,1}-[\tilde{\bK}^{\tilde{\bXi}'}_{t_0,t}]_{1,1}\big)\Big)\Big|.
\end{align*}

The first term of the sum above is bounded using Lemma \ref{lemma-flow-properties} and \cite[Lemma 6]{chaudruderaynalDegenerateSchauder}:
\begin{align*}
    &\frac{1}{2}\Big|\trace\Big(\big(D^{2}_{\bx_1}v^{i,i-1}(t_0,\btheta^{(i)}_{t_0,\tau}(\bXi'))-D^{2}_{\bx_1}v^{i,i-1}(t_0,\btheta^{(i)}_{t_0,\tau}(\tilde{\bXi}'))\big)[\tilde{\bK}^{\bXi'}_{t_0,t}]_{1,1}\Big)\Big|\Bigg|_{(\tau,\bXi',\tilde{\bXi}')=(t,\bx',\bx)}\\
    &\leq\frac{1}{2}\|D^{2}_{\bx_1}v^{i,i-1}(t_0,\cdot)\|_{C^{\gamma-\varepsilon}_{\dist}}\dist(\btheta^{(i)}_{t_0,\tau}(\bXi'),\btheta^{(i)}_{t_0,\tau}(\tilde{\bXi}'))^{\gamma-\varepsilon}(t_0-t)\Bigg|_{(\tau,\bXi',\tilde{\bXi}')=(t,\bx',\bx)}\\
    &\leq Cc_0^{1+\frac{\gamma-\varepsilon}{3}}\Big(\sum_{k=1}^{2}\|\bb_k\|_{L^\infty_t(B^{\beta_k}_{1,1,\dist})}\Big)^{\gamma-\varepsilon}\|u^{(i-1)}\|_{L^\infty_t(C^{2+\gamma}_{\mathrm{b},\dist})}^{\gamma-\varepsilon}\|v^{i,i-1}\|_{L^\infty_t(C^{2+\gamma}_{\dist})}\dist(\bx,\bx')^{2+\gamma-\varepsilon}.
\end{align*}

The second term of the sum is bounded applying \cite[Lemma 6]{chaudruderaynalDegenerateSchauder}:
\begin{align*}
    &\frac{1}{2}\Big|\trace\Big(D^{2}_{\bx_1}v^{i,i-1}(t_0,\btheta^{(i)}_{t_0,\tau}(\tilde{\bXi}'))\big([\tilde{\bK}^{\bXi'}_{t_0,t}]_{1,1}-[\tilde{\bK}^{\tilde{\bXi}'}_{t_0,t}]_{1,1}\big)\Big)\Big|\Bigg|_{(\tau,\bXi',\tilde{\bXi}')=(t,\bx',\bx)}\\
    &\leq C\|D^{2}_{\bx_1}v^{i,i-1}(t_0,\cdot)\|_{C^{\gamma-\varepsilon}_{\mathrm{b},\dist}}\Big(\sum_{k=1}^{2}\|\bb_k\|_{L^\infty_t(B^{\beta_k}_{1,1,\dist})}\Big)\|u^{(i-1)}\|_{L^\infty_t(C^{2+\gamma}_{\mathrm{b},\dist})}(t_0-t)\Big((t_0-t)^{\frac{\gamma}{2}}+\dist(\bx,\bx')^{\gamma}\Big)\\
    &\leq Cc_0^{1-\frac{\varepsilon}{2}}\Big(\sum_{k=1}^{2}\|\bb_k\|_{L^\infty_t(B^{\beta_k}_{1,1,\dist})}\Big)\|u^{(i-1)}\|_{L^\infty_t(C^{2+\gamma}_{\mathrm{b},\dist})}\|v^{i,i-1}\|_{L^\infty_t(C^{2+\gamma-\varepsilon}_{\mathrm{b},\dist})}\dist(\bx,\bx')^{2+\gamma-\varepsilon}(T-t)^{\frac{\varepsilon}{2}}.
\end{align*}

Therefore,
\begin{align*}
    &|\Delta_\text{discont-3}^{\bXi',\tilde{\bXi}'}(t,t_0,\bx')|\\
    &\leq Cc_0^{1-\frac{\varepsilon}{2}}\Bigg(\Big(\sum_{k=1}^{2}\|\bb_k\|_{L^\infty_t(B^{\beta_k}_{1,1,\dist})}\Big)^{\gamma-\varepsilon}\|u^{(i-1)}\|_{L^\infty_t(C^{2+\gamma}_{\mathrm{b},\dist})}^{\gamma-\varepsilon}\\
    &\quad+\sum_{k=1}^{2}\|\bb_k\|_{L^\infty_t(B^{\beta_k}_{1,1,\dist})}\|u^{(i-1)}\|_{L^\infty_t(C^{2+\gamma}_{\mathrm{b},\dist})}(T-t)^{\frac{\varepsilon}{2}}\Bigg)\|v^{i,i-1}\|_{L^\infty_t(C^{2+\gamma-\varepsilon}_{\mathrm{b},\dist})}\dist(\bx,\bx')^{2+\gamma-\varepsilon}.
\end{align*}

Finally,
\begin{align}
    \label{ineq-v-discontinuity-final}
    \begin{split}
        &\sup_{\stackrel{(t,\bx,\bx')\in[0,T]\times\R^{2d}\times\R^{2d}:}{T-t\geq c_0\dist(\bx,\bx')^2}}|\Delta_\text{discont}^{\bXi',\tilde{\bXi}'}(t,t_0,\bx')|\dist(\bx,\bx')^{-(2+\gamma-\varepsilon)}\\
        &\leq Cc_0^{1-\frac{\varepsilon}{2}}\Bigg(1+\Big(\sum_{k=1}^{2}\|\bb_k\|_{L^\infty_t(B^{\beta_k}_{1,1,\dist})}\Big)^{\gamma-\varepsilon}\|u^{(i-1)}\|_{L^\infty_t(C^{2+\gamma}_{\mathrm{b},\dist})}^{\gamma-\varepsilon}\\
        &\quad+\sum_{k=1}^{2}\|\bb_k\|_{L^\infty_t(B^{\beta_k}_{1,1,\dist})}\|u^{(i-1)}\|_{L^\infty_t(C^{2+\gamma}_{\mathrm{b},\dist})}T^{\frac{\varepsilon}{2}}\Bigg)\|v^{i,i-1}\|_{L^\infty_t(C^{2+\gamma-\varepsilon}_{\mathrm{b},\dist})}.
    \end{split}
\end{align}

\vspace{2mm}

Hence, combining the off-diagonal controls \eqref{ineq-v-source-off-diag}, \eqref{ineq-v-pert-off-diag} and the diagonal controls \eqref{ineq-v-source-loc-off-diag-final}, \eqref{ineq-v-source-loc-diag-final}, \eqref{ineq-v-pert-loc-off-diag-final}, \eqref{ineq-v-nondeg-pert-loc-diag-final}, \eqref{ineq-v-deg-pert-loc-diag-final}, \eqref{ineq-v-discontinuity-final}, we obtain
\begin{align}
    \label{ineq-v-deg-holder-final}
    \begin{split}
        &\sup_{(t,\bx_1)\in[0,T]\times\R^d}[v^{i,i-1}(t,\bx_1,\cdot)]_{2+\gamma-\varepsilon,\dist}\\
        &\leq C\Bigg(c_0^{-\frac{3}{2}+\frac{\gamma-\varepsilon}{2}}+c_0^{1-\frac{\varepsilon}{2}}\Big(1+\Big(\sum_{k=1}^{2}\|\bb_k\|_{L^\infty_t(B^{\beta_k}_{1,1,\dist})}\Big)^{\gamma}\|u^{(i-1)}\|_{L^\infty_t(C^{2+\gamma}_{\mathrm{b},\dist})}^{\gamma}\Big)\Bigg)\\
        &\quad\cdot\sum_{k=1}^{2}\|\bb_k\|_{L^\infty_t(B^{\beta_k}_{1,1,\dist})}\|D_{k}u^{(i-1)}\|_{L^\infty_t(C^{\gamma}_{\mathrm{b},\dist})}\|v^{i-1,i-2}\|_{L^\infty_t(C^{2+\gamma-\varepsilon}_{\mathrm{b},\dist})}T^{\frac{\varepsilon}{2}}\\
        &\quad+C\Big(c_0^{-\frac{3}{2}+\frac{\gamma-\varepsilon}{2}}+c_0^{1+\frac{\gamma-\varepsilon}{2}}\Big)\sum_{k=1}^{2}\|\bb_k\|_{L^\infty_t(B^{\beta_k}_{1,1,\dist})}\|u^{(i-1)}\|_{L^\infty_t(C^{2+\gamma}_{\mathrm{b},\dist})}\|v^{i,i-1}\|_{L^\infty_t(C^{2+\gamma-\varepsilon}_{\mathrm{b},\dist})}\\
        &\quad+Cc_0^{1-\frac{\varepsilon}{2}}\Bigg(1+\Big(\sum_{k=1}^{2}\|\bb_k\|_{L^\infty_t(B^{\beta_k}_{1,1,\dist})}\Big)^{\gamma-\varepsilon}\|u^{(i-1)}\|_{L^\infty_t(C^{2+\gamma}_{\mathrm{b},\dist})}^{\gamma-\varepsilon}\\
        &\quad+\sum_{k=1}^{2}\|\bb_k\|_{L^\infty_t(B^{\beta_k}_{1,1,\dist})}\|u^{(i-1)}\|_{L^\infty_t(C^{2+\gamma}_{\mathrm{b},\dist})}T^{\frac{\varepsilon}{2}}\Bigg)\|v^{i,i-1}\|_{L^\infty_t(C^{2+\gamma-\varepsilon}_{\mathrm{b},\dist})}.
    \end{split}
\end{align}

\vspace{1mm}

Combining \eqref{ineq-D2v-1-holder-final} and \eqref{ineq-v-deg-holder-final} and simplifying the constants, we retrieve exactly \eqref{ineq-D2v-1-full-holder-final}. Now, using Lemma \ref{lemma-v-sup-norms} and \ref{lemma-v-holder-moduli}, we have the final control on the norms \eqref{ineq-v-alpha-2-norm}. We have
\begin{align*}
    &\|v^{i,i-1}\|_{L^\infty_t(C^{2+\gamma-\varepsilon}_{\mathrm{b},\dist})}\\
    &\leq C\Bigg(c_0^{-\frac{3}{2}+\frac{\gamma-\varepsilon}{2}}+c_0^{1-\frac{\varepsilon}{2}}\Big(\sum_{k=1}^{2}\|\bb_k\|_{L^\infty_t(B^{\beta_k}_{1,1,\dist})}\Big)^{\gamma}\|u^{(i-1)}\|_{L^\infty_t(C^{2+\gamma}_{\mathrm{b},\dist})}^{\gamma}\Bigg)\\
    &\quad\cdot\sum_{k=1}^{2}\|\bb_k\|_{L^\infty_t(B^{\beta_k}_{1,1,\dist})}\|D_{k}u^{(i-1)}\|_{L^\infty_t(C^{\gamma}_{\mathrm{b},\dist})}\|v^{i-1,i-2}\|_{L^\infty_t(C^{2+\gamma-\varepsilon}_{\mathrm{b},\dist})}T^{\frac{\varepsilon}{2}}\\
    &\quad+C\Big(c_0^{-\frac{3}{2}+\frac{\gamma-\varepsilon}{2}}+c_0^{\frac{\gamma-\varepsilon}{2}}+T^{\frac{\gamma-\varepsilon}{2}}\Big)\sum_{k=1}^{2}\|\bb_k\|_{L^\infty_t(B^{\beta_k}_{1,1,\dist})}\|u^{(i-1)}\|_{L^\infty_t(C^{2+\gamma}_{\mathrm{b},\dist})}\|v^{i,i-1}\|_{L^\infty_t(C^{2+\gamma-\varepsilon}_{\mathrm{b},\dist})}\\
    &\quad+Cc_0^{1-\frac{\varepsilon}{2}}\Bigg[1+\Big(\sum_{k=1}^{2}\|\bb_k\|_{L^\infty_t(B^{\beta_k}_{1,1,\dist})}\Big)^{\gamma-\varepsilon}\|u^{(i-1)}\|_{L^\infty_t(C^{2+\gamma}_{\mathrm{b},\dist})}^{\gamma-\varepsilon}\\
    &\quad+\sum_{k=1}^{2}\|\bb_k\|_{L^\infty_t(B^{\beta_k}_{1,1,\dist})}\|u^{(i-1)}\|_{L^\infty_t(C^{2+\gamma}_{\mathrm{b},\dist})}T^{\frac{\varepsilon}{2}}\Bigg]\|v^{i,i-1}\|_{L^\infty_t(C^{2+\gamma-\varepsilon}_{\mathrm{b},\dist})}.
\end{align*}

Thanks to Lemma \ref{lemma-u-reg} and Lemma \ref{lemma-D2u-reg}, which guarantee uniform estimates on $\|u^{(i-1)}\|_{L^\infty_t(C^{2+\gamma}_{\mathrm{b},\dist})}$ and $\|D_{2}u^{(i-1)}\|_{L^\infty_t(C^{\gamma}_{\mathrm{b},\dist})}$ and thanks to the smallness condition \eqref{conditions-b-addit}, we deduce that there exists a constant $C^{\text{contr}}(T,\mu_0,\bb)>0$ independent of $i$, such that
\begin{align*}
    \|v^{i,i-1}\|_{L^\infty_t(C^{2+\gamma-\varepsilon}_{\mathrm{b},\dist})}\leq C^{\text{contr}}(T,\mu_0,\bb)T^{\frac{\varepsilon}{2}}\|v^{i-1,i-2}\|_{L^\infty_t(C^{2+\gamma-\varepsilon}_{\mathrm{b},\dist})},\quad\forall i\geq1.
\end{align*}

\section{Proof of the time continuity of the density}
\label{appendix-continuity}

In this section, we prove Lemma \ref{lemma-continuity} about the equicontinuity of $u^{(i)}_m$ stated and used in Section \ref{section-pde-proof-uniform-derivative}. 

\vspace{3mm}

We show that for all $\bx\in K\subset\R^{2d}$, where $K$ denotes a compact subset of $\R^{2d}$, $t\in[0,T]\mapsto u^{(i)}_m(t,\bx)$ is continuous uniformly in $m\in\N$. The uniform continuity of $(t,x)\in[0,T]\times K\mapsto u^{(i)}_m(t,\bx)$ then follows additionally from the spatial regularity estimates given by Lemma \ref{lemma-u-reg}. As before, we drop the mollification parameter $m$.

\vspace{1mm}

For $h>0$, from the Duhamel representation of $u^{(i)}$ \eqref{def-u-i-duhamel}, let
\begin{align*}
    I_1^{h,(\tau,\bXi)}(t,\bx)&:=\int_{\R^{2d}}\big(\tilde{p}^{(i),(\tau,\bXi)}(t+h,T,\bx,\by)-\tilde{p}^{(i),(\tau,\bXi)}(t,T,\bx,\by)\big)\mu_0(\by)d\by,\\
    I_2^{h,(\tau,\bXi)}(t,\bx)&:=\int_{t+h}^T \int_{\R^{2d}}\big(\tilde{p}^{(i),(\tau,\bXi)}(t+h,s,\bx,\by)-\tilde{p}^{(i),(\tau,\bXi)}(t,s,\bx,\by)\big)\big(\mathcal{L}^{(i)}_s-\tilde{\mathcal{L}}^{(i),(\tau,\bXi)}_s\big)u^{(i)}(s,\by)d\by ds,\\
    I_3^{h,(\tau,\bXi)}(t,\bx)&:=\int_t^{t+h} \int_{\R^{2d}}\tilde{p}^{(i),(\tau,\bXi)}(t,s,\bx,\by)\big(\mathcal{L}^{(i)}_s-\tilde{\mathcal{L}}^{(i),(\tau,\bXi)}_s\big)u^{(i)}(s,\by)d\by ds.
\end{align*}

Clearly, $|u^{(i)}(t+h,\bx)-u^{(i)}(t,\by)|\leq|I_1^{h,(\tau,\bXi)}(t,\bx)|+|I_2^{h,(\tau,\bXi)}(t,\bx)|+|I_3^{h,(\tau,\bXi)}(t,\bx)|$. 

\vspace{2mm}
$\bullet$ We have directly that $|I_3^{h,(\tau,\bXi)}(t,\bx)|\xrightarrow[h\to0]{}0$ since from the integration by parts and \eqref{ineq-kernel-holder-bound},
\begin{align*}
    &\Big|\int_{\R^{2d}}\tilde{p}^{(i),(\tau,\bXi)}(t,s,\bx,\by)\big(\mathcal{L}^{(i)}_s-\tilde{\mathcal{L}}^{(i),(\tau,\bXi)}_s\big)u^{(i)}(s,\by)d\by\Big|\Bigg|_{(\tau,\bXi)=(t,\bx)}\\
    &\leq\Big|\int_{\R^{2d}}D_{\by_1}\tilde{p}^{(i),(\tau,\bXi)}(t,s,\bx,\by)\Delta_{\bb_1}^{(i)}(s,\btheta^{(i)}_{s,\tau}(\bXi),\by,u^{(i-1)})u^{(i)}(s,\by)d\by\Big|\Bigg|_{(\tau,\bXi)=(t,\bx)}\\
    &\quad+\Big|\int_{\R^{2d}}D_{\by_2}\tilde{p}^{(i),(\tau,\bXi)}(t,s,\bx,\by)\Delta_{\bb_2}^{(i)}(s,\btheta^{(i)}_{s,\tau}(\bXi),\by,u^{(i-1)})u^{(i)}(s,\by)d\by\Big|\Big|_{(\tau,\bXi)=(t,\bx)}\\
    &\leq C\sum_{k=1}^{2}\|\bb_k\|_{L^\infty_t(B^{\beta_k}_{1,1,\dist})}\|u^{(i-1)}\|_{L^\infty_t(C^{2+\gamma}_{\mathrm{b},\dist})}\|u^{(i)}\|_{L^\infty_t(C^{2+\gamma}_{\mathrm{b},\dist})}\Big(\int_{\R^{2d}}|D_{\by_1}\tilde{p}^{(i),(\tau,\bXi)}(t,s,\bx,\by)|\dist(\by,\btheta^{(i)}_{s,\tau}(\bXi))^{\gamma}d\by\\
    &\quad+\int_{\R^{2d}}|D_{\by_2}\tilde{p}^{(i),(\tau,\bXi)}(t,s,\bx,\by)|\dist(\by,\btheta^{(i)}_{s,\tau}(\bXi))^{1+\gamma}d\by\Big)\Big|_{(\tau,\bXi)=(t,\bx)},
\end{align*}
where also for the last inequality the supremum norm of $u^{(i)}$ was taken out. Then, applying \eqref{ineq-proxy-smoothing} from Lemma \ref{lemma-gaussian-density-bound} and considering $(\tau,\bXi)=(t,\bx)$, we derive an integrable time singularity:
\begin{align*}
    &\int_{\R^{2d}}|D_{\by_1}\tilde{p}^{(i),(\tau,\bXi)}(t,s,\bx,\by)|\dist(\by,\btheta^{(i)}_{s,\tau}(\bXi))^{\gamma}d\by+\int_{\R^{2d}}|D_{\by_2}\tilde{p}^{(i),(\tau,\bXi)}(t,s,\bx,\by)|\dist(\by,\btheta^{(i)}_{s,\tau}(\bXi))^{1+\gamma}d\by\\
    &\leq C\Big((s-t)^{-\frac{1}{2}+\frac{\gamma}{2}}+(s-t)^{-1+\frac{\gamma}{2}}\Big).
\end{align*}

$\bullet$ To handle the term with the initial data $I_1^{h,(\tau,\bXi)}$, we distinguish two positions of $h$ w.r.t. $(T-t-h)^{\frac{3}{2}}$, where the exponent corresponds to the largest possible time singularity in our setting. Assume first that $h\leq(T-t-h)^{\frac{3}{2}}$, i.e., the so-called time diagonal regime holds. Expanding the difference of the densities in $I_1^{h,(\tau,\bXi)}(t,\bx)$ in the backward time variable and exploiting cancellation technique, we have
\begin{align}
    \label{def-cont-I-1}
    \begin{split}
        |I_1^{h,(\tau,\bXi)}(t,\bx)|&=h\Big|\int_{\R^{2d}}\int_0^1\partial_r\tilde{p}^{(i),(\tau,\bXi)}(t+\lambda h,T,\bx,\by)\mu_0(\by)d\lambda d\by\Big|\\
        &=h\Big|\int_{\R^{2d}}\int_0^1\partial_r\tilde{p}^{(i),(\tau,\bXi)}(t+\lambda h,T,\bx,\by)\big(\mu_0(\by)-\mu_0(\bm^{(i),(\tau,\bXi)}_{T,t+\lambda h}(\bx))\big)d\lambda d\by\Big|.
    \end{split}
\end{align}

Since $\mu_0$ is assumed to be in $C^{2+\gamma}_{\mathrm{b},\dist}$, it is in particular Lipschitz in the non-degenerate variable. More precisely, we have
\begin{align}
    \label{ineq-mu-Lipschitz}
    |\mu_0(\by)-\mu_0(\bm^{(i),(\tau,\bXi)}_{T,t+\lambda h}(\bx))|\leq C\|\mu_0\|_{C^{2+\gamma}_{\mathrm{b},\dist}}\Big(\dist(\by,\bm^{(i),(\tau,\bXi)}_{T,t+\lambda h}(\bx))^{2+\gamma}+\dist(\by,\bm^{(i),(\tau,\bXi)}_{T,t+\lambda h}(\bx))\Big).
\end{align}

Then, recalling that $\tilde{p}^{(i),(\tau,\bXi)}$ satisfies the backward equation \eqref{pde-limit-proxy-density-i}, we can express its time derivative in terms of spatial derivatives:
\begin{align}
    \label{def-proxy-time-der-expression}
    \begin{split}
        \partial_r\tilde{p}^{(i),(\tau,\bXi)}(t+\lambda h,T,\bx,\by)=-\Big(\frac{1}{2}\Delta_{\bx_1}+(\tilde{\bb}_{1,T}(r,\cdot)\ast u^{(i-1)}_r)(\btheta^{(i)}_{r,\tau}(\bXi))\cdot D_{\bx_1}+\big(-\bx_{1}+(\tilde{\bb}_{2,T}(r,\cdot)\ast u^{(i-1)}_r)(\btheta^{(i)}_{r,\tau}(\bXi))\\
        \quad+D_{\bx_1}(\tilde{\bb}_{2,T}(r,\cdot)\ast u^{(i-1)}_r)(\btheta^{(i)}_{r,\tau}(\bXi))(\bx_1-\btheta^{(i),1}_{r,\tau}(\bXi))\big)\cdot D_{\bx_2}\Big)\tilde{p}^{(i),(\tau,\bXi)}(t+\lambda h,T,\bx,\by),
    \end{split}
\end{align}
and
\begin{align*}
    |I_1^{h,(\tau,\bXi)}(t,\bx)|&\leq\frac{1}{2}h\Big|\int_{\R^{2d}}\int_0^1\Delta_{\bx_1}\tilde{p}^{(i),(\tau,\bXi)}(t+\lambda h,T,\bx,\by)\big(\mu_0(\by)-\mu_0(\bm^{(i),(\tau,\bXi)}_{T,t+\lambda h}(\bx))\big)d\lambda d\by\Big|\\
    &\quad+h\Big|\int_{\R^{2d}}\int_0^1(\tilde{\bb}_{1,T}(r,\cdot)\ast u^{(i-1)}_r)(\btheta^{(i)}_{r,\tau}(\bXi))\cdot D_{\bx_1}\tilde{p}^{(i),(\tau,\bXi)}(t+\lambda h,T,\bx,\by)\big(\mu_0(\by)-\mu_0(\bm^{(i),(\tau,\bXi)}_{T,t+\lambda h}(\bx))\big)d\lambda d\by\Big|\\
    &\quad+h\Big|\int_{\R^{2d}}\int_0^1\big(-\bx_{1}+(\tilde{\bb}_{2,T}(r,\cdot)\ast u^{(i-1)}_r)(\btheta^{(i)}_{r,\tau}(\bXi))\\
    &\qquad+D_{\bx_1}(\tilde{\bb}_{2,T}(r,\cdot)\ast u^{(i-1)}_r)(\btheta^{(i)}_{r,\tau}(\bXi))(\bx_1-\btheta^{(i),1}_{r,\tau}(\bXi))\big)\cdot D_{\bx_2}\tilde{p}^{(i),(\tau,\bXi)}(t+\lambda h,T,\bx,\by)\big(\mu_0(\by)-\mu_0(\bm^{(i),(\tau,\bXi)}_{T,t+\lambda h}(\bx))\big)d\lambda d\by\Big|\\
    &=:|I_{1,1}^{h,(\tau,\bXi)}(t,\bx)|+|I_{1,2}^{h,(\tau,\bXi)}(t,\bx)|+|I_{1,3}^{h,(\tau,\bXi)}(t,\bx)|.
\end{align*}

To control the terms, we just use \eqref{ineq-mu-Lipschitz} and \eqref{ineq-proxy-smoothing} from Lemma \ref{lemma-gaussian-density-bound} for $(\tau,\bXi)=(t,\bx)$:
\begin{align*}
    |I_{1,1}^{h,(\tau,\bXi)}(t,\bx)|&\leq Ch\|\mu_0\|_{C^{2+\gamma}_{\mathrm{b},\dist}}\int_0^1\int_{\R^{2d}}|\Delta_{\bx_1}\tilde{p}^{(i),(\tau,\bXi)}(t+\lambda h,T,\bx,\by)|\Big(\dist(\by,\bm^{(i),(\tau,\bXi)}_{T,t+\lambda h}(\bx))^{2+\gamma}+\dist(\by,\bm^{(i),(\tau,\bXi)}_{T,t+\lambda h}(\bx))\Big)d\by\Big|_{(\tau,\bXi)=(t,\bx)} d\lambda\\
    &\leq Ch\|\mu_0\|_{C^{2+\gamma}_{\mathrm{b},\dist}}\int_0^1\Big((T-t-\lambda h)^{\frac{\gamma}{2}}+(T-t-\lambda h)^{-\frac{1}{2}}\Big)d\lambda\\
    &\leq C\|\mu_0\|_{C^{2+\gamma}_{\mathrm{b},\dist}}\frac{h}{(T-t-h)^{\frac{1}{2}}}.
\end{align*}

Using the fact that $\Big(\frac{h}{(T-t-h)^{\frac{3}{2}}}\Big)^{1-\varepsilon}\leq1$ for any $\varepsilon<1$, we can write
\begin{align*}
    \frac{h}{(T-t-h)^{\frac{1}{2}}}&=\Bigg(\frac{h}{(T-t-h)^{\frac{3}{2}}}\Bigg)^{1-\varepsilon}\Bigg(\frac{h}{(T-t-h)^{\frac{3}{2}}}\Bigg)^{\varepsilon}(T-t-h)\\
    &\leq h^{\varepsilon}(T-t-h)^{1-\frac{3\varepsilon}{2}}\xrightarrow[h\to0]{}0,\quad \text{for }\varepsilon<\frac{2}{3}.
\end{align*}

Therefore,
\begin{align*}
    |I_{1,1}^{h,(\tau,\bXi)}(t,\bx)|&\leq C\|\mu_0\|_{C^{2+\gamma}_{\mathrm{b},\dist}}h^{\varepsilon}(T-t-h)^{1-\frac{3\varepsilon}{2}}\xrightarrow[h\to0]{}0,\quad \text{for }\varepsilon<\frac{2}{3}.
\end{align*}

Similarly for the third term:
\begin{align*}
    |I_{1,3}^{h,(\tau,\bXi)}(t,\bx)|&\leq C(K)\int_0^1\int_{\R^{2d}}|D_{\bx_2}\tilde{p}^{(i),(\tau,\bXi)}(t+\lambda h,T,\bx,\by)|\big(\dist(\by,\bm^{(i),(\tau,\bXi)}_{T,t+\lambda h}(\bx))^{2+\gamma}+\dist(\by,\bm^{(i),(\tau,\bXi)}_{T,t+\lambda h}(\bx))\big)d\by\Big|_{(\tau,\bXi)=(t,\bx)} d\lambda\\
    &\leq C(K)\|\mu_0\|_{C^{2+\gamma}_{\mathrm{b},\dist}}\frac{h}{(T-t-h)}\\
    &\leq C(K)\|\mu_0\|_{C^{2+\gamma}_{\mathrm{b},\dist}}h^{\varepsilon}(T-t-h)^{\frac{1}{2}-\frac{3\varepsilon}{2}}\xrightarrow[h\to0]{}0,\quad \text{for }\varepsilon<\frac{1}{3}.
\end{align*}

The second term involves the smallest time singularity and is handled directly:
\begin{align*}
    &|I_{1,2}^{h,(\tau,\bXi)}(t,\bx)|\\
    &\leq h\|\tilde{\bb}_{1,T}(r,\cdot)\ast u^{(i-1)}_r\|_{L^\infty(K)}\|\mu_0\|_{C^{2+\gamma}_{\mathrm{b},\dist}}\int_0^1\int_{\R^{2d}}|D_{\bx_1}\tilde{p}^{(i),(\tau,\bXi)}(t+\lambda h,T,\bx,\by)|\big(\dist(\by,\bm^{(i),(\tau,\bXi)}_{T,t+\lambda h}(\bx))^{2+\gamma}+\dist(\by,\bm^{(i),(\tau,\bXi)}_{T,t+\lambda h}(\bx))\big)d\by\Big|_{(\tau,\bXi)=(t,\bx)} d\lambda\\
    &\leq C(K)\|\mu_0\|_{C^{2+\gamma}_{\mathrm{b},\dist}}h\Big((T-t-h)^{\frac{1+\gamma}{2}}+1\Big)\xrightarrow[h\to0]{}0.
\end{align*}        

Therefore,
\begin{align*}
    |I_1^{h,(\tau,\bXi)}(t,\bx)|\ind_{\{h\leq(T-t-h)^{\frac{3}{2}}\}}\xrightarrow[h\to0]{}0.
\end{align*}

\vspace{1mm}

Assume now that $h>(T-t-h)^{\frac{3}{2}}$, i.e., the so-called time off-diagonal regime holds. Instead of expanding, we write
\begin{align*}
    &|I_1^{h,(\tau,\bXi)}(t,\bx)|\\
    &\leq\Big|\int_{\R^{2d}}\tilde{p}^{(i),(\tau,\bXi)}(t+h,T,\bx,\by)\big(\mu_0(\by)-\mu_0(\bm^{(i),(\tau,\bXi)}_{T,t+h}(\bx))\big)d\by\Big|\Bigg|_{(\tau,\bXi)=(t,\bx)}+\Big|\int_{\R^{2d}}\tilde{p}^{(i),(\tau,\bXi)}(t,T,\bx,\by)\big(\mu_0(\by)-\mu_0(\bm^{(i),(\tau,\bXi)}_{T,t}(\bx))\big)d\by\Big|\Bigg|_{(\tau,\bXi)=(t,\bx)}\\
    &\quad+\Big|\mu_0(\bm^{(i),(\tau,\bXi)}_{T,t+h}(\bx))-\mu_0(\bm^{(i),(\tau,\bXi)}_{T,t}(\bx))\Big|\\
    &=:|I_{1,3}^{h,(\tau,\bXi)}(t,\bx)|+|I_{1,4}^{h,(\tau,\bXi)}(t,\bx)|+|I_{1,5}^{h,(\tau,\bXi)}(t,\bx)|.
\end{align*}

We use the regularity property of $\mu_0$ \eqref{ineq-mu-Lipschitz}:
\begin{align*}
    |I_{1,3}^{h,(\tau,\bXi)}(t,\bx)|&\leq C\|\mu_0\|_{C^{2+\gamma}_{\mathrm{b},\dist}}\int_{\R^{2d}}\tilde{p}^{(i),(\tau,\bXi)}(t+h,T,\bx,\by)\big(\dist(\by,\bm^{(i),(\tau,\bXi)}_{T,t+h}(\bx))^{2+\gamma}+\dist(\by,\bm^{(i),(\tau,\bXi)}_{T,t+h}(\bx))\big)d\by\Big|_{(\tau,\bXi)=(t,\bx)}\\
    &\leq C\|\mu_0\|_{C^{2+\gamma}_{\mathrm{b},\dist}}(T-t-h)^{\frac{1}{2}}.
\end{align*}

To make $h$ appear, we use the consequence of our regime $\Big(\frac{h}{(T-t-h)^{\frac{3}{2}}}\Big)^{\varepsilon}\geq1$ for any $\varepsilon<1$. Precisely,
\begin{align*}
    (T-t-h)^{\frac{1}{2}}\leq h^{\varepsilon}(T-t-h)^{\frac{1}{2}-\frac{3\varepsilon}{2}}\xrightarrow[h\to0]{}0,\quad \text{for }\varepsilon<\frac{1}{3}.
\end{align*}

Hence,
\begin{align*}
    |I_{1,3}^{h,(\tau,\bXi)}(t,\bx)|\leq C\|\mu_0\|_{C^{2+\gamma}_{\mathrm{b},\dist}}h^{\varepsilon}(T-t-h)^{\frac{1}{2}-\frac{3\varepsilon}{2}}\xrightarrow[h\to0]{}0,\quad \text{for }\varepsilon<\frac{1}{3}.
\end{align*}

The contribution $I_{1,4}^{h,(\tau,\bXi)}(t,\bx)$ is controlled similarly by using $T-t-h\leq T-t$, and it gives
\begin{align*}
    |I_{1,4}^{h,(\tau,\bXi)}(t,\bx)|\leq C\|\mu_0\|_{C^{2+\gamma}_{\mathrm{b},\dist}}h^{\varepsilon}(T-t-h)^{\frac{1}{2}-\frac{3\varepsilon}{2}}\xrightarrow[h\to0]{}0,\quad \text{for }\varepsilon<\frac{1}{3}.
\end{align*}

Finally, the control on $I_{1,5}^{h,(\tau,\bXi)}(t,\bx)$ follows \eqref{ineq-mu-Lipschitz} and from the definition \eqref{def-mean}:
\begin{align*}
    |I_{1,5}^{h,(\tau,\bXi)}(t,\bx)|&\leq C\|\mu_0\|_{C^{2+\gamma}_{\mathrm{b},\dist}}\big(\dist(\bm^{(i),(\tau,\bXi)}_{T,t+h}(\bx),\bm^{(i),(\tau,\bXi)}_{T,t}(\bx))^{2+\gamma}+\dist(\bm^{(i),(\tau,\bXi)}_{T,t+h}(\bx),\bm^{(i),(\tau,\bXi)}_{T,t}(\bx))\big)\\
    &\leq C\|\mu_0\|_{C^{2+\gamma}_{\mathrm{b},\dist}}\big(\dist(\bx,\bm^{(i),(\tau,\bXi)}_{t+h,t}(\bx))^{2+\gamma}+\dist(\bx,\bm^{(i),(\tau,\bXi)}_{t+h,t}(\bx))\big)\xrightarrow[h\to0]{}0,
\end{align*}
since thanks to the regularity of $\bb_1$ and $\bb_2$, on a compact set $K$ we have
\begin{align}
    \label{ineq-dist-x-continuity}
    \dist(\bx,\bm^{(i),(t,\bx)}_{t,t+\lambda h}(\bx))\leq C(K)h^{\frac{1}{3}},
\end{align}
which can be checked directly from the definition of $\bm^{(i),(t,\bx)}_{t,t+\lambda h}(\bx)$ given by \eqref{def-mean}. Therefore, we conlude that
\begin{align*}
    |I_{1}^{h,(\tau,\bXi)}(t,\bx)|\ind_{\{h>(T-t-h)^{\frac{3}{2}}\}}\xrightarrow[h\to0]{}0.
\end{align*}

$\bullet$ To handle the perturbation term $I_2^{h,(\tau,\bXi)}(t,\bx)$, we need to consider different cases for the position of $h$ w.r.t. $s-t-h$, where $s\in[t+h,T]$ is the time integration variable. More precisely, $h$ must be compared to the largest singularity produced by the heat kernel, which is $(s-t-h)^{-\frac{3}{2}}$ in our case, and the former distiction for the time regimes between so-called diagonal and off-diagonal ones done for $I_1^{h,(\tau,\bXi)}(t,\bx)$ is now performed w.r.t. the current integration time. We have
\begin{align}
    \label{def-cont-I2}
    \begin{split}
        &|I_2^{h,(\tau,\bXi)}(t,\bx)|\\
        &\leq\sum_{k=1}^{2}\Bigg(\Big|\int_{t+h}^T\ind_{\{h\leq(s-t-h)^{\frac{3}{2}}\}} \int_{\R^{2d}}\big(\tilde{p}^{(i),(\tau,\bXi)}(t+h,s,\bx,\by)-\tilde{p}^{(i),(\tau,\bXi)}(t,s,\bx,\by)\big)\Delta_{\bb_k}^{(i)}(s,\btheta^{(i)}_{s,\tau}(\bXi),\by,u^{(i-1)})\cdot D_{\by_k}u^{(i)}(s,\by)d\by ds\Big|\\
        &\quad+\Big|\int_{t+h}^T\ind_{\{h>(s-t-h)^{\frac{3}{2}}\}} \int_{\R^{2d}}\big(\tilde{p}^{(i),(\tau,\bXi)}(t+h,s,\bx,\by)-\tilde{p}^{(i),(\tau,\bXi)}(t,s,\bx,\by)\big)\Delta_{\bb_k}^{(i)}(s,\btheta^{(i)}_{s,\tau}(\bXi),\by,u^{(i-1)})\cdot D_{\by_k}u^{(i)}(s,\by)d\by ds\Big|\Bigg)\\
        &=:\sum_{k=1}^{2}\Big(|I_{2,1}^{h,k,(\tau,\bXi)}(t,\bx)|+|I_{2,2}^{h,k,(\tau,\bXi)}(t,\bx)|\Big).
    \end{split}
\end{align}

To handle the first term, we expand in the backward time variable and apply integration by parts for $k=1,2$:
\begin{align*}
    |I_{2,1}^{h,k,(\tau,\bXi)}(t,\bx)|&=h\Big|\int_{t+h}^T\ind_{\{h\leq(s-t-h)^{\frac{3}{2}}\}} \int_{\R^{2d}}\int_0^1\partial_r\tilde{p}^{(i),(\tau,\bXi)}(t+\lambda h,s,\bx,\by)\Delta_{\bb_k}^{(i)}(s,\btheta^{(i)}_{s,\tau}(\bXi),\by,u^{(i-1)})\cdot D_{\by_k}u^{(i)}(s,\by)d\lambda d\by ds\Big|\\
    &=h\Big|\int_{t+h}^T\ind_{\{h\leq(s-t-h)^{\frac{3}{2}}\}} \int_{\R^{2d}}\int_0^1D_{\by_k}\partial_r\tilde{p}^{(i),(\tau,\bXi)}(t+\lambda h,s,\bx,\by)\Delta_{\bb_k}^{(i)}(s,\btheta^{(i)}_{s,\tau}(\bXi),\by,u^{(i-1)})u^{(i)}(s,\by)d\lambda d\by ds\Big|.
\end{align*}

Then, similarly to \eqref{def-cont-I-1}, we use equation \eqref{def-proxy-time-der-expression} to express the time derivative:
\begin{align*}
    &|I_{2,1}^{h,k,(\tau,\bXi)}(t,\bx)|\\
    &\leq h\Big|\int_{t+h}^T\ind_{\{h\leq(s-t-h)^{\frac{3}{2}}\}} \int_{\R^{2d}}\int_0^1D_{\by_k}\Delta_{\bx_1}\tilde{p}^{(i),(\tau,\bXi)}(t+\lambda h,s,\bx,\by)\Delta_{\bb_k}^{(i)}(s,\btheta^{(i)}_{s,\tau}(\bXi),\by,u^{(i-1)})u^{(i)}(s,\by)d\lambda d\by ds\Big|\\
    &\quad+h\Big|\int_{t+h}^T\ind_{\{h\leq(s-t-h)^{\frac{3}{2}}\}} \int_{\R^{2d}}\int_0^1(\tilde{\bb}_{1,T}(r,\cdot)\ast u^{(i-1)}_r)(\btheta^{(i)}_{r,\tau}(\bXi))\cdot D_{\by_k}D_{\bx_1}\tilde{p}^{(i),(\tau,\bXi)}(t+\lambda h,s,\bx,\by)\\
    &\qquad\Delta_{\bb_k}^{(i)}(s,\btheta^{(i)}_{s,\tau}(\bXi),\by,u^{(i-1)})u^{(i)}(s,\by)d\lambda d\by ds\Big|\\
    &\quad+h\Big|\int_{t+h}^T\ind_{\{h\leq(s-t-h)^{\frac{3}{2}}\}} \int_{\R^{2d}}\int_0^1\big(-\bx_{1}+(\tilde{\bb}_{2,T}(r,\cdot)\ast u^{(i-1)}_r)(\btheta^{(i)}_{r,\tau}(\bXi))\\
    &\qquad+D_{\bx_1}(\tilde{\bb}_{2,T}(r,\cdot)\ast u^{(i-1)}_r)(\btheta^{(i)}_{r,\tau}(\bXi))(\bx_1-\btheta^{(i),1}_{r,\tau}(\bXi))\big)\cdot D_{\by_k}D_{\bx_2}\tilde{p}^{(i),(\tau,\bXi)}(t+\lambda h,s,\bx,\by)\Delta_{\bb_k}^{(i)}(s,\btheta^{(i)}_{s,\tau}(\bXi),\by,u^{(i-1)})u^{(i)}(s,\by)d\lambda d\by ds\Big|\\
    &=:|I_{2,1,1}^{h,k,(\tau,\bXi)}(t,\bx)|+|I_{2,1,2}^{h,k,(\tau,\bXi)}(t,\bx)|+|I_{2,1,3}^{h,k,(\tau,\bXi)}(t,\bx)|.
\end{align*}

We only handle $|I_{2,1,3}^{h,k,(\tau,\bXi)}(t,\bx)|$ when $k=2$ as the term with the largest time singularity. The other terms are handled identically by using the fact $(s-t-h)^{-\frac{1}{2}}\leq(s-t-h)^{-1}\leq(s-t-h)^{-\frac{3}{2}}$. Unlike in \eqref{def-cont-I-1}, for the term with the initial measure $\mu_0$, we cannot freely add and subtract a term compatible with the heat kernel in order to directly apply the smoothing property \eqref{ineq-proxy-smoothing} of Lemma \ref{lemma-gaussian-density-bound}. Indeed, since $(\tau,\bXi)$ are fixed to be $(t,\bx)$, we have (as in \eqref{ineq-kernel-holder-bound})
\begin{align}
    \label{ineq-cont-b2}
    |\Delta_{\bb_k}^{(i)}(s,\btheta^{(i)}_{s,\tau}(\bXi),\by,u^{(i-1)})|\Big|_{(\tau,\bXi)=(t,\bx)}\leq C\|\bb_k\|_{L^\infty_t(B^{\beta_k}_{1,1})}\|u^{(i-1)}\|_{L^\infty_t(C^{2+\gamma}_{\mathrm{b},\dist})}\dist(\by,\btheta^{(i)}_{s,t}(\bx))^{1+\gamma},
\end{align}
and by Lemma \ref{lemma-flow-mean}, $\btheta^{(i)}_{s,t}(\bx)=\bm^{(i),(t,\bx)}_{s,t}(\bx)$, whereas the mean of the process with the transition density $\tilde{p}^{(i),(t,\bx)}(t+\lambda h,s,\bx,\by)$ is given by $\bm^{(i),(t,\bx)}_{s,t+\lambda h}(\bx)$. To circumvent this, similarly to the diagonal bound \eqref{ineq-proxy-diag-bound}, we make the proxy compatible with the difference of generators inducing \eqref{ineq-cont-b2}. Writing $\tilde{p}^{(i),(\tau,\bXi)}(t+\lambda h,s,\bx,\by)$ explicitly and performing the computations for the derivatives as in the proof of \cite[Proposition 3]{chaudruderaynalDegenerateSchauder}, we get
\begin{align*}
    |D_{\by_2}D_{\bx_2}\tilde{p}^{(i),(\tau,\bXi)}(t+\lambda h,s,\bx,\by)|&\leq\frac{C}{(s-t-\lambda h)^{3+2d}}\exp\Big(-C^{-1}(s-t-\lambda h)\big|\mathbb{T}^{-1}_{s-t-\lambda h}(\bm^{(i),(t,\bx)}_{s,t+\lambda h}(\bx)-\by)\big|^2\Big)\\
    &\leq\frac{C}{(s-t-\lambda h)^{3+2d}}\exp\Big(C^{-1}(s-t-\lambda h)\big|\mathbb{T}^{-1}_{s-t-\lambda h}(\bm^{(i),(t,\bx)}_{s,t+\lambda h}(\bx)-\bm^{(i),(t,\bx)}_{s,t}(\bx))\big|^2\Big)\\
    &\quad\cdot\exp\Bigg(-\frac{C^{-1}}{2}(s-t-\lambda h)\big|\mathbb{T}^{-1}_{s-t-\lambda h}(\bm^{(i),(t,\bx)}_{s,t}(\bx)-\by)\big|^2\Bigg),
\end{align*}
using the convexity inequality of the type $|a+b|^2\geq\frac{|a|^2}{2}-|b|^2$. We can additionally write
\begin{align*}
    \bm^{(i),(t,\bx)}_{s,t+\lambda h}(\bx)-\bm^{(i),(t,\bx)}_{s,t}(\bx)=\bm^{(i),(t,\bx)}_{t,t+\lambda h}(\bx)-\bx\leq C(K)h,
\end{align*}
from the definition \eqref{def-mean} and similarly to \eqref{ineq-dist-x-continuity}, and therefore from the definition of the intrinsic scale matrix $\mathbb{T}$ given in Lemma \ref{lemma-gaussian-density-bound},
\begin{align*}
    (s-t-\lambda h)\big|\mathbb{T}^{-1}_{s-t-\lambda h}(\bm^{(i),(t,\bx)}_{s,t+\lambda h}(\bx)-\bm^{(i),(t,\bx)}_{s,t}(\bx))\big|^2\leq C(K)\Bigg(\frac{h}{(s-h-\lambda h)^{\frac{3}{2}}}\Bigg)^2\leq C(K),
\end{align*}
where the last inequality follows from $h\leq(s-h-\lambda h)^{\frac{3}{2}}$. Also, when $h\leq s-t-\lambda h$, $\lambda\in[0,1]$, we have $s-t-\lambda h\geq\frac{1}{2}(s-t)$. Therefore,
\begin{align*}
    |D_{\by_2}D_{\bx_2}\tilde{p}^{(i),(\tau,\bXi)}(t+\lambda h,s,\bx,\by)|&\leq C\exp(C(K))(s-t-\lambda h)^{-3-2d}\exp\Bigg(-\frac{C^{-1}}{2}(s-t-\lambda h)\big|\mathbb{T}^{-1}_{s-t-\lambda h}(\bm^{(i),(t,\bx)}_{s,t}(\bx)-\by)\big|^2\Bigg)\\
    &\leq C\exp(C(K))(s-t)^{-3-2d}\exp\Bigg(-\bar{C}(s-t)\big|\mathbb{T}^{-1}_{s-t}(\bm^{(i),(t,\bx)}_{s,t}(\bx)-\by)\big|^2\Bigg)\\
    &=C\exp(C(K))(s-t)^{-3}\bar{p}_{\bar{C}}(t,s,\bx,\by).
\end{align*}

Now, the distance appearing in \eqref{ineq-cont-b2} is compatible with $\bar{p}_{\bar{C}}(t,s,\bx,\by)$. Precisely,
\begin{align*}
    &|I_{2,1,3}^{h,2,(\tau,\bXi)}(t,\bx)|\\
    &\leq C(K)\|u^{(i)}\|_{L^\infty_t(C^{2+\gamma}_{\mathrm{b},\dist})}h\int_{t+h}^T\ind_{\{h\leq(s-t-h)^{\frac{3}{2}}\}} \int_{\R^{2d}}\int_0^1|D_{\by_2}D_{\bx_2}\tilde{p}^{(i),(\tau,\bXi)}(t+\lambda h,s,\bx,\by)||\Delta_{\bb_k}^{(i)}(s,\btheta^{(i)}_{s,\tau}(\bXi),\by,u^{(i-1)})|d\lambda d\by ds\\
    &\leq C\exp(C(K))\|\bb_2\|_{L^\infty_t(B^{\beta_k}_{1,1})}\|u^{(i-1)}\|_{L^\infty_t(C^{2+\gamma}_{\mathrm{b},\dist})}\|u^{(i)}\|_{L^\infty_t(C^{2+\gamma}_{\mathrm{b},\dist})}h\int_{t+h}^T\ind_{\{h\leq(s-t-h)^{\frac{3}{2}}\}} (s-t)^{-3}\int_{\R^{2d}}\bar{p}_{\bar{C}}(t,s,\bx,\by)\dist(\by,\bm^{(i),(t,\bx)}_{s,t}(\bx))^{1+\gamma}d\by ds\\
    &\stackrel{\eqref{ineq-proxy-smoothing}}{\leq}C\exp(C(K))\|\bb_2\|_{L^\infty_t(B^{\beta_k}_{1,1})}\|u^{(i-1)}\|_{L^\infty_t(C^{2+\gamma}_{\mathrm{b},\dist})}\|u^{(i)}\|_{L^\infty_t(C^{2+\gamma}_{\mathrm{b},\dist})}h\int_{t+h}^T\ind_{\{h\leq(s-t-h)^{\frac{3}{2}}\}} (s-t)^{-1-\frac{3}{2}+\frac{\gamma}{2}}d\by ds.
\end{align*}

Using the fact that in our diagonal regime for $\varepsilon\ll1$ it holds
\begin{align*}
    \frac{h}{(s-t)^{1+\frac{3}{2}-\frac{\gamma}{2}}}=\Bigg(\frac{h}{(s-t)^{\frac{3}{2}}}\Bigg)^{1-\varepsilon}\Bigg(\frac{h}{(s-t)^{\frac{3}{2}}}\Bigg)^{\varepsilon}(s-t)^{-1+\frac{\gamma}{2}}\leq h^{\varepsilon}(s-t)^{-1+\frac{\gamma}{2}-\frac{3\varepsilon}{2}},
\end{align*}
we derive that
\begin{align*}
    &|I_{2,1,3}^{h,2,(\tau,\bXi)}(t,\bx)|\\
    &\leq C\exp(C(K))\|\bb_2\|_{L^\infty_t(B^{\beta_k}_{1,1})}\|u^{(i-1)}\|_{L^\infty_t(C^{2+\gamma}_{\mathrm{b},\dist})}\|u^{(i)}\|_{L^\infty_t(C^{2+\gamma}_{\mathrm{b},\dist})}h^{\varepsilon}\Big((T-t)^{\frac{\gamma}{2}-\frac{3\varepsilon}{2}}-h^{\frac{\gamma}{2}-\frac{3\varepsilon}{2}}\Big)\xrightarrow[h\to0]{}0,\quad\varepsilon<\frac{\gamma}{3}.
\end{align*}

Similarly, $|I_{2,1,3}^{h,1,(\tau,\bXi)}(t,\bx)|,|I_{2,1,1}^{h,k,(\tau,\bXi)}(t,\bx)|,|I_{2,1,2}^{h,k,(\tau,\bXi)}(t,\bx)|\xrightarrow[h\to0]{}0$, $k=1,2$.

\vspace{2mm}

To handle $|I_{2,2}^{h,k,(\tau,\bXi)}(t,\bx)|$ defined in \eqref{def-cont-I2} corresponding to the off-diagonal regime, we do not expand, and instead, we apply integration by parts and the triangle inequality:
\begin{align*}
    &|I_{2,2}^{h,k,(\tau,\bXi)}(t,\bx)|\leq\Big|\int_{t+h}^T\ind_{\{h>(s-t-h)^{\frac{3}{2}}\}} \int_{\R^{2d}}D_{\by_k}\tilde{p}^{(i),(\tau,\bXi)}(t+h,s,\bx,\by)\Delta_{\bb_k}^{(i)}(s,\btheta^{(i)}_{s,\tau}(\bXi),\by,u^{(i-1)})u^{(i)}(s,\by)d\by ds\Big|\\
    &\quad+\Big|\int_{t+h}^T\ind_{\{h>(s-t-h)^{\frac{3}{2}}\}} \int_{\R^{2d}}D_{\by_k}\tilde{p}^{(i),(\tau,\bXi)}(t,s,\bx,\by)\Delta_{\bb_k}^{(i)}(s,\btheta^{(i)}_{s,\tau}(\bXi),\by,u^{(i-1)})u^{(i)}(s,\by)d\by ds\Big|\\
    &=:|I_{2,2,1}^{h,k,(\tau,\bXi)}(t,\bx)|+|I_{2,2,2}^{h,k,(\tau,\bXi)}(t,\bx)|.
\end{align*}

For the second term, $I_{2,2,2}^{h,k,(\tau,\bXi)}(t,\bx)$, using \eqref{ineq-proxy-smoothing}, we directly have
\begin{align*}
    |I_{2,2,2}^{h,k,(\tau,\bXi)}(t,\bx)|&\leq C\|\bb_k\|_{L^\infty_t(B^{\beta_k}_{1,1,\dist})}\|u^{(i-1)}\|_{L^\infty_t(C^{2+\gamma}_{\mathrm{b},\dist})}\int_{t+h}^T\ind_{\{h>(s-t-h)^{\frac{3}{2}}\}}\\
    &\quad\int_{\R^{2d}}|D_{\by_k}\tilde{p}^{(i),(\tau,\bXi)}(t,s,\bx,\by)|\dist(\by,\btheta^{(i)}_{s,\tau}(\bXi))^{(k-1)+\gamma}|u^{(i)}(s,\by)|d\by ds\\
    &\leq C\|\bb_k\|_{L^\infty_t(B^{\beta_k}_{1,1,\dist})}\|u^{(i-1)}\|_{L^\infty_t(C^{2+\gamma}_{\mathrm{b},\dist})}\|u^{(i)}\|_{L^\infty_t(C^{2+\gamma}_{\mathrm{b},\dist})}\int_{t+h}^T\ind_{\{h>(s-t-h)^{\frac{3}{2}}\}}(s-t)^{-(k-\frac{1}{2})+\frac{k-1}{2}+\frac{\gamma}{2}}ds\\
    &\leq C\|\bb_k\|_{L^\infty_t(B^{\beta_k}_{1,1,\dist})}\|u^{(i-1)}\|_{L^\infty_t(C^{2+\gamma}_{\mathrm{b},\dist})}\|u^{(i)}\|_{L^\infty_t(C^{2+\gamma}_{\mathrm{b},\dist})}\int_{t+h}^T\ind_{\{h>(s-t-h)^{\frac{3}{2}}\}}(s-t-h)^{-\frac{k}{2}+\frac{\gamma}{2}}ds,
\end{align*}
where the last inequality follows from the fact that $s-t-h\leq s-t$, and thus, $(s-t)^{-\frac{k}{2}+\frac{\gamma}{2}}\leq(s-t-h)^{-\frac{k}{2}+\frac{\gamma}{2}}$. For $\varepsilon>0$ such that $-\frac{k}{2}+\frac{\gamma}{2}-\frac{3\varepsilon}{2}>-1$ for $k=1,2$, we can multiply the integrand by $\Big(\frac{h}{(s-t-h)^{\frac{3}{2}}}\Big)^\varepsilon\geq1$:
\begin{align*}
    &\int_{t+h}^T\ind_{\{h>(s-t-h)^{\frac{3}{2}}\}}(s-t-h)^{-\frac{k}{2}+\frac{\gamma}{2}}ds\leq h^\varepsilon\int_{t+h}^T(s-t-h)^{-\frac{k}{2}+\frac{\gamma}{2}-\frac{3\varepsilon}{2}}ds\\
    &\leq Ch^\varepsilon(T-t-h)^{1-\frac{k}{2}+\frac{\gamma}{2}-\frac{3\varepsilon}{2}}\leq Ch^\varepsilon(T-t-h)^{\frac{\gamma}{2}-\frac{3\varepsilon}{2}}\xrightarrow[h\to0]{}0.
\end{align*}

For the term $I_{2,2,1}^{h,k,(\tau,\bXi)}(t,\bx)$, we have the same issue of compatibility of the difference of the generators with the proxy as in the time diagonal regime. This time, unlike in the diagonal regime, we make the difference of the generators compatible with the proxy by adding and subtracting the suitable terms. We handle the case $k=2$, while the case $k=1$ can be handled more directly. To proceed, we first apply the Besov duality \eqref{besov-prop-d} in the degenerate variable on $I_{2,2,2}^{h,2,(\tau,\bXi)}(t,\bx)$:
\begin{align*}
    &|I_{2,2,2}^{h,2,(\tau,\bXi)}(t,\bx)|\leq\int_{t+h}^T\ind_{\{h>(s-t-h)^{\frac{3}{2}}\}} \int_{\R^{d}}\|D_{\by_2}\tilde{p}^{(i),(\tau,\bXi)}(t+h,s,\bx,\by_1,\cdot)\Delta_{\bb_2}^{(i)}(s,\btheta^{(i)}_{s,\tau}(\bXi),\by_1,\cdot,u^{(i-1)})\|_{B^{-\frac{2+\gamma}{3}}_{1,1}}\|u^{(i)}(s,\by_1,\cdot)\|_{C^{\frac{2+\gamma}{3}}_{\mathrm{b}}}d\by_1 ds\\
    &\leq\|u^{(i)}\|_{C^{2+\gamma}_{\mathrm{b},\dist}}\int_{t+h}^T\ind_{\{h>(s-t-h)^{\frac{3}{2}}\}} \int_{\R^{d}}\|D_{\by_2}\tilde{p}^{(i),(\tau,\bXi)}(t+h,s,\bx,\by_1,\cdot)\Delta_{\bb_2}^{(i)}(s,\btheta^{(i)}_{s,\tau}(\bXi),\by_1,\cdot,u^{(i-1)})\|_{B^{-\frac{2+\gamma}{3}}_{1,1}}d\by_1 ds.
\end{align*}

Then, we also write
\begin{align}
    \label{ineq-cont-b2-pivot}
    \begin{split}
        &|\Delta_{\bb_2}^{(i)}(s,\btheta^{(i)}_{s,\tau}(\bXi),\by,u^{(i-1)})|\Big|_{(\tau,\bXi)=(t,\bx)}\\
        &\leq|\Delta_{\bb_2}^{(i)}(s,\bm^{(i),(t,\bx)}_{s,t+h}(\bx),\by,u^{(i-1)})|+|\Delta_{\bb_2}^{(i)}(s,\bm^{(i),(t,\bx)}_{s,t+h}(\bx),\bm^{(i),(t,\bx)}_{s,t}(\bx),u^{(i-1)})|\\
        &\quad+\big|D_{\bx_1}(\tilde{\bb}_{2,T}(s,\cdot)\ast u^{(i-1)}_s)(\bm^{(i),(t,\bx)}_{s,t}(\bx))-D_{\bx_1}(\tilde{\bb}_{2,T}(s,\cdot)\ast u^{(i-1)}_s)(\bm^{(i),(t,\bx)}_{s,t+h}(\bx))\big||\by_1-\bm^{(i),(t,\bx),1}_{s,t+h}(\bx)|,
    \end{split}
\end{align}
from which we have
\begin{align}
    \label{ineq-deg-drift-continuity}
    \begin{split}
        |\Delta_{\bb_2}^{(i)}(s,\btheta^{(i)}_{s,\tau}(\bXi),\by,u^{(i-1)})|\Big|_{(\tau,\bXi)=(t,\bx)}&\leq C\|\bb_2\|_{L^\infty_t(B^{\beta_2}_{1,1})}\|u^{(i-1)}\|_{L^\infty_t(C^{2+\gamma}_{\mathrm{b},\dist})}\Big(\dist(\by,\bm^{(i),(t,\bx)}_{s,t+h}(\bx))^{1+\gamma}+\dist(\bx,\bm^{(i),(t,\bx)}_{t,t+h}(\bx))^{1+\gamma}\Big)\\
        &\quad+\|D_{\bx_1}(\bb_2\ast u^{(i-1)})\|_{L^\infty_t(C^{\gamma}_{\dist})}\dist(\bx,\bm^{(i),(t,\bx)}_{t,t+h}(\bx))^{\gamma}|\by_1-\bm^{(i),(t,\bx),1}_{s,t+h}(\bx)|.
    \end{split}
\end{align}

The first contribution in \eqref{ineq-cont-b2-pivot} is the least singular term as it is fully compatible with the proxy and it cancels out the non-integrable singularities. On the other hand, the second contribution in \eqref{ineq-cont-b2-pivot} is the most singular term, but thanks to the duality with the considered Besov regularity $-(2+\gamma)/3$, the singularities become integrable. Using this inequality, we have
\begin{align}
    \label{ineq-cont-duality-b2-pivot}
    \begin{split}
        &\|D_{\by_2}\tilde{p}^{(i),(\tau,\bXi)}(t+h,s,\bx,\by_1,\cdot)\Delta_{\bb_2}^{(i)}(s,\btheta^{(i)}_{s,\tau}(\bXi),\by_1,\cdot,u^{(i-1)})\|_{B^{-\frac{2+\gamma}{3}}_{1,1}}\\
        &=\Big\|D_{\by_2}\tilde{p}^{(i),(\tau,\bXi)}(t+h,s,\bx,\by_1,\cdot)\Big(\Delta_{\bb_2}^{(i)}(s,\bm^{(i),(t,\bx)}_{s,t+h}(\bx),\by_1,\cdot,u^{(i-1)})+\Delta_{\bb_2}^{(i)}(s,\bm^{(i),(t,\bx)}_{s,t+h}(\bx),\bm^{(i),(t,\bx)}_{s,t}(\bx),u^{(i-1)})\\
        &\quad+(D_{\bx_1}(\tilde{\bb}_{2,T}(s,\cdot)\ast u^{(i-1)}_s)(\bm^{(i),(t,\bx)}_{s,t}(\bx))-D_{\bx_1}(\tilde{\bb}_{2,T}(s,\cdot)\ast u^{(i-1)}_s)(\bm^{(i),(t,\bx)}_{s,t+h}(\bx)))(\by_1-\bm^{(i),(t,\bx),1}_{s,t+h}(\bx))\Big)\Big\|_{B^{-\frac{2+\gamma}{3}}_{1,1}}\\
        &\leq\|D_{\by_2}\tilde{p}^{(i),(\tau,\bXi)}(t+h,s,\bx,\by_1,\cdot)\Delta_{\bb_2}^{(i)}(s,\bm^{(i),(t,\bx)}_{s,t+h}(\bx),\by_1,\cdot,u^{(i-1)})\|_{B^{-\frac{2+\gamma}{3}}_{1,1}}\\
        &\quad+\|D_{\by_2}\tilde{p}^{(i),(\tau,\bXi)}(t+h,s,\bx,\by_1,\cdot)\Delta_{\bb_2}^{(i)}(s,\bm^{(i),(t,\bx)}_{s,t+h}(\bx),\bm^{(i),(t,\bx)}_{s,t}(\bx),u^{(i-1)})\|_{B^{-\frac{2+\gamma}{3}}_{1,1}}\\
        &\quad+\|D_{\by_2}\tilde{p}^{(i),(\tau,\bXi)}(t+h,s,\bx,\by_1,\cdot)(D_{\bx_1}(\tilde{\bb}_{2,T}(s,\cdot)\ast u^{(i-1)}_s)(\bm^{(i),(t,\bx)}_{s,t}(\bx))\\
        &\qquad-D_{\bx_1}(\tilde{\bb}_{2,T}(s,\cdot)\ast u^{(i-1)}_s)(\bm^{(i),(t,\bx)}_{s,t+h}(\bx)))(\by_1-\bm^{(i),(t,\bx),1}_{s,t+h}(\bx))\|_{B^{-\frac{2+\gamma}{3}}_{1,1}}.
    \end{split}
\end{align}

Now, we notice that
\begin{align*}
    &\|D_{\by_2}\tilde{p}^{(i),(\tau,\bXi)}(t+h,s,\bx,\by_1,\cdot)\Delta_{\bb_2}^{(i)}(s,\bm^{(i),(t,\bx)}_{s,t+h}(\bx),\bm^{(i),(t,\bx)}_{s,t}(\bx),u^{(i-1)})\|_{B^{-\frac{2+\gamma}{3}}_{1,1}}\\
    &=\|D_{\by_2}\tilde{p}^{(i),(\tau,\bXi)}(t+h,s,\bx,\by_1,\cdot)\|_{B^{-\frac{2+\gamma}{3}}_{1,1}}|\Delta_{\bb_2}^{(i)}(s,\bm^{(i),(t,\bx)}_{s,t+h}(\bx),\bm^{(i),(t,\bx)}_{s,t}(\bx),u^{(i-1)})|,
\end{align*}
since only $D_{\by_2}\tilde{p}^{(i),(\tau,\bXi)}$ has a dependence on $\by_2$, and similarly for the third term in \eqref{ineq-cont-duality-b2-pivot}. The first term of \eqref{ineq-cont-duality-b2-pivot} can be handled using the duality lemma \cite[Lemma 11]{chaudruderaynalDegenerateSchauder} with $n=2$, $\vartheta=(0,0)$, $i=2$ for the notations therein, which gives us
\begin{align*}
    &\int_{\R^d}\|D_{\by_2}\tilde{p}^{(i),(\tau,\bXi)}(t+h,s,\bx,\by_1,\cdot)\Delta_{\bb_2}^{(i)}(s,\bm^{(i),(t,\bx)}_{s,t+h}(\bx),\by_1,\cdot,u^{(i-1)})\|_{B^{-\frac{2+\gamma}{3}}_{1,1}}d\by_1\leq C(s-t-h)^{\frac{\gamma}{2}}.
\end{align*}

To handle the remaining two terms in \eqref{ineq-cont-duality-b2-pivot}, we use the following result:
\begin{align*}
    \int_{\R^d}\|D_{\by_2}\tilde{p}^{(i),(\tau,\bXi)}(t+h,s,\bx,\by_1,\cdot)\|_{B^{-\frac{2+\gamma}{3}}_{1,1}}|\by_1-\bm^{(i),(t,\bx),1}_{s,t+h}(\bx)|^{r}d\by_1\leq C(s-t-h)^{-1+\frac{\gamma}{2}+\frac{r}{2}},
\end{align*}
with $r=0,1$, which can be viewed as a consequence of \cite[Lemma 7]{marino2019schauderestimatesdegeneratestable} for the input data $n=2$, $j=2$, $\alpha_j=\frac{2}{3}$, $\beta_j=\frac{\gamma}{3}$, $\ell=0$ for this lemma. Even though the result therein is stated for $\alpha$-stable processes for $\alpha\in(1,2)$, it easily adapts to the Brownian case $\alpha=2$. Likewise, this control can be deduced from \cite[Lemma 11]{chaudruderaynalDegenerateSchauder}. Hence,
\begin{align*}
    &\int_{\R^d}\|D_{\by_2}\tilde{p}^{(i),(\tau,\bXi)}(t+h,s,\bx,\by_1,\cdot)\Delta_{\bb_2}^{(i)}(s,\bm^{(i),(t,\bx)}_{s,t+h}(\bx),\bm^{(i),(t,\bx)}_{s,t}(\bx),u^{(i-1)})\|_{B^{-\frac{2+\gamma}{3}}_{1,1}}dy_1\\
    &\leq C\|\bb_2\|_{L^\infty_t(B^{\beta_2}_{1,1})}\|u^{(i-1)}\|_{L^\infty_t(C^{2+\gamma}_{\mathrm{b},\dist})}\dist(\bx,\bm^{(i),(t,\bx)}_{t,t+h}(\bx))^{1+\gamma}\int_{\R^d}\|D_{\by_2}\tilde{p}^{(i),(\tau,\bXi)}(t+h,s,\bx,\by_1,\cdot)\|_{B^{-\frac{2+\gamma}{3}}_{1,1}}dy_1\\
    &\stackrel{\eqref{ineq-dist-x-continuity}}{\leq} C(K)\|\bb_2\|_{L^\infty_t(B^{\beta_2}_{1,1})}\|u^{(i-1)}\|_{L^\infty_t(C^{2+\gamma}_{\mathrm{b},\dist})}h^{\frac{1+\gamma}{3}}(s-t-h)^{-1+\frac{\gamma}{2}},
\end{align*}
and
\begin{align*}
    &\int_{\R^d}\|D_{\by_2}\tilde{p}^{(i),(\tau,\bXi)}(t+h,s,\bx,\by_1,\cdot)(D_{\bx_1}(\tilde{\bb}_{2,T}(s,\cdot)\ast u^{(i-1)}_s)(\bm^{(i),(t,\bx)}_{s,t}(\bx))\\
    &\qquad-D_{\bx_1}(\tilde{\bb}_{2,T}(s,\cdot)\ast u^{(i-1)}_s)(\bm^{(i),(t,\bx)}_{s,t+h}(\bx)))(\by_1-\bm^{(i),(t,\bx),1}_{s,t+h}(\bx))\|_{B^{-\frac{2+\gamma}{3}}_{1,1}}dy_1\\
    &\leq C\|\bb_2\|_{L^\infty_t(B^{\beta_2}_{1,1})}\|u^{(i-1)}\|_{L^\infty_t(C^{2+\gamma}_{\mathrm{b},\dist})}\dist(\bx,\bm^{(i),(t,\bx)}_{t,t+h}(\bx))^{\gamma}\int_{\R^d}\|D_{\by_2}\tilde{p}^{(i),(\tau,\bXi)}(t+h,s,\bx,\by_1,\cdot)\|_{B^{-\frac{2+\gamma}{3}}_{1,1}}|\by_1-\bm^{(i),(t,\bx),1}_{s,t+h}(\bx)|d\by_1\\
    &\stackrel{\eqref{ineq-dist-x-continuity}}{\leq} C(K)\|\bb_2\|_{L^\infty_t(B^{\beta_2}_{1,1})}\|u^{(i-1)}\|_{L^\infty_t(C^{2+\gamma}_{\mathrm{b},\dist})}h^{\frac{\gamma}{3}}(s-t-h)^{-\frac{1}{2}+\frac{\gamma}{2}}.
\end{align*}

Combining the three estimates together, we derive
\begin{align*}
    &|I_{2,2,2}^{h,2,(\tau,\bXi)}(t,\bx)|\leq C(K)\|\bb_2\|_{L^\infty_t(B^{\beta_2}_{1,1})}\|u^{(i-1)}\|_{L^\infty_t(C^{2+\gamma}_{\mathrm{b},\dist})}\|u^{(i)}\|_{C^{2+\gamma}_{\mathrm{b},\dist}}\int_{t+h}^T\ind_{\{h>(s-t-h)^{\frac{3}{2}}\}}(s-t-h)^{-1+\frac{\gamma}{2}} ds.
\end{align*}

And finally, we obtain
\begin{align*}
    &|I_{2,2,2}^{h,2,(\tau,\bXi)}(t,\bx)|\leq C(K)\|\bb_2\|_{L^\infty_t(B^{\beta_2}_{1,1})}\|u^{(i-1)}\|_{L^\infty_t(C^{2+\gamma}_{\mathrm{b},\dist})}\|u^{(i)}\|_{C^{2+\gamma}_{\mathrm{b},\dist}}h^{\varepsilon}(T-t-h)^{\frac{\gamma}{2}-\frac{3\varepsilon}{2}}\xrightarrow[h\to0]{}0,\quad \varepsilon\ll1.
\end{align*}

\vspace{2mm}

With these estimates in hand, we conclude that $|u^{(i)}(t+h,\bx)-u^{(i)}(t,\bx)|\xrightarrow[h\to0]{}0$ for $(t,\bx)\in[0,T]\times K$.

\section{Refined constant in Proposition \ref{prop-schauder-linear}: elements of proof}
\label{appendix-constant-proof}

In this section, we detail the elements of proof in \cite{chaudruderaynalDegenerateSchauder} where an additional dependency on the Hölder moduli of the drifts appear in \eqref{def-constant-linear-schauder}. Firstly, proving the control \eqref{ineq-schauder-linear} consists in estimating the norm
\begin{align*}
    \begin{split}
        \|u\|_{L^\infty_t(C^{2+\gamma}_{\mathrm{b},\dist})}&\leq\sup_{(t,\bx)\in[0,T]\times\R^{2d}}\Big(|u(t,\bx)|+|D_{1}u(t,\bx)|+|D^2_{1}u(t,\bx)|\Big)\\
        &\quad+\sup_{t\in[0,T]}[D^2_{1}u(t,\cdot)]_{\gamma,\dist}+\sup_{(t,\bx_1)\in[0,T]\times\R^d}[u(t,\bx_1,\cdot)]_{2+\gamma,\dist}.
    \end{split}
\end{align*}

Note that this is exactly \eqref{ineq-v-alpha-2-norm} with regularity $2+\gamma$ replacing $v^{i,i-1}$ with $u$. In bounding these norms we precisely kept track of the additional dependencies on the drifts, see Lemma \ref{lemma-v-contraction}. Therefore, the estimates on the source term, the perturbation term and the discontinuity stay roughly the same. The first difference is that keeping the source term $f$ general, we do not need to play with the regularity as was done in Lemma \ref{lemma-v-contraction}. The second difference is that $v^{i,i-1}$ satifies the PDE \eqref{pde-contraction}, which does not involve the terminal term, which is present in the general PDE \ref{pde-linear-kol}. Therefore, we just need to handle the terminal term.

\vspace{2mm}

Regarding the supremum norms, we need to control
\begin{align*}
    \Big|\int_{\R^{2d}}\tilde{p}^{(i),(\tau,\bXi)}(t,T,\bx,\by)g(\by)d\by \Big|+\Big|\int_{\R^{2d}}D_{\bx_1}\tilde{p}^{(i),(\tau,\bXi)}(t,T,\bx,\by)g(\by)d\by \Big|+\Big|\int_{\R^{2d}}D_{\bx_1}^{2}\tilde{p}^{(i),(\tau,\bXi)}(t,T,\bx,\by)g(\by)d\by \Big|.
\end{align*}

Controls on this terms directly follow from \cite[Lemma 12]{chaudruderaynalDegenerateSchauder} without involving dependency on the Hölder moduli of $(\bF_k)_{k\geq1}$. Let us now discuss the Hölder norms. The off-diagonal diagonal contributions of the terminal condition when estimating $[D^2_{1}u(t,\cdot)]_{\gamma,\dist}+[u(t,\bx_1,\cdot)]_{2+\gamma,\dist}$ produces the dependency on $(\bF_k)_{k\geq1}$ since Lemma \ref{lemma-flow-properties} is used therein. This is not the case for the diagonal contributions of the terminal condition. Therefore, we reproduce the refined arguments of \cite[Lemma 12]{chaudruderaynalDegenerateSchauder} only in the off-diagonal regime.

\vspace{1mm}

$\triangleright$ Consider the off-diagonal regime: $T-t<c_0\dist(\bx,\bx')^2$. The terminal condition contribution in this regime in $[D^2_{1}u(t,\cdot)]_{\gamma,\dist}$ is the following one:
\begin{align*}
    \Big|\int_{\R^{2d}}\big(D_{\bx_1}^{2}\tilde{p}^{(i),(\tau,\bXi)}(t,T,\bx,\by)-D_{\bx_1}^{2}\tilde{p}^{(i),(\tau,\bXi')}(t,T,\bx',\by)\big)g(\by)d\by \Big|.
\end{align*}

Following the proof of \cite[Lemma 14, (5.7)-(5.11)]{chaudruderaynalDegenerateSchauder}, we have
\begin{align*}
    &\Big|\int_{\R^{2d}}\big(D_{\bx_1}^{2}\tilde{p}^{(i),(\tau,\bXi)}(t,T,\bx,\by)-D_{\bx_1}^{2}\tilde{p}^{(i),(\tau,\bXi')}(t,T,\bx',\by)\big)g(\by)d\by \Big|\Bigg|_{(\tau,\bXi,\bXi')=(t,\bx,\bx')}\\
    &\leq 4Cc_0^{\frac{\gamma}{2}}\|g\|_{C^{2+\gamma}_{\mathrm{b},\dist}}\dist(\bx,\bx')^{\gamma}+|D^{2}_{\bx_1}g(\btheta_{T,t}(\bx))-D^{2}_{\bx_1}g(\btheta_{T,t}(\bx'))|.
\end{align*}

By Lemma \ref{lemma-flow-properties}, we have
\begin{align*}
    |D^{2}_{\bx_1}g(\btheta_{T,t}(\bx))-D^{2}_{\bx_1}g(\btheta_{T,t}(\bx'))|&\leq\|D^{2}_{\bx_1}g\|_{C^{\gamma}_{\dist}}\dist(\btheta_{T,t}(\bx),\btheta_{T,t}(\bx'))^{\gamma}\\
    &\leq C\|g\|_{C^{2+\gamma}_{\dist}}\Big(\sum_{k=1}^{2}\|\bF_k\|_{L^\infty_t(C^{\theta_{\textnormal{weak}}^{k}}_{\dist})}\Big)^{\gamma}\Big(\dist(\bx,\bx')^{\gamma}+(T-t)^{\frac{\gamma}{2}}\Big)\\
    &\leq C\Big(1+c_0^{\frac{\gamma}{2}}\Big)\|g\|_{C^{2+\gamma}_{\dist}}\Big(\sum_{k=1}^{2}\|\bF_k\|_{L^\infty_t(C^{\theta_{\textnormal{weak}}^{k}}_{\dist})}\Big)^{\gamma}\dist(\bx,\bx')^{\gamma}.
\end{align*}

Thus,
\begin{align*}
    &\Big|\int_{\R^{2d}}\big(D_{\bx_1}^{2}\tilde{p}^{(i),(\tau,\bXi)}(t,T,\bx,\by)-D_{\bx_1}^{2}\tilde{p}^{(i),(\tau,\bXi')}(t,T,\bx',\by)\big)g(\by)d\by \Big|\Bigg|_{(\tau,\bXi,\bXi')=(t,\bx,\bx')}\\
    &\leq C\|g\|_{C^{2+\gamma}_{\mathrm{b},\dist}}\Bigg(c_0^{\frac{\gamma}{2}}+\Big(1+c_0^{\frac{\gamma}{2}}\Big)\Big(\sum_{k=1}^{2}\|\bF_k\|_{L^\infty_t(C^{\theta_{\textnormal{weak}}^{k}}_{\dist})}\Big)^{\gamma}\Bigg)\dist(\bx,\bx')^{\gamma}\\
    &\leq C\|g\|_{C^{2+\gamma}_{\mathrm{b},\dist}}\Bigg(1+\Big(\sum_{k=1}^{2}\|\bF_k\|_{L^\infty_t(C^{\theta_{\textnormal{weak}}^{k}}_{\dist})}\Big)^{\gamma}\Bigg)\dist(\bx,\bx')^{\gamma}.
\end{align*}

This is exactly a more precise expression of \cite[Lemma 14]{chaudruderaynalDegenerateSchauder}. Let us now consider the off-diagonal contribution in $[u(t,\bx_1,\cdot)]_{2+\gamma,\dist}$. In this case, we are led to bound
\begin{align*}
    \Big|\int_{\R^{2d}}\big(\tilde{p}^{(i),(\tau,\bXi)}(t,T,\bx,\by)-\tilde{p}^{(i),(\tau,\bXi')}(t,T,\bx',\by)\big)g(\by)d\by \Big|.
\end{align*}

By \cite[(5.16)-(5.19)]{chaudruderaynalDegenerateSchauder}, we have
\begin{align*}
    &\Big|\int_{\R^{2d}}\big(\tilde{p}^{(i),(\tau,\bXi)}(t,T,\bx,\by)-\tilde{p}^{(i),(\tau,\bXi')}(t,T,\bx',\by)\big)g(\by)d\by \Big|\Bigg|_{(\tau,\bXi,\bXi')=(t,\bx,\bx')}\\
    &\leq 4Cc_0^{1+\frac{\gamma}{2}}\|g\|_{C^{2+\gamma}_{\mathrm{b},\dist}}\dist(\bx,\bx')^{2+\gamma}+\frac{1}{2}\trace\Big(\big(D^{2}_{\bx_1}g(\btheta_{T,t}(\bx))-D^{2}_{\bx_1}g(\btheta_{T,t}(\bx'))\big)[\tilde{\bK}^{x}_{T,t}]_{1,1}\Big)\\
    &\quad+\frac{1}{2}\trace\Big(\big([\tilde{\bK}^{x}_{T,t}]_{1,1}-[\tilde{\bK}^{x'}_{T,t}]_{1,1}\big)D^{2}_{\bx_1}g(\btheta_{T,t}(\bx'))\Big).
\end{align*}

We apply Lemma \ref{lemma-flow-properties} and Lemma \ref{lemma-gaussian-density-bound} to the second term in the r.h.s. above:
\begin{align*}
    \frac{1}{2}\trace\Big(\big(D^{2}_{\bx_1}g(\btheta_{T,t}(\bx))-D^{2}_{\bx_1}g(\btheta_{T,t}(\bx'))\big)[\tilde{\bK}^{x}_{T,t}]_{1,1}\Big)&\leq C\|g\|_{C^{2+\gamma}_{\dist}}\dist(\btheta_{T,t}(\bx),\btheta_{T,t}(\bx'))^{\gamma}(T-t)\\
    &\leq Cc_0\|g\|_{C^{2+\gamma}_{\dist}}\Big(\sum_{k=1}^{2}\|\bF_k\|_{L^\infty_t(C^{\theta_{\textnormal{weak}}^{k}}_{\dist})}\Big)^{\gamma}\dist(\bx,\bx')^{2+\gamma}.
\end{align*}

Similarly, for the third term above:
\begin{align*}
    \frac{1}{2}\trace\Big(\big([\tilde{\bK}^{x}_{T,t}]_{1,1}-[\tilde{\bK}^{x'}_{T,t}]_{1,1}\big)D^{2}_{\bx_1}g(\btheta_{T,t}(\bx'))\Big)&\leq\|D^{2}_{\bx_1}g\|_{L^\infty}|[\tilde{\bK}^{x}_{T,t}]_{1,1}-[\tilde{\bK}^{x'}_{T,t}]_{1,1}|\\
    &\leq C\|g\|_{C^{2+\gamma}_{\mathrm{b},\dist}}\sum_{k=1}^{2}\|\bF_k\|_{L^\infty_t(C^{\theta_{\textnormal{weak}}^{k}}_{\dist})}\Big(\dist(\bx,\bx')^{\gamma}+(T-t)^{\frac{\gamma}{2}}\Big)(T-t)\\
    &\leq Cc_0\|g\|_{C^{2+\gamma}_{\mathrm{b},\dist}}\sum_{k=1}^{2}\|\bF_k\|_{L^\infty_t(C^{\theta_{\textnormal{weak}}^{k}}_{\dist})}\dist(\bx,\bx')^{2+\gamma}.
\end{align*}

Above, we again absorbed the negligible $c_0$ to the positive power into the general constant $C$. Combining the above controls, we obtain
\begin{align*}
    &\Big|\int_{\R^{2d}}\big(\tilde{p}^{(i),(\tau,\bXi)}(t,T,\bx,\by)-\tilde{p}^{(i),(\tau,\bXi')}(t,T,\bx',\by)\big)g(\by)d\by \Big|\Bigg|_{(\tau,\bXi,\bXi')=(t,\bx,\bx')}\\
    &\leq C\|g\|_{C^{2+\gamma}_{\mathrm{b},\dist}}\Bigg(c_0^{1+\frac{\gamma}{2}}+c_0\sum_{k=1}^{2}\|\bF_k\|_{L^\infty_t(C^{\theta_{\textnormal{weak}}^{k}}_{\dist})}+c_0\Big(\sum_{k=1}^{2}\|\bF_k\|_{L^\infty_t(C^{\theta_{\textnormal{weak}}^{k}}_{\dist})}\Big)^{\gamma}\Bigg)\dist(\bx,\bx')^{2+\gamma}.
\end{align*}

\vspace{1mm}

$\triangleright$ Let us note that the diagonal regime, $T-t\geq c_0\dist(\bx,\bx')^2$, always produces the large constant $c_0^{-\frac{3}{2}+\frac{\gamma}{2}}$, see, e.g., \eqref{ineq-D2v-1-source-loc-diag-final}. Precisely,
\begin{align*}
    &\Big|\int_{\R^{2d}}\big(D_{\bx_1}^{2}\tilde{p}^{(i),(\tau,\bXi)}(t,T,\bx,\by)-D_{\bx_1}^{2}\tilde{p}^{(i),(\tau,\tilde{\bXi}')}(t,T,\bx',\by)\big)g(\by)d\by \Big|\Bigg|_{(\tau,\bXi,\tilde{\bXi}')=(t,\bx,\bx)}\leq Cc_0^{-\frac{3}{2}+\frac{\gamma}{2}}\|g\|_{C^{2+\gamma}_{\mathrm{b},\dist}}\dist(\bx,\bx')^{\gamma}.
\end{align*}
and
\begin{align*}
    &\Big|\int_{\R^{2d}}\big(\tilde{p}^{(i),(\tau,\bXi)}(t,T,\bx,\by)-\tilde{p}^{(i),(\tau,\tilde{\bXi}')}(t,T,\bx',\by)\big)g(\by)d\by \Big|\Bigg|_{(\tau,\bXi,\tilde{\bXi}')=(t,\bx,\bx)}\leq Cc_0^{-\frac{3}{2}+\frac{\gamma}{2}}\|g\|_{C^{2+\gamma}_{\mathrm{b},\dist}}\dist(\bx,\bx')^{2+\gamma}.
\end{align*}

This gives us that globally in \eqref{def-constant-linear-schauder} we have
\begin{align*}
    \bar{C}^{\frac{1}{N}}=\frac{A_{1}\vee A_{2}}{1-C\big(c_0^{-\frac{3}{2}+\frac{\gamma}{2}}+c_0^{\frac{\gamma}{2}}+T_0^{\frac{\gamma}{2}}\big)\sum_{k=1}^{2}\|\bF_k\|_{L^\infty_t(C^{\theta_{\textnormal{weak}}^{k}}_{\dist})}-A_{3}},
\end{align*}
where
\begin{align*}
    A_{1}&:=C\Bigg(c_0^{-\frac{3}{2}+\frac{\gamma}{2}}+c_0\sum_{k=1}^{2}\|\bF_k\|_{L^\infty_t(C^{\theta_{\textnormal{weak}}^{k}}_{\dist})}+\Big(\sum_{k=1}^{2}\|\bF_k\|_{L^\infty_t(C^{\theta_{\textnormal{weak}}^{k}}_{\dist})}\Big)^{\gamma}\Bigg)\\
    A_{2}&:=C\Bigg(c_0^{-\frac{3}{2}+\frac{\gamma}{2}}+c_0\Big(\sum_{k=1}^{2}\|\bF_k\|_{L^\infty_t(C^{\theta_{\textnormal{weak}}^{k}}_{\dist})}\Big)^{\gamma}\Bigg)\\
    A_{3}&:=C\Bigg[c_0\sum_{k=1}^{2}\|\bF_k\|_{L^\infty_t(C^{\theta_{\textnormal{weak}}^{k}}_{\dist})}+c_0^{\frac{\gamma}{3}}\Bigg(1+\Big(\sum_{k=1}^{2}\|\bF_k\|_{L^\infty_t(C^{\theta_{\textnormal{weak}}^{k}}_{\dist})}\Big)^{\gamma}\Bigg)\Bigg],
\end{align*}
recalling that $A_1$ is linked to $g$ and $A_2$ is linked to $f$.

\printbibliography

\end{document}